\documentclass[a4paper,10pt]{amsart}
\usepackage[inner=23mm,outer=23mm,top=26mm,bottom=26mm,headsep=7mm]{geometry}
\usepackage[expansion=false]{microtype}
\usepackage{amsmath,amssymb,amsthm,mathtools,mathrsfs,booktabs,enumitem,needspace}
\usepackage{xcolor,tikz}
\usepackage[hidelinks]{hyperref}
\definecolor{GnineCategory}{RGB}{156,41,54}
\tikzset{gnine diagram/.style={
  x=1cm,y=1cm,semithick,
  baseline={([yshift=-.5ex]current bounding box.center)},
  every node/.style={inner sep=.5pt,text=black}}}
\allowdisplaybreaks[1]
\newtheorem{theorem}{Theorem}[section]
\newtheorem{proposition}[theorem]{Proposition}
\newtheorem{lemma}[theorem]{Lemma}
\newtheorem{corollary}[theorem]{Corollary}
\theoremstyle{definition}\newtheorem{definition}[theorem]{Definition}
\theoremstyle{remark}\newtheorem{remark}[theorem]{Remark}
\numberwithin{equation}{section}
\newcommand{\C}{\mathbb C}\newcommand{\Z}{\mathbb Z}
\newcommand{\N}{\mathbb Z_{\geq0}}
\newcommand{\ii}{\mathbf i}\newcommand{\jj}{\mathbf j}\newcommand{\kk}{\mathbf k}
\newcommand{\A}{\mathsf A}\newcommand{\F}{\mathsf F}
\newcommand{\eps}{\varepsilon}
\newcommand{\End}{\operatorname{End}}\newcommand{\Hom}{\operatorname{Hom}}
\newcommand{\Span}{\operatorname{span}_{\C}}\newcommand{\res}{\operatorname{res}}
\newcommand{\Std}{\operatorname{Std}}\newcommand{\Td}{\mathcal T^{\rm ud}}
\newcommand{\sh}{\operatorname{sh}}\newcommand{\Ind}{\operatorname{Ind}}
\newcommand{\Res}{\operatorname{Res}}\newcommand{\U}{\mathcal U^\imath}
\newcommand{\Q}{\mathcal Q_\kappa}
\newcommand{\cf}[2]{\left[#1\right]_{w^{#2}}}
\newcommand{\fix}{I^{\rm fix}}
\newcommand{\s}{\mathsf s}\newcommand{\ft}{\mathsf t}

\newcommand{\Btot}{\mathsf{B}}
\newcommand{\counit}{\mathsf{c}}
\newcommand{\unitmap}{\mathsf{u}}
\newcommand{\GnineBottom}[1]{node[anchor=north] {$\scriptstyle #1$}}

\newcommand{\GnineTop}[1]{node[anchor=south] {$\scriptstyle #1$}}

\newcommand{\GnineIdempotent}[1]{%
  \begin{tikzpicture}[gnine diagram,draw=#1]
    \draw[-] (0,-.3) \GnineBottom{i_n} -- (0,.3);
    \node at (.6,0) {$\cdots$};
    \draw[-] (1.2,-.3) \GnineBottom{i_1} -- (1.2,.3);
    \node[anchor=west,text=gray] at (1.4,0) {$\scriptstyle\kappa$};
  \end{tikzpicture}}

\newcommand{\GnineDot}[2]{%
  \begin{tikzpicture}[gnine diagram,draw=#1]
    \draw[-] (0,-.3) \GnineBottom{#2} -- (0,.3) \GnineTop{#2};
    \node[inner sep=0pt,text=#1] at (0,0) {$\scriptstyle\bullet$};
  \end{tikzpicture}}

\newcommand{\GnineCross}[3]{%
  \begin{tikzpicture}[gnine diagram,draw=#1]
    \draw[-] (-.3,-.3) \GnineBottom{#2} -- (.3,.3) \GnineTop{#2};
    \draw[-] (.3,-.3) \GnineBottom{#3} -- (-.3,.3) \GnineTop{#3};
  \end{tikzpicture}}

\newcommand{\GnineCapPath}[3]{%
  \draw[-,draw=#1] (-.25,-.15) \GnineBottom{#2}
    to[out=90,in=90,looseness=3] (.25,-.15) \GnineBottom{#3};}

\newcommand{\GnineCupPath}[3]{%
  \draw[-,draw=#1] (-.25,.15) \GnineTop{#2}
    to[out=-90,in=-90,looseness=3] (.25,.15) \GnineTop{#3};}

\newcommand{\GnineCapCup}[3]{%
  \begin{tikzpicture}[gnine diagram]
    \begin{scope}[yshift=-.4cm]
      \GnineCapPath{#1}{\tau #2}{#2}
    \end{scope}
    \begin{scope}[yshift=.4cm]
      \GnineCupPath{#1}{\tau #3}{#3}
    \end{scope}
  \end{tikzpicture}}

\newcommand{\GmorphismArrows}{%
 x_s e_{\ii}=\GnineDot{GnineCategory}{i_s},\qquad
 \psi_r e_{\ii}=\GnineCross{GnineCategory}{i_{r+1}}{i_r},\qquad
 \eps_r(\jj,\ii)=\GnineCapCup{GnineCategory}{i_r}{j_r}}

\newcommand{\GmorphismComposite}[1]{%
\begin{tikzpicture}[gnine diagram,draw=GnineCategory,x=.84cm,y=.76cm]
\node[anchor=north] at (0.6,0) {$\scriptstyle a$};
\node[anchor=north] at (0,0) {$\scriptstyle \tau a$};
\draw[-] (0,0) .. controls (0,0.5848) and (0.6,0.5848) .. (0.6,0);
\draw[-] (0,1.1) .. controls (0,0.5152) and (0.6,0.5152) .. (0.6,1.1);
\draw[-] (0.6,1.1) -- (0.6,1.22);
\draw[-] (0,1.1) -- (0,1.22);
\draw[-] (0.6,1.22) -- (0.6,1.56);
\draw[-] (0,1.22) -- (0,1.56);
\node[anchor=east] at (-.06,1.11) {$\scriptstyle \tau b$};
\node[anchor=west] at (.66,1.11) {$\scriptstyle b$};
\ifnum#1=0\relax
  \fill[GnineCategory] (0,1.53) circle (1.05pt);
  \node[anchor=east] at (-.06,1.53) {$\scriptstyle d$};
\else
  \fill[GnineCategory] (.6,1.53) circle (1.05pt);
  \node[anchor=west] at (.66,1.53) {$\scriptstyle d$};
\fi
\draw[-] (0,1.56) .. controls (0,2.1449) and (0.6,2.1449) .. (0.6,1.56);
\draw[-] (0,2.66) .. controls (0,2.0752) and (0.6,2.0752) .. (0.6,2.66);
\node[anchor=south] at (0.6,2.66) {$\scriptstyle c$};
\node[anchor=south] at (0,2.66) {$\scriptstyle \tau c$};
\end{tikzpicture}}

\tikzset{Grel diagram/.style={gnine diagram,draw=GnineCategory,x=.92cm,y=.79cm}}

\newcommand{\GnineRelSixA}{%
\begin{tikzpicture}[Grel diagram]
\node[anchor=north] at (0.6,0) {$\scriptstyle a$};
\node[anchor=north] at (0,0) {$\scriptstyle b$};
\draw[-] (0.6,0) -- (0.6,0.34);
\draw[-] (0,0) -- (0,0.34);
\fill[GnineCategory] (0,0.17) circle (1.05pt);
\draw[-] (0.6,0.34) -- (0,0.94);
\draw[-] (0,0.34) -- (0.6,0.94);
\node[anchor=south] at (0.6,0.94) {$\scriptstyle b$};
\node[anchor=south] at (0,0.94) {$\scriptstyle a$};
\end{tikzpicture}}
\newcommand{\GnineRelSixB}{%
\begin{tikzpicture}[Grel diagram]
\node[anchor=north] at (0.6,0) {$\scriptstyle a$};
\node[anchor=north] at (0,0) {$\scriptstyle b$};
\draw[-] (0.6,0) -- (0,0.6);
\draw[-] (0,0) -- (0.6,0.6);
\draw[-] (0.6,0.6) -- (0.6,0.94);
\draw[-] (0,0.6) -- (0,0.94);
\fill[GnineCategory] (0.6,0.77) circle (1.05pt);
\node[anchor=south] at (0.6,0.94) {$\scriptstyle b$};
\node[anchor=south] at (0,0.94) {$\scriptstyle a$};
\end{tikzpicture}}
\newcommand{\GnineRelSixC}{%
\begin{tikzpicture}[Grel diagram]
\node[anchor=north] at (0.6,0) {$\scriptstyle a$};
\node[anchor=north] at (0,0) {$\scriptstyle b$};
\draw[-] (0.6,0) -- (0,0.6);
\draw[-] (0,0) -- (0.6,0.6);
\draw[-] (0.6,0.6) -- (0.6,0.94);
\draw[-] (0,0.6) -- (0,0.94);
\fill[GnineCategory] (0,0.77) circle (1.05pt);
\node[anchor=south] at (0.6,0.94) {$\scriptstyle b$};
\node[anchor=south] at (0,0.94) {$\scriptstyle a$};
\end{tikzpicture}}
\newcommand{\GnineRelSixD}{%
\begin{tikzpicture}[Grel diagram]
\node[anchor=north] at (0.6,0) {$\scriptstyle a$};
\node[anchor=north] at (0,0) {$\scriptstyle b$};
\draw[-] (0.6,0) -- (0.6,0.34);
\draw[-] (0,0) -- (0,0.34);
\fill[GnineCategory] (0.6,0.17) circle (1.05pt);
\draw[-] (0.6,0.34) -- (0,0.94);
\draw[-] (0,0.34) -- (0.6,0.94);
\node[anchor=south] at (0.6,0.94) {$\scriptstyle b$};
\node[anchor=south] at (0,0.94) {$\scriptstyle a$};
\end{tikzpicture}}
\newcommand{\GnineRelSixId}{%
\begin{tikzpicture}[Grel diagram]
\node[anchor=north] at (0.6,0) {$\scriptstyle a$};
\node[anchor=north] at (0,0) {$\scriptstyle b$};
\draw[-] (0.6,0) -- (0.6,0.6);
\draw[-] (0,0) -- (0,0.6);
\node[anchor=south] at (0.6,0.6) {$\scriptstyle a$};
\node[anchor=south] at (0,0.6) {$\scriptstyle b$};
\end{tikzpicture}}
\newcommand{\GnineRelSixCup}{%
\begin{tikzpicture}[Grel diagram]
\node[anchor=north] at (0.6,0) {$\scriptstyle a$};
\node[anchor=north] at (0,0) {$\scriptstyle \tau a$};
\draw[-] (0,0) .. controls (0,0.5848) and (0.6,0.5848) .. (0.6,0);
\draw[-] (0,1.1) .. controls (0,0.5152) and (0.6,0.5152) .. (0.6,1.1);
\node[anchor=south] at (0.6,1.1) {$\scriptstyle \tau a$};
\node[anchor=south] at (0,1.1) {$\scriptstyle a$};
\end{tikzpicture}}

\newcommand{\GnineRelSevenAa}{%
\begin{tikzpicture}[Grel diagram]
\node[anchor=north] at (0.6,0) {$\scriptstyle i_r$};
\node[anchor=north] at (0,0) {$\scriptstyle \tau i_r$};
\draw[-] (0,0) .. controls (0,0.5848) and (0.6,0.5848) .. (0.6,0);
\draw[-] (0,1.1) .. controls (0,0.5152) and (0.6,0.5152) .. (0.6,1.1);
\draw[-] (0.6,1.1) -- (0.6,1.44);
\draw[-] (0,1.1) -- (0,1.44);
\fill[GnineCategory] (0.6,1.27) circle (1.05pt);
\node[anchor=south] at (0.6,1.44) {$\scriptstyle j_r$};
\node[anchor=south] at (0,1.44) {$\scriptstyle \tau j_r$};
\end{tikzpicture}}
\newcommand{\GnineRelSevenAb}{%
\begin{tikzpicture}[Grel diagram]
\node[anchor=north] at (0.6,0) {$\scriptstyle i_r$};
\node[anchor=north] at (0,0) {$\scriptstyle \tau i_r$};
\draw[-] (0,0) .. controls (0,0.5848) and (0.6,0.5848) .. (0.6,0);
\draw[-] (0,1.1) .. controls (0,0.5152) and (0.6,0.5152) .. (0.6,1.1);
\draw[-] (0.6,1.1) -- (0.6,1.44);
\draw[-] (0,1.1) -- (0,1.44);
\fill[GnineCategory] (0,1.27) circle (1.05pt);
\node[anchor=south] at (0.6,1.44) {$\scriptstyle j_r$};
\node[anchor=south] at (0,1.44) {$\scriptstyle \tau j_r$};
\end{tikzpicture}}
\newcommand{\GnineRelSevenAc}{%
\begin{tikzpicture}[Grel diagram]
\node[anchor=north] at (0.6,0) {$\scriptstyle i_r$};
\node[anchor=north] at (0,0) {$\scriptstyle \tau i_r$};
\draw[-] (0.6,0) -- (0.6,0.34);
\draw[-] (0,0) -- (0,0.34);
\fill[GnineCategory] (0.6,0.17) circle (1.05pt);
\draw[-] (0,0.34) .. controls (0,0.9248) and (0.6,0.9248) .. (0.6,0.34);
\draw[-] (0,1.44) .. controls (0,0.8552) and (0.6,0.8552) .. (0.6,1.44);
\node[anchor=south] at (0.6,1.44) {$\scriptstyle j_r$};
\node[anchor=south] at (0,1.44) {$\scriptstyle \tau j_r$};
\end{tikzpicture}}
\newcommand{\GnineRelSevenAd}{%
\begin{tikzpicture}[Grel diagram]
\node[anchor=north] at (0.6,0) {$\scriptstyle i_r$};
\node[anchor=north] at (0,0) {$\scriptstyle \tau i_r$};
\draw[-] (0.6,0) -- (0.6,0.34);
\draw[-] (0,0) -- (0,0.34);
\fill[GnineCategory] (0,0.17) circle (1.05pt);
\draw[-] (0,0.34) .. controls (0,0.9248) and (0.6,0.9248) .. (0.6,0.34);
\draw[-] (0,1.44) .. controls (0,0.8552) and (0.6,0.8552) .. (0.6,1.44);
\node[anchor=south] at (0.6,1.44) {$\scriptstyle j_r$};
\node[anchor=south] at (0,1.44) {$\scriptstyle \tau j_r$};
\end{tikzpicture}}

\newcommand{\GnineRelEightAa}{%
\begin{tikzpicture}[Grel diagram,x=.77cm,y=.66cm]
\node[anchor=north] at (1.2,0) {$\scriptstyle a$};
\node[anchor=north] at (0.6,0) {$\scriptstyle b$};
\node[anchor=north] at (0,0) {$\scriptstyle \tau a$};
\draw[-] (1.2,0) -- (1.2,0.6);
\draw[-] (0.6,0) -- (0,0.6);
\draw[-] (0,0) -- (0.6,0.6);
\draw[-] (0.6,0.6) .. controls (0.6,1.1848) and (1.2,1.1848) .. (1.2,0.6);
\draw[-] (0.6,1.7) .. controls (0.6,1.1152) and (1.2,1.1152) .. (1.2,1.7);
\draw[-] (0,0.6) -- (0,1.7);
\draw[-] (0,1.7) .. controls (0,2.2849) and (0.6,2.2849) .. (0.6,1.7);
\draw[-] (0,2.8) .. controls (0,2.2152) and (0.6,2.2152) .. (0.6,2.8);
\draw[-] (1.2,1.7) -- (1.2,2.8);
\node[anchor=south] at (1.2,2.8) {$\scriptstyle b$};
\node[anchor=south] at (0.6,2.8) {$\scriptstyle c$};
\node[anchor=south] at (0,2.8) {$\scriptstyle \tau c$};
\end{tikzpicture}}
\newcommand{\GnineRelEightAb}{%
\begin{tikzpicture}[Grel diagram,x=.77cm,y=.66cm]
\node[anchor=north] at (1.2,0) {$\scriptstyle a$};
\node[anchor=north] at (0.6,0) {$\scriptstyle b$};
\node[anchor=north] at (0,0) {$\scriptstyle \tau a$};
\draw[-] (1.2,0) -- (0.6,0.6);
\draw[-] (0.6,0) -- (1.2,0.6);
\draw[-] (0,0) -- (0,0.6);
\draw[-] (0,0.6) .. controls (0,1.1848) and (0.6,1.1848) .. (0.6,0.6);
\draw[-] (0,1.7) .. controls (0,1.1152) and (0.6,1.1152) .. (0.6,1.7);
\draw[-] (1.2,0.6) -- (1.2,1.7);
\node[anchor=south] at (1.2,1.7) {$\scriptstyle b$};
\node[anchor=south] at (0.6,1.7) {$\scriptstyle c$};
\node[anchor=south] at (0,1.7) {$\scriptstyle \tau c$};
\end{tikzpicture}}
\newcommand{\GnineRelEightBa}{%
\begin{tikzpicture}[Grel diagram,x=.77cm,y=.66cm]
\node[anchor=north] at (1.2,0) {$\scriptstyle a$};
\node[anchor=north] at (0.6,0) {$\scriptstyle b$};
\node[anchor=north] at (0,0) {$\scriptstyle \tau b$};
\draw[-] (0,0) .. controls (0,0.5848) and (0.6,0.5848) .. (0.6,0);
\draw[-] (0,1.1) .. controls (0,0.5152) and (0.6,0.5152) .. (0.6,1.1);
\draw[-] (1.2,0) -- (1.2,1.1);
\draw[-] (0.6,1.1) .. controls (0.6,1.6848) and (1.2,1.6848) .. (1.2,1.1);
\draw[-] (0.6,2.2) .. controls (0.6,1.6152) and (1.2,1.6152) .. (1.2,2.2);
\draw[-] (0,1.1) -- (0,2.2);
\draw[-] (1.2,2.2) -- (1.2,2.8);
\draw[-] (0.6,2.2) -- (0,2.8);
\draw[-] (0,2.2) -- (0.6,2.8);
\node[anchor=south] at (1.2,2.8) {$\scriptstyle c$};
\node[anchor=south] at (0.6,2.8) {$\scriptstyle a$};
\node[anchor=south] at (0,2.8) {$\scriptstyle \tau c$};
\end{tikzpicture}}
\newcommand{\GnineRelEightBb}{%
\begin{tikzpicture}[Grel diagram,x=.77cm,y=.66cm]
\node[anchor=north] at (1.2,0) {$\scriptstyle a$};
\node[anchor=north] at (0.6,0) {$\scriptstyle b$};
\node[anchor=north] at (0,0) {$\scriptstyle \tau b$};
\draw[-] (0,0) .. controls (0,0.5848) and (0.6,0.5848) .. (0.6,0);
\draw[-] (0,1.1) .. controls (0,0.5152) and (0.6,0.5152) .. (0.6,1.1);
\draw[-] (1.2,0) -- (1.2,1.1);
\draw[-] (1.2,1.1) -- (0.6,1.7);
\draw[-] (0.6,1.1) -- (1.2,1.7);
\draw[-] (0,1.1) -- (0,1.7);
\node[anchor=south] at (1.2,1.7) {$\scriptstyle c$};
\node[anchor=south] at (0.6,1.7) {$\scriptstyle a$};
\node[anchor=south] at (0,1.7) {$\scriptstyle \tau c$};
\end{tikzpicture}}
\newcommand{\GnineRelEightCa}{%
\begin{tikzpicture}[Grel diagram,x=.77cm,y=.66cm]
\node[anchor=north] at (1.2,0) {$\scriptstyle a$};
\node[anchor=north] at (0.6,0) {$\scriptstyle b$};
\node[anchor=north] at (0,0) {$\scriptstyle \tau a$};
\draw[-] (1.2,0) -- (0.6,0.6);
\draw[-] (0.6,0) -- (1.2,0.6);
\draw[-] (0,0) -- (0,0.6);
\draw[-] (0,0.6) .. controls (0,1.1848) and (0.6,1.1848) .. (0.6,0.6);
\draw[-] (0,1.7) .. controls (0,1.1152) and (0.6,1.1152) .. (0.6,1.7);
\draw[-] (1.2,0.6) -- (1.2,1.7);
\draw[-] (0.6,1.7) .. controls (0.6,2.2849) and (1.2,2.2849) .. (1.2,1.7);
\draw[-] (0.6,2.8) .. controls (0.6,2.2152) and (1.2,2.2152) .. (1.2,2.8);
\draw[-] (0,1.7) -- (0,2.8);
\node[anchor=south] at (1.2,2.8) {$\scriptstyle c$};
\node[anchor=south] at (0.6,2.8) {$\scriptstyle \tau c$};
\node[anchor=south] at (0,2.8) {$\scriptstyle b$};
\end{tikzpicture}}
\newcommand{\GnineRelEightCb}{%
\begin{tikzpicture}[Grel diagram,x=.77cm,y=.66cm]
\node[anchor=north] at (1.2,0) {$\scriptstyle a$};
\node[anchor=north] at (0.6,0) {$\scriptstyle b$};
\node[anchor=north] at (0,0) {$\scriptstyle \tau a$};
\draw[-] (1.2,0) -- (1.2,0.6);
\draw[-] (0.6,0) -- (0,0.6);
\draw[-] (0,0) -- (0.6,0.6);
\draw[-] (0.6,0.6) .. controls (0.6,1.1848) and (1.2,1.1848) .. (1.2,0.6);
\draw[-] (0.6,1.7) .. controls (0.6,1.1152) and (1.2,1.1152) .. (1.2,1.7);
\draw[-] (0,0.6) -- (0,1.7);
\node[anchor=south] at (1.2,1.7) {$\scriptstyle c$};
\node[anchor=south] at (0.6,1.7) {$\scriptstyle \tau c$};
\node[anchor=south] at (0,1.7) {$\scriptstyle b$};
\end{tikzpicture}}
\newcommand{\GnineRelEightDa}{%
\begin{tikzpicture}[Grel diagram,x=.77cm,y=.66cm]
\node[anchor=north] at (1.2,0) {$\scriptstyle a$};
\node[anchor=north] at (0.6,0) {$\scriptstyle \tau a$};
\node[anchor=north] at (0,0) {$\scriptstyle b$};
\draw[-] (0.6,0) .. controls (0.6,0.5848) and (1.2,0.5848) .. (1.2,0);
\draw[-] (0.6,1.1) .. controls (0.6,0.5152) and (1.2,0.5152) .. (1.2,1.1);
\draw[-] (0,0) -- (0,1.1);
\draw[-] (0,1.1) .. controls (0,1.6848) and (0.6,1.6848) .. (0.6,1.1);
\draw[-] (0,2.2) .. controls (0,1.6152) and (0.6,1.6152) .. (0.6,2.2);
\draw[-] (1.2,1.1) -- (1.2,2.2);
\draw[-] (1.2,2.2) -- (0.6,2.8);
\draw[-] (0.6,2.2) -- (1.2,2.8);
\draw[-] (0,2.2) -- (0,2.8);
\node[anchor=south] at (1.2,2.8) {$\scriptstyle c$};
\node[anchor=south] at (0.6,2.8) {$\scriptstyle b$};
\node[anchor=south] at (0,2.8) {$\scriptstyle \tau c$};
\end{tikzpicture}}
\newcommand{\GnineRelEightDb}{%
\begin{tikzpicture}[Grel diagram,x=.77cm,y=.66cm]
\node[anchor=north] at (1.2,0) {$\scriptstyle a$};
\node[anchor=north] at (0.6,0) {$\scriptstyle \tau a$};
\node[anchor=north] at (0,0) {$\scriptstyle b$};
\draw[-] (0.6,0) .. controls (0.6,0.5848) and (1.2,0.5848) .. (1.2,0);
\draw[-] (0.6,1.1) .. controls (0.6,0.5152) and (1.2,0.5152) .. (1.2,1.1);
\draw[-] (0,0) -- (0,1.1);
\draw[-] (1.2,1.1) -- (1.2,1.7);
\draw[-] (0.6,1.1) -- (0,1.7);
\draw[-] (0,1.1) -- (0.6,1.7);
\node[anchor=south] at (1.2,1.7) {$\scriptstyle c$};
\node[anchor=south] at (0.6,1.7) {$\scriptstyle b$};
\node[anchor=south] at (0,1.7) {$\scriptstyle \tau c$};
\end{tikzpicture}}

\newcommand{\GnineRelNineAa}{%
\begin{tikzpicture}[Grel diagram,x=.88cm,y=.72cm]
\node[anchor=north] at (1.2,0) {$\scriptstyle a$};
\node[anchor=north] at (0.6,0) {$\scriptstyle b$};
\node[anchor=north] at (0,0) {$\scriptstyle \tau b$};
\draw[-] (0,0) .. controls (0,0.5848) and (0.6,0.5848) .. (0.6,0);
\draw[-] (0,1.1) .. controls (0,0.5152) and (0.6,0.5152) .. (0.6,1.1);
\draw[-] (1.2,0) -- (1.2,1.1);
\draw[-] (0.6,1.1) .. controls (0.6,1.6848) and (1.2,1.6848) .. (1.2,1.1);
\draw[-] (0.6,2.2) .. controls (0.6,1.6152) and (1.2,1.6152) .. (1.2,2.2);
\draw[-] (0,1.1) -- (0,2.2);
\draw[-] (0,2.2) .. controls (0,2.7849) and (0.6,2.7849) .. (0.6,2.2);
\draw[-] (0,3.3) .. controls (0,2.7152) and (0.6,2.7152) .. (0.6,3.3);
\draw[-] (1.2,2.2) -- (1.2,3.3);
\node[anchor=south] at (1.2,3.3) {$\scriptstyle a$};
\node[anchor=south] at (0.6,3.3) {$\scriptstyle c$};
\node[anchor=south] at (0,3.3) {$\scriptstyle \tau c$};
\end{tikzpicture}}
\newcommand{\GnineRelNineAb}{%
\begin{tikzpicture}[Grel diagram,x=.88cm,y=.72cm]
\node[anchor=north] at (1.2,0) {$\scriptstyle a$};
\node[anchor=north] at (0.6,0) {$\scriptstyle b$};
\node[anchor=north] at (0,0) {$\scriptstyle \tau b$};
\draw[-] (0,0) .. controls (0,0.5848) and (0.6,0.5848) .. (0.6,0);
\draw[-] (0,1.1) .. controls (0,0.5152) and (0.6,0.5152) .. (0.6,1.1);
\draw[-] (1.2,0) -- (1.2,1.1);
\node[anchor=south] at (1.2,1.1) {$\scriptstyle a$};
\node[anchor=south] at (0.6,1.1) {$\scriptstyle c$};
\node[anchor=south] at (0,1.1) {$\scriptstyle \tau c$};
\end{tikzpicture}}
\newcommand{\GnineRelNineBa}{%
\begin{tikzpicture}[Grel diagram,x=.88cm,y=.72cm]
\node[anchor=north] at (1.2,0) {$\scriptstyle a$};
\node[anchor=north] at (0.6,0) {$\scriptstyle \tau a$};
\node[anchor=north] at (0,0) {$\scriptstyle b$};
\draw[-] (0.6,0) .. controls (0.6,0.5848) and (1.2,0.5848) .. (1.2,0);
\draw[-] (0.6,1.1) .. controls (0.6,0.5152) and (1.2,0.5152) .. (1.2,1.1);
\draw[-] (0,0) -- (0,1.1);
\draw[-] (0,1.1) .. controls (0,1.6848) and (0.6,1.6848) .. (0.6,1.1);
\draw[-] (0,2.2) .. controls (0,1.6152) and (0.6,1.6152) .. (0.6,2.2);
\draw[-] (1.2,1.1) -- (1.2,2.2);
\draw[-] (0.6,2.2) .. controls (0.6,2.7849) and (1.2,2.7849) .. (1.2,2.2);
\draw[-] (0.6,3.3) .. controls (0.6,2.7152) and (1.2,2.7152) .. (1.2,3.3);
\draw[-] (0,2.2) -- (0,3.3);
\node[anchor=south] at (1.2,3.3) {$\scriptstyle c$};
\node[anchor=south] at (0.6,3.3) {$\scriptstyle \tau c$};
\node[anchor=south] at (0,3.3) {$\scriptstyle b$};
\end{tikzpicture}}
\newcommand{\GnineRelNineBb}{%
\begin{tikzpicture}[Grel diagram,x=.88cm,y=.72cm]
\node[anchor=north] at (1.2,0) {$\scriptstyle a$};
\node[anchor=north] at (0.6,0) {$\scriptstyle \tau a$};
\node[anchor=north] at (0,0) {$\scriptstyle b$};
\draw[-] (0.6,0) .. controls (0.6,0.5848) and (1.2,0.5848) .. (1.2,0);
\draw[-] (0.6,1.1) .. controls (0.6,0.5152) and (1.2,0.5152) .. (1.2,1.1);
\draw[-] (0,0) -- (0,1.1);
\node[anchor=south] at (1.2,1.1) {$\scriptstyle c$};
\node[anchor=south] at (0.6,1.1) {$\scriptstyle \tau c$};
\node[anchor=south] at (0,1.1) {$\scriptstyle b$};
\end{tikzpicture}}

\newcommand{\GnineRelTenAa}{%
\begin{tikzpicture}[Grel diagram]
\node[anchor=north] at (0.6,0) {$\scriptstyle a$};
\node[anchor=north] at (0,0) {$\scriptstyle \tau a$};
\draw[-] (0.6,0) -- (0,0.6);
\draw[-] (0,0) -- (0.6,0.6);
\draw[-] (0,0.6) .. controls (0,1.1848) and (0.6,1.1848) .. (0.6,0.6);
\draw[-] (0,1.7) .. controls (0,1.1152) and (0.6,1.1152) .. (0.6,1.7);
\node[anchor=south] at (0.6,1.7) {$\scriptstyle b$};
\node[anchor=south] at (0,1.7) {$\scriptstyle \tau b$};
\end{tikzpicture}}
\newcommand{\GnineRelTenAb}{%
\begin{tikzpicture}[Grel diagram]
\node[anchor=north] at (0.6,0) {$\scriptstyle a$};
\node[anchor=north] at (0,0) {$\scriptstyle \tau a$};
\draw[-] (0.6,0) -- (0.6,0.34);
\draw[-] (0,0) -- (0,0.34);
\fill[GnineCategory] (0,0.17) circle (1.05pt);
\node[anchor=east] at (-0.055,0.17) {$\scriptstyle t$};
\draw[-] (0,0.34) .. controls (0,0.9249) and (0.6,0.9249) .. (0.6,0.34);
\draw[-] (0,1.44) .. controls (0,0.8552) and (0.6,0.8552) .. (0.6,1.44);
\node[anchor=south] at (0.6,1.44) {$\scriptstyle b$};
\node[anchor=south] at (0,1.44) {$\scriptstyle \tau b$};
\end{tikzpicture}}
\newcommand{\GnineRelTenBa}{%
\begin{tikzpicture}[Grel diagram]
\node[anchor=north] at (0.6,0) {$\scriptstyle a$};
\node[anchor=north] at (0,0) {$\scriptstyle \tau a$};
\draw[-] (0,0) .. controls (0,0.5848) and (0.6,0.5848) .. (0.6,0);
\draw[-] (0,1.1) .. controls (0,0.5152) and (0.6,0.5152) .. (0.6,1.1);
\draw[-] (0.6,1.1) -- (0,1.7);
\draw[-] (0,1.1) -- (0.6,1.7);
\node[anchor=south] at (0.6,1.7) {$\scriptstyle b$};
\node[anchor=south] at (0,1.7) {$\scriptstyle \tau b$};
\end{tikzpicture}}
\newcommand{\GnineRelTenBb}{%
\begin{tikzpicture}[Grel diagram]
\node[anchor=north] at (0.6,0) {$\scriptstyle a$};
\node[anchor=north] at (0,0) {$\scriptstyle \tau a$};
\draw[-] (0,0) .. controls (0,0.5848) and (0.6,0.5848) .. (0.6,0);
\draw[-] (0,1.1) .. controls (0,0.5152) and (0.6,0.5152) .. (0.6,1.1);
\draw[-] (0.6,1.1) -- (0.6,1.44);
\draw[-] (0,1.1) -- (0,1.44);
\fill[GnineCategory] (0,1.27) circle (1.05pt);
\node[anchor=east] at (-0.055,1.27) {$\scriptstyle t$};
\node[anchor=south] at (0.6,1.44) {$\scriptstyle b$};
\node[anchor=south] at (0,1.44) {$\scriptstyle \tau b$};
\end{tikzpicture}}

\newcommand{\GnineRelElevenA}{%
\begin{tikzpicture}[Grel diagram]
\node[anchor=north] at (0.6,0) {$\scriptstyle p$};
\node[anchor=north] at (0,0) {$\scriptstyle \tau p$};
\draw[-] (0.6,0) -- (0,0.6);
\draw[-] (0,0) -- (0.6,0.6);
\draw[-] (0.6,0.6) -- (0,1.2);
\draw[-] (0,0.6) -- (0.6,1.2);
\node[anchor=south] at (0.6,1.2) {$\scriptstyle p$};
\node[anchor=south] at (0,1.2) {$\scriptstyle \tau p$};
\end{tikzpicture}}
\newcommand{\GnineRelElevenH}{%
\begin{tikzpicture}[Grel diagram]
\node[anchor=north] at (0.6,0) {$\scriptstyle p$};
\node[anchor=north] at (0,0) {$\scriptstyle \tau p$};
\draw[-] (0.6,0) -- (0.6,0.65);
\draw[-] (0,0) -- (0,0.65);
\draw[densely dotted] (0,0.325) -- (0.82,0.325);
\fill[GnineCategory] (0,0.325) circle (.8pt);
\fill[GnineCategory] (0.6,0.325) circle (.8pt);
\node[anchor=west,fill=white,draw=gray,line width=.3pt,inner sep=1.5pt] at (0.82,0.325) {$\scriptstyle H_{\tau p,p}(x_{r+1},x_r)$};
\node[anchor=south] at (0.6,0.65) {$\scriptstyle p$};
\node[anchor=south] at (0,0.65) {$\scriptstyle \tau p$};
\end{tikzpicture}}
\newcommand{\GnineRelElevenB}{%
\begin{tikzpicture}[Grel diagram]
\node[anchor=north] at (0.6,0) {$\scriptstyle p$};
\node[anchor=north] at (0,0) {$\scriptstyle \tau p$};
\draw[-] (0.6,0) -- (0.6,0.34);
\draw[-] (0,0) -- (0,0.34);
\fill[GnineCategory] (0,0.17) circle (1.05pt);
\node[anchor=east] at (-0.055,0.17) {$\scriptstyle B$};
\draw[-] (0,0.34) .. controls (0,0.9249) and (0.6,0.9249) .. (0.6,0.34);
\draw[-] (0,1.44) .. controls (0,0.8552) and (0.6,0.8552) .. (0.6,1.44);
\draw[-] (0.6,1.44) -- (0.6,1.78);
\draw[-] (0,1.44) -- (0,1.78);
\fill[GnineCategory] (0,1.61) circle (1.05pt);
\node[anchor=east] at (-0.055,1.61) {$\scriptstyle A$};
\node[anchor=south] at (0.6,1.78) {$\scriptstyle p$};
\node[anchor=south] at (0,1.78) {$\scriptstyle \tau p$};
\end{tikzpicture}}

\newcommand{\GnineRelTwelveA}{%
\begin{tikzpicture}[Grel diagram]
\node[anchor=north] at (0.6,0) {$\scriptstyle a$};
\node[anchor=north] at (0,0) {$\scriptstyle b$};
\draw[-] (0.6,0) -- (0,0.6);
\draw[-] (0,0) -- (0.6,0.6);
\draw[-] (0.6,0.6) -- (0,1.2);
\draw[-] (0,0.6) -- (0.6,1.2);
\node[anchor=south] at (0.6,1.2) {$\scriptstyle a$};
\node[anchor=south] at (0,1.2) {$\scriptstyle b$};
\end{tikzpicture}}
\newcommand{\GnineRelTwelveH}{%
\begin{tikzpicture}[Grel diagram]
\node[anchor=north] at (0.6,0) {$\scriptstyle a$};
\node[anchor=north] at (0,0) {$\scriptstyle b$};
\draw[-] (0.6,0) -- (0.6,0.65);
\draw[-] (0,0) -- (0,0.65);
\draw[densely dotted] (0,0.325) -- (0.82,0.325);
\fill[GnineCategory] (0,0.325) circle (.8pt);
\fill[GnineCategory] (0.6,0.325) circle (.8pt);
\node[anchor=west,fill=white,draw=gray,line width=.3pt,inner sep=1.5pt] at (0.82,0.325) {$\scriptstyle H_{b,a}(x_{r+1},x_r)$};
\node[anchor=south] at (0.6,0.65) {$\scriptstyle a$};
\node[anchor=south] at (0,0.65) {$\scriptstyle b$};
\end{tikzpicture}}

\newcommand{\GnineRelThirteenA}{%
\begin{tikzpicture}[Grel diagram,x=.88cm,y=.72cm]
\node[anchor=north] at (1.2,0) {$\scriptstyle i$};
\node[anchor=north] at (0.6,0) {$\scriptstyle j$};
\node[anchor=north] at (0,0) {$\scriptstyle k$};
\draw[-] (1.2,0) -- (1.2,0.6);
\draw[-] (0.6,0) -- (0,0.6);
\draw[-] (0,0) -- (0.6,0.6);
\draw[-] (1.2,0.6) -- (0.6,1.2);
\draw[-] (0.6,0.6) -- (1.2,1.2);
\draw[-] (0,0.6) -- (0,1.2);
\draw[-] (1.2,1.2) -- (1.2,1.8);
\draw[-] (0.6,1.2) -- (0,1.8);
\draw[-] (0,1.2) -- (0.6,1.8);
\node[anchor=south] at (1.2,1.8) {$\scriptstyle k$};
\node[anchor=south] at (0.6,1.8) {$\scriptstyle j$};
\node[anchor=south] at (0,1.8) {$\scriptstyle i$};
\end{tikzpicture}}
\newcommand{\GnineRelThirteenB}{%
\begin{tikzpicture}[Grel diagram,x=.88cm,y=.72cm]
\node[anchor=north] at (1.2,0) {$\scriptstyle i$};
\node[anchor=north] at (0.6,0) {$\scriptstyle j$};
\node[anchor=north] at (0,0) {$\scriptstyle k$};
\draw[-] (1.2,0) -- (0.6,0.6);
\draw[-] (0.6,0) -- (1.2,0.6);
\draw[-] (0,0) -- (0,0.6);
\draw[-] (1.2,0.6) -- (1.2,1.2);
\draw[-] (0.6,0.6) -- (0,1.2);
\draw[-] (0,0.6) -- (0.6,1.2);
\draw[-] (1.2,1.2) -- (0.6,1.8);
\draw[-] (0.6,1.2) -- (1.2,1.8);
\draw[-] (0,1.2) -- (0,1.8);
\node[anchor=south] at (1.2,1.8) {$\scriptstyle k$};
\node[anchor=south] at (0.6,1.8) {$\scriptstyle j$};
\node[anchor=south] at (0,1.8) {$\scriptstyle i$};
\end{tikzpicture}}
\newcommand{\GnineRelThirteenId}{%
\begin{tikzpicture}[Grel diagram,x=.88cm,y=.72cm]
\node[anchor=north] at (1.2,0) {$\scriptstyle i$};
\node[anchor=north] at (0.6,0) {$\scriptstyle j$};
\node[anchor=north] at (0,0) {$\scriptstyle k$};
\draw[-] (1.2,0) -- (1.2,0.6);
\draw[-] (0.6,0) -- (0.6,0.6);
\draw[-] (0,0) -- (0,0.6);
\node[anchor=south] at (1.2,0.6) {$\scriptstyle i$};
\node[anchor=south] at (0.6,0.6) {$\scriptstyle j$};
\node[anchor=south] at (0,0.6) {$\scriptstyle k$};
\end{tikzpicture}}

\newcommand{\GnineRelFourteenLeftA}{%
\begin{tikzpicture}[Grel diagram,x=.88cm,y=.72cm]
\node[anchor=north] at (1.2,0) {$\scriptstyle i$};
\node[anchor=north] at (0.6,0) {$\scriptstyle \tau i$};
\node[anchor=north] at (0,0) {$\scriptstyle k$};
\draw[-] (1.2,0) -- (1.2,0.6);
\draw[-] (0.6,0) -- (0,0.6);
\draw[-] (0,0) -- (0.6,0.6);
\draw[-] (1.2,0.6) -- (0.6,1.2);
\draw[-] (0.6,0.6) -- (1.2,1.2);
\draw[-] (0,0.6) -- (0,1.2);
\draw[-] (1.2,1.2) -- (1.2,1.8);
\draw[-] (0.6,1.2) -- (0,1.8);
\draw[-] (0,1.2) -- (0.6,1.8);
\node[anchor=south] at (1.2,1.8) {$\scriptstyle k$};
\node[anchor=south] at (0.6,1.8) {$\scriptstyle \tau i$};
\node[anchor=south] at (0,1.8) {$\scriptstyle i$};
\end{tikzpicture}}
\newcommand{\GnineRelFourteenLeftB}{%
\begin{tikzpicture}[Grel diagram,x=.88cm,y=.72cm]
\node[anchor=north] at (1.2,0) {$\scriptstyle i$};
\node[anchor=north] at (0.6,0) {$\scriptstyle \tau i$};
\node[anchor=north] at (0,0) {$\scriptstyle k$};
\draw[-] (1.2,0) -- (0.6,0.6);
\draw[-] (0.6,0) -- (1.2,0.6);
\draw[-] (0,0) -- (0,0.6);
\draw[-] (1.2,0.6) -- (1.2,1.2);
\draw[-] (0.6,0.6) -- (0,1.2);
\draw[-] (0,0.6) -- (0.6,1.2);
\draw[-] (1.2,1.2) -- (0.6,1.8);
\draw[-] (0.6,1.2) -- (1.2,1.8);
\draw[-] (0,1.2) -- (0,1.8);
\node[anchor=south] at (1.2,1.8) {$\scriptstyle k$};
\node[anchor=south] at (0.6,1.8) {$\scriptstyle \tau i$};
\node[anchor=south] at (0,1.8) {$\scriptstyle i$};
\end{tikzpicture}}
\newcommand{\GnineRelFourteenLeftCup}{%
\begin{tikzpicture}[Grel diagram,x=.88cm,y=.72cm]
\node[anchor=north] at (1.2,0) {$\scriptstyle i$};
\node[anchor=north] at (0.6,0) {$\scriptstyle \tau i$};
\node[anchor=north] at (0,0) {$\scriptstyle k$};
\draw[-] (0.6,0) .. controls (0.6,0.5848) and (1.2,0.5848) .. (1.2,0);
\draw[-] (0.6,1.1) .. controls (0.6,0.5152) and (1.2,0.5152) .. (1.2,1.1);
\draw[-] (0,0) -- (0,1.1);
\draw[-] (0,1.1) .. controls (0,1.6848) and (0.6,1.6848) .. (0.6,1.1);
\draw[-] (0,2.2) .. controls (0,1.6152) and (0.6,1.6152) .. (0.6,2.2);
\draw[-] (1.2,1.1) -- (1.2,2.2);
\node[anchor=south] at (1.2,2.2) {$\scriptstyle k$};
\node[anchor=south] at (0.6,2.2) {$\scriptstyle \tau i$};
\node[anchor=south] at (0,2.2) {$\scriptstyle i$};
\end{tikzpicture}}
\newcommand{\GnineRelFourteenRightA}{%
\begin{tikzpicture}[Grel diagram,x=.88cm,y=.72cm]
\node[anchor=north] at (1.2,0) {$\scriptstyle i$};
\node[anchor=north] at (0.6,0) {$\scriptstyle j$};
\node[anchor=north] at (0,0) {$\scriptstyle \tau j$};
\draw[-] (1.2,0) -- (1.2,0.6);
\draw[-] (0.6,0) -- (0,0.6);
\draw[-] (0,0) -- (0.6,0.6);
\draw[-] (1.2,0.6) -- (0.6,1.2);
\draw[-] (0.6,0.6) -- (1.2,1.2);
\draw[-] (0,0.6) -- (0,1.2);
\draw[-] (1.2,1.2) -- (1.2,1.8);
\draw[-] (0.6,1.2) -- (0,1.8);
\draw[-] (0,1.2) -- (0.6,1.8);
\node[anchor=south] at (1.2,1.8) {$\scriptstyle \tau j$};
\node[anchor=south] at (0.6,1.8) {$\scriptstyle j$};
\node[anchor=south] at (0,1.8) {$\scriptstyle i$};
\end{tikzpicture}}
\newcommand{\GnineRelFourteenRightB}{%
\begin{tikzpicture}[Grel diagram,x=.88cm,y=.72cm]
\node[anchor=north] at (1.2,0) {$\scriptstyle i$};
\node[anchor=north] at (0.6,0) {$\scriptstyle j$};
\node[anchor=north] at (0,0) {$\scriptstyle \tau j$};
\draw[-] (1.2,0) -- (0.6,0.6);
\draw[-] (0.6,0) -- (1.2,0.6);
\draw[-] (0,0) -- (0,0.6);
\draw[-] (1.2,0.6) -- (1.2,1.2);
\draw[-] (0.6,0.6) -- (0,1.2);
\draw[-] (0,0.6) -- (0.6,1.2);
\draw[-] (1.2,1.2) -- (0.6,1.8);
\draw[-] (0.6,1.2) -- (1.2,1.8);
\draw[-] (0,1.2) -- (0,1.8);
\node[anchor=south] at (1.2,1.8) {$\scriptstyle \tau j$};
\node[anchor=south] at (0.6,1.8) {$\scriptstyle j$};
\node[anchor=south] at (0,1.8) {$\scriptstyle i$};
\end{tikzpicture}}
\newcommand{\GnineRelFourteenRightCup}{%
\begin{tikzpicture}[Grel diagram,x=.88cm,y=.72cm]
\node[anchor=north] at (1.2,0) {$\scriptstyle i$};
\node[anchor=north] at (0.6,0) {$\scriptstyle j$};
\node[anchor=north] at (0,0) {$\scriptstyle \tau j$};
\draw[-] (0,0) .. controls (0,0.5848) and (0.6,0.5848) .. (0.6,0);
\draw[-] (0,1.1) .. controls (0,0.5152) and (0.6,0.5152) .. (0.6,1.1);
\draw[-] (1.2,0) -- (1.2,1.1);
\draw[-] (0.6,1.1) .. controls (0.6,1.6848) and (1.2,1.6848) .. (1.2,1.1);
\draw[-] (0.6,2.2) .. controls (0.6,1.6152) and (1.2,1.6152) .. (1.2,2.2);
\draw[-] (0,1.1) -- (0,2.2);
\node[anchor=south] at (1.2,2.2) {$\scriptstyle \tau j$};
\node[anchor=south] at (0.6,2.2) {$\scriptstyle j$};
\node[anchor=south] at (0,2.2) {$\scriptstyle i$};
\end{tikzpicture}}

\newcommand{\GnineRelFifteenA}{%
\begin{tikzpicture}[Grel diagram,x=.88cm,y=.72cm]
\node[anchor=north] at (1.2,0) {$\scriptstyle p$};
\node[anchor=north] at (0.6,0) {$\scriptstyle \tau p$};
\node[anchor=north] at (0,0) {$\scriptstyle p$};
\draw[-] (1.2,0) -- (1.2,0.6);
\draw[-] (0.6,0) -- (0,0.6);
\draw[-] (0,0) -- (0.6,0.6);
\draw[-] (1.2,0.6) -- (0.6,1.2);
\draw[-] (0.6,0.6) -- (1.2,1.2);
\draw[-] (0,0.6) -- (0,1.2);
\draw[-] (1.2,1.2) -- (1.2,1.8);
\draw[-] (0.6,1.2) -- (0,1.8);
\draw[-] (0,1.2) -- (0.6,1.8);
\node[anchor=south] at (1.2,1.8) {$\scriptstyle p$};
\node[anchor=south] at (0.6,1.8) {$\scriptstyle \tau p$};
\node[anchor=south] at (0,1.8) {$\scriptstyle p$};
\end{tikzpicture}}
\newcommand{\GnineRelFifteenB}{%
\begin{tikzpicture}[Grel diagram,x=.88cm,y=.72cm]
\node[anchor=north] at (1.2,0) {$\scriptstyle p$};
\node[anchor=north] at (0.6,0) {$\scriptstyle \tau p$};
\node[anchor=north] at (0,0) {$\scriptstyle p$};
\draw[-] (1.2,0) -- (0.6,0.6);
\draw[-] (0.6,0) -- (1.2,0.6);
\draw[-] (0,0) -- (0,0.6);
\draw[-] (1.2,0.6) -- (1.2,1.2);
\draw[-] (0.6,0.6) -- (0,1.2);
\draw[-] (0,0.6) -- (0.6,1.2);
\draw[-] (1.2,1.2) -- (0.6,1.8);
\draw[-] (0.6,1.2) -- (1.2,1.8);
\draw[-] (0,1.2) -- (0,1.8);
\node[anchor=south] at (1.2,1.8) {$\scriptstyle p$};
\node[anchor=south] at (0.6,1.8) {$\scriptstyle \tau p$};
\node[anchor=south] at (0,1.8) {$\scriptstyle p$};
\end{tikzpicture}}
\newcommand{\GnineRelFifteenId}{%
\begin{tikzpicture}[Grel diagram,x=.88cm,y=.72cm]
\node[anchor=north] at (1.2,0) {$\scriptstyle p$};
\node[anchor=north] at (0.6,0) {$\scriptstyle \tau p$};
\node[anchor=north] at (0,0) {$\scriptstyle p$};
\draw[-] (1.2,0) -- (1.2,0.6);
\draw[-] (0.6,0) -- (0.6,0.6);
\draw[-] (0,0) -- (0,0.6);
\node[anchor=south] at (1.2,0.6) {$\scriptstyle p$};
\node[anchor=south] at (0.6,0.6) {$\scriptstyle \tau p$};
\node[anchor=south] at (0,0.6) {$\scriptstyle p$};
\end{tikzpicture}}
\newcommand{\GnineRelFifteenLeft}{%
\begin{tikzpicture}[Grel diagram,x=.88cm,y=.72cm]
\node[anchor=north] at (1.2,0) {$\scriptstyle p$};
\node[anchor=north] at (0.6,0) {$\scriptstyle \tau p$};
\node[anchor=north] at (0,0) {$\scriptstyle p$};
\draw[-] (0,0) .. controls (0,0.5848) and (0.6,0.5848) .. (0.6,0);
\draw[-] (0,1.1) .. controls (0,0.5152) and (0.6,0.5152) .. (0.6,1.1);
\draw[-] (1.2,0) -- (1.2,1.1);
\draw[-] (0.6,1.1) .. controls (0.6,1.6848) and (1.2,1.6848) .. (1.2,1.1);
\draw[-] (0.6,2.2) .. controls (0.6,1.6152) and (1.2,1.6152) .. (1.2,2.2);
\draw[-] (0,1.1) -- (0,2.2);
\node[anchor=south] at (1.2,2.2) {$\scriptstyle p$};
\node[anchor=south] at (0.6,2.2) {$\scriptstyle \tau p$};
\node[anchor=south] at (0,2.2) {$\scriptstyle p$};
\end{tikzpicture}}
\newcommand{\GnineRelFifteenRight}{%
\begin{tikzpicture}[Grel diagram,x=.88cm,y=.72cm]
\node[anchor=north] at (1.2,0) {$\scriptstyle p$};
\node[anchor=north] at (0.6,0) {$\scriptstyle \tau p$};
\node[anchor=north] at (0,0) {$\scriptstyle p$};
\draw[-] (0.6,0) .. controls (0.6,0.5848) and (1.2,0.5848) .. (1.2,0);
\draw[-] (0.6,1.1) .. controls (0.6,0.5152) and (1.2,0.5152) .. (1.2,1.1);
\draw[-] (0,0) -- (0,1.1);
\draw[-] (0,1.1) .. controls (0,1.6848) and (0.6,1.6848) .. (0.6,1.1);
\draw[-] (0,2.2) .. controls (0,1.6152) and (0.6,1.6152) .. (0.6,2.2);
\draw[-] (1.2,1.1) -- (1.2,2.2);
\node[anchor=south] at (1.2,2.2) {$\scriptstyle p$};
\node[anchor=south] at (0.6,2.2) {$\scriptstyle \tau p$};
\node[anchor=south] at (0,2.2) {$\scriptstyle p$};
\end{tikzpicture}}
\newcommand{\GbraidDotsPlus}[3]{%
\begin{tikzpicture}[Grel diagram,x=.88cm,y=.72cm]
\node[anchor=north] at (1.2,0) {$\scriptstyle p$};
\node[anchor=north] at (0.6,0) {$\scriptstyle \tau p$};
\node[anchor=north] at (0,0) {$\scriptstyle p$};
\draw[-] (1.2,0) -- (1.2,0.34);
\draw[-] (0.6,0) -- (0.6,0.34);
\draw[-] (0,0) -- (0,0.34);
\fill[GnineCategory] (1.2,0.17) circle (1.05pt);
\node[anchor=west] at (1.255,0.17) {$\scriptstyle #3$};
\draw[-] (1.2,0.34) -- (1.2,0.68);
\draw[-] (0.6,0.34) -- (0.6,0.68);
\draw[-] (0,0.34) -- (0,0.68);
\fill[GnineCategory] (0,0.51) circle (1.05pt);
\node[anchor=east] at (-0.055,0.51) {$\scriptstyle #2$};
\draw[-] (0,0.68) .. controls (0,1.2649) and (0.6,1.2649) .. (0.6,0.68);
\draw[-] (0,1.78) .. controls (0,1.1952) and (0.6,1.1952) .. (0.6,1.78);
\draw[-] (1.2,0.68) -- (1.2,1.78);
\draw[-] (1.2,1.78) -- (1.2,2.12);
\draw[-] (0.6,1.78) -- (0.6,2.12);
\draw[-] (0,1.78) -- (0,2.12);
\fill[GnineCategory] (0,1.95) circle (1.05pt);
\node[anchor=east] at (-0.055,1.95) {$\scriptstyle #1$};
\node[anchor=south] at (1.2,2.12) {$\scriptstyle p$};
\node[anchor=south] at (0.6,2.12) {$\scriptstyle \tau p$};
\node[anchor=south] at (0,2.12) {$\scriptstyle p$};
\end{tikzpicture}}
\newcommand{\GnineRelFifteenPlus}{\GbraidDotsPlus{A}{B}{C}}
\newcommand{\GbraidDotsMinus}[3]{%
\begin{tikzpicture}[Grel diagram,x=.88cm,y=.72cm]
\node[anchor=north] at (1.2,0) {$\scriptstyle p$};
\node[anchor=north] at (0.6,0) {$\scriptstyle \tau p$};
\node[anchor=north] at (0,0) {$\scriptstyle p$};
\draw[-] (1.2,0) -- (1.2,0.34);
\draw[-] (0.6,0) -- (0.6,0.34);
\draw[-] (0,0) -- (0,0.34);
\fill[GnineCategory] (0.6,0.17) circle (1.05pt);
\node[anchor=east] at (0.545,0.17) {$\scriptstyle #3$};
\draw[-] (0.6,0.34) .. controls (0.6,0.9249) and (1.2,0.9249) .. (1.2,0.34);
\draw[-] (0.6,1.44) .. controls (0.6,0.8552) and (1.2,0.8552) .. (1.2,1.44);
\draw[-] (0,0.34) -- (0,1.44);
\draw[-] (1.2,1.44) -- (1.2,1.78);
\draw[-] (0.6,1.44) -- (0.6,1.78);
\draw[-] (0,1.44) -- (0,1.78);
\fill[GnineCategory] (0.6,1.61) circle (1.05pt);
\node[anchor=east] at (0.545,1.61) {$\scriptstyle #2$};
\draw[-] (1.2,1.78) -- (1.2,2.12);
\draw[-] (0.6,1.78) -- (0.6,2.12);
\draw[-] (0,1.78) -- (0,2.12);
\fill[GnineCategory] (0,1.95) circle (1.05pt);
\node[anchor=east] at (-0.055,1.95) {$\scriptstyle #1$};
\node[anchor=south] at (1.2,2.12) {$\scriptstyle p$};
\node[anchor=south] at (0.6,2.12) {$\scriptstyle \tau p$};
\node[anchor=south] at (0,2.12) {$\scriptstyle p$};
\end{tikzpicture}}
\newcommand{\GnineRelFifteenMinus}{\GbraidDotsMinus{A}{B}{C}}
\newcommand{\KFourId}{%
\begin{tikzpicture}[Grel diagram,x=.88cm,y=.72cm]
\node[anchor=north] at (1.2,0) {$\scriptstyle 0$};
\node[anchor=north] at (0.6,0) {$\scriptstyle 3$};
\node[anchor=north] at (0,0) {$\scriptstyle 0$};
\draw[-] (1.2,0) -- (1.2,0.6);
\draw[-] (0.6,0) -- (0.6,0.6);
\draw[-] (0,0) -- (0,0.6);
\node[anchor=south] at (1.2,0.6) {$\scriptstyle 0$};
\node[anchor=south] at (0.6,0.6) {$\scriptstyle 3$};
\node[anchor=south] at (0,0.6) {$\scriptstyle 0$};
\end{tikzpicture}}
\newcommand{\KFourLeft}{%
\begin{tikzpicture}[Grel diagram,x=.88cm,y=.72cm]
\node[anchor=north] at (1.2,0) {$\scriptstyle 0$};
\node[anchor=north] at (0.6,0) {$\scriptstyle 3$};
\node[anchor=north] at (0,0) {$\scriptstyle 0$};
\draw[-] (0,0) .. controls (0,0.5848) and (0.6,0.5848) .. (0.6,0);
\draw[-] (0,1.1) .. controls (0,0.5152) and (0.6,0.5152) .. (0.6,1.1);
\draw[-] (1.2,0) -- (1.2,1.1);
\draw[-] (0.6,1.1) .. controls (0.6,1.6848) and (1.2,1.6848) .. (1.2,1.1);
\draw[-] (0.6,2.2) .. controls (0.6,1.6152) and (1.2,1.6152) .. (1.2,2.2);
\draw[-] (0,1.1) -- (0,2.2);
\node[anchor=south] at (1.2,2.2) {$\scriptstyle 0$};
\node[anchor=south] at (0.6,2.2) {$\scriptstyle 3$};
\node[anchor=south] at (0,2.2) {$\scriptstyle 0$};
\end{tikzpicture}}
\newcommand{\KFourRight}{%
\begin{tikzpicture}[Grel diagram,x=.88cm,y=.72cm]
\node[anchor=north] at (1.2,0) {$\scriptstyle 0$};
\node[anchor=north] at (0.6,0) {$\scriptstyle 3$};
\node[anchor=north] at (0,0) {$\scriptstyle 0$};
\draw[-] (0.6,0) .. controls (0.6,0.5848) and (1.2,0.5848) .. (1.2,0);
\draw[-] (0.6,1.1) .. controls (0.6,0.5152) and (1.2,0.5152) .. (1.2,1.1);
\draw[-] (0,0) -- (0,1.1);
\draw[-] (0,1.1) .. controls (0,1.6848) and (0.6,1.6848) .. (0.6,1.1);
\draw[-] (0,2.2) .. controls (0,1.6152) and (0.6,1.6152) .. (0.6,2.2);
\draw[-] (1.2,1.1) -- (1.2,2.2);
\node[anchor=south] at (1.2,2.2) {$\scriptstyle 0$};
\node[anchor=south] at (0.6,2.2) {$\scriptstyle 3$};
\node[anchor=south] at (0,2.2) {$\scriptstyle 0$};
\end{tikzpicture}}
\newcommand{\KFourBraidA}{%
\begin{tikzpicture}[Grel diagram,x=.88cm,y=.72cm]
\node[anchor=north] at (1.2,0) {$\scriptstyle 1$};
\node[anchor=north] at (0.6,0) {$\scriptstyle 3$};
\node[anchor=north] at (0,0) {$\scriptstyle 1$};
\draw[-] (1.2,0) -- (1.2,0.6);
\draw[-] (0.6,0) -- (0,0.6);
\draw[-] (0,0) -- (0.6,0.6);
\draw[-] (1.2,0.6) -- (0.6,1.2);
\draw[-] (0.6,0.6) -- (1.2,1.2);
\draw[-] (0,0.6) -- (0,1.2);
\draw[-] (1.2,1.2) -- (1.2,1.8);
\draw[-] (0.6,1.2) -- (0,1.8);
\draw[-] (0,1.2) -- (0.6,1.8);
\node[anchor=south] at (1.2,1.8) {$\scriptstyle 1$};
\node[anchor=south] at (0.6,1.8) {$\scriptstyle 3$};
\node[anchor=south] at (0,1.8) {$\scriptstyle 1$};
\end{tikzpicture}}
\newcommand{\KFourBraidB}{%
\begin{tikzpicture}[Grel diagram,x=.88cm,y=.72cm]
\node[anchor=north] at (1.2,0) {$\scriptstyle 1$};
\node[anchor=north] at (0.6,0) {$\scriptstyle 3$};
\node[anchor=north] at (0,0) {$\scriptstyle 1$};
\draw[-] (1.2,0) -- (0.6,0.6);
\draw[-] (0.6,0) -- (1.2,0.6);
\draw[-] (0,0) -- (0,0.6);
\draw[-] (1.2,0.6) -- (1.2,1.2);
\draw[-] (0.6,0.6) -- (0,1.2);
\draw[-] (0,0.6) -- (0.6,1.2);
\draw[-] (1.2,1.2) -- (0.6,1.8);
\draw[-] (0.6,1.2) -- (1.2,1.8);
\draw[-] (0,1.2) -- (0,1.8);
\node[anchor=south] at (1.2,1.8) {$\scriptstyle 1$};
\node[anchor=south] at (0.6,1.8) {$\scriptstyle 3$};
\node[anchor=south] at (0,1.8) {$\scriptstyle 1$};
\end{tikzpicture}}
\newcommand{\KFourDotted}[1]{%
\begin{tikzpicture}[Grel diagram,x=.88cm,y=.72cm]
\node[anchor=north] at (1.2,0) {$\scriptstyle 1$};
\node[anchor=north] at (0.6,0) {$\scriptstyle 3$};
\node[anchor=north] at (0,0) {$\scriptstyle 1$};
\draw[-] (0,0) -- (0,1.8);
\draw[-] (0.6,0) -- (0.6,0.35);
\draw[-] (1.2,0) -- (1.2,0.35);
\draw[-] (0.6,0.35) .. controls (0.6,0.9349) and (1.2,0.9349) .. (1.2,0.35);
\draw[-] (0.6,1.45) .. controls (0.6,0.8651) and (1.2,0.8651) .. (1.2,1.45);
\draw[-] (0.6,1.45) -- (0.6,1.8);
\draw[-] (1.2,1.45) -- (1.2,1.8);
\ifcase#1\or
 \fill[GnineCategory] (0,1.625) circle (1.2pt);
\or
 \fill[GnineCategory] (0.6,1.625) circle (1.2pt);
\or
 \fill[GnineCategory] (0.6,0.175) circle (1.2pt);
\fi
\node[anchor=south] at (1.2,1.8) {$\scriptstyle 1$};
\node[anchor=south] at (0.6,1.8) {$\scriptstyle 3$};
\node[anchor=south] at (0,1.8) {$\scriptstyle 1$};
\end{tikzpicture}}
\newcommand{\KFourSingle}[1]{%
 \begin{tikzpicture}[Grel diagram,x=.88cm,y=.72cm]
 \foreach \x/\vtx in {0/0,.6/3,1.2/0}{
   \node[anchor=north] at (\x,0) {$\scriptstyle \vtx$};
   \node[anchor=south] at (\x,1.10) {$\scriptstyle \vtx$};}
 \ifnum#1=1\relax
   \draw (0,0)--(0,1.10);
   \def\offset{.528cm}%
 \else
   \draw (1.2,0)--(1.2,1.10);
   \def\offset{0cm}%
 \fi
 \begin{scope}[xshift=\offset]
 \draw (0,0) .. controls (0,.5848) and (.6,.5848) .. (.6,0);
 \draw (0,1.1) .. controls (0,.5152) and (.6,.5152) .. (.6,1.1);
 \end{scope}
 \end{tikzpicture}}
\newcommand{\KFourOne}{\KFourSingle{1}}
\newcommand{\KFourTwo}{\KFourSingle{2}}

\newcommand{\KfixedLoop}[1]{%
\begin{tikzpicture}[gnine diagram,draw=GnineCategory,x=.88cm,y=.73cm]
 \draw (0,0)\GnineBottom{2} .. controls (0,.585) and (.6,.585) .. (.6,0)\GnineBottom{2};
 \draw (0,2.38)\GnineTop{2} .. controls (0,1.795) and (.6,1.795) .. (.6,2.38)\GnineTop{2};
 \draw (0,1.19) .. controls (0,.46) and (.6,.46) .. (.6,1.19)
     .. controls (.6,1.92) and (0,1.92) .. cycle;
 \node[anchor=east] at (-.04,1.19) {$\scriptstyle #1$};
 \node[anchor=west] at (.64,1.19) {$\scriptstyle #1$};
\end{tikzpicture}}
\newcommand{\BMW}{\operatorname{BMW}}
\newcommand{\AK}{\mathcal{AK}}
\newcommand{\CK}{\mathcal{CK}}
\theoremstyle{plain}
\newtheorem{mainthm}{Theorem}

\theoremstyle{definition}
\newtheorem{worked}{Example}

\colorlet{ink}{black}
\newcommand{\HH}{\operatorname{Hom}}
\newcommand{\EE}{\operatorname{End}}
\newcommand{\uu}{\mathcal U^\imath}
\newcommand{\one}{\mathbf 1}
\newcommand{\cT}{\mathcal T}
\newcommand{\da}{\delta}
\title[Graded cyclotomic BMW algebras and projectives]
{Graded cyclotomic BMW algebras and the $\imath$-canonical basis\\
at roots of unity}
\author[M. Gao]{Mengmeng Gao}
\author[H. Rui]{Hebing Rui}
\author[L. Song]{Linliang Song}
\hypersetup{pdftitle={Graded cyclotomic BMW algebras and the i-canonical basis at roots of unity},
pdfauthor={Mengmeng Gao, Hebing Rui, Linliang Song},
pdfkeywords={affine Kauffman category, cyclotomic BMW algebra, graded triangular basis, quantum symmetric pair, i-canonical basis, singular Soergel bimodules}}

\date{}
\begin{document}
\begin{abstract}
We prove a graded analogue of Ariki's theorem for cyclotomic
Birman--Murakami--Wenzl algebras over $\C$ with $3\leq
e=\operatorname{ord}(q_0^2)<\infty$ and $\mathbf u\in(sq_0^{2\Z})^\ell$,
$s\in\{1,q_0\}$. At every positive level $\ell$ we allow repeated
cyclotomic parameters and both admissible values of the BMW parameter $t$.

The classes of self-dual indecomposable projectives for the cyclotomic
Kauffman category correspond to the $\imath$-canonical basis of an
irreducible highest weight module of type~$A_{e-1}^{(1)}$ restricted to a
coideal subalgebra. Inversion of dot eigenvalues determines the diagram
involution, and the choice of $t$ determines the coideal parameters. We express
the graded decomposition numbers of cell modules in terms of those for
cyclotomic Hecke algebras and the coefficients of the $\imath$-canonical
basis in the ordinary canonical basis.

A cyclotomic quotient of a principal $2$-representation of the
$\imath$-Kac--Moody $2$-category gives the grading. Pairs of up--down
tableaux index a homogeneous basis of each morphism space and a graded
cellular basis at each rank. We give a homogeneous presentation of the
endomorphism algebras and a graded triangular basis with cyclotomic
quiver Hecke algebras as strata. Using singular Soergel bimodules, we
prove that lower-rank standard sections in self-dual indecomposable
projectives have strictly positive shifts.
\end{abstract}
\maketitle
\tableofcontents

\section{Introduction}\label{sec:introduction}

We determine the graded decomposition numbers of the cell modules for
cyclotomic Birman--Murakami--Wenzl (BMW) algebras over $\C$ when $q_0^2$
has finite order $e\geq3$. The cyclotomic parameters all lie in
$q_0^{2\Z}$ or all in $q_0^{1+2\Z}$ and may repeat. At each level we
treat both admissible values of $t$. Here $TE=ET=t^{-1}E$ for the
crossing $T$ and cup--cap $E$. Our formula involves two
bases of the irreducible highest weight module $V(\Lambda)$ of affine
type~$A$. The ordinary canonical basis labels the indecomposable
projectives for cyclotomic Hecke algebras. We identify the classes of
self-dual indecomposable projectives for the cyclotomic Kauffman category
with the $\imath$-canonical basis of Bao and Wang~\cite{BWcanonical}. For
each $n$ we determine which simple modules of this category are nonzero
at rank $n$. Their projective covers evaluated at $n$ give all
indecomposable projectives of the cyclotomic BMW algebra of rank $n$, up
to grading shift.

\subsection{Decomposition numbers and the rank filtration}

Ariki~\cite{Ariki} proved the decomposition-number part of the conjecture
of Lascoux, Leclerc and Thibon~\cite{LLT} by identifying the classes of
indecomposable projectives for cyclotomic Hecke algebras with the
canonical basis at $v=1$. Brundan and Kleshchev~\cite{BKgraded} proved
the graded analogue. A canonical basis element $b$ labels a projective
for the Hecke algebra of rank
$\operatorname{ht}(\Lambda-\operatorname{wt}(b))$.

For the cyclotomic BMW algebras of H\"aring-Oldenburg~\cite{HO}, a
multipartition of size $r$ labels cell modules at ranks
$r,r+2,r+4,\ldots$. Rui and Xu~\cite[Definition~2.27 and
Theorem~4.19]{RX} introduced the $\mathbf u$-admissibility condition and
constructed a weakly cellular basis under this condition. They also
classified the simple modules~\cite[Theorem~5.3]{RX}. Rui and
Si~\cite{RSiBMW} gave a recursive formula for the Gram determinants of
the cell modules. When a cell form is singular and nonzero, its
determinant does not determine its rank, the dimension of the
corresponding simple module. More generally, one seeks the multiplicity
of each simple module in each cell module. At level one, Rui and
Song~\cite{RuiSong} related the ungraded decomposition numbers over $\C$
to tilting multiplicities for quantum groups of types $B$, $C$ and $D$.
For $t=\pm q_0^a$ with $a\in\Z$, their calculation at roots of
unity assumes $\operatorname{ord}(q_0^2)\geq29$.

For Hecke parameter $q_0^2$ and cyclotomic parameters
$u_1,\ldots,u_\ell$, the node in row $i$, column $j$ and component $b$
has content $c=u_bq_0^{2(j-i)}$. In an up--down tableau the corresponding
entry is $c$ for an addition and $c^{-1}$ for a
removal~\cite[(3.2)--(3.3)]{RX}. By Rui and
Si~\cite[Theorem~3.17]{RSiBMW} these are the diagonal entries of the
triangular action of the Jucys--Murphy elements on the cell modules. The
same eigenvalue can therefore record either step.

Gao, Rui and Song~\cite{Basis} introduced the affine Kauffman category
and its cyclotomic quotients. With the circle parameters specialized, the
endomorphism algebra of the object $n$ is the affine BMW algebra on $n$
strands~\cite[Theorem~5.3]{Basis}. Under $\mathbf u$-admissibility the
endomorphism algebra of $n$ in the cyclotomic quotient is the cyclotomic
BMW algebra~\cite[Corollary~6.22]{Basis}. Cups and caps connect the
ranks. At rank $r$ the quotient by morphisms factoring through smaller
ranks is a cyclotomic Hecke algebra. Inducing its indecomposable
projectives gives the standard modules of the cyclotomic Kauffman
category.

In the ungraded setting Gao, Rui and Song~\cite[Proposition~6.6 and
Theorem~6.8]{GRSTri} proved weak triangularity and identified the
complexified Grothendieck group of modules admitting finite standard
filtrations with a highest weight module restricted to a Lie subalgebra.
On an inversion-stable orbit this subalgebra is generated by $e_i+f_{\tau
i}$, where $e_i,f_i$ are Chevalley generators and inversion induces
$\tau$~\cite[Theorem~5.14 and \S6.3]{GRSTri}. They proposed a relation
between the decomposition numbers of cyclotomic BMW algebras and
$\imath$-canonical bases~\cite[Introduction]{GRSTri}.

We prove that $[P_b]$ corresponds to $b^\imath$ for each self-dual
indecomposable graded projective $P_b$. More precisely, if
$b^\imath=\sum_a t_{ba}(v)a$ in the ordinary canonical basis, then the
graded standard multiplicities are $(P_b:\Delta_a)_v=t_{ba}(v^{-1})$.

For cyclotomic Brauer categories, cyclotomic quotients of principal
$2$-representations of $\imath$-Kac--Moody $2$-categories give the
corresponding gradings. See Gao, Rui, Song and Wu~\cite[Theorem~10.8 and
Corollary~10.9]{Integral} for integral charges and Gao, Rui and
Song~\cite[Theorem~8.6 and Corollary~8.7]{HalfIntegral} for half-integral
charges at odd level. Brundan, Savage and
Webster~\cite[Theorem~10.8]{BSW} established an equivalence for deformed
cyclotomic Brauer quotients with arbitrary spectra over a
finite-dimensional commutative local algebra over an algebraically closed
field of characteristic different from two.

For half-integral charges at even level, let $m$ be the multiplicity of
$-\tfrac12$. In \cite[(8.3), (8.8)]{HalfIntegral} the colour $-\tfrac12$
corresponds to a downward strand labelled $\tfrac12$ with cyclotomic dot
relation $x^{m+1}=0$. The comparison with the cyclotomic Brauer category
in \cite[Proposition~4.10 and Remark~4.11]{BrauerIC} uses $x^m=0$. Thus
the boundary summand in the latter comparison vanishes for $m=0$.

For both integral and half-integral charges at every level, Gao and
Rui~\cite[Theorems~B and~C]{BrauerIC} give a graded presentation of the
cyclotomic Brauer algebras and a graded triangular basis of the category
algebra. They identify the classes of self-dual indecomposable graded
projectives with the $\imath$-canonical basis~\cite[Theorem~A]{BrauerIC}.

For $q$ of infinite order and $u_j=q^{2a_j}$, with all $a_j$
in $\Z$ or all in $\tfrac12+\Z$, Gao, Hao, Rui and
Song~\cite[Theorem~7.8]{KCat} identify the cyclotomic BMW algebras
with cyclotomic Nazarov--Wenzl algebras. The additive charges
are $a_j$, except that they are $-a_j$ for half-integral charges
when $t=-q^{(1+(-1)^\ell)/2}\prod_j u_j$.

At a root of unity the residues form a cycle. Inversion fixes two
vertices, interchanges the endpoints of two edges, or fixes one vertex
and interchanges the endpoints of one edge. We treat all three cases,
including periods three and four, and determine how the choice of $t$
affects the $\imath$-canonical basis and the decomposition numbers.

\subsection{Cyclotomic parameters and defining relations}

Fix $q_0\in\C^\times$ and put
\[
 \xi=q_0^2,\qquad 3\le e=\operatorname{ord}(\xi)<\infty,\qquad
 I=\Z/e\Z,\qquad \iota(a)=s\xi^a,\quad s\in\{1,q_0\}.
\]
Let $\ell\geq1$ and $\mathbf u=(u_1,\ldots,u_\ell)\in(s\xi^\Z)^\ell$. The
$u_b$ may repeat. Write $u_b=\iota(c_b)$, $m_a=\#\{b:c_b=a\}$ and
$\Lambda=\sum_{a\in I}m_a\Lambda_a$. Each orbit $s\xi^\Z$ is stable under
inversion. For $q_0$ of odd order the two choices of $s$ give the same
orbit up to translation of the labels. Inversion induces the involution
\[
 \iota(\tau a)=\iota(a)^{-1},\qquad
 \tau a=\begin{cases}-a&s=1,\\-1-a&s=q_0.\end{cases}
\]
Thus a cap joins residues $a$ and $\tau a$. For odd $e$ there is
one fixed vertex and one edge whose endpoints are interchanged.
For even $e$ the involution has two fixed vertices if $s=1$
and interchanges the endpoints of two edges if $s=q_0$.

Put $p=\prod_{j=1}^{\ell}u_j$. For $\epsilon_\pm\in\{1,-1\}$ with
$\epsilon_+\epsilon_-=(-1)^\ell$, the two $\mathbf u$-admissible values of $t$ are
\[
 t_*=\epsilon_- p q_0^{-(\epsilon_++\epsilon_-)/2}
 \in\begin{cases}
   \{p,-p\} & \text{if $\ell$ is odd},\\
   \{q_0^{-1}p,-q_0p\} & \text{if $\ell$ is even}.
 \end{cases}
\]
Let $\CK_{q_0,\mathbf u}$ be the quotient of the affine Kauffman category
$\AK$ by the left tensor ideal generated by $M(X)=\prod_j(X-u_j)=0$ on
the generating object, $t=t_*$ and the circle relations
\eqref{eq:admissible-K-circles}. Here $X$ is the invertible dot. We
suppress $t_*$ from the notation and put
\[
 A=\bigoplus_{m,n\ge0}\Hom_{\CK_{q_0,\mathbf u}}(m,n),\qquad
 E_n=1_n,\qquad K_n=E_nAE_n=\BMW^{(\ell)}_n(q_0,\mathbf u).
\]
Composition makes $A$ a locally unital algebra.
The basis theorem of Gao, Rui and Song~\cite{Basis} gives
the dimensions of the spaces $E_nAE_m$.

The ideal $F_{<r}=\sum_{0\leq j<r}AE_jA$ is spanned by morphisms
factoring through objects of rank less than $r$.

The cyclotomic comparison of~\cite[Theorem~8.4]{KCat} gives a grading on
the spaces $E_nAE_m$ compatible with composition. Let $\Q$ be the
cyclotomic quotient of the principal $2$-representation at the weight
$\kappa$ of Subsection~\ref{sec:dict}. The summand of the rank-$n$ object
indexed by $\ii=(i_1,\ldots,i_n)$ is $M_\ii=B_{i_n}\cdots
B_{i_1}1_\kappa$. Its identity $e_\ii$ projects onto the joint
generalized eigenspace with eigenvalues $\iota(i_1),\ldots,\iota(i_n)$.
On the $\iota(a)$-summand the homogeneous dot is
\[
 x=\frac{2(X-\iota(a))}{X+\iota(a)}.
\]
Simultaneous inversion of $X$ and $\iota(a)$ sends $x$ to $-x$. At the
right boundary the cyclotomic relation is $x^{m_a}=0$, even when
reciprocal roots cancel in $\check M/M$, where $\check
M(u)=\prod_j(u-u_j^{-1})$.

We number strands from right to left and compose diagrams from bottom to
top. The residues of $e_\ii$ thus read $i_n,\ldots,i_1$ from left to
right. In $\Q$ we use the following endomorphisms of
$X_n=\bigoplus_{\ii\in I^n}M_\ii$, omitting unchanged strands in the last
three diagrams.
\[
 e_\ii=\GnineIdempotent{GnineCategory},\qquad
 x_t e_\ii=\GnineDot{GnineCategory}{i_t},\qquad
 \psi_r e_\ii=\GnineCross{GnineCategory}{i_{r+1}}{i_r},\qquad
 \eps_r(\jj,\ii)=\GnineCapCup{GnineCategory}{i_r}{j_r} .
\]
The cap followed by the cup replaces $(a,\tau a)$ in positions $r,r+1$ by
$(b,\tau b)$ and fixes the remaining entries.

For the algebraic presentation, fix $\Omega_{\rm K}$ and $\kappa$
as in Subsection~\ref{sec:dict}. For $n\ge1$ take the quiver with
vertices $\ii\in I^n$, vertex idempotents $e_\ii$ and arrows
\[
 x_t e_\ii:\ii\to\ii,\qquad
 \psi_r e_\ii:\ii\to s_r\ii,\qquad
 \eps_r(\jj,\ii):\ii\to\jj .
\]
Here $1\leq t\leq n$, $1\leq r<n$, $s_r$ interchanges positions $r,r+1$,
and $\jj$ runs over the above replacements. Let $\A_n$ be the path
algebra over $\C$ modulo \textup{(R2)} and \textup{(R4)--(R15)} of
Subsection~\ref{sec:local-generators}, as in Definition~\ref{def:A}.
Relations \textup{(R1)} and \textup{(R3)} already hold in the path
algebra. The cyclotomic relation \textup{(R2)} reads
$x_1^{m_{i_1}}e_\ii=0$. The polynomials $\pi$ and $\beta$ in the dots are
given by \eqref{eq:coeff}. Write $J_n$ for the two-sided ideal generated
by the cup--caps $\eps_r(\jj,\ii)$. Set $\A_0=\C$ and $J_0=J_1=0$.

\theoremstyle{plain}
\begin{mainthm}[A graded presentation of cyclotomic BMW algebras]\label{main:BMW}
For $n\geq1$ and either choice of $t_*$, $K_n$ is generated
by $e_\ii$, $x_t e_\ii$, $\psi_r e_\ii$ and $\eps_r(\jj,\ii)$
subject only to the relations \mbox{\textup{(R1)--(R15)}}.
These relations are homogeneous for the degrees in \eqref{eq:degrees}.
For every $n\geq0$ we have graded algebra isomorphisms
\[
 \A_n\xrightarrow[\Phi_n]{\ \sim\ }\End^\bullet_{\Q}(X_n)
       \xrightarrow{\ \sim\ }K_n,\qquad
 \dim_\C\A_n=\dim_\C K_n=\ell^n(2n-1)!! .
\]
The composite identifies $J_n$ with $E_nF_{<n}E_n$ and
induces the second of the graded isomorphisms
\[
 R_n^\Lambda\xrightarrow{\ \sim\ }\A_n/J_n
 \xrightarrow{\ \sim\ }K_n/(E_nF_{<n}E_n),
\]
where $R_n^\Lambda$ is the cyclotomic quiver Hecke algebra
of type $A_{e-1}^{(1)}$ associated with $\Lambda$.
\end{mainthm}

By Theorem~\ref{thm:K-presentation}, $\Phi_n$ sends the generators to the
diagrams above. The comparison \cite[Theorem~8.4]{KCat} transports the
grading to $K_n$. The isomorphism $R_n^\Lambda\to\A_n/J_n$ of
Proposition~\ref{prop:pure} identifies idempotents and dots. It sends
$\widehat\chi_r e_\ii$ to the class of $\psi_r e_\ii$ with a minus sign
precisely for $(i_r,i_{r+1})=(\tau a,a)$ with $a\in I^+$ as in
Subsection~\ref{sec:dict}.

For Theorem~\ref{main:BMW} we adapt the adjunction argument, tableau
recursion and induction on rank of Gao and Rui~\cite[Sections~3--5, 7
and~8]{BrauerIC}. Sections~\ref{sec:K-triangular}--\ref{sec:K-truncation}
extend the constructions of \cite[Sections~6, 9, 10 and~14]{BrauerIC} to
the cyclic quiver. Gao and Rui identify the projective classes using
parabolic tilting modules of type~$D$~\cite[Sections~11--13]{BrauerIC}.
We compute endomorphism algebras using singular Soergel bimodules for
affine reflection groups.

For an up--down tableau $\ft$ of length $n$ and final shape
$\lambda$ of size $r$, we construct a homogeneous morphism
\[
 C_\ft:M_{\ii^\ft}\longrightarrow M_{\ii^\lambda}.
\]
Here $\ii^\ft$ and $\ii^\lambda$ are the residue sequences of $\ft$ and
of the row-reading tableau of shape $\lambda$. For a final addition of
residue $a$ we apply $B_a$ on the left and reorder the strands. For a
removal of residue $a$ we apply $B_{\tau a}$ on the left, use a
homogeneous representative from the induction filtration of a Specht
module and contract two strands by a cap. Modulo smaller ranks,
adjunction relates $C_\ft$ to maps from rank $n-1$ to ranks $r-1$ and
$r+1$, corresponding to restriction and induction of Specht modules,
respectively. The dimension formula for the cyclotomic Kauffman category
forces equality in the resulting bounds on each rank layer.

At finite period the rows of the cyclic Cartan matrix sum to zero,
whereas the prescribed crossing signs in a row can have product $-1$. We
enlarge the weight lattice to define the required characters. Also, nodes
on different diagonals of one component can have the same residue. At
$e=3$ and charge zero the row element for $(3)$ contains a dot, and for
$\Gamma=(4,3,3)$ the insertion monomial of
Remark~\ref{rem:insertionfailure} would involve a negative dot power. The
graded branching filtrations of Specht modules~\cite{BKW,HM,HMind} give
homogeneous polynomial representatives.

By adjunction and the multiplication isomorphisms for the rank layers,
the ideal of endomorphisms of $X_n$ factoring through smaller ranks is
isomorphic as a vector space to
\[
 \End^\bullet_{\Q}(X_{n-1})
 \otimes_{\End^\bullet_{\Q}(X_{n-2})}
 \End^\bullet_{\Q}(X_{n-1})\qquad(n\ge2).
\]
Both actions come from adding a strand on the left. The defining
relations give a surjection from the corresponding tensor product of
presented algebras onto the ideal generated by $\eps_{n-1}$. Comparing
the two maps proves completeness by induction on $n$, even when all
closed circles vanish.

\subsection{Homogeneous bases, standard modules and projective covers}

By Theorem~\ref{thm:K-comparison} we identify $E_nAE_m$ with
$\Hom^\bullet_{\Q}(X_m,X_n)$. Let $\Td_n(\lambda)$ be the set of
up--down tableaux of length $n$ and final shape $\lambda$.
Write $D$ for reflection in a horizontal line and $m_\lambda$
for the product of dots in \eqref{eq:rowelement}.

\begin{mainthm}[Tableau bases and a graded triangular basis]\label{main:GTB}
Under the hypotheses of Theorem~\ref{main:BMW}, for all $m,n\geq0$
the morphisms
\[
 \psi^\lambda_{\s,\ft}=D(C_\s)m_\lambda C_\ft,\qquad
 \s\in\Td_n(\lambda),\quad\ft\in\Td_m(\lambda),
\]
form a homogeneous basis of $E_nAE_m$ as $\lambda$ varies.
For $m=n$ this is a graded cellular basis of $K_n$ with
anti-involution $D$.

The algebra $A$ has
a graded triangular basis in the sense of
\cite[Definition~1.1]{BrundanGTB} after decomposing each $e_\ii$
into primitive idempotents of degree zero. The stratum at rank $r$ is
\[
 H_r=E_r(A/F_{<r})E_r\cong R_r^\Lambda.
\]
If $p_a,p_b$ are idempotents in these decompositions, the products
$xhy$ in \eqref{eq:K-GTB} form a homogeneous basis of $p_aAp_b$.
\end{mainthm}

Put $A^{(r)}=A/F_{<r}$. Multiplication identifies
$A^{(r)}E_r\otimes_{H_r}E_rA^{(r)}$ with the rank-$r$ layer by
Proposition~\ref{prop:K-rank-layer}, giving a graded version of the
weakly triangular decomposition of~\cite[Proposition~6.6]{GRSTri}. The
right $H_r$-module $p_aA^{(r)}E_r$ and the left $H_r$-module
$E_rA^{(r)}p_b$ are projective. Lifts of homogeneous generators of their
heads give the factors $x$ and $y$ in Theorem~\ref{thm:K-GTB}. Refining
each layer by the cell ideals of $H_r$ gives the cellular filtration of
$K_n$, with reflection interchanging the tableaux.
Theorem~\ref{thm:K-cellular-rank-algebras} identifies the cell modules.

Let $\mathcal A=\Z[v,v^{-1}]$ with $v$ independent of $q_0$. Our
convention $(P\langle1\rangle)_j=P_{j-1}$ gives $[P\langle1\rangle]=v[P]$
in the graded Grothendieck group. Write $\mathcal B$ for the ordinary
canonical basis of the irreducible highest weight module $V(\Lambda)$ of
type~$A_{e-1}^{(1)}$. For $b\in\mathcal B$ put
$r(b)=\operatorname{ht}(\Lambda-\operatorname{wt}(b))$. By type~$A$
categorification~\cite{BKgraded,KK}, $b$ labels a self-dual
indecomposable projective $Q_b$ over $H_{r(b)}$. Its head determines a
unique self-dual simple graded $A$-module $L_b$ of lowest rank $r(b)$. We
use projective duality on projectives and componentwise graded vector
space duality on simples, both twisted by reflection. Let $P_b$ be the
projective cover of $L_b$. Inducing $Q_b$ and its head gives the standard
module $\Delta_b$ and the proper standard module $\bar\Delta_b$,
respectively.

In a finite standard filtration of $P_b$ the unique section of rank
$r(b)$ is $\Delta_b$ without shift. For $r(a)<r(b)$ put
$d_{ba}(v)=(P_b:\Delta_a)_v$, where the coefficient of $v^j$ counts the
sections $\Delta_a\langle j\rangle$. The standard classes form an
$\mathcal A$-basis of $G=K_0^{\rm split}(A\text{-gproj})$ by
Proposition~\ref{prop:K-standard-flags}.

\subsection{The $\imath$-canonical basis and decomposition numbers}

On $V(\Lambda)$ write $E_i,F_i,K_i^{\pm1}$ for the Chevalley and toral
generators. In $A$ we retain $E_j$ for the rank-$j$ idempotent and
$K_j=E_jAE_j$ for the corresponding algebra. On restriction to the
coideal subalgebra associated with $\tau$, the generator of residue $i$
acts as
\[
 B_i^{\rm st}=F_i+v^{s'_i}E_{\tau i}K_i^{-1}.
\]
We have $s'_i=-1$ at a fixed vertex and $s'_i=0$ for distinct nonadjacent
$i,\tau i$. If $i,\tau i$ are adjacent, exactly one of
$\iota(i),\iota(\tau i)$ belongs to
$\{q_0^{\epsilon_+},-q_0^{\epsilon_-}\}$. The exponent is $1$ at that
vertex and $0$ at the other. The same choice enters $\kappa$, whose
parity coordinate at a fixed vertex $f$ is $m_f\bmod 2$.

\begin{mainthm}[Projective duality and the bar involution]
\label{main:IC}
In each of the three affine cases and for either choice of $t_*$,
projective duality induces a semilinear
involution $\beta$ on $G$ fixing every $[P_b]$. Under the
$\mathcal A$-linear isomorphism $\Phi$ from $G$ onto the integral
form $V_{\mathcal A}(\Lambda)$ in Theorem~\ref{thm:K-algebraic-bar},
$\beta$ corresponds to the bar $\psi^\imath$ on $V(\Lambda)$ fixing the highest vector
$\eta_\Lambda$ and commuting with every $B_i^{\rm st}$ of
Section~\ref{sec:K-affine-bar}. On the torus it satisfies
$\psi^\imath K_h=K_{-h}\psi^\imath$ for
$h\in Y^\imath=\{h\in Y:\tau h=-h\}$, where $Y$ is the dual lattice
in \eqref{eq:rootdatum}.
Each $b\in\mathcal B$ has a unique
bar-invariant lift
\[
 b^\imath\in b+\sum_{r(a)<r(b)}v^{-1}\Z[v^{-1}]a .
\]
The lifts $b^\imath$ form the $\imath$-canonical basis. Write
$\mathsf C_b=\Phi^{-1}(b^\imath)$. The self-dual projectives
give a bar-invariant basis $p_b=\Phi([P_b])$ with
\[
 p_b=b+\sum_{r(a)<r(b)}d_{ba}(v^{-1})a,\qquad
 d_{ba}(v)\in\N[v,v^{-1}].
\]
In the basis $\{p_b\}$ every matrix entry of $B_i^{\rm st}$
belongs to $\N[v,v^{-1}]$ and is invariant under $v\mapsto v^{-1}$.
For each $b$, one has $p_b=b^\imath$ exactly when all $d_{ba}(v)$ with $r(a)<r(b)$ belong to $v\N[v]$.
\end{mainthm}

Let $\Theta([\Delta_a])=a$ and let $\psi$ be the ordinary bar on
$V(\Lambda)$. The branching sequence of Section~\ref{sec:K-affine-bar}
gives the action on standard classes. With the above normalization the
intertwiner is $\Phi=\psi\Theta\beta$. Since $\beta[P_b]=[P_b]$ and
$\psi(a)=a$, the coefficient of $a$ in $p_b$ for $r(a)<r(b)$ is
$d_{ba}(v^{-1})$. Unitriangularity of $\beta$ gives the invariant lifts
by Du's IC basis construction~\cite[Theorem~1.2]{DuIC}. We identify them
with the vectors of Bao and Wang~\cite[Theorems~6.12--6.13]{BWcanonical}.

Write $b^\imath=\sum_a t_{ba}(v)a$. Put $\mathcal B_n^{\rm
vis}=\{b\in\mathcal B:E_nL_b\ne0\}$, $S_b^{(n)}=E_nL_b$ for $b\in\mathcal
B_n^{\rm vis}$ and $\bar\Delta_a^{(n)}=E_n\bar\Delta_a$. For an
$\ell$-multipartition $\lambda$ of $r$ with $n-r\in2\N$, let $\mathcal
S_n^\lambda$ be the graded cell module obtained from the Specht module
$S^\lambda$ of $H_r$ by \eqref{eq:K-cell-standardization}. For a
finite-length graded $K_n$-module $M$, the coefficient of $v^j$ in
$[M:S_b^{(n)}]_v$ counts the composition factors $S_b^{(n)}\langle
j\rangle$.

\begin{mainthm}[The graded analogue of Ariki's theorem]\label{main:recognition}
For either choice of $t_*$ in Theorem~\ref{main:BMW}, take the coideal
parameters in \eqref{flag:eq:K-three-parameters}. In each of the
three affine types $\imath\jmath$ (equivalently $\jmath\imath$),
$\imath\imath$ and $\jmath\jmath$ of \eqref{flag:eq:K-three-table}, every $b\in\mathcal B$ satisfies
\[
 [P_b]=\mathsf C_b,\qquad p_b=b^\imath,\qquad
 d_{ba}(v)=t_{ba}(v^{-1})\in v\N[v]\quad\text{if }r(a)<r(b).
\]
In particular $p_b(1)=b^\imath(1)$. For each label
$b\in\mathcal B_n^{\rm vis}$, the map in
\eqref{eq:K-truncation-injection} gives
\[
   (\Phi\circ\upsilon_n)([E_nP_b])=b^\imath .
\]
The modules $E_nP_b$ for these labels are precisely the self-dual
indecomposable projectives of $K_n$ up to graded isomorphism.
For $a\in\mathcal B$ and $\lambda$ as above, we have
\[
 [\bar\Delta_a^{(n)}:S_b^{(n)}]_v=t_{ba}(v^{-1}),\qquad
 [\mathcal S_n^\lambda:S_b^{(n)}]_v=
  \sum_{r(a)=|\lambda|}D^{\rm H}_{\lambda a}(v)t_{ba}(v^{-1}).
\]
Here $D^{\rm H}_{\lambda a}(v)$ is the graded composition
multiplicity in $S^\lambda$ of the self-dual simple head of $Q_a$.
Corollary~\ref{cor:K-visible} determines $\mathcal B_n^{\rm vis}$
from the multiplicities $m_i$ and $t_*$.
\end{mainthm}

Gao, Rui and Song~\cite[Proposition~4.3(2) and Remark~6.9]{GRSTri} proved
the ungraded factorization. Since standardization and truncation are
exact, a copy of the head of $Q_a$ in $S^\lambda$ with shift $j$
contributes $\bar\Delta_a^{(n)}\langle j\rangle$. A factor with shift $k$
in $\bar\Delta_a^{(n)}$ therefore occurs with shift $j+k$. Thus only the
second factor involves the substitution $v\mapsto v^{-1}$. At rank four
with $\epsilon_+=\epsilon_-=1$, Example~\ref{ex:rank-four} on
page~\pageref{ex:K-rank-four} gives $v^4(v^2+v^4)=v^6+v^8$. Changing $t_*$
leaves $\Lambda$ and $D^{\rm H}$ unchanged but can change both
$t_{ba}(v)$ and $\mathcal B_n^{\rm vis}$. At period three it interchanges two
decomposition numbers in Example~\ref{ex:rank-three}. For $q_0$ of order
eight and $\mathbf u=(q_0^{-1})$, Example~\ref{ex:two-framings} gives the
coefficient of $\eta_\Lambda$ in the $\imath$-canonical basis vector
indexed by $F_0F_3\eta_\Lambda$. It is $v^{-1}$ for $\epsilon_-=1$ and
$0$ for $\epsilon_-=-1$. The simple of lowest rank zero is nonzero at
rank two precisely when $\epsilon_-=-1$.

\subsection{Identification of the projective classes}

Suppose that $\Delta_a\langle m\rangle$ occurs $k$ times in a standard
filtration of $P_b$, with $r(a)<r(b)$. The rank-$r(a)$ layer contributes
at least $k^2$ to $\dim\End_A^{2m}(P_b)$, and the top layer contributes
one in degree zero. Thus the Cartan factorization gives
$\dim\End_A^{2m}(P_b)\ge k^2+\delta_{m,0}$. By
Proposition~\ref{prop:K-endomorphism-test}, strict positivity of the
shifts follows once $\End_A^{\le0}(P_b)=\C 1_{P_b}$.

Following Ariki~\cite[Proposition~3.5 and Theorem~3.8]{ArikiLectures}, we
first study $1$-morphisms with source $\kappa$ and then impose the
cyclotomic relations. For the first step we use singular Soergel
bimodules. The weight depends only on differences of block sizes and on
parities. Increasing all sizes by two raises the auxiliary rank (the
number of independent block coordinates) without changing the weight.

The map from the bubble algebra to the specialized invariant ring is not
flat (Remark~\ref{flag:nonflat}). For a finite list of parallel
composites with source $\kappa$ and a common total twist, we evaluate the
free module on dotted matchings over this ring. A split filtration of the
bimodule maps gives an isomorphism through any fixed degree bound for all
sufficiently large even $N$ as in Lemma~\ref{flag:sizelemma}. By right
exactness of scalar extension, only finitely many relations are needed
for descent in these degrees. We verify them and the required products at
a common auxiliary rank (Theorem~\ref{flag:compare}). Taking the bound to
be zero compares the endomorphism algebras in nonpositive degrees.
Lemmas~\ref{flag:singpos} and~\ref{flag:descend} then give
$\End_A^{\le0}(P_b)=\C 1_{P_b}$ in the cyclotomic quotient. Hence
\eqref{eq:K-layer-squares} gives $d_{ba}(v)\in v\N[v]$ for $r(a)<r(b)$.
Bar invariance and uniqueness of the $\imath$-canonical lift prove
Theorem~\ref{main:recognition}. Proposition~\ref{flag:lift} treats a
prescribed indecomposable summand before passage to the quotient. The
comparison of bases for the modified coideal algebra in
\cite[Remark~6.20]{BWW} remains a separate question.

\subsection{Organization of the paper}

Section~\ref{sec:data} compares the principal cyclotomic quotient with
the cyclotomic Kauffman category. In Sections~\ref{sec:branching}
and~\ref{sec:tableaux} we use induction and restriction for cyclotomic
quiver Hecke algebras to study the rank filtration and construct
homogeneous tableau bases. Section~\ref{sec:local} proves
Theorem~\ref{main:BMW}. Section~\ref{sec:K-triangular} gives the
triangular basis and the self-dual projectives. In
Section~\ref{sec:K-affine-bar} we derive the branching sequence and
construct the bar involution. Section~\ref{sec:K-truncation} passes to
each rank and reduces the identification of projective classes to an
endomorphism criterion. We construct the singular Soergel bimodules and
verify the diagram relations in Section~\ref{sec:singular-model}. The
comparison of morphism spaces and products in Section~\ref{flag:full}
completes the proof of Theorem~\ref{main:recognition}.

\medskip
\noindent\textbf{Use of generative AI.}\enspace
Our constructions of the graded presentation, the tableau and
triangular bases, and the bar involution follow the approach of
Gao and Rui~\cite{BrauerIC} in the degenerate case. Under our
direction, generative AI assisted in adapting these constructions
to the case of roots of unity and in working out the proofs.
We checked the details of these proofs ourselves, with assistance
from AI.

Generative AI took the lead in applying geometric representation
theory to the proof of Theorem~\ref{main:recognition}. To identify the classes
of self-dual indecomposable projectives with the $\imath$-canonical
basis, we proposed adapting Ariki's strategy for proving the LLT
conjecture. The AI suggested using singular Soergel bimodules for
affine reflection groups, developed the comparison of morphism
spaces in bounded degrees, and produced an initial draft of the
argument presented in Sections~\ref{sec:singular-model}
and~\ref{flag:full}.

\Needspace{11\baselineskip}
\section{Cyclic data and the principal cyclotomic quotient}\label{sec:data}
\subsection{Cyclic colours and reflection types}
We work over $\C$ with $q_0$ as in the introduction. For
$E=\operatorname{ord}(q_0)$ we have $e=E/\gcd(E,2)$. The hypothesis
$e\ge3$ excludes the double edge at period two. On $s\xi^\Z$ put $d=0$ if
$s=1$ and $d=-1$ if $s=q_0$. Then $s^{-2}=\xi^d$ and
\[
 I=\Z/e\Z,\qquad \tau(a)=d-a,\qquad
 a_{ij}=2\delta_{ij}-\delta_{j,i+1}-\delta_{j,i-1}.
\]
We read colours modulo $e$ and take all symmetrizing integers to be one.
We work on a single spectral component. The algebraic arguments in
Sections~\ref{sec:data}--\ref{sec:local} also apply after translating the
labels. Subsection~\ref{sec:dict} fixes the representatives for the
Kauffman comparison.

\begin{proposition}\label{prop:types}
Up to translation of the labels, the reflection data are as follows.
The counts refer to orbits of $\tau$.
\[
\begin{array}{ccccc}\toprule
e&\tau&0\text{-type}&\tfrac12\text{-type}&A\text{-type}\\\midrule
2r+1&a\mapsto-a&1&1&r-1\\
2r&a\mapsto-a&2&0&r-1\\
2r&a\mapsto-a-1&0&2&r-2\\\bottomrule
\end{array}
\]
Here a $0$-type orbit is a fixed vertex, a $\frac12$-type orbit consists
of two adjacent exchanged vertices, and an $A$-type orbit consists of
two nonadjacent exchanged vertices.
\end{proposition}
\begin{proof}
Translation by $c$ replaces $d$ by $d+2c$, giving one class for odd $e$
and two classes distinguished by the parity of $d$ for even $e$. The
fixed vertices satisfy $2a=d$ and the ends of an adjacent exchanged pair
satisfy $2a=d-1$ and $2a=d+1$, respectively. Counting the solutions and
the remaining two-element orbits gives the table. There is no $A$-type
orbit for $e=3$ or in the third row for $e=4$, where each exchanged pair
consists of adjacent vertices.
\end{proof}

\subsection{Normalization characters on the cycle}
Choose an orientation $\Omega$ of the cycle reversed by $\tau$, so $i\to
j$ implies $\tau j\to\tau i$. Let $I^+$ represent the nonfixed orbits and
put $I^-=\tau(I^+)$. We use both the cyclic orientation $i\to i+1$ and
the exchanged-edge orientation of the Kauffman comparison. Define
\begin{equation}\label{eq:Q}
 Q_{ij}(x,y)=
 \begin{cases}
 0&i=j,\\ x-y&i\longrightarrow j\text{ in }\Omega,\\
 y-x&j\longrightarrow i\text{ in }\Omega,\\1&\text{otherwise}.
 \end{cases}
\end{equation}
Put $t_{ii}=1$ and $t_{ij}=Q_{ij}(1,0)$ for $i\ne j$. For the cyclic
orientation $i\to i+1$ we have $t_{ij}=(-1)^{\delta_{j,i-1}}$. On
$X_0=\bigoplus_{i\in I}\Z\Lambda_i$ with $\alpha_j^0=\sum_i
a_{ij}\Lambda_i$ we have
\[
 \sum_j\alpha_j^0=0,\qquad \prod_jt_{ij}=-1.
\]
Thus for the normalization $r_{ij}=1$ no character $\mathfrak
c_i:X_0\to\C^\times$ satisfies $\mathfrak c_i(\alpha_j^0)=t_{ij}$ for all
$j$.

Choose one $\tau$-orbit $O\subseteq I$. Set
\begin{equation}\label{eq:rootdatum}
\begin{aligned}
 X&=\bigoplus_{i\in I}\Z\Lambda_i\oplus\Z D,
 &Y&=\Hom_{\Z}(X,\Z),\\
 h_i(\Lambda_j)&=\delta_{ij},&h_i(D)&=0,\\
 \alpha_j&=\sum_i a_{ij}\Lambda_i+2\mathbf1_{j\in O}D,
 &\tau(D)&=D,\quad \tau(\Lambda_i)=\Lambda_{\tau i}.
\end{aligned}
\end{equation}
The action of $\tau$ on $Y$ is the dual action, $\tau(h)=h\circ\tau$.
For $d=0$ we may take $O=\{0\}$. For even $e$ and $d=-1$ we may take
$O=\{0,e-1\}$. This extends the mixed root datum in \cite[\S9.1]{Integral}.

\begin{lemma}\label{lem:characters}
The datum \eqref{eq:rootdatum} is $Y$-regular, the simple roots are
linearly independent, and there are characters $\mathfrak c_i:X\to\C^\times$ such that
\begin{equation}\label{eq:chars}
 \mathfrak c_i(\alpha_j)=t_{ij},\qquad
 \mathfrak c_{\tau i}(\tau\mu)=(-1)^{h_i(\mu)}\mathfrak c_i(\mu)\quad(i\ne\tau i).
\end{equation}
In particular $r_{ij}:=\mathfrak c_i(\alpha_j)t_{ij}^{-1}=1$ for all $i,j$.
\end{lemma}
\begin{proof}
The $h_i$ belong to the basis of $Y$ dual to the given basis of $X$ and
satisfy $h_i(\alpha_j)=a_{ij}$. Since $\tau O=O$ and $a_{\tau i,\tau
j}=a_{ij}$, we have $\tau\alpha_j=\alpha_{\tau j}$. If $\sum_j
b_j\alpha_j=0$, pairing with the $h_i$ gives $0=\sum_{i,j}b_i
a_{ij}b_j=\sum_i(b_i-b_{i+1})^2$. Thus the $b_j$ are equal. The
$D$-coordinate gives $2|O|b_0=0$, whence $b_j=0$ for all $j$.

For each $i\in I^+\cup\fix$ define $\mathfrak c_i$ on
$L=\sum_j\Z\alpha_j$ by $\mathfrak c_i(\alpha_j)=t_{ij}$. By Smith normal
form, $X$ has a basis $u_1,\ldots,u_{e+1}$ such that
$s_1u_1,\ldots,s_eu_e$ is a basis of $L$ for positive integers
$s_1,\ldots,s_e$. Extend $\mathfrak c_i$ to $X$ by choosing $\mathfrak
c_i(u_j)$ to be any $s_j$-th root of $z_j=\mathfrak c_i(s_ju_j)$ for
$j\le e$ and $\mathfrak c_i(u_{e+1})\in\C^\times$ arbitrarily. For $i\in
I^+$ define $\mathfrak c_{\tau i}(\nu)=(-1)^{h_{\tau i}(\nu)}\mathfrak
c_i(\tau\nu)$. The identity
\[
 t_{\tau i,j}=(-1)^{a_{\tau i,j}}t_{i,\tau j}
\]
gives the prescribed values on the simple roots. Applying the rule twice
recovers $\mathfrak c_i$, proving \eqref{eq:chars} for both vertices.
\end{proof}

The extensions are part of the data, since the root values need not
determine a character on $X$. As $\sum_j\alpha_j=2|O|D$, we have
$\mathfrak c_i(D)^{2|O|}=\prod_jt_{ij}$. For the cyclic orientation this
product is $-1$, so the characters need not be sign-valued.

\subsection{Weights, parity and bubble scalars}
Write bars for classes in $X^\imath=X/(1+\tau)X$. We call these classes
\emph{folded weights}. Root shifts preserve the subgroup with zero $\bar
D$-coordinate. For a lift $\widehat\lambda$ of $\lambda$ put
\[
 \lambda_i=(h_i-h_{\tau i})(\widehat\lambda),\qquad
 t_f(\lambda)=h_f(\widehat\lambda)\pmod2\quad(f\in\fix),
 \qquad \fix=\{f:\tau f=f\}.
\]
The coordinates are independent of the lift. For even $e$ with two fixed
vertices we retain both parities, as seen from the decomposition
\[
 X^\imath\cong
 \bigoplus_{i\in I^+}\Z\bar\Lambda_i
 \oplus\bigoplus_{f\in\fix}(\Z/2)\bar\Lambda_f
 \oplus(\Z/2)\bar D,
 \qquad \bar\Lambda_{\tau i}=-\bar\Lambda_i.
\]
The roots have even $D$-coordinate, hence zero $\bar D$-coordinate. A
change of lift by $\mu+\tau\mu$ leaves $\lambda_i$ unchanged since
$(h_i-h_{\tau i})(\mu+\tau\mu)=0$. It changes $h_f(\widehat\lambda)$ by
$2h_f(\mu)$. For all $i,j$,
\begin{equation}\label{eq:weightshift}
 (\lambda-\bar\alpha_j)_i=\lambda_i-a_{ij}+a_{\tau i,j},\qquad
 t_f(\lambda-\bar\alpha_j)=t_f(\lambda)-a_{fj}\pmod2.
\end{equation}
Also $\bar\alpha_{\tau j}=-\bar\alpha_j$ and
$\bar\alpha_f=0$ for $f\in\fix$. For the latter assertion the two neighbours
of $f$ are exchanged, $2\bar\Lambda_f=0$, and the $D$-coefficient is even.

Put
\[
 \varsigma_i=\begin{cases}-1&i=\tau i,\\
 \mathbf1_{\tau i=i-1}&i\ne\tau i.
 \end{cases}
\]
Then $\varsigma_i+\varsigma_{\tau i}=-a_{i,\tau i}$.
Choose $\zeta_f=-1/2$ at fixed vertices. On each nonfixed pair choose
$\zeta_i=1$ for $i\in I^+$ and
\[
 \zeta_{\tau i}=(-1)^{\varsigma_i+1}
                   t_{\tau i,i}2^{-a_{i,\tau i}}.
\]
For the cyclic orientation and $i\in I^+$ we obtain $\zeta_{\tau i}=2$
for adjacent $i,\tau i$ and $\zeta_{\tau i}=-1$ otherwise. The formula
above also covers reversal of an exchanged edge. Define
\begin{equation}\label{eq:gamma}
 \gamma_i(\lambda)=(-1)^{h_{\tau i}(\widehat\lambda)}
       \frac{\mathfrak c_i(\widehat\lambda)}{\mathfrak c_{\tau i}(\widehat\lambda)},
 \qquad z_i(\lambda)=\zeta_i\gamma_i(\lambda).
\end{equation}

\begin{proposition}\label{prop:parameters}
The data above satisfy Hypothesis 3.3 and equation (3.19) of \cite{BWW}.
The functions $\gamma_i$ are well-defined characters on $X^\imath$, and
\begin{gather}
 \gamma_i(\lambda)\gamma_{\tau i}(\lambda)=(-1)^{\lambda_i},\qquad
 z_f(\lambda)=-\tfrac12(-1)^{t_f(\lambda)}\quad(f\in\fix),
 \label{eq:gammaproduct}\\
 \frac{z_i(\lambda-\bar\alpha_j)}{z_i(\lambda)}
 =(-1)^{a_{\tau i,j}}\frac{t_{\tau i,j}}{t_{ij}}.
 \label{eq:zshift}
\end{gather}
\end{proposition}
\begin{proof}
Equation \eqref{eq:chars} proves the character compatibility and
$r_{\tau i,i}=1$. Directly from \eqref{eq:Q},
\[
 Q_{ij}(x,y)=Q_{ji}(y,x),\qquad
 Q_{\tau i,\tau j}(x,y)=Q_{ij}(-x,-y).
\]
For nonfixed $i$ one has
$Q_{\tau i,i}(x,-x)=t_{\tau i,i}(2x)^{-a_{i,\tau i}}$.
The definition of the two $\zeta$ values therefore gives
\[
 Q_{\tau i,i}(x,-x)=(-1)^{\varsigma_i+1}
                     \zeta_i\zeta_{\tau i}x^{-a_{i,\tau i}},
\]
with nonzero normalized coefficient. This holds for both vertices since
$t_{i,\tau i}=(-1)^{a_{i,\tau i}}t_{\tau i,i}$ and
$\varsigma_i+\varsigma_{\tau i}=-a_{i,\tau i}$.

For $i\ne\tau i$, \eqref{eq:chars} shows that changing the lift by
$(1+\tau)\mu$ multiplies the character ratio in \eqref{eq:gamma} by
$(-1)^{(h_i+h_{\tau i})(\mu)}$. This cancels the change in the first
factor. At a fixed vertex the ratio is one and the exponent changes by an
even integer. Multiplying the formulas for $i$ and $\tau i$ gives
\eqref{eq:gammaproduct}. Finally
\[
 \gamma_i(-\bar\alpha_j)
 =(-1)^{a_{\tau i,j}}\frac{t_{\tau i,j}}{t_{ij}}
\]
which proves \eqref{eq:zshift}.
For the cyclic orientation this ratio is
$(-1)^{\delta_{j,i-1}+\delta_{j,\tau i+1}}$.
\end{proof}

Fix henceforth $\kappa\in X^\imath$ in the subgroup with zero
$\bar D$-coordinate. Choose an ordered multicharge
\[
 \mathbf c=(c_1,\ldots,c_\ell)\in I^\ell,\qquad
 \ell\geq1,\qquad m_i=\#\{b:c_b=i\}.
\]
In the spanning assertion of Theorem~\ref{thm:quotient-basis} we may
choose $\kappa$ independently of $\mathbf c$. For the BMW algebra we use
the vacuum weight \eqref{eq:K-vacuum}. We write $\mathfrak c_i$ for the
normalization character at $i$ and $c_b$ for the charge of component $b$.

\subsection{Coefficient polynomials}\label{sec:presentation}
For a residue sequence $\ii=(i_1,\ldots,i_n)\in I^n$ put
\[
 \lambda^{(r)}(\ii)=\kappa-\sum_{q<r}\bar\alpha_{i_q},\qquad
 b_{a,r}=\varsigma_a-\lambda^{(r)}(\ii)_a.
\]
For any $\ii\in I^n$ let $x_q$ be a formal dot and $e_\ii$ the identity
on $\ii$. We evaluate the following polynomials on the corresponding
summand of the principal quotient. Put
\begin{equation}\label{eq:N}
 N_{a,r}(w;\ii)=w^{\varsigma_a-\kappa_a}
 \prod_{q=r-1}^{1}(w-x_q)^{a_{a,i_q}}(w+x_q)^{-a_{\tau a,i_q}}.
\end{equation}
Order the factors by decreasing $q$ and expand negative powers at
$w=\infty$. We write $w$ for $we_\ii$ and take the empty product to be
$e_\ii$. In $N_{a,r}=\sum_{s\geq0}N_{a,r}^{(s)}w^{b_{a,r}-s}$ put
$N_{a,r}^{(0)}=e_\ii$ and $N_{a,r}^{(s)}=0$ for $s<0$. Each coefficient
is a polynomial in the ordered dots to the right of position $r$. Define
\begin{align}
 P_{a,r}(w;\ii)&=
 \begin{cases}[z_a(\lambda^{(r)})N_{a,r}]_{\geq0}&a\notin\fix,\\
 -e_\ii/(2w)&a\in\fix,
 \end{cases}\label{eq:P}\\
 D_{a,r}(w;\ii)&=[z_a(\lambda^{(r)})N_{a,r}]_{<0}
                      +\frac{\mathbf1_{a\in\fix}}{2w}e_\ii,\label{eq:D}\\
 \pi_{a,r}^{(k)}(\ii)&=[P_{a,r}]_{w^k},\qquad
 \beta_{a,r}^{(d)}(\ii)=[D_{a,r}]_{w^{-d-1}}\quad(k,d\geq0).
 \label{eq:coeff}
\end{align}
Put $A_q=a_{a,i_q}$ and $B_q=-a_{\tau a,i_q}$. The binomial expansion
gives
\[
 N_{a,r}^{(s)}=
 \sum_{\substack{u_q,v_q\geq0\ (q<r)\\\sum_{q<r}(u_q+v_q)=s}}
 \prod_{q=r-1}^{1}
       (-1)^{u_q}\binom{A_q}{u_q}\binom{B_q}{v_q}x_q^{u_q+v_q}.
\]
Here $\binom h k=h(h-1)\cdots(h-k+1)/k!$ for $h\in\Z$, with $\binom
h0=1$. For fixed $s$ the sum is finite, with the indicated order of
factors even before imposing dot commutation. For $a\notin\fix$ we obtain
\[
 \pi_{a,r}^{(k)}=z_a(\lambda^{(r)})N_{a,r}^{(b_{a,r}-k)},\qquad
 \beta_{a,r}^{(h)}=z_a(\lambda^{(r)})N_{a,r}^{(b_{a,r}+h+1)}.
\]
Thus $P_{a,r}$ is a polynomial and $\pi_{a,r}^{(k)}=0$ for $k>b_{a,r}$.
At a fixed vertex $f$ we have $b_{f,r}=-1$, $\pi_{f,r}^{(k)}=0$ and
$\beta_{f,r}^{(h)}=z_f(\lambda^{(r)})N_{f,r}^{(h)}
+\frac12\delta_{h0}e_\ii$. In particular,
\begin{equation}\label{eq:fixedbubble}
 \beta_{f,r}^{(0)}(\ii)=
 \frac{1-(-1)^{t_f(\kappa)+\#\{q<r:i_q=f-1\text{ or }f+1\}}}{2}e_\ii.
\end{equation}
This follows by taking the coefficient of $w^{-1}$ in \eqref{eq:D} and
applying \eqref{eq:weightshift}. The two neighbours are distinct since
$e>2$.

Put
\[
 H_{ij}(x,y)=(-1)^{\delta_{i,\tau j}}Q_{ij}(x,y),\qquad
 d(i,j)=\begin{cases}t_{ij}&a_{ij}=-1,\\0&\text{otherwise},\end{cases}
 \qquad
 \widetilde d(i,j)=(-1)^{\delta_{i,\tau j}}d(i,j).
\]
The divided difference of $H_{ij}$ in its first variable is the constant
$\widetilde d(i,j)$.

For a colour $p$ and a weight $\nu$ write
\[
 g(p;\nu)=1+\varsigma_{\tau p}+\nu_p,\qquad
 h(p;\nu)=g(\tau p;\nu)=1+\varsigma_p-\nu_p.
\]
Then
\begin{align}
 g(p;\nu)+g(\tau p;\nu)&=2-a_{p,\tau p},\label{eq:g1}\\
 g(p;\nu-\bar\alpha_j)&=g(p;\nu)-a_{pj}+a_{\tau p,j},\label{eq:g2}\\
 g(p;\nu-\bar\alpha_p)&=-g(\tau p;\nu).\label{eq:g3}
\end{align}
They follow from \eqref{eq:weightshift} and the sum of the two
$\varsigma$ parameters.

\subsection{The principal quotient}
\label{C:sec:quotient}
Let $\U$ be the graded $2$-category of \cite[Definition~3.5]{BWW} with
the data and normalization of Section~\ref{sec:data}. Its objects are the
elements of $X^\imath$ and its generating $1$-morphisms are
$B_i1_\lambda:\lambda\to\lambda-\bar\alpha_i$. We use the generating
$2$-morphisms and degrees in \cite[Table~3]{BWW}, the relations
\cite[(3.30)--(3.39)]{BWW} and the generating-series conventions of
\cite[(3.25)--(3.29)]{BWW}. A circle with $d\ge0$ dots is an \emph{actual
bubble}. For $i\ne\tau i$ the \emph{fake bubbles} are the coefficients of
$w^{\varsigma_i-\lambda_i-n}$ in $P_i(w;\lambda)$ below for $1\le
n\le\varsigma_i-\lambda_i$~\cite[(3.26)--(3.29)]{BWW}.

For $\ii=(i_1,\ldots,i_n)$ write $M_\ii=B_{i_n}\cdots B_{i_1}1_\kappa$.
Left horizontal composition by $B_a$ appends $a$ to $\ii$. Left and right
refer to the diagram, so the first step is the rightmost strand. A dot
has degree $2$ and a crossing of colours $i,j$ has degree $-a_{ij}$. For
consecutive steps $i,\tau i$ write
\[
 u_{\tau i}[\lambda]:1_\lambda\longrightarrow B_{\tau i}B_i1_\lambda,
 \qquad
 c_{\tau i}[\lambda]:B_{\tau i}B_i1_\lambda\longrightarrow1_\lambda
\]
for the cup and cap, indexed by the left leg. Both have degree $g(\tau
i;\lambda)=1+\varsigma_i-\lambda_i$. The reverse pair in region
$\lambda-\bar\alpha_i$ has the opposite degree by \eqref{eq:g3}. Both
zigzags are identities. Moving a dot across a cup or cap changes its
sign. On $(i,j,\tau i)$, crossing the first two strands and capping the
last two agrees with crossing the last two and capping the first two.
Reflection gives the cup relation.

With $x_1$ on the right leg the actual bubbles form the series
\[
 D_i(w;\lambda)=\sum_{d\geq0}c_{\tau i}[\lambda]x_1^d
                     u_{\tau i}[\lambda]\,w^{-d-1}.
\]
The normalized bubble series $\mathcal N_i(w;\lambda)$ of
\cite[(3.27)]{BWW} satisfies $z_i(\lambda)\mathcal
N_i(w;\lambda)=P_i(w;\lambda)+D_i(w;\lambda)$. For $i\notin\fix$, $P_i$
is the part of $z_i\mathcal N_i$ in nonnegative powers of $w$. For
$i\in\fix$ we have $P_i=-1_{1_\lambda}/(2w)$.

\subsubsection{The boundary ideal}
Let
\[
 \mathcal P_\kappa(\lambda)=\Hom_{\U}(\kappa,\lambda)
\]
be the principal $2$-representation, with $\U$ acting by horizontal
composition on the left. We take additive closures and
allow grading shifts throughout. Write
$\Hom^\bullet=\bigoplus_{d\in\Z}\Hom^d$ for the total graded
morphism space. At $\lambda=\kappa$ write
\[
 \mathcal N_a(w;\kappa)=
 w^{b_{a,1}}1_{1_\kappa}+\sum_{s\geq1}n_{a,s}w^{b_{a,1}-s},
 \qquad b_{a,1}=\varsigma_a-\kappa_a .
\]
Here $n_{a,s}\in\End^\bullet_{\U}(1_\kappa)$ and
$1_{1_\kappa}$ is the identity $2$-morphism of $1_\kappa$.
We use the normalization of Subsection~\ref{sec:presentation}, including
the fixed-vertex term in \eqref{eq:D}.

\begin{definition}[The principal cyclotomic quotient]\label{C:def:quotient}
Let $\mathcal I_\kappa$ be the smallest family of categorical
ideals in $\mathcal P_\kappa$ that is stable under grading shifts
and left horizontal action and contains
\begin{equation}\label{C:eq:boundary-generators}
 x^{m_i}1_{B_i1_\kappa}\quad(i\in I),\qquad
 n_{a,s}\quad(a\in I,\ s\geq1),
\end{equation}
where $x$ is the dot on $B_i1_\kappa$. Define
\[
 \Q(\lambda)=\mathcal P_\kappa(\lambda)/\mathcal I_\kappa(\lambda).
\]
Thus the boundary relations are
$x^{m_i}1_{B_i1_\kappa}=0$ and
$\mathcal N_a(w;\kappa)
=w^{\varsigma_a-\kappa_a}1_{1_\kappa}$,
the latter understood coefficientwise.
\end{definition}

The ideal $\mathcal I_\kappa$ is closed under linear combinations,
vertical pre- and postcomposition and left whiskering $f\mapsto1_H*f$. By
interchange it is stable under arbitrary $2$-morphisms on the left. In
particular, $x_1^{m_{i_1}}1_{B_{i_n}\cdots B_{i_1}1_\kappa}=0$. We impose
the dot and bubble relations at the right boundary only, with no closure
under right whiskering. Transport determines the bubbles in the other
regions.

For $m_i=0$ the first generator in \eqref{C:eq:boundary-generators} is
the identity, so $B_i1_\kappa=0$ in $\Q$. The dot powers have degree
$2m_i$ and $n_{a,s}$ has degree $2s$ by \cite[(3.28)--(3.29)]{BWW}. Thus
$\mathcal I_\kappa$ is homogeneous and $\Q$ is a graded
$2$-representation.

\subsubsection{Compatibility and boundary bubble specialization}
At the boundary the monomials give the infinite-Grassmannian identity
\cite[(3.31)]{BWW} in the form
\[
 \mathcal N_{\tau a}(w;\kappa)\mathcal N_a(-w;\kappa)
 =(-1)^{b_{a,1}}w^{-a_{a,\tau a}}1_{1_\kappa}.
\]
This follows from
\[
 b_{a,1}+b_{\tau a,1}=\varsigma_a+\varsigma_{\tau a}=-a_{a,\tau a}.
\]
At every fixed vertex $f$, the identity is
$w^{-1}(-w)^{-1}=-w^{-2}$. The undotted actual bubble is
\[
 \left(z_f(\kappa)+\frac12\right)1_{1_\kappa}
 =\frac{1-(-1)^{t_f(\kappa)}}2\,1_{1_\kappa}.
\]
For even $e$ and $\tau(a)=-a$ the undotted bubbles at $0$ and $e/2$
therefore depend on $t_0(\kappa)$ and $t_{e/2}(\kappa)$, respectively.

The boundary polynomial algebra in \cite[Definition 5.8]{BWW} is
\[
 R^\imath=\C[v_{a,s},v_{f,2s-1}:a\in I^+,\ f\in\fix,\ s\geq1].
\]
The degree of $v_{a,s}$ is $2s$, and that of $v_{f,2s-1}$ is
$2(2s-1)$. For a symmetric Cartan matrix with
$Q_{ij}(x,y)=t_{ij}(x-y)^{-a_{ij}}$ for $i\ne j$,
\cite[Theorem~5.10]{BWW} identifies $R^\imath$ with
$\End^\bullet_{\U}(1_\kappa)$ via the boundary map.
In normalized coefficients it sends $v_{a,s}$ to $n_{a,s}$ and
$v_{f,2s-1}$ to $n_{f,2s-1}$.

Setting the positive-degree coefficients to zero gives the augmentation.
For a nonfixed orbit, remove the leading monomials. The
infinite-Grassmannian relation then gives the series for $\tau a$ as the
inverse of the series for $a$ at $-w$. For $s>0$ its coefficient of
$w^{-s}$ is a homogeneous polynomial of degree $2s$ with zero constant
term in the first $s$ coefficients of the latter series below the leading
term. For fixed $f$ write $A_f(w)=1+\sum_{s>0}n_{f,s}w^{-s}$ after
removing the leading monomial. Then $A_f(w)A_f(-w)=1$ gives
\[
 2n_{f,2m}=-\sum_{s=1}^{2m-1}(-1)^s n_{f,s}n_{f,2m-s}.
\]
Since $2$ is invertible in $\C$, induction expresses each even
coefficient as a polynomial with zero constant term in the preceding odd
coefficients. Hence the $n_{a,s}$ generate the augmentation ideal
$R^\imath_+$, and
\[
 \epsilon:R^\imath\to\C,\qquad v_{a,s},v_{f,2s-1}\mapsto0
\]
is the monomial boundary specialization.

Let $\mathcal B_\kappa$ be the left-stable categorical ideal
generated by the $n_{a,s}$ alone. For composites $M,N$ of generating $1$-morphisms with source $\kappa$
and the same target, we have
\[
 \mathcal B_\kappa(M,N)=\Hom^\bullet_{\U}(M,N)R^\imath_+,
\]
where $R^\imath$ acts at the distinguished boundary. By interchange the
right-hand sides form a left-stable ideal containing the generators.
Conversely, for $f\in\Hom^\bullet_{\U}(M,N)$ and $v\in R^\imath_+$ we
have $fv=f\circ(1_M*v)\in\mathcal B_\kappa$. Thus the quotient by the
boundary bubble ideal has morphism spaces
\[
 \frac{\Hom^\bullet_{\U}(M,N)}
      {\Hom^\bullet_{\U}(M,N)R^\imath_+}
 \cong\Hom^\bullet_{\U}(M,N)\otimes_{R^\imath,\epsilon}\C .
\]
The full quotient also imposes the dot relations.

\subsubsection{Transport to an interior region}
\begin{lemma}[Coefficient transport]\label{C:lem:transport}
Let $\ii=(i_1,\ldots,i_n)\in I^n$, $1\leq r\leq n$,
and $M_\ii=B_{i_n}\cdots B_{i_1}1_\kappa$.
In $\Q$, the normalized bubble immediately to the right of
strand $r$ is given by \eqref{eq:N}, evaluated at
$e_\ii=1_{M_\ii}$ and the dots on $M_\ii$.
The same evaluation gives the auxiliary series, actual-bubble
series and their coefficients in
\eqref{eq:P}--\eqref{eq:coeff}.
\end{lemma}
\begin{proof}
For \eqref{eq:Q} the rational functions of \cite[(2.36)]{BWW} are
$R_{a,j}(w,x)=(w-x)^{-a_{a,j}}$, including $a=j$. Expanding at $w=\infty$
in the bubble slide \cite[(3.32)]{BWW} gives the multiplier
\[
 (-1)^{a_{\tau a,j}}\frac{R_{\tau a,j}(-w,x)}{R_{a,j}(w,x)}
 =(w-x)^{a_{a,j}}(w+x)^{-a_{\tau a,j}}.
\]
Starting with $w^{\varsigma_a-\kappa_a}$ at the right boundary
(Definition~\ref{C:def:quotient}), slide across positions $1,\ldots,r-1$.
The strand sequence $\ii_{\leq r-1}$ gives the region
$\lambda^{(r)}(\ii)=\kappa-\sum_{q<r}\bar\alpha_{i_q}$. The successive
multipliers give the ordered product \eqref{eq:N}, empty for $r=1$. Each
coefficient is a polynomial in the dots, independently of nilpotence. For
$\deg w=2$ the series has total degree $2b_{a,r}(\ii)$. Decomposing it by
\cite[(3.26)--(3.29)]{BWW} gives \eqref{eq:P} and \eqref{eq:D}. At a
fixed vertex the auxiliary term $-1/(2w)$ has no nonnegative powers and
contributes $+1/(2w)$ to the actual bubble series upon subtraction. For
$f\in\fix$,
\[
 t_f\!\left(\kappa-\sum_{q<r}\bar\alpha_{i_q}\right)
 \equiv t_f(\kappa)+\#\{q<r:i_q=f-1\text{ or }f+1\}\pmod2,
\]
which gives \eqref{eq:fixedbubble} at each fixed vertex.
\end{proof}

\subsection{Adjunction and reflection}\label{sec:adj-reflect}
For $\ii=(i_1,\ldots,i_n)$ the target weight of $M_\ii=B_{i_n}\cdots
B_{i_1}1_\kappa$ is $\kappa-\sum_s\bar\alpha_{i_s}$. We call $p$ and
$\tau p$ \emph{opposite} and consecutive entries $(p,\tau p)$ an
\emph{opposite pair}. Crossings and replacements of opposite pairs
preserve the target weight since $\bar\alpha_p+\bar\alpha_{\tau p}=0$ for
$p\in I$. Form the finite sum $X_n=\bigoplus_{\ii\in I^n}M_\ii$ in the
additive sum of the target weight categories. Put
\[
 \mathcal E_n=\End^\bullet_{\Q}(X_n)
 =\bigoplus_{\ii,\jj\in I^n}\Hom^\bullet_{\Q}(M_\ii,M_\jj),
\]
where entries with different target weights are zero. Multiplication
is composition, with the $(\jj,\ii)$ entry going from $M_\ii$ to
$M_\jj$.

Write $\Btot$ for the direct sum of the left actions $B_a$ on
$\bigoplus_\lambda\Q(\lambda)$. Thus $X_n=\Btot^n1_\kappa$.
In total morphism spaces put
\[
 \unitmap_Y:Y\longrightarrow\Btot^2Y,\qquad
 \counit_Y:\Btot^2Y\longrightarrow Y
\]
equal to the sums of $u_{\tau a}[Y]$ and $c_{\tau a}[Y]$, respectively.
For $Y$ of weight $\nu$ the components on $(a,\tau a)$ have degree
$h(a;\nu)$. The counit vanishes on all other pairs. The triangle
identities
\begin{equation}\label{eq:triangles}
 \counit_{\Btot Y}\Btot(\unitmap_Y)=1_{\Btot Y},
 \qquad \Btot(\counit_Y)\unitmap_{\Btot Y}=1_{\Btot Y}
\end{equation}
follow on each summand from the zigzags, with $h(\tau
a;\nu-\bar\alpha_a)=-h(a;\nu)$. Interchange gives naturality in $Y$. Thus
$\Btot$ is self-adjoint after forgetting degrees. For graded maps we use
the individual homogeneous components.

For $\jj,\ii\in I^n$ write $\jj\overset r\sim\ii$ if they agree outside
positions $r,r+1$ and each has a pair of the form $(a,\tau a)$ there.
Write $\eps_r(\jj,\ii)$ for the corresponding component of a cap followed
by a cup. As in the introduction, $e_\ii$, $x_s e_\ii$ and $\psi_r e_\ii$
denote the projection, dot and crossing. We sum the components to obtain
$\eps_r$, $x_s$ and $\psi_r$. For example, on $X_n$,
\[
 \eps_r=\Btot^{n-r-1}
   \bigl(\unitmap_{X_{r-1}}\counit_{X_{r-1}}\bigr).
\]
All unchanged strands to the left come from the left action.
The object $X_{r-1}$ specifies the region in which the cup
and cap act.

\begin{proposition}\label{prop:K-reflection}
There is an involutive degree-preserving anti-equivalence $D$ of
$\bigoplus_\lambda\Q(\lambda)$, fixing every $M_\ii$ and each dot,
and commuting with left whiskering by each unshifted generator $B_i$. It extends to the
additive graded Karoubi envelope by
$D(X\langle d\rangle)=D(X)\langle-d\rangle$.
It preserves the ideals of morphisms factoring through sums of objects
of rank less than $r$, for every $r$.
\end{proposition}
\begin{proof}
The symmetry $\Psi^\imath$ of \cite[(3.51)]{BWW} has target parameters
$Q'_{ij}=r_{ij}r_{ji}Q_{ij}$. Since $r_{ij}=1$ by
Lemma~\ref{lem:characters}, the presentation, $\varsigma,\zeta,\mathfrak
c_i$ and the region labels are unchanged. Horizontal reflection fixes
dots, reflects crossings without a scalar and exchanges the specified
cups and caps. It also fixes the fake bubbles by \cite[(3.51)]{BWW}. It
reverses vertical composition, commutes with left whiskering by each
unshifted $B_i$ and squares to the identity on generators.

Reflection fixes each boundary dot power and preserves the
positive-degree augmentation ideal in $\End^\bullet_{\U}(1_\kappa)$ since
it preserves degrees. This is the bubble part of the boundary ideal by
Subsection~\ref{C:sec:quotient}. The vertical composites of left
translates of these generators span the boundary ideal, so reflection
preserves it. Thus $D$ descends to $\Q$. Since $D$ fixes every $M_\ii$,
it preserves the indicated factorization ideals.
\end{proof}

\begin{lemma}\label{lem:matchings}
Morphisms $X_m\to X_n$ are spanned by reduced matching diagrams
with dots. They vanish for $m+n$ odd. Modulo morphisms factoring
through a sum of objects of smaller rank, $\mathcal E_n$ is
spanned by products of crossings, dots and projections.
\end{lemma}
\begin{proof}
Cups and caps change rank by two, so morphisms vanish for $m+n$ odd.
Suppose $M_\ii,M_\jj$ have the same target weight and
$|\ii|\equiv|\jj|\pmod 2$. By \cite[Lemma~5.9]{BWW}, reduced matchings
with an arbitrary nonnegative dot power at a chosen point of each
component span the morphism space over the boundary ring. In $\Q$ this
ring acts by the augmentation $\epsilon$. Suppose $m=n$. If there is a
lower cap, choose one whose interval contains no complete lower pair.
Cross one endpoint over the intervening strands, cap the pair and repeat
on the remaining endpoints. Each intervening strand is paired outside the
interval, so each crossing is forced and the diagram is reduced. The
first cap factors through $X_{n-2}$. In the absence of lower caps take a
reduced expression for the permutation and put the dots at its bottom
endpoints.
\end{proof}

\subsection{The affine Kauffman category and admissible parameters}
\label{sec:framings}
We use the affine Kauffman category $\AK$ of Gao, Rui and
Song~\cite[Definition~1.3]{Basis}, reversing the tensor factors as in
\cite[Definition~3.1]{KCat}. Put $z=q_0-q_0^{-1}$. This strict
$\C[t,t^{-1}]$-linear monoidal category has strand numbers as objects and
addition as tensor product on objects. Its generators are the invertible
dot $X:1\to1$, the invertible crossing $T:2\to2$, the cup $U:0\to2$ and
the cap $C:2\to0$. Write $1_j$ for the identity on $j$ strands and put
\[
 E=UC,\quad X_L=X\otimes1_1,\quad X_R=1_1\otimes X,
 \quad T_L=T\otimes1_1,\quad T_R=1_1\otimes T.
\]
Here $L$ and $R$ indicate the physical left and right tensor factors.
Besides invertibility, the relations are
\[
\begin{aligned}
 (C\otimes1_1)(1_1\otimes U)&=1_1,&
 (1_1\otimes C)(U\otimes1_1)&=1_1,\\
 T-T^{-1}&=z(1_2-E),&
 CU&=\left(1+\frac{t-t^{-1}}{z}\right)1_0,\\
 TU&=t^{-1}U,&
 C T&=t^{-1}C,\\
 T_L(1_1\otimes U)&=T_R^{-1}(U\otimes1_1),&
 (1_1\otimes C)T_L&=(C\otimes1_1)T_R^{-1},\\
 TX_RT&=X_L,&
 X_LU&=X_R^{-1}U,\\
 C X_L&=C X_R^{-1},&
 T_LT_RT_L&=T_RT_LT_R.
\end{aligned}
\]
Write $\ell(X^j)=C(1_1\otimes X^j)U$. The affine relations determine the
undotted circle. We use the finite spectral orbit to specify the circle
character and the polynomial at the right boundary.

Use $s\in\{1,q_0\}$ and $\iota(a)=s\xi^a$ as in the introduction.
Put $u_b=\iota(c_b)$ for $1\le b\le\ell$. For either pair of
signs $\epsilon_+,\epsilon_-\in\{1,-1\}$ with
$\epsilon_+\epsilon_-=(-1)^\ell$ set
\begin{equation}\label{eq:admissible-K-parameters}
\begin{gathered}
 M(u)=\prod_{b=1}^{\ell}(u-u_b),\qquad
 \check M(u)=\prod_{b=1}^{\ell}(u-u_b^{-1}),\qquad
 p=\prod_bu_b,\\
 t_*=\epsilon_- p q_0^{-(\epsilon_++\epsilon_-)/2},\qquad
 A_\ell(u)=(u-q_0^{\epsilon_+})(u+q_0^{\epsilon_-}),\\
 z=q_0-q_0^{-1},\qquad p_\pm(u)=u^2\pm zu-1,\qquad
 \mathcal O_*(u)=\frac{t_*A_\ell(u)\check M(u)}{p_-(u)M(u)}.
\end{gathered}
\end{equation}
Since $M(0)=(-1)^\ell p=\epsilon_+q_0^{(\epsilon_++\epsilon_-)/2}t_*$,
the signs in \cite[(5.13)--(5.14)]{SW} are $\epsilon_+,\epsilon_-$. Thus
$\mathcal O_*(u)$ and $\mathcal O_*(u^{-1})$ are the rational functions
of Savage and Webster~\cite[(5.15)]{SW}. Their criterion
\cite[(5.17)--(5.18)]{SW} identifies $\mathbf u$-admissibility with the
two series identities. Define the positive and negative circle scalars by
the expansions at infinity
\begin{align}
 \sum_{r\geq0}\omega_ru^{-r}
 &=\frac{p_-(u)\mathcal O_*(u)
          -(t_*^{-1}-z)u^2+t_*^{-1}}{z(u^2-1)},\notag\\
 \sum_{r\geq0}\omega_{-r}u^{-r}
 &=\frac{(t_*+z)u^2-t_*-p_+(u)\mathcal O_*(u^{-1})}{z(u^2-1)}.
 \label{eq:admissible-K-circles}
\end{align}
Both constant terms equal $1+(t_*-t_*^{-1})/z$. To verify $\mathbf
u$-admissibility in the sense of Rui and Xu~\cite[Definition~2.27]{RX}
and Gao, Rui and Song~\cite[Assumption~1.12 and Definition~1.13]{Basis},
take $\delta=z$ and $\varrho=t_*^{-1}$ in \cite{RX}. As in
\cite[Definition~2.20(2)]{RX}, $\alpha=t_*/p$ lies in $\{1,-1\}$ at odd
level and in $\{q_0^{-1},-q_0\}$ at even level. Put $g_\ell(u)=1$ for odd
$\ell$ and $g_\ell(u)=-u$ for even $\ell$. For either value of $t_*$,
\[
 t_*A_\ell(u)=p\left(\frac{p}{t_*}(u^2-1)+zu g_\ell(u)\right).
\]
Substitution and inversion give
\begin{align*}
 \frac{p_-(u)\mathcal O_*(u)}{z(u^2-1)}
   &=\left(\frac{p^2}{zt_*}+\frac{pu g_\ell(u)}{u^2-1}\right)
       \frac{\check M(u)}{M(u)},\\
 \frac{p_+(u)\mathcal O_*(u^{-1})}{z(u^2-1)}
   &=\left(\frac{1}{zt_*}-\frac{u}{p g_\ell(u)(u^2-1)}\right)
       \frac{M(u)}{\check M(u)}.
\end{align*}
The second equality uses $\check M(u^{-1})/M(u^{-1})=p^{-2}M(u)/\check
M(u)$. Subtracting $\omega_0$ from the second expansion in
\eqref{eq:admissible-K-circles} gives the negative-index series starting
at $r=1$ in \cite[Lemma~2.28]{RX} and \cite[Definition~1.13]{Basis}.
Repeated $u_b$ are allowed by \cite[Lemma~2.23]{RX}. In the examples we
take $\epsilon_-=1$ unless otherwise specified.

Let $\CK_{q_0,\mathbf u}$ be the quotient of $\AK$ by the left tensor
ideal generated by $M(X)$, the circles $\ell(X^r)=\omega_r$ for $r\in\Z$
and $t=t_*$. This ideal is closed under vertical composition and
$f\mapsto1_H\otimes f$. Reversing the tensor factors in
\cite[Definitions~1.3 and~1.11]{Basis} sends the left-leg circle to
$\ell(X^r)$ with the same exponent $r$ and the right tensor ideal to our
left tensor ideal. Thus $M(X)$ acts at rank $n$ as $1_{n-1}\otimes M(X)$.
We use the left action of $\AK$ on the quotient, without an internal
tensor product. In particular,
\[
 K_n=\End_{\CK_{q_0,\mathbf u}}(n)=\BMW^{(\ell)}_n(q_0,\mathbf u)
\]
is the cyclotomic Birman--Murakami--Wenzl algebra
\cite[Corollary~6.22]{Basis}, with multiplication by stacking.
The admissible basis theorem
\cite[Theorem 1.15]{Basis} gives
\begin{equation}\label{eq:Kdim}
 \dim\Hom_{\CK_{q_0,\mathbf u}}(m,n)=
 \begin{cases}
 \ell^{(m+n)/2}(m+n-1)!!&m+n\text{ even},\\
 0&m+n\text{ odd},
 \end{cases}
 \qquad \dim K_n=\ell^n(2n-1)!!.
\end{equation}
Here $(-1)!!=1$. For $m=n\ge1$ this recovers the rank formula of
\cite[Theorem~4.19]{RX}. In ranks zero and one we have $\End(0)=\C$ and
$\End(1)=\C[X,X^{-1}]/(M(X))$, with no semisimplicity assumption.

\subsection{The vacuum weight and the boundary ideals}\label{sec:dict}
Choose the representatives
\[
 I^+=\begin{cases}
 \{1,\ldots,\lfloor(e-1)/2\rfloor\}&s=1,\\
 \{0,\ldots,\lfloor e/2\rfloor-1\}&s=q_0.
 \end{cases}
\]
Let $\Omega_{\rm K}$ be the orientation $a\to a+1$ except on exchanged
edges, which we orient $a\to\tau a$ for $a\in I^+$. Then $\tau$ reverses
$\Omega_{\rm K}$. Throughout the comparison we use \eqref{eq:Q} and the
characters and $\zeta$ parameters of Section~\ref{sec:data} for this
orientation. The change of generators \eqref{eq:pure-convention-map}
gives the corresponding cellular basis of $H_n$.

Define, for every $a\in I$,
\[
 b_a=\mathbf1_{\iota(a)=q_0^{\epsilon_+}}
       +\mathbf1_{\iota(a)=-q_0^{\epsilon_-}},\qquad
 D_a=m_{\tau a}+b_a-m_a.
\]
The integer $b_a$ is the multiplicity of $\iota(a)$ as a root of $A_\ell$.
We count each of $q_0^{\epsilon_+}$ and $-q_0^{\epsilon_-}$
only when it lies in $s\xi^{\Z}$. Put $\delta_a=-a_{a,\tau a}$ for $a\in I^+$.
The two auxiliary inversion pairs are distinct, contain no fixed
vertex, and satisfy
\begin{equation}\label{eq:auxiliary-boundary-count}
 b_a+b_{\tau a}=\delta_a\quad(a\in I^+),\qquad b_f=0\quad(f\in\fix).
\end{equation}
Since $e>2$, the four values $q_0,q_0^{-1}$ and $-q_0,-q_0^{-1}$ are
pairwise distinct. An inversion pair is adjacent precisely when the
square of a member is $\xi$ or $\xi^{-1}$. The polynomial $A_\ell$
selects one member of each such pair.

Specialize the vacuum weight by
\begin{equation}\label{eq:K-vacuum}
 \kappa_a=\varsigma_a-D_a\quad(a\in I^+),\qquad
 t_f(\kappa)=m_f\pmod2\quad(f\in\fix),\qquad \kappa_D=0.
\end{equation}
These coordinates on $X^\imath$ determine
one weight. An explicit lift is
\[
 \widehat\kappa=\Lambda+\sigma,\qquad
 \Lambda=\sum_a m_a\Lambda_a,\qquad
 \sigma=\sum_{a\in I^+}(\varsigma_a-b_a)\Lambda_a.
\]
Equivalently, put $\bar\Lambda(x)=\bar\Lambda_a$ for
$x=\iota(a)$ and $\bar\Lambda(x)=0$ outside $s\xi^\Z$. Then
\[
 [\sigma]=\frac{1-\epsilon_+}{2}\bar\Lambda(q_0)
           +\frac{1-\epsilon_-}{2}\bar\Lambda(-q_0),
 \qquad \kappa=[\Lambda]+[\sigma].
\]
At a nonfixed vertex $\varsigma_a$ is the indicator of
$\iota(a)\in\{q_0,-q_0\}$. Replacing either root by its inverse adds the
class of the original fundamental weight to the correction since
$\bar\Lambda_{\tau a}=-\bar\Lambda_a$. Both choices preserve the fixed
parities and cyclotomic dot exponents.

\begin{proposition}[Identification of the boundary ideals]
\label{prop:K-ideal-dictionary}
Use the colour bijection $a\mapsto\iota(a)$ and the finite-period
data of \cite[\S2]{KCat} with the choices above. At the right
boundary define, for $a\in I^+$,
\[
 \mathscr H_a(w)=\mathcal N_a(w;\kappa),\qquad
 \mathscr H_a^{\rm op}(w)=2^{\delta_a}(-1)^{D_{\tau a}}
                    \mathcal N_{\tau a}(-w;\kappa).
\]
For $f\in\fix$ let $\mathscr B_f$ denote the actual bubble series
at $\kappa$ before specialization. The ideal of
Definition~\ref{C:def:quotient} is
generated, under the same operations, by the first-strand dot
powers $x_a^{m_a}$ for $a\in I$ and the coefficients of the
relations
\[
 \mathscr H_a(w)=w^{D_a},\qquad
 \mathscr H_a^{\rm op}(w)=2^{\delta_a}w^{D_{\tau a}},\qquad
 \mathscr B_f(w)=\frac{1-(-1)^{m_f}}{2w}.
\]
\end{proposition}
\begin{proof}
The map $\iota$ preserves the Cartan entries and the involution. Choosing
the same orbit $O$ and character extensions after relabelling identifies
the extended lattices, their duals, the involutions and the $\bar D=0$
components. For $a\in I^+$ and $i=\iota(a)$, the parameter $\kappa_i$ of
\cite[\S2.1]{KCat} is $\mathbf1_{\iota(a)^2=\xi}=\mathbf1_{\tau
a=a-1}=\varsigma_a$. Also $\delta_i=\delta_a$, which determines the
opposite $\varsigma$. With $\Omega_{\rm K}$, $\zeta_{\tau
a}=(-1)^{\varsigma_a+1}t_{\tau a,a}2^{\delta_a}$, $\zeta_a=1$ and
$\zeta_f=-1/2$, the $\gamma$ functions and generating diagrams agree. At
$X=\iota(a)$ use the formal local coordinate
\begin{equation}\label{eq:K-dot-coordinate}
 x_a=\frac{2(X-\iota(a))}{X+\iota(a)}.
\end{equation}

For $a\in I^+$ the orientation gives $t_{\tau a,a}=(-1)^{\delta_a}$.
By \eqref{eq:gammaproduct} and \eqref{eq:K-vacuum},
\[
 -z_a(\kappa)z_{\tau a}(\kappa)
 =(-1)^{\varsigma_a+\kappa_a+\delta_a}2^{\delta_a}
 =(-1)^{D_{\tau a}}2^{\delta_a}.
\]
This is the factor in the opposite series of \cite[\S2.4]{KCat}. By
\eqref{eq:auxiliary-boundary-count}, $D_a+D_{\tau a}=\delta_a$ and the
leading exponents of $\mathcal N_a,\mathcal N_{\tau a}$ are $D_a,D_{\tau
a}$, respectively. Replacing $w$ by $-w$ in the infinite-Grassmannian
identity gives
\[
 \mathscr H_a(w)\mathscr H_a^{\rm op}(w)=2^{\delta_a}w^{\delta_a}.
\]
Thus $\mathscr H_a(w)=w^{D_a}$ kills all positive-degree normalized
coefficients for $a$ and determines $\mathscr H_a^{\rm op}$. After
removal of the leading monomial each positive-degree coefficient of the
inverse series is a polynomial with zero constant term in finitely many
original coefficients. Hence the coefficient ideals agree for each
nonfixed pair. At a fixed vertex,
\[
 \mathscr B_f(w)=\frac{1-(-1)^{m_f}A_f(w)}{2w},\qquad
 A_f(w)=1+\sum_{r>0}n_{f,r}w^{-r}.
\]
Since $(-1)^{m_f}/2$ is invertible, $\mathscr B_f=(1-(-1)^{m_f})/(2w)$ is
equivalent to $n_{f,r}=0$ for all $r>0$. The dot powers also agree,
including exponent zero. Closing under vertical composition, shifts and
left horizontal action gives the same ideal in all ranks.
\end{proof}

\subsection{Specialization at finite period}\label{sec:uniformfinite}
In \cite[\S8]{KCat} take $q=q_0$, $Q=\xi$ and the orbit $s\xi^\Z$. The
representative $c$ and signs $(s,b)$ there are our $s$ and
$(\epsilon_+,\epsilon_-)$, respectively. The parameter $t$ and the normalized
circle character specialize to $t_*$ and $\mathcal O_*$ in
\eqref{eq:admissible-K-parameters}. For the right-leg circles put
$\Omega(u)=\sum_{r\ge0}\omega_ru^{-r}$. The negative series is
$\omega_0-\Omega(u^{-1})$ by rational substitution, giving both
expansions in \eqref{eq:admissible-K-circles}.

Under $a\mapsto\iota(a)$ the vacuum weight of \cite[Lemma~8.1 and
Theorem~8.4]{KCat} is $\kappa$. Its coordinate at nonfixed $a$ is
$\varsigma_a$ minus the order of $p_-\mathcal O_*$ at $\iota(a)$, and
\[
 \operatorname{ord}_{u=\iota(a)}(p_-(u)\mathcal O_*(u))
     =m_{\tau a}+b_a-m_a=D_a.
\]
At $\rho=\pm1$ the fixed-point formula of \cite[Lemma~8.1]{KCat} gives
\[
 \mathcal O_*(\rho)=\rho(-1)^{m(\rho)},\qquad
 m(\rho)=\#\{b:u_b=\rho\}.
\]
Thus each fixed vertex $f$ has parity $m_f\bmod2$. Together with $\bar
D$-coordinate zero these coordinates give \eqref{eq:K-vacuum}.
Cancellation in $\check M/M$ leaves the dot exponents $m_a$ unchanged.

\subsection{The cyclotomic comparison}\label{sec:finite-comparison}
Let $\mathcal X$ have objects $X_n$ and all total morphism spaces
between them in $\Q$, with the grading forgotten.

\begin{theorem}[Cyclotomic comparison, {\cite[Theorem~8.4]{KCat}}]\label{thm:K-comparison}\label{hyp:comparison}
For either choice of $t_*$ in \eqref{eq:admissible-K-parameters} and the
corresponding weight \eqref{eq:K-vacuum} there is an
isomorphism of $\C$-linear categories
\[
 F:\mathcal X\xrightarrow{\sim}\CK_{q_0,\mathbf u},
 \qquad X_n=\bigoplus_{\ii\in I^n}B_{i_n}\cdots B_{i_1}1_\kappa
       \longmapsto n.
\]
It takes the idempotents $1_{M_\ii}$ to the joint spectral projections and
the dot in position $r$ to \eqref{eq:K-dot-coordinate} on the
corresponding primary summand, with $a=i_r$ and $X$ on the $r$th
strand from the right. Transporting the grading by $F$ gives
isomorphisms of graded algebras
\[
 \bigoplus_{m,n\ge0}\Hom^\bullet_{\Q}(X_m,X_n)
       \xrightarrow{\ \sim\ } A,\qquad
 \End^\bullet_{\Q}(X_n)\xrightarrow{\ \sim\ }K_n.
\]
The first isomorphism preserves the local units $1_{X_n}\mapsto E_n$.
Adding a strand on the left corresponds to $\bigoplus_{a\in I}B_a$
and preserves degrees.
\end{theorem}
\begin{proof}
For the specialization in Subsection~\ref{sec:uniformfinite}, the vacuum
$\lambda_*$ of \cite[Theorem~8.4]{KCat} equals $\kappa$.
Proposition~\ref{prop:K-ideal-dictionary} and the bubble normalization of
\cite[\S2.3]{KCat} identify the graded $2$-category of
\cite[Definition~2.2]{KCat} with the full $2$-subcategory of $\U$ on
weights with zero $\bar D$-coordinate. The ideal of
\cite[Definition~7.2]{KCat} is generated under shifts and left horizontal
composition by $\End^\bullet_{\U}(1_\kappa)_{>0}$ and the $m_a$-th dot
powers on $B_a1_\kappa$, $a\in I$. By Subsection~\ref{C:sec:quotient} the
$n_{a,s}$ with $s>0$ generate this positive-degree ideal. Since the dots
act on the rightmost strand, we obtain the ideal of
Definition~\ref{C:def:quotient}. The Kauffman polynomial and circle
relations hold at the same boundary. Thus \cite[Theorem~8.4]{KCat} gives
$F$ on each pair of ranks with the stated projections and dots. Summing
over the ranks gives the first algebra isomorphism and restricting to
$1_{X_n}$ gives the second. Adding a strand is left whiskering, which
preserves degrees under this comparison.
\end{proof}

\section{Cyclotomic quiver Hecke algebras and the rank filtration}\label{sec:branching}
\subsection{Multipartitions and tableau conventions}
A partition is a weakly decreasing sequence of nonnegative integers with
finite sum. An $\ell$-multipartition $\lambda=(\lambda^{(1)},\ldots,
\lambda^{(\ell)})$ has diagram
\[
 [\lambda]=\{(r,c,b):1\leq b\leq\ell,\ r\geq1,
                         1\leq c\leq\lambda_r^{(b)}\}
\]
and size $|\lambda|=\sum_b|\lambda^{(b)}|$. A node is addable or
removable if adding or removing it gives a multipartition diagram. For
$A=(r,c,b)$ put $\res A=c_b+c-r\in I$. Then $A$ is below $A'=(r',c',b')$
if $b>b'$ or if $b=b'$ and $r>r'$. For multipartitions of equal size
write $\lambda\unrhd\mu$ if
\[
 \sum_{b<k}|\lambda^{(b)}|+\sum_{s=1}^{r}\lambda_s^{(k)}
 \geq \sum_{b<k}|\mu^{(b)}|+\sum_{s=1}^{r}\mu_s^{(k)}
 \quad(1\leq k\leq\ell,\ r\geq1).
\]
Strict dominance is denoted by $\triangleright$.

A standard tableau $T$ of shape $\lambda$ is a chain of additions from
$\varnothing$ to $\lambda$, or equivalently a filling increasing along
rows and down columns in each component. Write $\Std(\lambda)$ for the
set of these tableaux and $\ii^T$ for the residues in order of addition.
The row tableau $t^\lambda$ fills successive components row by row. Put
$\ii^\lambda=\ii^{t^\lambda}$. For an addable or removable $a$-node $A$
put
\[
 d_A(\mu)=\#\{\text{addable $a$-nodes of $\mu$ below $A$}\}
       -\#\{\text{removable $a$-nodes of $\mu$ below $A$}\}.
\]
For an addable $A$, $d_A(\mu)=d_A(\mu+A)$ because every other
node whose status changes on adding $A$ has residue $a-1$ or $a+1$. Define $\deg(\varnothing)=0$ and
$\deg T=\deg T_{\leq r-1}+d_A(T_r)$ when the last node of $T$ is $A$.
Set $\delta_\lambda=\deg t^\lambda$.

An up--down tableau of length $n$ is a chain $S=(S_0,\ldots,S_n)$
starting at $\varnothing$, each step adding or removing one node. Its
residue sequence $\ii^S$ records $\res A$ for an addition of $A$ and
$\tau(\res A)$ for a removal. Write $\Td_n(\lambda)$ for the set of such
tableaux ending at $\lambda$. Put
\[
 \Lambda_{\ell,n}=\{\lambda:|\lambda|=n-2f,\ 0\leq f\leq\lfloor n/2\rfloor\},
 \quad S_n(\mathbf c)=\{\ii^S:S\in\Td_n(\lambda),\lambda\in\Lambda_{\ell,n}\}.
\]
Both sets are finite.
For $S\in\Td_n(\lambda)$ one has
\[
 \sum_{r=1}^n\bar\alpha_{i_r^S}
 =\sum_{A\in[\lambda]}\bar\alpha_{\res A}.
\]
An addition contributes $\bar\alpha_a$ and a removal contributes
$\bar\alpha_{\tau a}=-\bar\alpha_a$. Hence the final shape determines the
target $2$-weight.

\subsection{The cyclotomic quiver Hecke algebra}
Let $H_n=R_n^\Lambda$ be the cyclotomic Khovanov--Lauda--Rouquier (KLR)
algebra for $\Lambda=\sum_i m_i\Lambda_i$, with $H_0=\C$. Its generators
are the orthogonal idempotents $e_\ii$ summing to $1$, the dots $\widehat
y_s$ and the crossings $\widehat\chi_r$. Dots commute with one another
and with the idempotents, and
$\widehat\chi_re_\ii=e_{s_r\ii}\widehat\chi_r$. Generators in disjoint
positions commute. The remaining relations are $\widehat
y_1^{m_{i_1}}e_\ii=0$ and
\begin{align*}
 (\widehat\chi_r\widehat y_{r+1}-\widehat y_r\widehat\chi_r)e_\ii
 &=\delta_{i_r,i_{r+1}}e_\ii,\\
 (\widehat y_{r+1}\widehat\chi_r-\widehat\chi_r\widehat y_r)e_\ii
 &=\delta_{i_r,i_{r+1}}e_\ii,\\
 \widehat\chi_r^2e_\ii&=Q_{i_r,i_{r+1}}(\widehat y_r,\widehat y_{r+1})e_\ii,\\
 (\widehat\chi_{r+1}\widehat\chi_r\widehat\chi_{r+1}
 -\widehat\chi_r\widehat\chi_{r+1}\widehat\chi_r)e_\ii
 &=\delta_{i_r,i_{r+2}}d(i_r,i_{r+1})e_\ii.
\end{align*}
The respective degrees are $0,2,-a_{i_r,i_{r+1}}$. The anti-involution
$*$ fixes the global dots, crossings and idempotents. Uniform appending
gives the homomorphism $\iota_n:H_n\to H_{n+1}$ by summing over the last
colour. Its colour-$a$ component has identity $e_a=\sum_{\ii\in
I^n}e_{(\ii,a)}$. We assume no injectivity for individual components.

\subsection{Reduced expressions and the row element}
Suppose $\Gamma=\mu+A$, $a=\res A$, $r=|\Gamma|$, and $A$ occurs
in position $k$ in $t^\Gamma$. Define the insertion operator
\[
 \widehat P_A=e_{\ii^\Gamma}\widehat\chi_k\widehat\chi_{k+1}
                 \cdots\widehat\chi_{r-1}e_{(\ii^\mu,a)}.
\]
If $k=r$, then $\widehat P_A=e_{\ii^\Gamma}$.
For $T=(T_{\leq r-1},\Gamma)$ define
\begin{equation}\label{eq:PT}
 \widehat P_T=\widehat P_A\theta_a(\widehat P_{T_{\leq r-1}}),
 \qquad \widehat P_\varnothing=1.
\end{equation}
Here $\theta_a(b)=e_a\iota_{r-1}(b)$. Each insertion moves the last node
to its row position, preserving the relative order of the other nodes. It
creates exactly the inversions involving that node. Thus lengths add and
the expressions from $\ii^T$ to $\ii^\Gamma$ are reduced and compatible
with truncation.

If the nodes of $t^\lambda$ are $A_1,\ldots,A_r$, set
$h_e(A_k)=d_{A_k}(\sh(t^\lambda_{\leq k}))$, where $\sh(T)$
denotes the shape of $T$. Define
\begin{equation}\label{eq:rowelement}
 \widehat m_\lambda=e_{\ii^\lambda}\prod_{k=1}^r\widehat y_k^{h_e(A_k)},
 \qquad m_\lambda=e_{\ii^\lambda}\prod_{k=1}^rx_k^{h_e(A_k)}.
\end{equation}
\begin{lemma}\label{lem:rowexponents}
Let $A=(r,c,b)$ be a node of $\lambda$. At the step at which
$t^\lambda$ adds $A$, we have
\begin{equation}\label{eq:he}
 h_e(A)=\#\{b'>b:c_{b'}=\res A\}+\mathbf1_{e\mid c}.
\end{equation}
All these exponents are nonnegative and $\deg m_\lambda=2\delta_\lambda$.
\end{lemma}
\begin{proof}
The rows below $r$ and the later components are empty, so no removable
node lies below $A$. In component $b$ the only addable node below $A$ is
$(r+1,1,b)$. Its residue differs by $-c$, so it contributes exactly for
$e\mid c$. Each later component contributes $(1,1,b')$ precisely when its
charge equals $\res A$. The exponents sum to $\delta_\lambda$, giving the
degree assertion.
\end{proof}

\begin{remark}\label{rem:insertionfailure}
At level one, period three and charge zero, the term $\mathbf1_{e\mid c}$
in \eqref{eq:he} gives $m_{(3)}=e_{(0,1,2)}x_3$. For infinitely many
colours the insertion monomial $D_\alpha$ of
\cite[Definition~5.2]{BrauerIC} uses differences of exponents. If $i<j$
are successive positions of the inserted residue starting at the
insertion position, the exponent at $j-1$ is that at node $i$ minus that
at node $j$.

Take $\mu=(3,3,3)$, $A=(1,4)$ and $\Gamma=\mu+A=(4,3,3)$. From $A$
onwards the nodes of residue zero in $t^\Gamma$ are $(1,4),(2,2),(3,3)$
in positions $4,6,10$, with $h_e$-values $0,0,1$. Substituting these
values in $D_\alpha$ would give exponent $0-1=-1$ at position $9$. We use
polynomial lifts of the branching vectors.
\end{remark}

\subsection{Graded Specht modules and branching filtrations}
Let $Q^\circ$ be \eqref{eq:Q} for the cyclic orientation $i\to i+1$. For
each unordered adjacent pair choose $\rho_{ij}=\rho_{ji}$ with
\[
 \rho_{ij}^2=Q^\circ_{ij}(x,y)/Q_{ij}(x,y)\in\{1,-1\};
\]
put $\rho_{ii}=1$ and $\rho_{ij}=1$ for nonadjacent pairs. The ratio is
independent of $x,y$. In \cite{BKW,HM} the crossing square at $i\to i+1$
is $y_{r+1}-y_r$. The change of generators from that presentation to ours
is
\begin{equation}\label{eq:pure-convention-map}
 e_\ii^{\rm std}\longmapsto e_\ii,\qquad
 y_r^{\rm std}\longmapsto-\widehat y_r,\qquad
 \chi_r^{\rm std}e_\ii\longmapsto
       -\rho_{i_r,i_{r+1}}\widehat\chi_re_\ii.
\end{equation}
For equal colours both signs in the dot--crossing relation change,
preserving its constant. For unequal colours the constant is zero. The
factor $\rho_{ij}^2$ takes $Q_{ij}$ to $Q^\circ_{ij}$ in the square
relation, and negating the dots supplies the remaining sign. Both triple
crossings on $(i,j,k)$ acquire the factor $-\rho_{ij}\rho_{ik}\rho_{jk}$.
A nonzero braid correction requires $i=k\ne j$, when
$\rho_{ij}^2d(i,j)=d^\circ(i,j)$. The equal-colour square is zero,
distant relations are unchanged and the cyclotomic relation acquires the
unit $(-1)^{m_{i_1}}$. The reciprocal scalars give the inverse. The
isomorphism commutes with $*$ by symmetry of $\rho_{ij}$ and with
appending a colour.

Let $u_T$ be the product of $-\rho_{ab}$ over the crossings in $\widehat
P_T$. The standard row element maps to $(-1)^{\delta_\lambda}\widehat
m_\lambda$ and the tableau crossing product to $u_T\widehat P_T$. The
scalar $(-1)^{\delta_\lambda}u_Su_T$ on a cellular basis element
separates into row and column factors, preserving cellularity and
degrees. In a restriction layer with last node $A$, $u_T/u_{T_{\le r-1}}$
is the scalar for $\widehat P_A$, independent of the truncation.
Rescaling the layer isomorphism therefore gives the truncation
representatives below. The same tower isomorphism transports the
induction filtrations, whose row lifts may be rescaled independently.
This includes the exchanged-edge orientation.

\begin{lemma}\label{lem:KLR-free}
Under $\iota_r$, $H_{r+1}$ is free of rank $\ell(r+1)$ over
$H_r$ on either side after forgetting the grading.
\end{lemma}
\begin{proof}
By \eqref{eq:pure-convention-map} and the Brundan--Kleshchev isomorphism
in the conventions of \cite[\S2 and (4.5)]{BKW}, we may use the usual
inclusion of cyclotomic Hecke algebras. Let $T_w$ denote the permutation
elements and $X_j$ the commuting Jucys--Murphy elements. The Ariki--Koike
basis recalled after \cite[(2.7)]{BKW} consists of
\[
 T_wX_1^{a_1}\cdots X_{r+1}^{a_{r+1}},
 \qquad w\in\mathfrak S_{r+1},\quad 0\leq a_j<\ell .
\]
Write $w=du$ with $u\in\mathfrak S_r$ and $d$ of minimal length
in $w\mathfrak S_r$. Then $T_w=T_dT_u$ and $X_{r+1}$ commutes
with $H_r$. Grouping the basis by $(d,a_{r+1})$ gives the
right basis $T_dX_{r+1}^{a_{r+1}}$. Apply $*$ for the left basis.
\end{proof}

For graded $H_r$-modules put $M\langle s\rangle_d=M_{d-s}$. Let
$H_r^{\triangleright\mu}$ be the span of cellular basis elements of shape
strictly dominating $\mu$, and put
\[
 K_\mu=\widehat m_\mu H_r\cap H_r^{\triangleright\mu},\qquad
 \Delta_\mu^R=\widehat m_\mu H_r/K_\mu,\qquad
 v_\mu=\widehat m_\mu+K_\mu.
\]
Let $\Delta_\mu^L$ be the left module obtained from $\Delta_\mu^R$ by the anti-involution $*$ of $H_r$.

\begin{proposition}[Cellularity and branching for $H_r$]\label{prop:branching-input}
Over $\C$, for every $e>2$ and every ordered multicharge, including
repeated charges, the following hold.
\begin{enumerate}[label=\textup{(\roman*)},leftmargin=*]
\item The elements
$\widehat P_S^*\widehat m_\lambda\widehat P_T$, for
$S,T\in\Std(\lambda)$ and $|\lambda|=r$, form a graded cellular
basis of $H_r$, ordered by dominance. Their degree is
$\deg S+\deg T$. Thus $\dim H_r=\ell^r r!$.
\item $\Delta_\mu^R$ is cyclic with homogeneous basis
$v_T=v_\mu\widehat P_T$, of degree $\delta_\mu+\deg T$.
It is isomorphic to the transported right graded Specht module
$S^{\mu,R}\langle\delta_\mu\rangle$.
The cell bimodule for $\mu$ is
$(\Delta_\mu^L\otimes_\C\Delta_\mu^R)\langle-2\delta_\mu\rangle$;
its standard tensor maps to the indicated cellular basis class.
\item For the addable $a$-nodes $A_1,\ldots,A_t$ of $\mu$, ordered
from top to bottom, $\Ind_a\Delta_\mu^R=\Delta_\mu^R\otimes_{H_r}
e_aH_{r+1}$ has a graded filtration
$0=F_0\subseteq\cdots\subseteq F_t=\Ind_a\Delta_\mu^R$ with
\[
 F_j/F_{j-1}\cong\Delta_{\mu+A_j}^R
 \langle\delta_\mu+d_{A_j}(\mu)-\delta_{\mu+A_j}\rangle\qquad(1\leq j\leq t).
\]
The $H_r$ action on $e_aH_{r+1}$ is through $\iota_r$.
There is the reflected left version $H_{r+1}e_a\otimes_{H_r}\Delta_\mu^L$.
\item Let $r=|\Gamma|\geq1$ and order the removable nodes
$A_1,\ldots,A_s$ of $\Gamma$ from bottom to top.
The restriction of $\Delta_\Gamma^R$ along $\iota_{r-1}:H_{r-1}\to H_r$
has a graded filtration
$0=G_0\subseteq\cdots\subseteq G_s=\Delta_\Gamma^R$.
Here $G_j$ is spanned by the $v_T$ for which $r$ occupies one of
$A_1,\ldots,A_j$, and
\[
 G_j/G_{j-1}\cong\Delta_{\Gamma-A_j}^R
 \langle\delta_\Gamma+d_{A_j}(\Gamma)-\delta_{\Gamma-A_j}\rangle
 \qquad(1\leq j\leq s).
\]
The isomorphism sends the class of $v_T$ with last node $A_j$
to $v_{T_{\leq r-1}}$. On iterating restriction, the successive
layers are indexed by sequences of removed nodes. The basis in each
layer is indexed by the tableaux obtained by deleting these nodes.
The same description holds for left modules.
\end{enumerate}
\end{proposition}
\begin{proof}[Proof of the branching formulas with the stated shifts]
Part (i) follows from the homogeneous cellular basis theorem
\cite[Theorem 5.8]{HM} with the row exponents of
Lemma~\ref{lem:rowexponents} and the reduced expressions \eqref{eq:PT}.
Cellularity gives the cyclic quotient in (ii). Under \cite[Corollary~5.10
and its proof]{HM} the right Specht row vector maps to the class of the
row element and the tableau vectors to its products with the
corresponding crossings. The two row degrees are $\delta_\mu$ and
$2\delta_\mu$, giving the shift $\delta_\mu$ in (ii). Since
$\deg(v_S^L\otimes v_T)=2\delta_\mu+\deg S+\deg T$, the cell bimodule has
shift $-2\delta_\mu$. For (iii), shift the induction factor
$S^{\mu+A,R}\langle d_A(\mu)\rangle$ of \cite[Main Theorem]{HMind} by
$\delta_\mu$ and apply (ii).

For (iv) take the Murphy filtration of \cite[Theorem~4.1]{MathasRes} in
bottom-to-top order. The transition from the $v_T$ to the Murphy basis is
triangular for dominance with nonzero diagonal by \cite[Lemma~5.4 and
Corollary~5.10]{HM} and \eqref{eq:pure-convention-map}. Hence the
filtration has the stated spans $G_j$. Put $\mu=\Gamma-A_j$ and let $T_j$
end at $A_j$ with truncation $t^\mu$. By maximality of $t^\mu$, every
tableau strictly dominating $T_j$ lies in an earlier layer. Thus the
Murphy isomorphism on $G_j/G_{j-1}$ sends $[v_{T_j}]$ to a nonzero
multiple of $v_\mu$. Normalize the isomorphism by $[v_{T_j}]\mapsto
v_\mu$. For each $T$ ending at $A_j$, \eqref{eq:PT} gives
$v_T=v_{T_j}\,\iota_{r-1}(\widehat P_{T_{\leq r-1}})$. Right
$H_{r-1}$-linearity now gives the truncation map. Since $\deg T-\deg
T_{\leq r-1}=d_{A_j}(\Gamma)$, (ii) gives the shift
$\delta_\Gamma+d_{A_j}(\Gamma)-\delta_\mu$ as in
\cite[Theorem~5.5]{MathasRes} and \cite[Theorem~4.11]{BKW}. Iteration
gives the successive layers and $*$ the left version.

Over $\C$ the integer $e$ is invertible. The separation conditions of
\cite[\S3.1]{HM} and \cite[\S2.1]{HMind} concern the \emph{integer lifts}
of the charges. Fix an upper bound $N$ on the ranks in an application,
including the rank after induction. Choose any lift $\widetilde c_\ell$
of $c_\ell$. Successively for $b=\ell-1,\ldots,1$ choose $\widetilde
c_b\equiv c_b\pmod e$ with $\widetilde c_b-\widetilde c_{b+1}\geq N$.
These lifts work throughout the finite tower. Since $\xi^e=1$, the
parameters $\xi^{\widetilde c_b}$, residues, tableau degrees, row
elements and component order are unchanged. Thus repeated residue charges
are allowed. We apply these results only to cyclotomic KLR algebras.
\end{proof}

\subsection{Polynomial branching lifts}
\begin{lemma}\label{lem:lifts}
For every addable $a$-node $A$ of $\mu$, $\Gamma=\mu+A$, one can
choose a homogeneous element
\begin{equation}\label{eq:branchlift}
 A_{\mu,A}\in e_{(\ii^\mu,a)}H_{r+1}e_{\ii^\Gamma},\qquad
 \deg A_{\mu,A}=d_A(\mu)+\delta_\Gamma-\delta_\mu,
 \quad r=|\mu|,
\end{equation}
so that $v_\mu\otimes A_{\mu,A}\widehat P_T$ represents the standard
vector of $T\in\Std(\Gamma)$ in the corresponding induction layer.
The union of these vectors over all addable $a$-nodes is a basis of
$\Ind_a\Delta_\mu^R$. Each lift can be represented by a finite
homogeneous linear combination of KLR monomials with nonnegative
dot exponents.
\end{lemma}
\begin{proof}
Fix the layer isomorphisms of the filtration $0=F_0\subset\cdots\subset
F_t=\Ind_a\Delta_\mu^R$ in Proposition~\ref{prop:branching-input}(iii).
Lift the row vector of the $j$-th layer homogeneously to $w_j\in F_j$.
Replacing $w_j$ by $w_je_{\ii^\Gamma}$ preserves its class since the row
vector has this right idempotent. Its degree is
$\delta_\mu+\delta_\Gamma+d_A(\mu)$.

The map $e_{(\ii^\mu,a)}H_{r+1}\to\Ind_a\Delta_\mu^R$, $h\mapsto
v_\mu\otimes h$, has degree $2\delta_\mu$ and is onto. Every first factor
has the form $v_\mu b$. Balancing moves $\iota_r(b)$ to the second
factor, where we may project on the left by $e_{(\ii^\mu,a)}$ since
$v_\mu e_{\ii^\mu}=v_\mu$. Taking a homogeneous preimage of $w_j$ and
multiplying on the right by $e_{\ii^\Gamma}$ gives \eqref{eq:branchlift}.
The products with $\widehat P_T$ lie in $F_j$ and project to a basis of
$F_j/F_{j-1}$. Induction on $j$ gives the asserted basis.

Since $H_{r+1}$ is a homogeneous quotient of a path algebra with
polynomial dots, projection to the indicated endpoints and degree gives a
finite representative with nonnegative dot exponents.
\end{proof}

In the cellular basis of $H_{r+1}$ these choices amount to solving
$v_\mu\otimes h=w_j$ for $h$ in the prescribed homogeneous idempotent
block. For a fixed ordering, row reduction with free coordinates zero
gives one choice. Expanding $h$ gives a finite linear combination of
products of KLR generators.

\subsection{The rank filtration of the principal quotient}
In $\Q$ take the cyclic data of Section~\ref{sec:data} with $\kappa$
arbitrary, subject to the zero $\bar D$-coordinate condition. Write
\[
 A_\kappa=\bigoplus_{m,n\geq0}\Hom^\bullet_{\Q}(X_m,X_n),
 \qquad E_n=1_{X_n}.
\]
For $\Omega_{\rm K}$ and the vacuum \eqref{eq:K-vacuum} of
Subsection~\ref{sec:dict}, Theorem~\ref{thm:K-comparison} identifies this
algebra with $A$. We write $A$ for $A_\kappa$ throughout the
construction. Following \cite[\S3]{BrauerIC}, put
\begin{equation}\label{eq:K-rank-ideals}
 F_{<r}=\sum_{d<r}AE_dA,\quad
 F_{\leq r}=\sum_{d\leq r}AE_dA,\quad
 A^{(r)}=A/F_{<r},\quad T_r=E_rA^{(r)}E_r.
\end{equation}
These ideals are homogeneous, and
$E_NF_{\leq r}E_M=E_NAE_M$ for $r\ge\min(N,M)$, since a morphism
factors through either endpoint.

Put
\[
 \eta(a,b)=\begin{cases}-1&a\in I^-,\ b=\tau a,\\1&\text{otherwise}.
 \end{cases}
\]
Let
\[
 V_{r,n}=E_rA^{(r)}E_n,\qquad U_{n,r}=E_nA^{(r)}E_r .
\]
Thus $V_{r,n}$ consists of maps $X_n\to X_r$ modulo sums of maps
factoring through ranks below $r$. Set both spaces to zero for negative
indices. They vanish for $n<r$ or $n-r$ odd, and $D$ interchanges them.

\begin{proposition}\label{prop:top-KLR}
There is a surjective graded homomorphism
\begin{equation}\label{S:eq:gauge}
 \begin{split}
 \pi_r:H_r&\longrightarrow T_r,\\
 e_\ii&\longmapsto[e_\ii],\qquad
 \widehat y_se_\ii\longmapsto[x_se_\ii],\qquad
 \widehat\chi_se_\ii\longmapsto
       \eta(i_s,i_{s+1})[\psi_se_\ii].
 \end{split}
\end{equation}
It is compatible with $\iota_r$ on the source and the left
action of $\Btot$ on the target. The same assertion holds after
projection to a specified last colour. At rank zero $\pi_0$
maps $1$ to the identity class of $1_\kappa$.
\end{proposition}
\begin{proof}
Each correction containing a cup--cap factors through $X_{r-2}$. Thus in
$T_r$ the dot--crossing relations of \cite[(3.36)--(3.39)]{BWW} reduce to
the usual ones. The terms without horizontal pairs give
$H_{ab}(x_s,x_{s+1})$ for the square on $(a,b)$ and
$\delta_{ac}\widetilde d(a,b)$ for the braid difference on $(a,b,c)$.
Subsection~\ref{sec:local-generators} derives the full formulas from the
$2$-category relations.

The product $\eta(a,b)\eta(b,a)$ is $-1$ for distinct opposite colours
and $1$ otherwise. Hence the rescaled square is $Q_{ab}(x_s,x_{s+1})$,
with both squares zero at a fixed equal pair. Since $\eta(a,a)=1$, the
equal-colour dot--crossing relations are unchanged. Both triple crossings
on $(a,b,c)$ acquire the factor $\eta(a,b)\eta(a,c)\eta(b,c)$. A nonzero
braid correction requires $a=c\ne b$, so the factor cancels the sign in
$\widetilde d(a,b)$. Dot relations, distant commutations and cyclotomy
are unchanged. This gives a homomorphism, surjective by
Lemma~\ref{lem:matchings}. The action of $\Btot$ sends factorizations
through $X_s$ to factorizations through $X_{s+1}$, inducing $T_r\to
T_{r+1}$. It appends the last colour without changing the rescaling
factors.
\end{proof}

Via $\pi_r$, $H_r$ acts on the left of $V_{r,n}$ and on the right of
$U_{n,r}$. For a fixed homogeneous expression $W$ in KLR generators let
$\operatorname{ev}(W)$ be its evaluation in $\mathcal E_r$ by
\eqref{S:eq:gauge} before passing to the rank quotient. In particular,
set
\begin{equation}\label{eq:PD}
 P_T=\operatorname{ev}(\widehat P_T),\qquad P_A=\operatorname{ev}(\widehat P_A),\qquad
 R_{\mu,A}=\operatorname{ev}(A_{\mu,A}).
\end{equation}
Fix the expressions in Lemma~\ref{lem:lifts} with their endpoint
projections. For $\Gamma=\mu+A$ and $a=\res A$ they give morphisms
\[
 P_A:M_{(\ii^\mu,a)}\longrightarrow M_{\ii^\Gamma},
 \qquad R_{\mu,A}:M_{\ii^\Gamma}\longrightarrow M_{(\ii^\mu,a)}.
\]
The class of $\operatorname{ev}(W)$ in $T_r$ depends only on the element
of $H_r$ represented by $W$. Its lift to $\mathcal E_r$ uses the chosen
expression.

\subsection{Reflection on the rank quotient}

Put
\begin{equation}\label{S:eq:G}
 G(\ii)=(-1)^{\#\{r<s:i_r\in I^-,\ i_s=\tau i_r\}}.
\end{equation}
For every monomial $W:\ii\to\jj$ in the KLR generators,
\begin{equation}\label{S:eq:star-gauge}
 D(\operatorname{ev}(W))=G(\jj)G(\ii)\operatorname{ev}(W^*).
\end{equation}
Under reflection the crossing factor $\eta$ changes sign precisely for
distinct opposite colours, exactly when the interchange changes the sign
of $G$. Dots preserve $G$ and intermediate factors telescope. The formula
extends by linearity to expressions with fixed endpoints.

Put $g_r=\sum_{\ii\in I^r}G(\ii)e_\ii$ in $H_r$ and
$\sigma_r=\operatorname{Ad}(g_r)\circ *$. Then $g_r^2=1$ and
$D\pi_r=\pi_r\sigma_r$. For a right $H_r$-module $M$ give
$M^{L,\sigma_r}$ the action $a\cdot
v^{\sigma_r}=(v\sigma_r(a))^{\sigma_r}$. The degree-zero map
$v^{\sigma_r}\mapsto vg_r$ identifies it with the left module obtained
using $*$, giving an isomorphism of the two dualities on the rank
quotient.

\subsection{The two terms given by adjunction}
Following Gao and Rui~\cite[Proposition~3.4]{BrauerIC}, we use adjunction
in $\Q$ to relate the last step of a tableau to induction and restriction
along $\iota_r$.

\begin{proposition}\label{prop:rank-exact}
For $n\geq1$ and $r\geq0$ there is an exact sequence of
ungraded left $H_r$-modules
\begin{equation}\label{eq:rank-exact}
 H_r\otimes_{H_{r-1}}V_{r-1,n-1}
 \xrightarrow{\alpha} V_{r,n}
 \xrightarrow{\beta} \Res^{H_{r+1}}_{H_r}V_{r+1,n-1}
 \longrightarrow0 .
\end{equation}
For $r=0$ the first term and $\operatorname{im}\alpha$ are zero.
For $b\in H_r$ choose
$\widetilde b\in\mathcal E_r$ representing $\pi_r(b)$. Then
\[
 \alpha(b\otimes[f])=[\widetilde b\,\Btot(f)],\qquad
 \beta([u])=[\Btot(u)\unitmap_{X_{n-1}}].
\]
In particular the inverse of the map induced by $\beta$ is
\begin{equation}\label{eq:rank-gamma}
 \gamma:\Res^{H_{r+1}}_{H_r}V_{r+1,n-1}
  \longrightarrow V_{r,n}/\operatorname{im}\alpha,\qquad
 [z]\longmapsto [\counit_{X_r}\Btot(z)]\bmod\operatorname{im}\alpha.
\end{equation}
\end{proposition}
\begin{proof}
Since $\Btot$ raises the factorization rank by one, both maps are
independent of representatives. Proposition~\ref{prop:top-KLR} gives
balancing for $\alpha$ and $H_r$-linearity for $\beta$. Naturality of
$\unitmap$ gives
\[
 \Btot(\widetilde b\,\Btot(f))\unitmap_{X_{n-1}}
   =\Btot(\widetilde b)\unitmap_{X_{r-1}}f .
\]
This factors through $X_{r-1}$, so $\beta\alpha=0$.

On the full morphism spaces, the adjunction and its inverse are
\[
 \begin{aligned}
 \Hom^\bullet_{\Q}(X_n,X_r)&\ \rightleftarrows\
       \Hom^\bullet_{\Q}(X_{n-1},X_{r+1}),\\
 u&\ \longmapsto\ \Btot(u)\unitmap_{X_{n-1}},\\
 \counit_{X_r}\Btot(z)&\ \longleftarrow\ z .
 \end{aligned}
\]
The composites are identities by \eqref{eq:triangles}, so $\beta$ is
onto. If $\beta([u])=0$, the adjoint of $u$ is a sum of composites $b_j
a_j$ through $X_{s_j}$ with $s_j<r+1$. By parity $s_j\leq r-1$. The
corresponding summand $\counit_{X_r}\Btot(b_j)\Btot(a_j)$ of $u$ vanishes
in $V_{r,n}$ for $s_j<r-1$. For $s_j=r-1$ the first two factors compose
to an endomorphism of $X_r$ whose class lifts to $H_r$ by
Proposition~\ref{prop:top-KLR}. Thus the summand lies in
$\operatorname{im}\alpha$, proving exactness and the formula for
$\gamma$.
\end{proof}

\subsection{Multiplication in each rank layer}
As in \cite[Proposition~3.5]{BrauerIC}, let $d(N,r)$ count partial
matchings of $N$ points with $r$ unpaired points and a label in
$\{1,\ldots,\ell\}$ on each pair. Then
\begin{equation}\label{eq:K-half-rank}
 d(N,r)=\begin{cases}
 \displaystyle\ell^k\frac{N!}{r!\,2^k k!}&N-r=2k\geq0,\\
 0&\text{otherwise}.
 \end{cases}
\end{equation}
By considering the last point we obtain
\begin{equation}\label{eq:d-rank-rec}
 d(N,r)=d(N-1,r-1)+\ell(r+1)d(N-1,r+1)\qquad (N\geq1),
\end{equation}
with $d(N,-1)=0$. The last point is either unpaired or paired with one of
the $r+1$ previously unpaired points, with a choice of label.

\begin{proposition}\label{prop:rank-bound}
For all the cyclic data, $V_{r,N}$ is a quotient of
$H_r^{\oplus d(N,r)}$ as an ungraded left module, and $U_{N,r}$
is a quotient of the same number of copies of the right regular
module. Multiplication induces a graded surjection
\begin{equation}\label{eq:rank-product}
 U_{N,r}\otimes_{H_r} V_{r,M}
    \longrightarrow E_N(F_{\leq r}/F_{<r})E_M .
\end{equation}
\end{proposition}
\begin{proof}
For $N=0$ use $\pi_0$. By induction in \eqref{eq:rank-exact}, the first
term needs at most $d(N-1,r-1)$ generators and the last at most
$\ell(r+1)d(N-1,r+1)$ by Lemma~\ref{lem:KLR-free}. Lifting generators of
the quotient and applying \eqref{eq:d-rank-rec} gives the bound.
Reflection gives the second assertion since $D\pi_r=\pi_r\sigma_r$.
Multiplication is balanced over $H_r$. Its image consists of sums of
classes of composites through $X_r$, precisely the indicated layer.
\end{proof}

For the BMW vacuum weights this gives a graded analogue of the rank
decomposition in \cite[Proposition~6.6]{GRSTri}. Following
\cite[Theorem~4.12, Lemma~4.13 and Corollary~4.14]{BrauerIC}, we compare
the sum of the layer bounds with the dimension of the full morphism
space.

\begin{proposition}[Multiplication in a rank layer]\label{prop:K-rank-layer}
For either choice of $t_*$, take the data of Subsection~\ref{sec:dict},
including the orientation $\Omega_{\rm K}$ and the corresponding
vacuum weight \eqref{eq:K-vacuum}. Then $\pi_r$ is an isomorphism,
$\alpha$ in \eqref{eq:rank-exact} is injective, and multiplication
induces a graded isomorphism
\begin{equation}\label{eq:K-layer-multiplication}
 pA^{(r)}E_r\otimes_{H_r}E_rA^{(r)}q
   \xrightarrow{\sim}p(F_{\leq r}/F_{<r})q
\end{equation}
for any idempotents $p\in E_NAE_N$ and $q\in E_MAE_M$ of degree zero.
Both tensor factors are finite-dimensional graded projective modules over
$H_r$ on their respective sides. For $p=E_N$ and $q=E_M$
they are free as ungraded modules of ranks $d(N,r)$ and $d(M,r)$,
respectively.
\end{proposition}
\begin{proof}
By Proposition~\ref{prop:rank-bound},
\[
 \dim E_N(F_{\leq r}/F_{<r})E_M
     \leq d(N,r)d(M,r)\dim H_r .
\]
Joining the $r$ unpaired points at either end by a permutation and
labelling the resulting pairs gives
\[
 \sum_{r\geq0} d(N,r)d(M,r)\ell^r r!
    =\dim E_NAE_M.
\]
The sum counts all labelled matchings, hence equals
$\dim\Hom_{\CK_{q_0,\mathbf u}}(M,N)$ by \eqref{eq:Kdim}.
Proposition~\ref{prop:rank-bound} bounds the dimension in $A_\kappa$ by
this sum independently of Theorem~\ref{thm:K-comparison}. Fullness of $F$
gives the reverse inequality and hence faithfulness. Here
\cite[Theorem~8.4]{KCat} supplies the full functor, its values on
idempotents and dots, and compatibility with adding a strand on the left.

Equality holds in every layer. Taking $N=M=r$ gives $\dim T_r=\dim H_r$,
so $\pi_r$ is an isomorphism. For $N=r$ or $M=r$ the module surjections
of Proposition~\ref{prop:rank-bound} are between spaces of equal
dimension. They are therefore isomorphisms, as is
\eqref{eq:rank-product}. Comparing dimensions in \eqref{eq:rank-exact}
using \eqref{eq:d-rank-rec} and Lemma~\ref{lem:KLR-free} proves
injectivity of $\alpha$.

Left multiplication by $p$ and right multiplication by $q$ select direct
summands of the respective free $H_r$-modules. Restriction to their
tensor product gives \eqref{eq:K-layer-multiplication}. Both summands are
thus projective as ungraded modules. For a graded surjection onto either
summand take the degree-zero component of an ungraded splitting $s$.
Comparing components of degree $\deg h+\deg v$ in $s(hv)=hs(v)$ for
homogeneous $h,v$ gives module linearity, and similarly on the right.
This component still splits the surjection, proving graded projectivity.
Since multiplication is bijective of degree zero, its inverse also has
degree zero.
\end{proof}

\section{A homogeneous basis of morphism spaces}\label{sec:tableaux}
\subsection{Morphisms attached to up--down tableaux}
Following Gao and Rui~\cite[Definitions~5.6 and~5.7]{BrauerIC}, we
associate to each up--down tableau a morphism in $\Q$ with target the
object of the row-reading tableau. At finite period each removal uses
Lemma~\ref{lem:lifts}. Put
\[
 L_\lambda=M_{\ii^\lambda},\qquad
 \nu_\lambda=\kappa-\sum_{A\in[\lambda]}\bar\alpha_{\res A}.
\]
Thus $L_\lambda$ has weight $\nu_\lambda$ and rank $|\lambda|$. A map
between summands of $X_m$ and $X_n$ denotes the corresponding matrix
entry, extended by zero elsewhere.

\begin{definition}\label{S:def:psi}
For $\ft\in\Td_n(\lambda)$ define $C_\ft:M_{\ii^\ft}\to L_\lambda$
recursively. Set $C_\varnothing=1_{1_\kappa}$. If $n>0$, write
$\ft'$ for the truncation to length $n-1$, $\mu$ for its final
shape, $A$ for the node changed in the last step and $a=\res A$.
For $\lambda=\mu+A$ use
\begin{equation}\label{eq:C-add}
 M_{\ii^\ft}=B_a M_{\ii^{\ft'}}
 \xrightarrow{\,B_a(C_{\ft'})\,} B_aL_\mu
 \xrightarrow{\,P_A\,} L_\lambda .
\end{equation}
For $\mu=\lambda+A$ use
\begin{equation}\label{eq:C-remove}
 M_{\ii^\ft}=B_{\tau a}M_{\ii^{\ft'}}
 \xrightarrow{\,B_{\tau a}(C_{\ft'})\,} B_{\tau a}L_\mu
 \xrightarrow{\,B_{\tau a}(R_{\lambda,A})\,} B_{\tau a}B_aL_\lambda
 \xrightarrow{\,c_{\tau a}[L_\lambda]\,} L_\lambda .
\end{equation}
For $\s\in\Td_n(\lambda)$ and $\ft\in\Td_m(\lambda)$ set
\begin{equation}\label{eq:psi-cat}
 \psi^\lambda_{\s,\ft}=D(C_\s)m_\lambda C_\ft
 \in\Hom^\bullet_{\Q}(M_{\ii^\ft},M_{\ii^\s}).
\end{equation}
Here $m_\lambda$ is the endomorphism of $L_\lambda$ in
\eqref{eq:rowelement}.
\end{definition}

For $n=|\lambda|$ we have $C_\ft=P_\ft$ by \eqref{eq:PT}. Each monomial
in $C_\ft$ uses only dots, crossings, identities and caps. Hence every
cap precedes every cup in \eqref{eq:psi-cat}, excluding closed
components. The diagrams for \eqref{eq:C-add} and \eqref{eq:C-remove}
have right boundary $\kappa$. A line labelled by an object stands for its
identity, possibly on several strands.
\[
\begin{tikzpicture}[gnine diagram,draw=GnineCategory,x=1.02cm,y=.83cm]
 \draw (0,0) node[below] {$\scriptstyle a$} -- (0,1.88);
 \draw (1.55,0) node[below] {$\scriptstyle M_{\ii^{\ft'}}$} -- (1.55,.47);
 \draw (1.04,.47) rectangle (2.06,1.15);
 \node at (1.55,.81) {$C_{\ft'}$};
 \draw (1.55,1.15) -- (1.55,1.88);
 \node[anchor=west] at (1.64,1.54) {$\scriptstyle L_\mu$};
 \draw (-.30,1.88) rectangle (2.06,2.60);
 \node at (.82,2.24) {$P_A$};
 \draw (.82,2.60) -- (.82,3.27) node[above] {$\scriptstyle L_\lambda$};
\end{tikzpicture}
\hspace{2.8cm}
\begin{tikzpicture}[gnine diagram,draw=GnineCategory,x=1.02cm,y=.83cm]
 \draw (0,0) node[below] {$\scriptstyle\tau a$} -- (0,2.57)
  to[out=90,in=90,looseness=1.8] (1.04,2.57) -- (1.04,2.25);
 \node[anchor=west] at (1.12,2.61) {$\scriptstyle a$};
 \draw (1.77,0) node[below] {$\scriptstyle M_{\ii^{\ft'}}$} -- (1.77,.47);
 \draw (1.26,.47) rectangle (2.28,1.13);
 \node at (1.77,.80) {$C_{\ft'}$};
 \draw (1.77,1.13) -- (1.77,1.62);
 \node[anchor=west] at (1.87,1.37) {$\scriptstyle L_\mu$};
 \draw (.70,1.62) rectangle (2.84,2.25);
 \node at (1.77,1.935) {$R_{\lambda,A}$};
 \draw (2.50,2.25) -- (2.50,3.27) node[above] {$\scriptstyle L_\lambda$};
\end{tikzpicture}
\]

Both composites use only the left action and vertical composition. At a
removal the cap contracts the two strands immediately to the left of
$L_\lambda$, so its degree is evaluated at $\nu_\lambda$.

\begin{lemma}\label{S:lem:closing}
Set $d_\varnothing=0$ and, with the notation of
Definition~\ref{S:def:psi}, put
\begin{equation}\label{eq:degree-C}
 d_\ft=d_{\ft'}+
 \begin{cases}
   \deg\widehat P_A&\lambda=\mu+A,\\
   \deg A_{\lambda,A}+h(a;\nu_\lambda)&\mu=\lambda+A .
 \end{cases}
\end{equation}
Then $C_\ft$ is homogeneous of degree $d_\ft$ and
$\psi^\lambda_{\s,\ft}$ is homogeneous of degree
$d_\s+d_\ft+2\delta_\lambda$. Moreover
$D(\psi^\lambda_{\s,\ft})=\psi^\lambda_{\ft,\s}$.
\end{lemma}
\begin{proof}
The endpoint projections in \eqref{eq:PD} and the colours of removals
give the stated sources and targets. Both $\operatorname{ev}$ and left
horizontal action preserve degrees. The degree formulas follow by
induction from \eqref{eq:C-add}, \eqref{eq:C-remove} and
Lemma~\ref{lem:rowexponents}. Since the dots commute and $D$ fixes each
dot, it fixes the row element.
\end{proof}

\subsection{Branching and passage to a quotient}
Following \cite[Lemma~5.10 and Theorem~5.11]{BrauerIC}, we use
\eqref{eq:rank-exact} and the branching filtrations to prove
that the tableau morphisms span each rank layer.

\begin{lemma}\label{lem:span-transfer}
Let $W_{r,n}$ be left $H_r$-modules, zero unless
$0\le r\le n$ and $n-r$ is even. Suppose for $n>0$ we have
$H_r$-linear maps
\begin{align*}
 \alpha &: H_r\otimes_{H_{r-1}} W_{r-1,n-1}\longrightarrow W_{r,n},\\
 \gamma &: \Res_{H_r}^{H_{r+1}} W_{r+1,n-1}
   \twoheadrightarrow W_{r,n}/\operatorname{im}\alpha ,
\end{align*}
where $\operatorname{im}\alpha=0$ if $r=0$. Suppose that
$w_\ft\in W_{r,n}$ is given for each $\ft\in\Td_n(\lambda)$,
$|\lambda|=r$, that $w_\varnothing$ spans $W_{0,0}$, and that
\begin{equation}\label{eq:transfer-assumptions}
 \begin{aligned}
 w_\ft&=\alpha(\widehat P_A\otimes w_{\ft'})
                         &&(\lambda=\mu+A),\\
 w_\ft+\operatorname{im}\alpha
       &=\gamma(A_{\lambda,A}w_{\ft'})
                         &&(\mu=\lambda+A).
 \end{aligned}
\end{equation}
Then
\begin{equation}\label{eq:transfer-span}
 \Delta_\lambda^R\otimes_{H_r} W_{r,n}
   =\Span\{v_\lambda\otimes w_\ft\mid\ft\in\Td_n(\lambda)\}.
\end{equation}
\end{lemma}
\begin{proof}
We induct on $n$, starting with $n=0$. Tensor $W_{r,n}\to
W_{r,n}/\operatorname{im}\alpha$ on the left by $\Delta_\lambda^R$. By
right exactness the kernel is $\operatorname{im}(1\otimes\alpha)$. For
$r>0$ the source of $1\otimes\alpha$ identifies with
\[
 (\Res^{H_r}_{H_{r-1}}\Delta_\lambda^R)
               \otimes_{H_{r-1}} W_{r-1,n-1}.
\]
Filter the first factor by
Proposition~\ref{prop:branching-input}\textup{(iv)}. In the layer for a
removable node $A$, $v_\lambda\widehat P_A$ represents $v_{\lambda-A}$.
By induction the tensors $v_\lambda\widehat P_A\otimes w_{\ft'}$ with
$\ft'$ ending at $\lambda-A$ span as $A$ varies. Their images give the
vectors of \eqref{eq:transfer-span} ending in an addition.

For the quotient use $1\otimes\gamma$ and the natural isomorphism
\[
 \Delta_\lambda^R\otimes_{H_r}
       \Res^{H_{r+1}}_{H_r}W_{r+1,n-1}
 \ \cong\
 (\Delta_\lambda^R\otimes_{H_r}H_{r+1})
       \otimes_{H_{r+1}} W_{r+1,n-1}.
\]
Decompose the induced module by last colour and apply
Proposition~\ref{prop:branching-input}\textup{(iii)}. In the layer for
$A$, $v_\lambda\otimes A_{\lambda,A}$ represents $v_{\lambda+A}$ by
Lemma~\ref{lem:lifts}. Induction gives the spanning tensors
$(v_\lambda\otimes A_{\lambda,A})\otimes w_{\ft'}$ with $\ft'$ ending at
$\lambda+A$. Their images give the classes ending in a removal by
\eqref{eq:transfer-assumptions}.

In both cases we filter the tensor product by the images of the filtered
submodules. For successive terms $F'\subset F$, right exactness gives a
surjection from the tensor product with $F/F'$ onto the corresponding
quotient of images. Thus spanning in the layers suffices.
\end{proof}

Apply Lemma~\ref{lem:span-transfer} with $W_{r,n}=V_{r,n}$ and
$w_\ft=[C_\ft]$. For an addition the source projection of $P_A$ selects
colour $a$ in $\Btot(C_{\ft'})$. For a removal we have $[R_{\lambda,A}
C_{\ft'}]=A_{\lambda,A}[C_{\ft'}]$, and only the counit component for
$(a,\tau a)$ contributes on $\Btot(R_{\lambda,A} C_{\ft'})$ in
\eqref{eq:rank-gamma}. This gives \eqref{eq:transfer-assumptions}.

\subsection{The two tableau indices}
Write $W_{r,n}^\sigma$ for the right $H_r$-module obtained from $W_{r,n}$
by $\sigma_r$, with $w^\sigma b=(\sigma_r(b)w)^\sigma$ for $w\in
W_{r,n}$.

\begin{lemma}\label{lem:transfer-pairs}
Under the hypotheses of Lemma~\ref{lem:span-transfer},
$W_{r,n}^\sigma\otimes_{H_r}W_{r,m}$ is spanned by
\begin{equation}\label{eq:pair-tensors}
 w_\s^\sigma\otimes\widehat m_\lambda w_\ft,\qquad
 |\lambda|=r,\quad \s\in\Td_n(\lambda),\quad \ft\in\Td_m(\lambda).
\end{equation}
\end{lemma}
\begin{proof}
Choose a linear extension of dominance with dominant shapes first. Let
$\mathfrak{a}'\subset \mathfrak{a}$ be consecutive cell ideals of $H_r$
with corresponding shape $\lambda$. For reflection, the cell bimodule
isomorphism of Proposition~\ref{prop:branching-input} becomes
\begin{equation}\label{eq:sigma-middle}
 \begin{split}
 ((\Delta_\lambda^R)^{L,\sigma_r}\otimes_\C\Delta_\lambda^R)
   \langle-2\delta_\lambda\rangle &\xrightarrow{\ \sim\ } \mathfrak{a}/\mathfrak{a}',\\
 (v_\lambda b)^{\sigma_r}\otimes v_\lambda b'
      &\longmapsto \sigma_r(b)\widehat m_\lambda b'+\mathfrak{a}'.
 \end{split}
\end{equation}
We have $\sigma_r(b)\widehat m_\lambda =G(\ii^\lambda)g_rb^*\widehat
m_\lambda$. Left multiplication by $G(\ii^\lambda)g_r$ is invertible and
preserves both ideals. The displayed map intertwines both actions, and
$\sigma_r$ interchanges the factors since $\sigma_r(\widehat
m_\lambda)=\widehat m_\lambda$.

Insert the regular bimodule $H_r$ between $W_{r,n}^\sigma$ and
$W_{r,m}$ and filter by the images of the cell ideals. Each
successive quotient is a quotient of
\[
 \bigl(W_{r,n}^\sigma\otimes_{H_r}
          (\Delta_\lambda^R)^{L,\sigma_r}\bigr)
 \otimes_\C
 \bigl(\Delta_\lambda^R\otimes_{H_r}W_{r,m}\bigr)
\]
up to the indicated shift. Since $\sigma_r^2=1$, exchanging the factors
in the first parenthesis identifies it as a vector space with
$\Delta_\lambda^R\otimes_{H_r}W_{r,n}$. Applying \eqref{eq:transfer-span}
twice and using \eqref{eq:sigma-middle} gives \eqref{eq:pair-tensors}.
\end{proof}

\subsection{A homogeneous basis for each morphism space}
\begin{lemma}\label{lem:tableau-count}
For $|\lambda|=r$ one has
$|\Td_n(\lambda)|=d(n,r)|\Std(\lambda)|$.
\end{lemma}
\begin{proof}
On the vector space with basis the multipartitions, let $\mathsf U$ sum
over additions of one node and $\mathsf D$ over removals. Operations in
distinct components commute. Within each component, interchanging two
distinct nodes cancels the off-diagonal terms of $\mathsf D\mathsf
U-\mathsf U\mathsf D$. Addable and removable nodes alternate along the
boundary, with one more addable node. Thus $[\mathsf D,\mathsf
U]=\ell\,1$ and
\[
 \mathsf D\mathsf U^{r+1}\varnothing
      =\ell(r+1)\mathsf U^r\varnothing .
\]
By \eqref{eq:d-rank-rec} this gives, inductively,
\[
 (\mathsf U+\mathsf D)^n\varnothing
       =\sum_{r=0}^n d(n,r)\mathsf U^r\varnothing .
\]
Compare coefficients of $\lambda$.
\end{proof}

\begin{theorem}\label{thm:quotient-basis}
For the cyclic data of Section~\ref{sec:data} the maps
\eqref{eq:psi-cat} span $\Hom^\bullet_{\Q}(X_m,X_n)$.
Suppose now that the data are those of Subsection~\ref{sec:dict},
including the orientation $\Omega_{\rm K}$, and that $\kappa$ is the
vacuum weight for either choice of $t_*$. Then these maps form a
homogeneous basis
and the classes with $|\lambda|=r$ give a basis of the
rank-$r$ layer. Moreover,
\begin{equation}\label{eq:row-vectors}
 \{v_\lambda\otimes [C_\ft]\mid\ft\in\Td_m(\lambda)\}
 \ \text{is a basis of}\quad
 \Delta_\lambda^R\otimes_{H_r}V_{r,m}.
\end{equation}
\end{theorem}
\begin{proof}
The map $[f]^\sigma\mapsto[D(f)]$ identifies $V_{r,n}^\sigma$ with the
right module $U_{n,r}$. By Lemma~\ref{lem:transfer-pairs} and
\eqref{eq:rank-product} the images of \eqref{eq:pair-tensors} span the
rank-$r$ layer. Since $\pi_r(\widehat m_\lambda)=[m_\lambda]$, these are
the classes of \eqref{eq:psi-cat} of final size $r$. Lifting through the
finite filtration proves spanning.

Under the hypotheses of Proposition~\ref{prop:K-rank-layer}, the number
of maps of final size $r$ is
\[
 \sum_{|\lambda|=r}|\Td_n(\lambda)|\,|\Td_m(\lambda)|
   =d(n,r)d(m,r)\dim H_r
\]
by Lemma~\ref{lem:tableau-count} and
Proposition~\ref{prop:branching-input}. This equals the layer dimension
by Proposition~\ref{prop:K-rank-layer}. Hence the classes in each layer
and the maps themselves are independent. For \eqref{eq:row-vectors} the
same proposition gives dimension $d(m,r)|\Std(\lambda)|$.
Lemmas~\ref{lem:span-transfer} and~\ref{lem:tableau-count} now give the
basis.
\end{proof}

\begin{corollary}\label{cor:object-support}
For all cyclic data, $\ii\notin S_n(\mathbf c)$ implies $M_\ii=0$.
Under the hypotheses of Proposition~\ref{prop:K-rank-layer},
$M_\ii\ne0$ if and only if $\ii\in S_n(\mathbf c)$.
\end{corollary}
\begin{proof}
Multiplying the tableau expansion of $1_{X_n}$ on both sides by $e_\ii$
leaves only tableaux of residue sequence $\ii$. Conversely, under the
additional hypotheses, Theorem~\ref{thm:quotient-basis} gives
$\psi^\lambda_{\ft,\ft}\ne0$ in $\End(M_{\ii^\ft})$ for every
$\ft\in\Td_n(\lambda)$.
\end{proof}

\subsection{Endomorphisms factoring through smaller ranks}
Fix the data of Proposition~\ref{prop:K-rank-layer}. Following Gao and
Rui~\cite[Proposition~8.1 and Corollary~8.2]{BrauerIC}, we describe
$E_nF_{<n}E_n$ in terms of ranks $n-1$ and $n-2$, allowing the vacuum
circle to vanish.

\begin{proposition}\label{prop:lower-product}
For $n\ge2$ multiplication gives a graded isomorphism
\begin{equation}\label{eq:lower-product}
 E_nAE_{n-2}\otimes_{\mathcal E_{n-2}} E_{n-2}AE_n
       \ \xrightarrow{\ \sim\ }\ E_nF_{<n}E_n .
\end{equation}
Consequently there is an ungraded vector space isomorphism
\begin{equation}\label{eq:adjunction-product}
 \begin{aligned}
 \mathcal E_{n-1}\otimes_{\mathcal E_{n-2}}\mathcal E_{n-1}
       &\ \xrightarrow{\ \sim\ }\ E_nF_{<n}E_n,\\
 b\otimes b'&\ \longmapsto\
       \Btot(b)\unitmap_{X_{n-2}}\counit_{X_{n-2}}\Btot(b').
 \end{aligned}
\end{equation}
Both actions of $\mathcal E_{n-2}$ in \eqref{eq:adjunction-product}
are induced by $\Btot$.
\end{proposition}
\begin{proof}
First allow every intermediate rank below $n$ of the same parity.
Put
\[
 p=\sum_{\substack{0\le s<n\\s\equiv n\pmod2}}E_s,\qquad
 f=E_{n-2},\qquad R=pAp,\qquad M=E_nAp,\quad N=pAE_n .
\]
By parity $MN=E_nF_{<n}E_n$. Filter $M\otimes_R N$ by
the subspaces $L_{\le r}$ spanned by the tensors $u\otimes v$
with $u=uE_s$, $v=E_sv$, $s\le r$. For each $r$ in the sum
defining $p$ we have surjections
\[
 U_{n,r}\otimes_{H_r}V_{r,n}
 \ \longrightarrow\ L_{\le r}/L_{<r}
 \ \longrightarrow\ E_n(F_{\le r}/F_{<r})E_n ,
 \qquad L_{<r}=L_{\le r-1}.
\]
The first map takes representatives. If $u=u_1u_2$ factors through $X_s$
with $s<r$, then $u_2\in R$ and $u\otimes v=u_1\otimes u_2v\in L_{<r}$.
Similarly for $v$. Thus balancing over $E_rAE_r$ descends to $T_r\simeq
H_r$. The second map is multiplication. Their composite is the
isomorphism of Proposition~\ref{prop:K-rank-layer}, so both surjections
are isomorphisms. The filtrations are finite, whence $M\otimes_R N\to MN$
is an isomorphism.

We next show $M=MfR$. Given $u:X_s\to X_n$ with $s<n-2$,
let $u^\flat=\counit_{X_{n-1}}\Btot(u):X_{s+1}\to X_{n-1}$.
By naturality and \eqref{eq:triangles},
\[
 u=\Btot(u^\flat)\unitmap_{X_s}:X_s\longrightarrow
          X_{s+2}\longrightarrow X_n .
\]
Repeating with the map $X_{s+2}\to X_n$ gives the desired
factorization through $X_{n-2}$. Reflecting gives $N=RfN$.

Let $K$ be the kernel of $Mf\otimes_{fRf}fR\twoheadrightarrow M$. Right
multiplication by $f$ gives the canonical isomorphism
$Mf\otimes_{fRf}fRf\to Mf$, so $Kf=0$. For $k\in K$, $a\in R$ and $v\in
N$ we have $k\otimes afv=kaf\otimes v=0$. Since $N=RfN$, we obtain
$K\otimes_R N=0$. Right exactness gives
\[
 Mf\otimes_{fRf}fN
 \ \cong\ (Mf\otimes_{fRf}fR)\otimes_R N
 \ \xrightarrow{\ \sim\ }\ M\otimes_R N .
\]
Since $fRf=\mathcal E_{n-2}$, composition with multiplication proves
\eqref{eq:lower-product}. Multiplication preserves degrees, so the
isomorphism obtained on total morphism spaces is graded.

Finally apply adjunction to the two factors of
\eqref{eq:lower-product}. The mutually corresponding entries are
\[
 \begin{aligned}
 b\in\mathcal E_{n-1}&\ \longmapsto\
    \Btot(b)\unitmap_{X_{n-2}}\in E_nAE_{n-2},\\
 b'\in\mathcal E_{n-1}&\ \longmapsto\
    \counit_{X_{n-2}}\Btot(b')\in E_{n-2}AE_n .
 \end{aligned}
\]
They give isomorphisms of right and left $\mathcal E_{n-2}$-modules,
respectively, by naturality and the triangle identities.
Multiplication gives \eqref{eq:adjunction-product}.
\end{proof}

\section{A presentation of the endomorphism algebras}\label{sec:local}
\label{sec:realization}
Following \cite[Sections~7 and~8]{BrauerIC}, we derive the local
relations in $\mathcal E_n=\End^\bullet_{\Q}(X_n)$. To prove that they
present $\mathcal E_n$ (Theorem~\ref{thm:K-presentation}), we compare the
ideal generated by the last cup--cap with the tensor product in
\eqref{eq:adjunction-product}.

\subsection{Local identities in the principal quotient}\label{sec:local-generators}
Use the notation of Subsection~\ref{sec:adj-reflect}. The diagrams
represent morphisms in $\Q$, with unchanged strands omitted. Writing
$\ii\to\jj$ for $M_\ii\to M_\jj$, we have
\[
 e_\ii=\GnineIdempotent{GnineCategory},\qquad \GmorphismArrows .
\]

Global symbols denote sums of these arrows. Between fixed endpoints a
product is summed over compatible intermediate sequences, except in (R7b)
where the intermediate sequence is fixed. In (R8) and (R9) there is at
most one choice. For successive cup--caps in neighbouring positions, the
unchanged colour at the far end of the second pair determines the shared
colour and hence both colours of that pair. The endpoints and crossings
determine the remaining colours.

From right to left the colours of a cup--cap are $i_r,\tau i_r$ at the
bottom and $j_r,\tau j_r$ at the top. A dot label gives its multiplicity,
with zero denoting an undecorated strand. The marks on a polynomial box
in (R11) and (R12) indicate its arguments from left to right and carry no
dots.

Take $\ii,\jj,\kk\in I^n$, $1\le s,t\le n$ for dots, $1\le r<n$ for
crossings and cup--caps, $2\le r<n$ in (R8)--(R9), and $1\le r\le n-2$ in
(R13)--(R15). The rightmost factor acts first. In $e_\ii\mathcal E_n
e_\ii$ write $c$ for $ce_\ii$ and put $x_s^0 e_\ii=e_\ii$. Evaluate $\pi$
and $\beta$ of \eqref{eq:coeff} at the specified source. Products with
incompatible endpoints vanish. A term with a Kronecker delta occurs only
when the indicated colours agree.
\Needspace{6.7\baselineskip}
\begin{enumerate}[label=\textup{(R\arabic*)},ref=R\arabic*,
 leftmargin=*,itemsep=.45\baselineskip]
\item \textbf{Orthogonal idempotents.}
\[
 e_\ii e_\jj=\delta_{\ii,\jj}e_\ii,\qquad
 1=\sum_{\ii\in I^n}e_\ii.
\]

\item \textbf{Cyclotomic relation.}
For every $\ii$, we have $x_1^{m_{i_1}}e_\ii=0$. If $m_{i_1}=0$, then $e_\ii=0$.
\item \textbf{Sources and targets.}
For $\ii,\jj\in I^n$, the local arrows, when defined, have the following sources and targets.
\[
 x_s e_\ii:\ii\longrightarrow\ii,\qquad
 \psi_r e_\ii:\ii\longrightarrow s_r\ii,\qquad
 \eps_r(\jj,\ii):\ii\longrightarrow\jj
 \quad(\jj\overset r\sim\ii).
\]
Thus
\[
 e_\jj x_s e_\ii=\delta_{\jj,\ii}x_s e_\ii,\qquad
 e_\jj\psi_r e_\ii=\delta_{\jj,s_r\ii}\psi_r e_\ii,\qquad
 e_\jj\eps_r e_\ii=
 \begin{cases}
  \eps_r(\jj,\ii)&\text{if }\jj\overset r\sim\ii,\\
  0&\text{otherwise}.
 \end{cases}
\]

\item \textbf{Dots and nonincident generators.}
We have
\[
\begin{aligned}
 \textup{(a)}\quad x_s x_t e_\ii&=x_t x_s e_\ii
       &&(1\leq s<t\leq n),\\
 \textup{(b)}\quad x_s\psi_r e_\ii&=\psi_r x_s e_\ii
       &&(s\notin\{r,r+1\}),\\
 \textup{(c)}\quad(x_s e_\jj)\eps_r(\jj,\ii)
       &=\eps_r(\jj,\ii)(x_s e_\ii)
       &&(s\notin\{r,r+1\},\ \jj\overset r\sim\ii).
\end{aligned}
\]
\item \textbf{Distant commutation.}
Suppose that $1\le r,s<n$ and $|r-s|>1$.
For $u_r\in\{\psi_r,\eps_r\}$ and $v_s\in\{\psi_s,\eps_s\}$ we have
\[
 e_\jj u_r v_s e_\ii=e_\jj v_s u_r e_\ii .
\]
The intermediate sequence on the left agrees with $\jj$ in positions
$s,s+1$ and with $\ii$ elsewhere. On the right the same rule applies
with $r$ in place of $s$.

\Needspace{10\baselineskip}
\item \textbf{Dot--crossing relations.}
Put $a=i_r$ and $b=i_{r+1}$. Then
\[
\begin{aligned}
 (\psi_r x_{r+1}-x_r\psi_r)e_\ii
  &=\delta_{a,b}e_\ii-e_{s_r\ii}\eps_re_\ii,\\
 (x_{r+1}\psi_r-\psi_r x_r)e_\ii
  &=\delta_{a,b}e_\ii-e_{s_r\ii}\eps_re_\ii.
\end{aligned}
\]
Both terms occur when $a=b=f$ at any fixed vertex $f$.
\[
 \GnineRelSixA-\GnineRelSixB
 =\GnineRelSixC-\GnineRelSixD
 =\delta_{a,b}\GnineRelSixId-\delta_{a,\tau b}\GnineRelSixCup.
\]
\Needspace{9.4\baselineskip}
\item \textbf{Dot slides and dotted cup--cap products.}
\begin{itemize}[leftmargin=2em,itemsep=.3\baselineskip]
\item[(a)]\label{D:eq:R7a}
For $\jj\overset r\sim\ii$,
\[
 (x_r e_\jj)\eps_r(\jj,\ii)=-(x_{r+1}e_\jj)\eps_r(\jj,\ii),\qquad
 \eps_r(\jj,\ii)(x_r e_\ii)=-\eps_r(\jj,\ii)(x_{r+1}e_\ii).
\]
\[
 \GnineRelSevenAa=-\GnineRelSevenAb,\qquad
 \GnineRelSevenAc=-\GnineRelSevenAd.
\]
\item[(b)]\label{D:eq:R7b}
For $\ii,\kk\in I^n$, the following identity holds for every
$\jj\in I^n$ with $\ii\overset r\sim\jj\overset r\sim\kk$ and every $d\geq0$.
\[
 e_\kk\eps_r e_\jj x_{r+1}^d e_\jj\eps_r e_\ii
   =(-1)^d\eps_r(\kk,\ii)\,\beta_{j_r,r}^{(d)}(\ii).
\]
Put $(a,b,c)=(i_r,j_r,k_r)$, without summing over $\jj$.
Sliding the dots to the right leg gives $(-1)^d$.
The coefficient is $\beta_{b,r}^{(d)}(\ii)=[D_{b,r}(w;\ii)]_{w^{-d-1}}$.
\[
 \GmorphismComposite{0}
 =(-1)^d\,\GmorphismComposite{1}
 =(-1)^d\,\GnineCapCup{GnineCategory}{a}{c}\,
           \beta_{b,r}^{(d)}(\ii).
\]
\end{itemize}
\Needspace{12\baselineskip}
\item \textbf{Pitchfork relations.}
{For all $\ii,\jj\in I^n$ we have the following four identities.
In (R8) and (R9), read each product componentwise as in (R3).
A product is zero if there is no compatible sequence of intermediate summands from $\ii$ to $\jj$.
\[
\begin{aligned}
 \textup{(a)}\quad e_\jj\eps_r\eps_{r-1}\psi_r e_\ii
    &=e_\jj\eps_r\psi_{r-1}e_\ii,\\
 \textup{(b)}\quad e_\jj\psi_r\eps_{r-1}\eps_r e_\ii
    &=e_\jj\psi_{r-1}\eps_r e_\ii,\\
 \textup{(c)}\quad e_\jj\eps_{r-1}\eps_r\psi_{r-1}e_\ii
    &=e_\jj\eps_{r-1}\psi_r e_\ii,\\
 \textup{(d)}\quad e_\jj\psi_{r-1}\eps_r\eps_{r-1}e_\ii
    &=e_\jj\psi_r\eps_{r-1}e_\ii.
\end{aligned}
\]}
In (R8) and (R9) the displayed positions are $r+1,r,r-1$
from left to right, with $a,b,c\in I$.
\[
 \textup{(a)}\,\GnineRelEightAa=\GnineRelEightAb,\quad
 \textup{(b)}\,\GnineRelEightBa=\GnineRelEightBb,\quad
 \textup{(c)}\,\GnineRelEightCa=\GnineRelEightCb,\quad
 \textup{(d)}\,\GnineRelEightDa=\GnineRelEightDb.
\]

\item \textbf{Temperley--Lieb relations.}
{For all $\ii,\jj\in I^n$, we have
\[
\begin{aligned}
 \textup{(a)}\quad e_\jj\eps_r\eps_{r-1}\eps_r e_\ii
    &=e_\jj\eps_r e_\ii,\\
 \textup{(b)}\quad e_\jj\eps_{r-1}\eps_r\eps_{r-1}e_\ii
    &=e_\jj\eps_{r-1}e_\ii.
\end{aligned}
\]}
\[
 \textup{(a)}\quad\GnineRelNineAa=\GnineRelNineAb,\qquad\qquad
 \textup{(b)}\quad\GnineRelNineBa=\GnineRelNineBb.
\]

\Needspace{11.8\baselineskip}
\item \textbf{Crossings and cup--caps.}
Here $\jj\overset r\sim\ii$, $a=i_r$ and $b=j_r$.
Then
\[
\begin{aligned}
 \textup{(a)}\quad e_\jj\eps_r e_{s_r\ii}\psi_r e_\ii
   &=\sum_{t\geq0}\eps_r(\jj,\ii)(x_{r+1}^t e_\ii)
                           \pi_{\tau a,r}^{(t)}(\ii),\\
 \textup{(b)}\quad e_\jj\psi_r e_{s_r\jj}\eps_r e_\ii
   &=\sum_{t\geq0}(x_{r+1}^t e_\jj)\eps_r(\jj,\ii)
                           \pi_{\tau b,r}^{(t)}(\ii).
\end{aligned}
\]
\[
 \textup{(a)}\quad
 \GnineRelTenAa=\sum_{t\geq0}\;\GnineRelTenAb\,\pi_{\tau a,r}^{(t)}(\ii),
 \qquad\qquad\textup{(b)}\quad
 \GnineRelTenBa=\sum_{t\geq0}\;\GnineRelTenBb\,\pi_{\tau b,r}^{(t)}(\ii).
\]

\item \textbf{Crossing square for opposite colours.}
If $(i_r,i_{r+1})=(p,\tau p)$, then
\[
\begin{aligned}
 e_\ii\psi_r e_{s_r\ii}\psi_r e_\ii
   &=H_{\tau p,p}(x_{r+1},x_r)e_\ii\\
   &\quad+\sum_{A,B\geq0}(x_{r+1}^A e_\ii)\eps_r(\ii,\ii)
                     (x_{r+1}^B e_\ii)\pi_{\tau p,r}^{(A+B+1)}(\ii).
\end{aligned}
\]
\[
 \GnineRelElevenA=\GnineRelElevenH
   +\sum_{A,B\geq0}\;\GnineRelElevenB\,\pi_{\tau p,r}^{(A+B+1)}(\ii).
\]
The coefficient of $w^{-1}$ in $w^{-A-B-2}P_{\tau p,r}(w;\ii)$
is $\pi_{\tau p,r}^{(A+B+1)}(\ii)$.

\Needspace{10\baselineskip}
\item \label{D:eq:R12}\textbf{Crossing square for other colours.}
Put $a=i_r$ and $b=i_{r+1}$. If $b\ne\tau a$, then
\[
 e_\ii\psi_r e_{s_r\ii}\psi_r e_\ii=H_{b,a}(x_{r+1},x_r)e_\ii.
\]
\[
 \GnineRelTwelveA=\GnineRelTwelveH.
\]

\Needspace{9\baselineskip}
\item \label{D:eq:R13}\textbf{Braid relation, I.}
In (R13)--(R15) write $(i,j,k)=(i_r,i_{r+1},i_{r+2})$ and put
\[
 C_r=
 (\psi_{r+1}\psi_r\psi_{r+1}-\psi_r\psi_{r+1}\psi_r)e_\ii .
\]
If $i\ne\tau j$ and $j\ne\tau k$, then
$C_r=\delta_{i,k}d(i,j)e_\ii$.
\[
 \GnineRelThirteenA-\GnineRelThirteenB
    =\delta_{i,k}d(i,j)\GnineRelThirteenId.
\]

\item \textbf{Braid relation, II.}
Let $\jj$ be obtained from $\ii$ by replacing $(i,j,k)$ by
$(k,j,i)$. In each row below, $\nu$ agrees with $\ii$ outside the
three indicated positions.
\[
\begin{array}{c@{\quad}l@{\quad}c@{\quad}l}
 &\text{Condition}&(\nu_r,\nu_{r+1},\nu_{r+2})&\text{Relation}\\[2pt]
 \textup{(a)}&i=\tau j,\ j\ne\tau k&(k,\tau k,k)&
 C_r=-d(j,k)\eps_{r+1}(\jj,\nu)\eps_r(\nu,\ii),\\
 \textup{(b)}&j=\tau k,\ i\ne\tau j&(i,\tau i,i)&
 C_r=-d(j,i)\eps_r(\jj,\nu)\eps_{r+1}(\nu,\ii).
\end{array}
\]
\[
 \textup{(a)}\;\GnineRelFourteenLeftA-\GnineRelFourteenLeftB
   =-d(j,k)\GnineRelFourteenLeftCup,\qquad
 \textup{(b)}\;\GnineRelFourteenRightA-\GnineRelFourteenRightB
   =-d(j,i)\GnineRelFourteenRightCup.
\]

\Needspace{21\baselineskip}
\item \textbf{Braid relation, III.}
Suppose that $(i,j,k)=(p,\tau p,p)$. Put $X_s=x_se_\ii$ and
$X_s^0=e_\ii$ for $s=r,r+1,r+2$, and $E_s=\eps_s(\ii,\ii)$ for
$s=r,r+1$. Then
\[
\begin{aligned}
 C_r
   &=-d(p,\tau p)(e_\ii+E_rE_{r+1}+E_{r+1}E_r)\\
   &\quad+\sum_{A,B,C\geq0}
       X_{r+2}^{A}E_{r+1}\pi_{p,r+1}^{(A+B+C+2)}(\ii)
                   X_{r+2}^{B}X_r^{C}\\
   &\quad-\sum_{A,B,C\geq0}(-1)^A
       X_{r+2}^{A}X_{r+1}^{B}E_r\pi_{\tau p,r}^{(A+B+C+2)}(\ii)
                   X_{r+1}^{C}.
\end{aligned}
\]
Put $L=A+B+C$. By (R4a) we may move
$\pi_{p,r+1}^{(L+2)}(\ii)$ past $X_{r+2}^BX_r^C$ and
$\pi_{\tau p,r}^{(L+2)}(\ii)$ past $X_{r+1}^C$.
\[
\begin{aligned}
 \GnineRelFifteenA-\GnineRelFifteenB
   &=-d(p,\tau p)\left(
   \GnineRelFifteenId+\GnineRelFifteenLeft+\GnineRelFifteenRight
   \right)\\[4pt]
   &\quad+\sum_{A,B,C\geq0}\;
      \GnineRelFifteenPlus\,\pi_{p,r+1}^{(L+2)}(\ii)
   -\sum_{A,B,C\geq0}(-1)^A
      \GnineRelFifteenMinus\,\pi_{\tau p,r}^{(L+2)}(\ii).
\end{aligned}
\]
In $E_rE_{r+1}$ and $E_{r+1}E_r$ the endpoints force the intermediate
residue sequence to be $\ii$.
\end{enumerate}
If $\jj\overset r\sim\ii$, then $\ii_{\leq r-1}=\jj_{\leq r-1}$. Hence
for each coefficient $c_{a,r}$ of \eqref{eq:coeff}, (R4) gives
\[
 \eps_r(\jj,\ii)c_{a,r}(\ii)=c_{a,r}(\jj)\eps_r(\jj,\ii).
\]
Thus (R10) uses the source coefficients. The first coefficient in (R15)
uses $\lambda^{(r+1)}=\lambda^{(r)}-\bar\alpha_p$. Dot commutation puts
the coefficients on the right, and the bound on $\pi$ makes the sums
finite. Relations (R13)--(R15) distinguish the triples according to which
adjacent pairs are opposite, also for $e=3$. For $f\in\fix$ the braid on
$(f,f,f)$ is ordinary and the square on $(f,f)$ is zero. When $\tau$
exchanges the ends of two edges, each edge contributes its own correction
terms.

\subsubsection*{Verification of the identities}
We evaluate coefficients by Lemma~\ref{C:lem:transport}, expanding all
resolvents at infinity. Write $[\ ]_{w^{-1}}$ for coefficient extraction.

\subsubsection*{(R1)--(R5) support, cyclotomic relations and disjoint moves}
The projections $1_{M_\ii}$ give (R1) and the endpoints of the generators
give (R3). Left whiskering of the boundary dot relation by $B_{i_n}\cdots
B_{i_2}$ gives (R2), $x_1^{m_{i_1}}e_{\ii}=0$. Dot commutation and
disjoint interchanges give (R4)--(R5).

\subsubsection*{(R6) the two dot--crossing identities}
For $a=i_r$, $b=i_{r+1}$, \cite[(3.36)]{BWW} gives
\[
 (\psi_rx_{r+1}-x_r\psi_r)e_{\ii}
 =(x_{r+1}\psi_r-\psi_rx_r)e_{\ii}
 =\delta_{a,b}e_{\ii}-e_{s_r\ii}\eps_re_\ii
\]
after evaluation. The cup--cap term occurs only for opposite colours.
At $a=b=f\in\fix$, both terms occur, giving
$e_{\ii}-\eps_r(\ii,\ii)$.

\subsubsection*{(R7) dot slide and evaluation of dotted loops}
For $\jj\overset r\sim\ii$, \cite[(3.34)]{BWW} gives
$(x_r+x_{r+1})\eps_r(\jj,\ii) =\eps_r(\jj,\ii)(x_r+x_{r+1})=0$. Fix
$\ii\overset r\sim\jj\overset r\sim\kk$ and $d\geq0$. The middle loop of
$\eps_r(\kk,\jj)x_{r+1}^d\eps_r(\jj,\ii)$ has left colour $j_{r+1}=\tau
j_r$ and right colour $j_r$. Its series $D_{j_r}(w;\lambda)$ uses dots on
the right leg at position $r$, in region
$\lambda^{(r)}(\ii)=\lambda^{(r)}(\jj)=\lambda^{(r)}(\kk)$. Sliding the
$d$ dots to this leg contributes $(-1)^d$ by \cite[(3.34)]{BWW}.
Lemma~\ref{C:lem:transport} gives \textup{(R7b)} for this fixed $\jj$,
with source $\ii$ and target $\kk$. Equivalently,
\[
 \eps_r(\kk,\jj)(w-x_{r+1})^{-1}\eps_r(\jj,\ii)
 =-\eps_r(\kk,\ii)D_{j_r,r}(-w;\ii).
\]
The minus sign before $D_{j_r,r}(-w;\ii)$ follows from the slide factor
$(-1)^d$ and $(-w)^{-d-1}=(-1)^{d+1}w^{-d-1}$.

\subsubsection*{(R8)--(R9) pitchforks and triangles}
Adding an exterior cup or cap to \cite[(3.35)]{BWW} gives the four closed
pitchforks (R8) since $r_{ij}=1$. The successive residue sequences for
the first are
\[
 (a,b,\tau a)\longrightarrow(a,\tau a,b)
 \longrightarrow(b,\tau b,b)\longrightarrow(b,c,\tau c).
\]
Closing the two open ends in the triangle identities \cite[(3.33)]{BWW}
gives (R9). If $p$ is the colour of the through strand, the middle
triple is $(p,\tau p,p)$.

\subsubsection*{(R10) the two curl identities}
Both identities are adjunction mates of the rotated curl relation. With
cups and caps as in Subsection~\ref{C:sec:quotient}, index the crossing
from left to right by
\[
 \psi_{q,q'}[\nu]:B_qB_{q'}1_\nu\to B_{q'}B_q1_\nu.
\]
Let $P_q(w;\nu)$ be the auxiliary bubble series of \cite[(3.26)]{BWW}
with left colour $\tau q$, and put $\pi_q^{(t)}(\nu)=[P_q(w;\nu)]_{w^t}$.
Write $\otimes$ for horizontal composition and $1_q$ for an identity
strand in the required region. For $\mu_q=\lambda+\bar\alpha_q$ the left
curl of $B_q1_{\mu_q}:\mu_q\to\lambda$ is
\[
 L_q=(c_{\tau q}[\lambda]\otimes1_q)
       (1_{\tau q}\otimes\psi_{q,q}[\mu_q])
       (u_{\tau q}[\lambda]\otimes1_q).
\]
The bubble lies in region $\lambda$ and the through strand in the first
term on the right of \cite[(3.45)]{BWW} contributes $(w-x)^{-1}$. By
\cite[(3.27)]{BWW}, $z_q(\lambda)\mathcal N_q(w;\lambda)
=P_q(w;\lambda)+D_q(w;\lambda)$, where $D_q$ is the actual-bubble series.
Taking the coefficient of $w^{-1}$ gives
\begin{equation}\label{C:eq:curl-residue}
 L_q=\cf{P_q(w;\lambda)(w-x)^{-1}}{-1}
     =\sum_{t\geq0}\pi_q^{(t)}(\lambda)x^t .
\end{equation}
Since $D_q$ has only negative powers, both $D_q(w;\lambda)(w-x)^{-1}$ and
the fixed-vertex correction start at $w^{-2}$.

The cup and cap pitchforks, with $r_{ij}=1$, identify the
following two adjunction mates with $L_q$.
\[
\begin{aligned}
 (c_{\tau q}[\lambda]\psi_{q,\tau q}[\lambda]\otimes1_q)
       (1_q\otimes u_{\tau q}[\mu_q])&=L_q,\\
 (1_q\otimes c_{\tau q}[\mu_q])
       (\psi_{\tau q,q}[\lambda]\otimes1_q)
       (u_{\tau q}[\lambda]\otimes1_q)&=L_q.
\end{aligned}
\]
The triangle identities give the inverse mate maps.
Applying them to \eqref{C:eq:curl-residue} yields
\[
\begin{aligned}
 c_{\tau q}[\lambda]\psi_{q,\tau q}[\lambda]
   &=\sum_{t\geq0}c_q[\lambda]\pi_q^{(t)}(\lambda)
                               x_{\mathrm{left}}^t,\\
 \psi_{\tau q,q}[\lambda]u_{\tau q}[\lambda]
   &=\sum_{t\geq0}x_{\mathrm{left}}^tu_q[\lambda]
                               \pi_q^{(t)}(\lambda).
\end{aligned}
\]
Here $x_{\mathrm{left}}$ is the dot on the physical left leg
of $B_qB_{\tau q}1_\lambda$.

For $\jj\overset r\sim\ii$ put $a=i_r$, $b=j_r$ and
$\lambda=\lambda^{(r)}(\ii)$. In the first identity take $q=\tau a$ and
attach $u_{\tau b}[\lambda]$ at the target. Since
$x_{\mathrm{left}}=x_{r+1}$, Lemma~\ref{C:lem:transport} gives
\begin{equation}\label{C:eq:R10a}
 \eps_r(\jj,s_r\ii)\psi_re_{\ii}
   =\sum_{t\geq0}\eps_r(\jj,\ii)
               \pi_{\tau a,r}^{(t)}(\ii)x_{r+1}^t.
\end{equation}
Taking $q=\tau b$ in the second identity and attaching $c_{\tau
a}[\lambda]$ at the source gives
\begin{equation}\label{C:eq:R10b}
 e_{\jj}\psi_r\eps_r(s_r\jj,\ii)
   =\sum_{t\geq0}x_{r+1}^t\eps_r(\jj,\ii)\pi_{\tau b,r}^{(t)}(\ii).
\end{equation}
Both maps go from $\ii$ to $\jj$. We evaluate both coefficients on $\ii$
since $\ii_{\leq r-1}=\jj_{\leq r-1}$ and
$\lambda^{(r)}(\ii)=\lambda^{(r)}(\jj)$.

\subsubsection*{(R11)--(R12) the crossing squares}
For the opposite pair $(p,\tau p)$, put $E_r=\eps_r(\ii,\ii)$.
By \cite[(3.38)]{BWW}, the difference between the crossing square
and $H_{\tau p,p}(x_{r+1},x_r)$ is
\[
 \cf{(w-x_{r+1})^{-1}E_rP_{\tau p,r}(w;\ii)(w-x_{r+1})^{-1}}{-1}
 =\sum_{A,B\geq0}x_{r+1}^AE_r
                   \pi_{\tau p,r}^{(A+B+1)}(\ii)x_{r+1}^B .
\]
The two factors $(w-x_{r+1})^{-1}$ are the dot series on the left leg
above the cup and below the cap. The left colour $p$ of the bubble gives
index $\tau p$, yielding (R11) with polynomial part $H_{\tau p,p}$. For
$p=f\in\fix$, $P_{f,r}=-e_\ii/(2w)$, so the correction starts at $w^{-3}$
and its $w^{-1}$ coefficient vanishes. Also $H_{f,f}=0$. For nonopposite
colours the correction diagram is absent, giving (R12) also for equal
nonfixed colours.

\subsubsection*{(R13)--(R15) the braid relations}
Put $(i,j,k)=(i_r,i_{r+1},i_{r+2})$, $w_0=s_rs_{r+1}s_r$ and
$C_r=(\psi_{r+1}\psi_r\psi_{r+1} -\psi_r\psi_{r+1}\psi_r)e_{\ii}$ as in
(R13). The strands read $(k,j,i)$ from left to right, so the first term
begins by crossing the leftmost two. For \eqref{eq:Q} the divided
difference is
\[
 \frac{H_{kj}(x,y)-H_{kj}(z,y)}{x-z}=\widetilde d(k,j).
\]
In this order of the triple crossings, \cite[(3.39)]{BWW} gives the
constant $\delta_{i,k}\widetilde d(k,j)e_{\ii} =\delta_{i,k}\widetilde
d(i,j)e_{\ii}$ and the two cup--cap products
\[
 \begin{aligned}
 &-\delta_{i,\tau j}\widetilde d(j,k)
    e_{w_0\ii}\eps_{r+1}\eps_re_{\ii},\\
 &-\delta_{j,\tau k}\widetilde d(j,i)
    e_{w_0\ii}\eps_r\eps_{r+1}e_{\ii}.
 \end{aligned}
\]
The products retain the idempotents of the intermediate triples $(k,\tau
k,k)$ and $(i,\tau i,i)$, respectively. With no opposite adjacent pair we
obtain (R13). With exactly one such pair, the constant vanishes and only
the corresponding cup--cap product remains. Its divided difference
involves nonopposite colours, so $\widetilde d=d$, giving (R14).

If both pairs are opposite, the triple is $(p,\tau p,p)$. Put
$E_s=\eps_s(\ii,\ii)=e_{\ii}\eps_se_{\ii}$ for $s=r,r+1$. Both products
pass through $\ii$. The constant is $\widetilde d(p,\tau p)=-d(p,\tau p)$
and both $E_{r+1}E_r$ and $E_rE_{r+1}$ have coefficient $-\widetilde
d(\tau p,p)=-d(p,\tau p)$. These coefficients are nonzero precisely on
adjacent exchanged pairs, including both pairs when $\tau$ interchanges
the ends of two edges. The remaining terms give $T_1-T_2$, where
\begin{align}
 T_1&=\cf{(w-x_{r+2})^{-1}E_{r+1}P_{p,r+1}(w;\ii)
                     (w-x_{r+2})^{-1}(w-x_r)^{-1}}{-1},
                     \label{C:eq:T1}\\
 T_2&=\cf{(w+x_{r+2})^{-1}(w-x_{r+1})^{-1}E_r
                P_{\tau p,r}(w;\ii)(w-x_{r+1})^{-1}}{-1}.
                     \label{C:eq:T2}
\end{align}
The two bubbles lie in the regions
\[
 \lambda^{(r+1)}(\ii)=\kappa-\sum_{q\leq r}\bar\alpha_{i_q},
 \qquad
 \lambda^{(r)}(\ii)=\kappa-\sum_{q<r}\bar\alpha_{i_q},
\]
respectively. Since $i_r=p$, the regions for $P_{p,r+1}$ and $P_{\tau
p,r}$ satisfy $\lambda^{(r+1)}(\ii)=\lambda^{(r)}(\ii)-\bar\alpha_p$. For
$p=f\in\fix$, $\bar\alpha_f=0$ and both auxiliary series equal
$-e_\ii/(2w)$. In $T_2$ the through strand at $r+2$ contributes
$(w+x_{r+2})^{-1}$ with coefficient $(-1)^Ax_{r+2}^A$ at $w^{-A-1}$.
Sliding the dots from the right legs of the cup and cap to the left legs
replaces each $(w+x_r)^{-1}$ by $(w-x_{r+1})^{-1}$. Hence
\begin{align*}
 T_1&=\sum_{A,B,C\geq0}
 x_{r+2}^AE_{r+1}\pi_{p,r+1}^{(A+B+C+2)}(\ii)x_{r+2}^Bx_r^C,\\
 T_2&=\sum_{A,B,C\geq0}(-1)^A
 x_{r+2}^Ax_{r+1}^BE_r
      \pi_{\tau p,r}^{(A+B+C+2)}(\ii)x_{r+1}^C.
\end{align*}
Adding the identity and cup--cap terms gives (R15). At $p=f\in\fix$ both
series start at $w^{-4}$. Thus $T_1=T_2=0$ and the braid on $(f,f,f)$ is
ordinary. For $a\ne f$ the triples $(f,f,a)$ and $(a,f,f)$ satisfy (R14),
with nonzero coefficient exactly for $a=f\pm1$.

Each of these coefficients is a finite sum by the bound in
Subsection~\ref{sec:presentation}. This proves (R1)--(R15).

\subsection{The algebra given by the local relations}\label{C:sec:realization}
\begin{definition}\label{def:A}
Set $\A_0=\C$. For $n\geq1$ let $\F_n$ be the path algebra
with vertices all sequences in $I^n$, including those that
may represent zero objects in $\Q$. The arrows are the formal
symbols with the endpoints in \textup{(R3)}. Global generators
are sums of these arrows. Set
$\A_n=\A_n(e,d,\kappa,\mathbf c;\mathfrak c_i,I^+,\Omega)$ equal
to the quotient of $\F_n$ by the two-sided ideal generated by the
relations \textup{(R2)} and \textup{(R4)--(R15)}, for all the indicated
indices and components. Relations \textup{(R1)} and \textup{(R3)}
already hold in $\F_n$. In \textup{(R7b)} the intermediate
vertex is fixed. The coefficients are the polynomials of
\eqref{eq:coeff} in the formal dots.
\end{definition}

We use the same symbols for the formal generators in $\A_n$ and the
morphisms in $\mathcal E_n$ of Subsection~\ref{sec:adj-reflect}. Assign
degrees by
\begin{equation}\label{eq:degrees}
\begin{split}
 \deg e_\ii&=0,\quad\deg(x_se_\ii)=2,\quad
 \deg(\psi_re_\ii)=-a_{i_r,i_{r+1}},\\
 \deg\eps_r(\jj,\ii)&=g(j_{r+1};\lambda^{(r)}(\ii))
                         +g(i_{r+1};\lambda^{(r)}(\ii)).
\end{split}
\end{equation}

\begin{proposition}\label{prop:grading}
The defining ideal is homogeneous for \eqref{eq:degrees}, so $\A_n$ is
a $\Z$-graded algebra for each of the three cyclic Satake types.
\end{proposition}
\begin{proof}
Give $w$ degree $2$. Formula \eqref{eq:N} has total degree $2b_{a,r}$,
so
\[
 \deg\pi_{a,r}^{(k)}=2(b_{a,r}-k),\qquad
 \deg\beta_{a,r}^{(h)}=2(b_{a,r}+h+1)
\]
whenever the indicated coefficient is nonzero. At a fixed vertex the
additional $1/(2w)$ term has degree $-2=2b_{f,r}$.
For the cup--caps we use \eqref{eq:g1}--\eqref{eq:g3}.

Relation (R2) has degree $2m_{i_1}$. In (R4)--(R5) a move preserves the
region of each disjoint generator. Both interchanging adjacent entries
and replacing $(i,\tau i)$ by $(j,\tau j)$ preserve
$\sum_q\bar\alpha_{i_q}$ in $X^\imath$ since
$\bar\alpha_i+\bar\alpha_{\tau i}=0$. In (R6) the dot--crossing terms
have degree $2-a_{ab}$. The identity requires $a=b$ and the cup--cap
requires $b=\tau a$, when \eqref{eq:g1} gives the same degree. Both
slides have degree $\deg\eps_r+2$. In (R7b) put $\nu=\lambda^{(r)}(\ii)$.
The extra degree on the left is $2g(j_{r+1};\nu)+2d=2(b_{j_r,r}+d+1)$,
the degree of $\beta_{j_r,r}^{(d)}$ when nonzero.

For (R8a), in chronological order the longer path is
\[
 (a,b,\tau a)\longrightarrow(a,\tau a,b)
 \longrightarrow(b,\tau b,b)\longrightarrow(b,c,\tau c).
\]
Let $\nu$ be the initial right region and $\mu_b=\nu-\bar\alpha_b$. By
\eqref{eq:g3} the degree is $-a_{b,\tau a}+g(\tau a;\nu)+g(\tau
c;\mu_b)$. By \eqref{eq:g2} and Cartan symmetry this equals the shorter
path degree $-a_{ab}+g(\tau a;\mu_b)+g(\tau c;\mu_b)$. For (R8c) the same
calculation gives $-a_{ab}+g(\tau a;\mu_b)+g(\tau c;\nu) =-a_{b,\tau
a}+g(\tau a;\nu)+g(\tau c;\nu)$. Reversal gives (R8b,d). In (R9) let $p$
be the through colour on the right, $p=a$ in (a) and $p=b$ in (b). In
positions $r-1,r,r+1$ both intermediate triples on the left are $(p,\tau
p,p)$. If $\nu$ precedes these three steps, the degree difference is
$2(g(p;\nu-\bar\alpha_p)+g(\tau p;\nu))=0$ by \eqref{eq:g3}.

In (R10a), for source $(a,\tau a)$ and target $(b,\tau b)$,
each summand has degree
\[
 2t+g(\tau a;\nu)+g(\tau b;\nu)+2(b_{\tau a,r}-t)
 =g(a;\nu)+g(\tau b;\nu)-a_{a,\tau a}.
\]
This is the degree of the left-hand side. In (R10b) the two degrees
$g(b;\nu)+g(\tau a;\nu)-a_{b,\tau b}$ and $g(\tau b;\nu)+g(\tau
a;\nu)+2b_{\tau b,r}$ agree since $2b_{\tau b,r}=g(b;\nu)-g(\tau
b;\nu)-a_{b,\tau b}$. In (R11) the cup--cap correction has degree
\[
 2(A+B)+2g(\tau p;\nu)+2(b_{\tau p,r}-A-B-1)
 =-2a_{p,\tau p}.
\]
This is the degree of the square. In general $H_{b,a}(x_{r+1},x_r)$ is
zero or homogeneous of degree $-2a_{ab}$, giving (R12) as well.

Both triple crossings have degree $D=-a_{ij}-a_{ik}-a_{jk}$. A nonzero
constant in (R13) requires $i=k$ and $a_{ij}=-1$, hence $D=0$. The
cup--cap product in (R14a) has degree $D+2+2a_{jk}$, equal to $D$ when
its coefficient is nonzero. For (R14b) replace $a_{jk}$ by $a_{ij}$. The
two sequences of cup--caps are
\[
 (i,\tau i,k)\longrightarrow(k,\tau k,k)\longrightarrow(k,\tau i,i),
 \qquad
 (i,j,\tau j)\longrightarrow(i,\tau i,i)\longrightarrow(\tau j,j,i).
\]
For the first, with $\mu_k=\nu-\bar\alpha_k$, the degree is
\[
 g(j;\nu)+g(\tau k;\nu)+g(k;\mu_k)+g(i;\mu_k)
 =2-a_{ij}-a_{ik}+a_{jk}.
\]
For the second, with $\mu_i=\nu-\bar\alpha_i$, it is
\[
 g(k;\mu_i)+g(i;\mu_i)+g(\tau i;\nu)+g(j;\nu)
 =2-a_{jk}-a_{ik}+a_{ij}.
\]
Both degree differences follow from \eqref{eq:g1}--\eqref{eq:g3}. In
(R15) put $\eta=a_{p,\tau p}$ and $L=A+B+C$. The respective degrees of
the two sums are
\[
 2L+2g(p;\nu-\bar\alpha_p)+2(b_{p,r+1}-L-2)
 =-2\eta-2,
\]
and
\[
 2L+2g(\tau p;\nu)+2(b_{\tau p,r}-L-2)=-2\eta-2.
\]
By \eqref{eq:g3} the products of two cup--caps have degree zero. A
nonzero coefficient requires $\eta=-1$, when the braid degree is zero. At
a fixed vertex all correction terms vanish.
\end{proof}

\begin{theorem}[Realization]\label{C:thm:realization}
There is a graded algebra homomorphism
\[
 \Phi_n:\A_n\longrightarrow\mathcal E_n
\]
sending each generator to the component of the same name in
Subsection~\ref{sec:adj-reflect}. At $n=0$ it sends $c$ to
$c1_{1_\kappa}$.
\end{theorem}
\begin{proof}
For $n\ge1$ the endpoints define a homomorphism on $\F_n$, which factors
through $\A_n$ by \textup{(R1)--(R15)} in
Subsection~\ref{sec:local-generators}.

The idempotents $1_{M_\ii}$ have degree zero.
\cite[Table~3]{BWW} gives degree $2$ for a dot and
$-a_{i_r,i_{r+1}}$ for a crossing.
The cap and cup in $\eps_r(\jj,\ii)$ have the same exterior
region $\lambda^{(r)}(\ii)$, so their degrees add to
\[
 g(j_{r+1};\lambda^{(r)}(\ii))+g(i_{r+1};\lambda^{(r)}(\ii)),
 \qquad g(p;\lambda)=1+\varsigma_{\tau p}+\lambda_p .
\]
These agree with the degrees in
\eqref{eq:degrees}, so the induced map is graded.
\end{proof}

\subsection{The quotient by the ideal generated by the cup--caps}
Let $J_n$ be the two-sided ideal of $\A_n$ generated by all cup--caps $\eps_r(\jj,\ii)$.
Set $J_0=J_1=0$.
\begin{proposition}\label{prop:pure}
There is a graded isomorphism
\begin{equation}\label{eq:formal-top}
 H_n\xrightarrow{\sim}\A_n/J_n,\qquad
 e_\ii\mapsto e_\ii,\quad \widehat y_re_\ii\mapsto x_re_\ii,\quad
 \widehat\chi_re_\ii\mapsto\eta(i_r,i_{r+1})\psi_re_\ii.
\end{equation}
It commutes with uniform appending and last-colour projection.
\end{proposition}
\begin{proof}
Modulo $J_n$, \textup{(R6)} and \textup{(R11)--(R15)} give the
dot--crossing, square and braid relations of
Proposition~\ref{prop:top-KLR} before rescaling. The same rescaling gives
the homomorphism. For the inverse fix $e_\ii$ and send $\eps_r(\jj,\ii)$
to zero, $x_se_\ii$ to $\widehat y_se_\ii$ and $\psi_re_\ii$ to
$\eta(i_r,i_{r+1})\widehat\chi_re_\ii$. Terms containing cup--caps vanish
and the remaining identities are precisely the KLR relations just
verified. Both maps preserve degrees and commute with appending a colour.
\end{proof}

\begin{lemma}[A spanning set for $H_n$]\label{lem:pure-PBW}
For any chosen reduced expression for each $w\in\mathfrak S_n$,
$H_n$ is spanned by
$\widehat y_1^{a_1}\cdots\widehat y_n^{a_n}\widehat\chi_we_\ii$,
where $a_s\geq0$ and $\ii\in I^n$.
\end{lemma}
\begin{proof}
Put $D_j=s_{n-1}\cdots s_j$ for $1\leq j<n$ and $D_n=1$. Up to
commutations and braid moves,
\[
 D_js_i=
 \begin{cases}
 s_iD_j&i<j-1,\\
 D_{j-1}&i=j-1,\\
 D_{j+1}s_js_j&i=j,\\
 s_{i-1}D_j&i>j .
 \end{cases}
\]
In the last case commute the final $s_i$ past $s_j,\ldots,s_{i-2}$, braid
$s_is_{i-1}s_i$ and move the first $s_{i-1}$ to the left. Reading a word
from left to right and recursing in $\mathfrak S_{n-1}$ gives either an
adjacent square or $uD_j$ with $u$ in normal form in $\mathfrak S_{n-1}$.
The position of $n$ in one-line notation determines $j$, and insertion
there adds $n-j$ inversions. Thus the normal form is unique and reduced,
and any two reduced expressions are connected by commutations and braid
moves.

Move the dots to the left by the dot--crossing relations, whose error
terms have fewer crossings. Apply the preceding moves to the crossings.
Commutations are exact, braid errors have three fewer crossings and a
square gives the polynomial $Q$. Induction on the number of crossings
gives the stated spanning set for any choice of reduced expressions,
independently of dot nilpotence or a dimension formula.
\end{proof}

\subsection{Appending a strand and reversing a product}\label{sec:spanning}
For $0\leq d\leq n$ there is a unital graded homomorphism
\[
 \vartheta_{d,n}:\A_d\longrightarrow\A_n .
\]
It sends $e_\ii$ to $\sum_{J\in I^{n-d}}e_{(\ii,J)}$ and each arrow to
the sum over suffixes $J$ appended to both endpoints. The new strands lie
on the left by Section~\ref{sec:data}. Products have matching suffixes by
\textup{(R1)}. Since the coefficients in \eqref{eq:coeff} use only
earlier colours and dots, the map preserves all relations, including
\textup{(R7b)} with fixed intermediate vertex. Composition concatenates
suffixes. We have
\begin{equation}\label{eq:theta-B}
 \Phi_n\vartheta_{d,n}=\Btot^{n-d}\Phi_d .
\end{equation}
We usually suppress $\vartheta_{d,n}$ in products at rank $n$, using the
image of each smaller algebra without assuming injectivity.

\begin{lemma}\label{lem:formal-star}
Reversing the order of multiplication and fixing the global
generators $x_s,\psi_j,\eps_j$ and all $e_\ii$ gives a graded
anti-involution $\star$ of $\A_n$. It commutes with
$\vartheta_{d,n}$ and satisfies $\Phi_n(b^\star)=D(\Phi_n(b))$.
\end{lemma}
\begin{proof}
On paths, reversal takes $\psi_j e_\ii$ to $\psi_j e_{s_j\ii}$ and
$\eps_j(\jj,\ii)$ to $\eps_j(\ii,\jj)$. It preserves \textup{(R1)--(R5)}
and exchanges the two equations of \textup{(R6)} and the two slides of
\textup{(R7a)}. In \textup{(R7b)} the intermediate sequence is fixed. The
polynomial $\beta$ involves only dots in positions $<r$ and has the same
coefficients at both endpoints, so it commutes with $\eps_r$. Reversal
interchanges (a) with (b) and (c) with (d) in \textup{(R8)} and preserves
\textup{(R9)}. The same prefix argument applies to $\pi$ in
\textup{(R10)--(R11)}. The two equations of \textup{(R10)} are exchanged,
as are $A,B$ in \textup{(R11)}. Relations \textup{(R12)--(R13)} are
preserved. Replacing $(i,j,k)$ by $(k,j,i)$ exchanges the rows of
\textup{(R14)}. In the first sum of \textup{(R15)} interchange $A,B$ and
use $X_rE_{r+1}=E_{r+1}X_r$. In the second interchange $B,C$ and use
$X_{r+2}E_r=E_rX_{r+2}$. The sign $(-1)^A$ is unchanged and the products
of two cup--caps are exchanged. Thus reversal preserves the ideal. The
remaining claims follow from the degrees, the appending maps and the
action of $D$ on generators.
\end{proof}

\subsection{The ideal generated by the last cup--cap}\label{sec:cupideal}
We derive the analogue of \cite[Lemma~8.8 and Proposition~8.9]{BrauerIC}
from the defining relations of $\A_n$. Put
\[
 p_{j,a}=\sum_{\ii:\,i_j=a}e_\ii,\qquad
 P=\vartheta_{n-1,n}(\A_{n-1}),\qquad
 E=\eps_{n-1},\quad s=\psi_{n-1}
\]
for $n\ge2$. A product of subspaces denotes the span of the products
of their elements.

\begin{proposition}\label{S:prop:BC}
For $n\geq2$ one has
\begin{equation}\label{eq:BC-uniform}
 \A_nE=PE,\qquad E\A_n=EP,\qquad J_n=PEP.
\end{equation}
Moreover
\begin{equation}\label{eq:tower-expansion}
 \A_n=\sum_{a\in I,\,k\geq0} P x_n^k p_{n,a}
              +PsP+PEP.
\end{equation}
At $n=1$ only the first sum occurs, with $P=\C1$.
\end{proposition}
\begin{proof}
We induct on $n$. The rank-one formula follows from the presentation. For
$n\ge2$ put
\[
 C=\vartheta_{n-2,n}(\A_{n-2}),\qquad
 X=x_n,\quad Z=x_{n-1},\qquad \mathcal L=PE .
\]
By disjoint commutation $E$ and $s$ commute with every element of $C$, so
$\mathcal L C\subset\mathcal L$. The space $\mathcal L$ is stable under
left multiplication by $P$, and also by $X$ and $p_{n,b}$ since these
commute with $P$ and
\[
 XE=-ZE,\qquad p_{n,b}E=p_{n-1,\tau b}E .
\]
In particular every vertex projection preserves $\mathcal L$.

For stability under $s,E$ put $t=\psi_{n-2}$, $F=\eps_{n-2}$ and
$V=x_{n-2}$ when $n\ge3$. Since $s,E$ commute with $C$, the induction
hypothesis \eqref{eq:tower-expansion} for $P$ reduces the verification to
left multiplication by $s$ and $E$ on
\begin{equation}\label{eq:three-tests}
 Z^k p_{n-1,a}E,\qquad tE,\qquad FE.
\end{equation}
For instance $s c_1t c_2 E=c_1(stE)c_2$ for $c_1,c_2\in C$.
At $n=2$ only the first test is needed.

\smallskip
\noindent\emph{Powers of the penultimate dot.}
By \textup{(R7a)}, $Z^kE=(-X)^kE$. Applying \textup{(R7b)} at the
specified intermediate colour gives
\[
 E Z^k p_{n-1,a}E=
 \left(\sum_{\nu\in I^{n-2}}
      \beta_{a,n-1}^{(k)}(\nu)\,e_\nu\right)E\in CE .
\]
Here $\beta^{(k)}_{a,n-1}(\nu)$ is evaluated on the prefix $\nu$, with
the vertex identity suppressed. The two signs $(-1)^k$ cancel. By
\textup{(R10b)}, $s p_{n-1,a}E$ is a sum of terms $X^j p_{n-1,\tau a}
bE\in\mathcal L$ with $b\in C$ a polynomial in the prefix dots and
projections. For the induction on $k$ use
\[
 (sZ-Xs)e_\ii=-\delta_{i_{n-1},i_n}e_\ii
                         +e_{s_{n-1}\ii}E e_\ii .
\]
On $Z^kp_{n-1,a}E$ the first correction belongs to $\mathcal L$. In the
second the intermediate vertex fixes the prefix, $a$ and $\tau a$, so
\textup{(R7b)} applies componentwise as above. The term with $X$ lies in
$\mathcal L$ by induction on $k$.

\smallskip
\noindent\emph{The two adjacent positions.}
For $n\ge3$, \textup{(R8b)} and \textup{(R9a)} give
\[
 sFE=tE,\qquad EFE=E .
\]
We will also use
\begin{equation}\label{eq:forced-three}
 E e_\rho X^j FE\in CE\qquad(\rho\in I^n,\ j\ge0).
\end{equation}
The dot slides and disjoint commutations give
\[
 XFE=FXE=-FZE=FVE=FEV ,
\]
so $X^jFE=FEV^j$. For a source of $EFE$ beginning with $(\nu,d)$ of
length $n-2$, the only possible sequence after $F$ is $(\nu,d,\tau d,d)$.
Immediately before $F$ the last triple must also be $(d,\tau d,d)$. Thus
$E e_\rho FE$ vanishes unless $\rho=(\nu,d,\tau d,d)$, when it equals
$e_{(\nu,d)}E$ by \textup{(R9a)}. This proves \eqref{eq:forced-three}.

Now $EtE=EsFE$. Expand $Es$ by \textup{(R10a)} and move the prefix
polynomial past $E$ in each term. The remaining factor $E e_\rho X^j FE$
satisfies \eqref{eq:forced-three}. Similarly, $stE=s^2FE$. The through
terms of \textup{(R11)--(R12)} act on $FE$ by polynomials in $X,Z$ and
vertex projections, preserving $\mathcal L$. Each remaining term has the
form
\[
 X^i b\, e_\rho E e_\rho X^j FE
\]
with $b\in C$ a polynomial in the prefix dots and projections. Apply
\eqref{eq:forced-three} again. In both calculations the prefix polynomial
passes only through $E$, so $x_{n-2}$ need never commute past $F$.

\smallskip
Thus \eqref{eq:three-tests} makes $\mathcal L$ a left ideal and
$\A_nE=PE$. Applying $\star$ gives $E\A_n=EP$. By \textup{(R9b)},
$\eps_j=\eps_j\eps_{j+1}\eps_j$, so every cup--cap belongs to the ideal
generated by $E$. Taking components with the vertex projections gives
$J_n=PEP$.

For \eqref{eq:tower-expansion} work modulo $J_n$ and use
Proposition~\ref{prop:pure} and Lemma~\ref{lem:pure-PBW} with the
expressions $uD_j$. If $j=n$, only a power of $X$ and the last-colour
projection lie outside $P$. For $j<n$ the monomial contains $s$ exactly
once. Move $X^k$ past $s$ by \textup{(R6)}, which replaces $Xs$ by $sZ$
plus a sum of projections modulo $J_n$. Terms without $s$ belong to the
first sum in \eqref{eq:tower-expansion}. In the other terms use $s
p_{n,a}=p_{n-1,a}s$ and commutation of $p_{n,a}$ with $P$ to absorb the
last-colour projection into the left factor. For a fixed source and
permutation, \eqref{eq:formal-top} contributes only a scalar. This gives
$PsP$ modulo the first sum and $J_n$, completing the induction.
\end{proof}

\subsection{Completeness of the presentation}
For the vacuum weights \eqref{eq:K-vacuum} we compare the ideal generated
by $\eps_{n-1}$ with the endomorphisms factoring through smaller ranks,
following \cite[Lemma~8.11 and Theorem~8.12]{BrauerIC}.

\begin{theorem}\label{thm:K-presentation}
For either choice of $t_*$ and the orientation $\Omega_{\rm K}$
the realization gives graded isomorphisms
\[
 \A_n\xrightarrow[\ \Phi_n\ ]{\ \sim\ }\mathcal E_n\cong K_n,
 \qquad \Phi_n(J_n)=E_nF_{<n}E_n.
\]
\end{theorem}
\begin{proof}
Since every $\Phi_n(\eps_j)$ factors through $X_{n-2}$, $\Phi_n$ induces
$\A_n/J_n\to T_n$. Its composite with \eqref{eq:formal-top} is $\pi_n$ on
the KLR generators. Both $\pi_n$ and \eqref{eq:formal-top} are
isomorphisms by Propositions~\ref{prop:K-rank-layer} and~\ref{prop:pure},
proving the claim on quotients. For $n=0,1$ both ideals vanish by
definition and parity.

Suppose $n\ge2$ and use induction at ranks $n-1$ and $n-2$.
There is a surjection of vector spaces
\[
 \Gamma_n:\A_{n-1}\otimes_{\A_{n-2}}\A_{n-1}
    \longrightarrow J_n,\qquad
 b\otimes b'\longmapsto
 \vartheta_{n-1,n}(b)\eps_{n-1}\vartheta_{n-1,n}(b') .
\]
Both $\A_{n-2}$-actions use $\vartheta_{n-2,n-1}$. Disjoint commutation
gives balancing and Proposition~\ref{S:prop:BC} gives surjectivity. By
\eqref{eq:theta-B}, $\Phi_{n-1}\otimes\Phi_{n-1}$ identifies the source
with $\mathcal E_{n-1}\otimes_{\mathcal E_{n-2}}\mathcal E_{n-1}$. Since
$\Phi_n(\eps_{n-1})=\unitmap_{X_{n-2}}\counit_{X_{n-2}}$, we obtain
\[
 \Phi_n\Gamma_n(b\otimes b')
    =\Btot(\Phi_{n-1}(b))\unitmap_{X_{n-2}}
       \counit_{X_{n-2}}\Btot(\Phi_{n-1}(b')).
\]
The composite is an isomorphism onto $E_nF_{<n}E_n$ by
\eqref{eq:adjunction-product}. Hence $\Gamma_n$ and $\Phi_n|_{J_n}$ are
isomorphisms. The quotient isomorphism now gives bijectivity of $\Phi_n$,
which is graded by Theorem~\ref{C:thm:realization}.

Theorem~\ref{thm:K-comparison} gives the other isomorphism.
\end{proof}

\begin{corollary}\label{cor:basis}
For either choice of $t_*$, a homogeneous basis of $K_n$ is given by
the morphisms $\psi^\lambda_{\s,\ft}$ of Definition~\ref{S:def:psi}
with both tableaux of length $n$. The idempotent $e_\ii$ is
nonzero in $\A_n$ precisely for $\ii\in S_n(\mathbf c)$.
\end{corollary}
\begin{proof}
Use Theorem~\ref{thm:K-presentation} together with
Theorem~\ref{thm:quotient-basis} and
Corollary~\ref{cor:object-support}. This completes the proof
of Theorem~\ref{main:BMW}.
\end{proof}

Every choice in Lemma~\ref{lem:lifts} gives a homogeneous tableau basis
for the same grading and leaves the isomorphism unchanged.

\subsection{The spectral coordinate in rank one}\label{app:coordinate}
The admissible one-strand algebra is $\C[X,X^{-1}]/(M(X))$. In its
$r$-primary summand put
\[
 y_r(X)=\frac{2(X-r)}{X+r},\qquad X=r\frac{2+y_r}{2-y_r}.
\]
At $X=r$ we have $X+r=2r\ne0$. Hence $X+r$ and all $X-u_b$ with $u_b\ne
r$ are units in this summand. Since $X-r=2r y_r/(2-y_r)$, the primary
cyclotomic ideal for $r=\iota(a)$ is $(y_r^{m_a})$. The Chinese remainder
theorem gives
\[
 \A_1=\bigoplus_{a:m_a>0}\C[x_a]/(x_a^{m_a})
 \cong\C[X,X^{-1}]/(M(X)),\qquad
 x_a\longmapsto y_{\iota(a)}(X)e_{\iota(a)}.
\]
The inverse substitution holds also for repeated roots. Directly,
$y_{r^{-1}}(X^{-1})=-y_r(X)$, including $r=\pm1$. The coordinate
$(X-r)/(X+r)$ is half the dot of \eqref{eq:K-dot-coordinate}, so their
$m$-th powers generate the same ideal for every $m\ge0$. The factor $2$
agrees with the normalization of \cite[Theorem~8.4]{KCat}.

\Needspace{10\baselineskip}
\subsection{Rank three at period four}\label{sec:two-braids}
Let $q_0$ have order eight. We evaluate the sums in (R15) at $r=1$ on two
spectral orbits, writing $E_j=\eps_j(\ii,\ii)$ and $X_j=x_je_\ii$.

\smallskip
\noindent\textit{An exchanged edge.}
Take $s=q_0$, $\mathbf u=(q_0)$ and $(\epsilon_+,\epsilon_-)=(-1,1)$. The representatives are $0,1$,
the exchanged edges are $0\to3$ and $1\to2$, and the roots of
$A_1$ have labels $2,3$. Thus $D_0=-1$, $\kappa_0=2$ and
$\kappa_3=-2$. Put $p=0$ and $\ii=(0,3,0)$.
The two exponents are
\[
 b_{0,2}=\varsigma_0-(\kappa-\bar\alpha_0)_0=2,
 \qquad b_{3,1}=\varsigma_3-\kappa_3=2 .
\]
Only $A=B=C=0$ can contribute to either sum. Put $z_*=z_0(\kappa)$.
Since $t_{3,0}=-1$ and $\zeta_3=-2$, equations
\eqref{eq:gammaproduct}--\eqref{eq:zshift} give
\[
 z_0(\kappa-\bar\alpha_0)=z_*,\qquad
 z_3(\kappa)=-2/z_*.
\]
Here $d(0,3)=1$. Both crossings out of $\ii$ are zero, since
$M_{(3,0,0)}=M_{(0,0,3)}=0$ by Corollary~\ref{cor:object-support}.
Hence (R15) becomes
\[
 e_\ii+E_1E_2+E_2E_1=z_* E_2+2z_*^{-1}E_1.
\]
In left-to-right order the diagrammatic identity is
\[
 \KFourId+\KFourLeft+\KFourRight
   =z_*\,\KFourTwo+\frac{2}{z_*}\,\KFourOne .
\]

For these parameters $M_{(2)}=0$ by \textup{(R2)}. Since
$\bar\alpha_0+\bar\alpha_3=0$, the target of $B_3B_0 1_\kappa$ is
$\kappa$. In the original $2$-category, composing $B_2 1_\kappa$ on the
right with this composite gives $M_{(0,3,2)}$. Its image in $\Q$ is
nonzero by Corollary~\ref{cor:object-support}, since the column tableau
of shape $(1,1,1)$ has this residue sequence. Thus this right horizontal
composition fails to descend to $\Q$. Both \eqref{eq:C-add} and
\eqref{eq:C-remove} use only the left action.

\smallskip
\noindent\textit{A nonadjacent opposite pair.}
Take $s=1$, $\mathbf u=(\xi,\xi,\xi)$, $p=1$ and $\ii=(1,3,1)$.
Now $d(1,3)=0$ and $\kappa_1=3$. We have
$b_{1,2}=-1$ and $b_{3,1}=3$, so
$P_{1,2}=0$ and $P_{3,1}=z_3(\kappa)w^3e_\ii$.
In the second sum only the terms with $A+B+C=1$ remain.
The term with $A=1$ has the opposite sign to the other two, giving
\[
 C_1=z_3(\kappa)\bigl(X_3E_1-X_2E_1-E_1X_2\bigr).
\]
The through strand contributes the sign from $(w+X_3)^{-1}$.
The positions of the three dots distinguish the summands.
\[
 \KFourBraidA-\KFourBraidB
   = z_3(\kappa)\left(\KFourDotted{1}-\KFourDotted{2}-\KFourDotted{3}\right) .
\]

\section{Graded triangular structure and self-dual projectives}
\label{sec:K-triangular}
Fix either value of $t_*$ and the corresponding data of
Subsections~\ref{sec:framings} and~\ref{sec:dict}. Let $\mathscr C$ be
the full graded subcategory of $\bigoplus_\lambda\Q(\lambda)$ on $M_\ii$
for $\ii\in S_n(\mathbf c)$ and $n\ge0$. A sequence outside this set,
including one obtained by left horizontal composition, gives the zero
object by Corollary~\ref{cor:object-support}. We extend modules by zero
to such objects. By Theorem~\ref{thm:K-comparison} the graded algebra of
the introduction is
\[
 A=\bigoplus_{\ii,\jj}\Hom^\bullet_{\mathscr C}(M_{\jj},M_{\ii}),
 \qquad M_{\ii}=B_{i_n}\cdots B_{i_1}1_\kappa.
\]
Put $e_{\ii}=1_{M_\ii}$. The identity at rank $n$ is $E_n=\sum_{\ii\in
S_n(\mathbf c)}e_{\ii}$. We reserve $\eps_j$ for the local cup--cap. The
decomposition above is the matrix decomposition of
$\Hom^\bullet_{\Q}(X_m,X_n)$ in Theorem~\ref{thm:K-comparison} summed
over $m,n$, with $fg=f\circ g$. Our grading convention $(V\langle
a\rangle)_d=V_{d-a}$ gives $[V\langle a\rangle]=v^a[V]$. For
finite-dimensional graded $V$ put $\operatorname{gdim}V=\sum_d(\dim_\C
V_d)v^d$.

\subsection{Tableau coordinates and adjunction}
For sequences $\ii,\jj$ of lengths $m,n$ put
\[
 \mathcal B(\jj,\ii)=
 \{\psi^\lambda_{\s,\ft}\mid \s\in\Td_n(\lambda),\
       \ft\in\Td_m(\lambda),\
       \ii^\s=\jj,\ \ii^\ft=\ii\}.
\]
By Theorem~\ref{thm:quotient-basis} this is a homogeneous basis of
$\Hom^\bullet_{\Q}(M_\ii,M_\jj)$. The elements of final size less than
$r$ form a basis of $e_\jj F_{<r}e_\ii$. For the adjunction shifts in
Example~\ref{ex:rank-four}, let $\omega=(\omega_1,\ldots,\omega_t)$ and
put
\[
 \nu^{(s)}(\omega)=\kappa-\sum_{j<s}\bar\alpha_{\omega_j},
 \qquad H_{\omega,k}=\sum_{s=k+1}^t h(\omega_s;\nu^{(s)}(\omega)).
\]
The weight $\nu^{(s)}(\omega)$ labels the region immediately before
step $s$ and includes the parity at each fixed vertex.

\begin{lemma}[Homogeneous bases from adjunction]\label{lem:K-adjunction-bases}
Let $|\ii|=m$ and $|\jj|=n$. The space
$\Hom^\bullet(M_\ii,M_\jj)$ has a finite homogeneous basis obtained
from Corollary~\ref{cor:basis} by adjunction. It is zero if the
final folded weights differ or $m+n$ is odd.
Otherwise put $k=(m+n)/2$. If $n\geq m$, set
\[
 \ii'=(i_1,\ldots,i_m,\tau j_n,\ldots,\tau j_{k+1}),
 \qquad \jj'=(j_1,\ldots,j_k).
\]
Applying adjunction successively to $B_{j_n},\ldots,B_{j_{k+1}}$
in the target gives an isomorphism
\[
 \Hom^\bullet(M_{\ii},M_{\jj})
   \longrightarrow\Hom^\bullet(M_{\ii'},M_{\jj'})
\]
of degree $H_{\jj,k}$. If $m>n$, instead use
\[
 \ii'=(i_1,\ldots,i_k),\qquad
 \jj'=(j_1,\ldots,j_n,\tau i_m,\ldots,\tau i_{k+1});
\]
applying adjunction successively to $B_{i_m},\ldots,B_{i_{k+1}}$
in the source
gives an isomorphism of degree $H_{\ii,k}$. The inverse images
of the tableau basis elements in $e_{\jj'}K_k e_{\ii'}$ form
another homogeneous basis of the original morphism space.
If $M_{\ii'}$ or $M_{\jj'}$ is zero this basis is empty.
\end{lemma}
\begin{proof}
Morphisms between different target weights vanish, and diagrams give the
assertion for odd total length. For $B_a1_\nu$ the adjunction unit and
opposite counit have degree $h(a;\nu)$ and their partners have degree
$-h(a;\nu)$ by \eqref{eq:g3}. Moving $B_a$ from target to source uses the
cap $B_{\tau a}B_a1_\nu\to1_\nu$, and moving $B_a$ from source to target
uses the cup $1_\nu\to B_{\tau a}B_a1_\nu$. Each transfer adds $h(a;\nu)$
to the degree. Iteration gives $\ii',\jj'$ and the stated shifts. The
triangle identities give the inverse maps in $\Q$ by stability of the
ideal under vertical composition and the left action. Both sequences have
length $k$, so Corollary~\ref{cor:basis} applies. A basis element of
degree $d$ pulls back to degree $d-H_{\omega,k}$, with $\omega=\jj$ for
$n\geq m$ and $\omega=\ii$ otherwise.
\end{proof}

\subsection{Homogeneous primitive refinement}
\begin{lemma}\label{lem:K-primitives}
In a finite-dimensional graded complex algebra $T$, its radical $J$
is homogeneous, $\operatorname{rad}(T_0)=J\cap T_0$, and every
primitive idempotent of $T_0$ is primitive in $T$.
\end{lemma}
\begin{proof}
Scaling degree $d$ by $z^d$ preserves $J$ for all $z\in\C^\times$.
Vandermonde projection onto the finitely many degrees gives homogeneity.
On each matrix block of $T/J$ the grading derivation is diagonalizable
and inner, say $\operatorname{ad}(D)$. The nilpotent part of $D$ has zero
adjoint action, so we may take $D$ diagonalizable. Its eigenvalue
differences are degrees, hence integers. Adding a scalar gives integral
eigenvalues $d_u$ and matrix units $E_{uv}$ of degree $d_u-d_v$. Thus
$(T/J)_0$ is a product of matrix algebras. Since $J\cap T_0$ is
nilpotent, it equals $\operatorname{rad}(T_0)$. A primitive idempotent
$p$ of $T_0$ maps to a rank-one projector in one full matrix block. Hence
$pTp$ has nilpotent radical and quotient $\C$, so it is local and $p$ is
primitive in $T$.
\end{proof}

Choose a complete orthogonal degree-zero primitive decomposition
$e_{\ii}=\sum_{a\in J(\ii)}p_a$, and let
$J=\coprod_\ii J(\ii)$ and $n(a)=|\ii|$.
Define
\[
 S_r=\{a\in J:n(a)=r,\ \bar p_a\ne0\text{ in }H_r\},
 \qquad S=\coprod_rS_r,\qquad \partial(s)=r\quad(s\in S_r).
\]
The nonzero images form a complete family of primitive idempotents
of $H_r$, since $\bar p_a H_r\bar p_a$ is then a nonzero quotient
of the local algebra $p_a A p_a$.
Moreover
\begin{equation}\label{eq:K-special-ideals}
 F_{<r}=\sum_{s\in S,\ \partial(s)<r}Ap_sA.
\end{equation}
For $d=n(a)<r$, either $a\in S_d$ or $p_a\in F_{<d}$. Induction on $d$
gives the forward inclusion. Conversely, $p_s=E_{\partial(s)}p_s\in
F_{<r}$ for $\partial(s)<r$. Each $S_r$ is finite.

\begin{lemma}[Homogeneous generators of graded projective modules]\label{lem:K-top}
Let $R$ be a finite-dimensional graded algebra with radical $J_R$
and a complete degree-zero primitive family $q_s$. Choose one
representative in each simple matrix block of $R/J_R$.
For a graded projective left module $P$, let $s$ range over the chosen
representatives. Homogeneous lifts $v\in q_sP$ of a homogeneous
basis of $q_s(P/J_RP)$ give an isomorphism
\[
 \bigoplus_{s,v}Rq_s\langle\deg v\rangle\longrightarrow P,
 \qquad(h_v)\longmapsto\sum_v h_vv.
\]
The right-module version holds as well.
\end{lemma}
\begin{proof}
On each graded matrix block the multiplication map $(R/J_R)E_{00}\otimes
E_{00}W\to W$ for a semisimple module $W$ has inverse
$w\mapsto\sum_uE_{u0}\otimes E_{0u}w$. Both are homogeneous by the
matrix-unit degrees in Lemma~\ref{lem:K-primitives}. Thus the map in the
statement induces an isomorphism on tops. Since $J_R$ is nilpotent, the
cokernel vanishes. The surjection splits by graded projectivity of $P$,
so its kernel has zero top and hence vanishes. Reversing sides proves the
right-module assertion.
\end{proof}

Apply the lemma to $p_aA^{(r)}E_r$ and $E_rA^{(r)}p_a$. For $n(a)>r$ lift
the homogeneous generators with their prescribed endpoints to
\[
 X_r(a,s)\subset p_aAp_s,\qquad
 Y_r(s,a)\subset p_sAp_a\qquad(s\in S_r).
\]
For $s\in S_r$ and $n(a)>r$ set $X(a,s)=X_r(a,s)$ and $Y(s,a)=Y_r(s,a)$,
taking $X_r(a,s)=Y_r(s,a)=\varnothing$ for $s$ outside the
representatives of Lemma~\ref{lem:K-top}. For $n(a)\le r$ set
$X(a,s)=Y(s,a)=\{p_s\}$ if $a=s$ and $X(a,s)=Y(s,a)=\varnothing$
otherwise. For $s,t\in S_r$ choose homogeneous lifts $H(s,t)\subset
p_sAp_t$ of a basis of $\bar p_sH_r\bar p_t$, with no multiplicativity
requirement. Set $H(s,t)=\varnothing$ for unequal ranks.

\begin{theorem}[Graded triangular basis]\label{thm:K-GTB}
The idempotents $p_a$, the special index set $S$, the rank map
$\partial$ and the sets $X,H,Y$ above form a graded triangular
basis of $A$ in the sense of \cite[Definition 1.1]{BrundanGTB},
with rank poset $\N$ in its usual order. Namely, a homogeneous
basis of $p_aAp_b$ is
\begin{equation}\label{eq:K-GTB}
 \{xhy:r\geq0,\ s,t\in S_r,\ x\in X(a,s),\
                          h\in H(s,t),\ y\in Y(t,b)\}.
\end{equation}
The middle algebra at rank $r$ is the entire $R_r^\Lambda$.
Taking the union of these bases over the primitive summands of the
residue idempotents gives a homogeneous basis of each
$\Hom^\bullet_{\mathscr C}(M_\jj,M_\ii)$ and hence of each $K_n$.
This holds in all three cases of Proposition~\ref{prop:types},
including $e=3$.
\end{theorem}
\begin{proof}
Insert the projective decompositions of Lemma~\ref{lem:K-top}
into \eqref{eq:K-layer-multiplication}. The middle multiplication
\[
 \bar p_sH_r\otimes_{H_r}H_r\bar p_t
       \longrightarrow\bar p_sH_r\bar p_t
\]
is an isomorphism with inverse $z\mapsto\bar p_s\otimes z$. Hence the
products of rank $r$ in \eqref{eq:K-GTB} project to a basis of that
layer. The filtration of $p_aAp_b$ is finite and exhaustive. Successive
subtraction of highest-rank components proves spanning, and projection of
a relation to its highest nonzero layer proves independence by descent.

By construction $X(s,s)=Y(s,s)=\{p_s\}$. For distinct special indices,
$X(s,t)\ne\varnothing$ implies $\partial(s)>\partial(t)$ and
$Y(s,t)\ne\varnothing$ implies $\partial(s)<\partial(t)$. The set
$H(s,t)$ is empty unless the ranks agree. For nonspecial $a$, the sets
$X(a,s)$ and $Y(s,a)$ are empty unless $\partial(s)\le n(a)$. Finiteness
of the fibres $S_r$ gives the incident-index finiteness axiom. Lower
finiteness of the poset and finite-dimensionality of $p_aAp_b$ give the
other finiteness and degree bounds. By \eqref{eq:K-special-ideals} the
quotient by the $p_s$ with $\partial(s)<r$ is $A^{(r)}$, where
$\sum_{s\in S_r}\bar p_s=\bar E_r$. Thus
Proposition~\ref{prop:K-rank-layer} identifies the middle algebras.
Finally $e_\ii Ae_\jj=\bigoplus_{a\in J(\ii),b\in J(\jj)}p_aAp_b$.
\end{proof}

\begin{remark}[Finite construction in tableau coordinates]
The homogeneous coordinates of Theorem~\ref{thm:quotient-basis} suffice
for all these choices. For example,
\[
 e_\ii F_{<r}e_\jj=
 \Span\{uv:|\omega|<r,\
 u\in\mathcal B(\ii,\omega),\ v\in\mathcal B(\omega,\jj)\}.
\]
Degreewise row reduction gives the quotient and the heads of the two
projective $H_r$-modules in \eqref{eq:K-layer-multiplication}. Lift a
complete family of primitive idempotents modulo the radical in $(e_\ii A
e_\ii)^0$. Multiplication by the lifts selects the endpoints of the
chosen generators and basis elements. Thus each $xhy$ is a finite linear
combination of elements of $\mathcal B(\ii,\jj)$, and the change of basis
is homogeneous and block triangular for the rank filtration.
\end{remark}
\Needspace{10\baselineskip}
\begin{worked}[One residue sequence and two possible final shapes]\label{ex:two-shapes}
Take $q_0$ of order eight, $s=q_0$ and $\mathbf u=(q_0)$. Then $e=4$ and
$\tau(a)=-1-a$. Write $S_2(\mathbf c)=\{01,03\}$. The sequence $01$ leads
to $(2)$, while $03$ gives two tableaux
\[
 \s=(\varnothing,(1),(1,1)),\qquad
 \ft=(\varnothing,(1),\varnothing).
\]
Choose the identity representative for the induction from
$H_0$ to $H_1=\C$. Then $C_\s=1_{M_{03}}$ and
$C_\ft=c:M_{03}\to1_\kappa$ is the cap.
Put $u=D(c):1_\kappa\to M_{03}$. Both row elements are
identities. In $\mathcal E_2$ we obtain
\[
 e_{01}=\begin{tikzpicture}[Grel diagram]
  \draw (0,0)\GnineBottom{1}--(0,1.1)\GnineTop{1};
  \draw (.60,0)\GnineBottom{0}--(.60,1.1)\GnineTop{0};
 \end{tikzpicture},\qquad
 e_{03}=\begin{tikzpicture}[Grel diagram]
  \draw (0,0)\GnineBottom{3}--(0,1.1)\GnineTop{3};
  \draw (.60,0)\GnineBottom{0}--(.60,1.1)\GnineTop{0};
 \end{tikzpicture},\qquad
 U=\eps_1(03,03)=
 \begin{tikzpicture}[gnine diagram]
  \begin{scope}[yshift=-.4cm]\GnineCapPath{GnineCategory}{3}{0}\end{scope}
  \begin{scope}[yshift=.4cm]\GnineCupPath{GnineCategory}{3}{0}\end{scope}
 \end{tikzpicture}.
\]
Here $\psi^{(1,1)}_{\s,\s}=e_{03}$ and $\psi^\varnothing_{\ft,\ft}=U=uc$.
By Theorem~\ref{thm:quotient-basis}, $e_{01},e_{03},U$ form a homogeneous
basis, and $U$ spans the ideal of morphisms factoring through rank zero.

Since $\varsigma_0=1$, $D_0=b_0-1$ and $N_{0,1}=w^{D_0}$, the degrees and
circle values for the two choices of $t_*$ follow from \eqref{eq:D} and
\eqref{eq:K-vacuum}.
\[
\begin{array}{c|ccccc}
 (\epsilon_+,\epsilon_-)& b_0&\kappa_0&\deg c=\deg u&cu&U^2\\ \hline
 (-1,1)&0&2&0& z_0(\kappa)1_{1_\kappa}&z_0(\kappa)U\\
 (1,-1)&1&1&1&0&0
\end{array}
\]
The two roots of $A_1$ have labels $3,2$ in the first row and $0,1$ in
the second. In both cases $U^2=u(cu)c$.

In the first row $z_0(\kappa)\ne0$. For $p=U/z_0(\kappa)$ the nonzero
orthogonal idempotents $p,e_{01},e_{03}-p$ sum to $1$. They are primitive
since $\dim\mathcal E_2=3$. The rank-zero factorization $xhy=p$ in
\eqref{eq:K-GTB} is
\[
 x=u=\begin{tikzpicture}[gnine diagram]\GnineCupPath{GnineCategory}{3}{0}\end{tikzpicture},
 \qquad h=1_{M_{\varnothing}},
 \qquad y=z_0(\kappa)^{-1}c=
 z_0(\kappa)^{-1}\begin{tikzpicture}[gnine diagram]\GnineCapPath{GnineCategory}{3}{0}\end{tikzpicture},
 \qquad yx=h .
\]
In the second row $e_{03}\mathcal E_2 e_{03}$ has basis $e_{03},U$ with
$U^2=0$. Thus it is local and $e_{03}$ is primitive. Taking $x=u$,
$h=1_{1_\kappa}$ and $y=c$ gives $xhy=U\ne0$ and $yx=0$. Hence
\eqref{eq:lower-product} identifies the tensor product with $\C U$ even
for $cu=0$.
\end{worked}

\Needspace{17\baselineskip}
\begin{worked}[Two fixed vertices at period four]\label{ex:fixed-four}
Now take $q_0$ of order eight, $s=1$ and $\mathbf u=(1)$. The reflection
$a\mapsto-a$ fixes $0,2$ with vacuum parities $(1,0)$. In the prefix $01$
of the row tableau of shape $(2)$, residue $0$ preserves both parities
and $1$ changes both since it is adjacent to both fixed vertices. The
resulting parities are $(0,1)$.

Put $\ii=(0,1,2,2)$ and $\jj_f=(0,1,f,f)$ for $f=0,2$. The sequence
$\ii$ occurs by adding and then removing the last node of $(3)$.
Formula~\eqref{eq:fixedbubble} gives
$\beta_{0,3}^{(0)}(\ii)=0$ and $\beta_{2,3}^{(0)}(\ii)=e_\ii$.
With the two strands of the common prefix omitted, (R7b) reads
\[
 \underbrace{\KfixedLoop{0}}_{e_\ii\eps_3e_{\jj_0}\eps_3e_\ii}=0,
 \qquad\qquad
 \underbrace{\KfixedLoop{2}}_{e_\ii\eps_3e_{\jj_2}\eps_3e_\ii}
 =
 \begin{tikzpicture}[gnine diagram]
   \begin{scope}[yshift=-.4cm]\GnineCapPath{GnineCategory}{2}{2}\end{scope}
   \begin{scope}[yshift=.4cm]\GnineCupPath{GnineCategory}{2}{2}\end{scope}
 \end{tikzpicture}
 =\eps_3(\ii,\ii).
\]
The prefix $01$ reaches only $(2)$ and the next residue is $2$ or $3$, so
$e_{\jj_0}=0$. For this intermediate sequence (R7b) agrees with the
vanishing circle. The second cup--cap is nonzero since the cap composed
with the cup is $1_{M_{01}}\ne0$ by Corollary~\ref{cor:basis}. The two
fixed colours have vanishing $\pi$-coefficients and distinct circle
values.
\end{worked}

\subsection{Graded modules}
\label{sec:K-projectives}
We take unital left $A$-modules, so $M=\bigoplus_nE_nM$. A graded module
$M$ is locally finite-dimensional if $\dim_\C E_nM<\infty$ for every $n$,
counting all degrees. This holds for finitely generated graded
projectives by Theorem~\ref{thm:quotient-basis}. Write $\mathcal
A=\Z[v,v^{-1}]$.

\subsection{Lifting projectives from the least possible rank}
All projectives in this subsection are finitely generated. For an
indecomposable graded projective $P$, let $r(P)$ be the least $r$ such
that $AE_r$ contains a shift of $P$ as a summand. Such an $r$ exists by
Krull--Schmidt, since $P$ is a summand of a finite sum of shifts of
$Ae_\ii$ and the morphism spaces between these modules are finite
dimensional.

\begin{lemma}[Projectives are determined by their images at minimal rank]
\label{lem:K-minimal-rank}
The functor
$P\mapsto E_r(P/F_{<r}P)$ gives a bijection, up to grading shift,
between indecomposable projectives with $r(P)=r$ and
indecomposable projectives of $H_r=R_r^\Lambda$.
The module $E_r(P/F_{<r}P)$ is nonzero and indecomposable. An isomorphism
of any specified degree between two such images lifts to an
isomorphism of that degree between the projectives.
\end{lemma}
\begin{proof}
By Krull--Schmidt write $P=Ap\langle u\rangle$ for a primitive
$p\in(e_\ii A e_\ii)^0$ with $|\ii|=r$. By Lemma~\ref{lem:K-primitives},
$pAp$ is local. If $p$ vanishes in $H_r$, express it as a sum of products
through lower ranks. Multiplying on both sides by $p$ and taking degree
zero gives
\[
 p=\sum_j f_jg_j,\qquad f_j\in pAe_{\ii_j},\quad
 g_j\in e_{\ii_j}Ap,\quad |\ii_j|<r,\quad
 \deg f_j=-\deg g_j
\]
with homogeneous factors. Some $f_jg_j$ is a unit in $pAp$ since the
nonunits form its unique maximal ideal. Put $d=\deg f_j$. Right
multiplication by $f_j$ gives a degree-zero map $P\to Ae_{\ii_j}\langle
u-d\rangle$ with degree-zero retraction given by right multiplication by
$g_j(f_jg_j)^{-1}$. This contradicts minimality of $r$. Conversely, if
$p$ survives in $H_r$, the identity of $Ap$ cannot factor through shifts
of projectives of smaller rank, since such composites vanish in $H_r$.

For $\bar p\ne0$, $\bar p H_r\bar p$ is a nonzero quotient of the local
algebra $pAp$, hence local. Thus $H_r\bar p$ is indecomposable. As shown
before \eqref{eq:K-special-ideals}, the nonzero images of a complete
primitive family in $E_rAE_r$ form a complete primitive family in $H_r$.
This gives every indecomposable projective $H_r$-module up to shift.

For uniqueness lift mutually inverse homogeneous maps between the
quotient summands using degreewise surjectivity of $pAq\to\bar pH_r\bar
q$ and its analogue with $p,q$ interchanged. The composites differ from
the identities by elements of proper ideals in the local algebras $pAp$
and $qAq$, hence by radical elements. Both composites are units, so the
lifts are isomorphisms. The inverse of a degree-zero isomorphism has
degree zero. Shifting gives the assertion in any prescribed degree.
\end{proof}

For a canonical basis element $b$ of weight $\Lambda-\alpha$ call
$\alpha$ its \emph{content} and put $r=\operatorname{ht}(\alpha)$. Let
$Q_b$ be the corresponding indecomposable graded projective $H_r$-module
with simple head $L_b^{\rm pure}$ and cover map of degree zero. The
superscript $\rm pure$ refers to modules and multiplicities for $H_r$.
The $*$-twisted dual $\Hom_{H_r}^\bullet(-,H_r)$ fixes $Q_b$ and the
$*$-twisted graded vector space dual fixes $L_b^{\rm pure}$ up to graded
isomorphism. These normalizations follow from cyclotomic KLR
categorification in characteristic zero and the type~$A$ canonical basis
theorem~\cite{BKgraded,KK}. The isomorphism
\eqref{eq:pure-convention-map} commutes with $*$, and the inner conjugacy
following \eqref{S:eq:star-gauge} preserves both normalizations under
$H_r\cong\A_r/J_r$.

For an ordinary weight $\nu\in X$ put $\nu_i=h_i(\nu)$. Here and in
Section~\ref{sec:K-affine-bar}, for $\omega=[\nu+\sigma]\in X^\imath$ set
$\omega_i=(h_i-h_{\tau i})(\nu+\sigma)$. At a fixed vertex $f$,
$\omega_f=0$ even if $\nu_f\ne0$. We distinguish these coordinates from
the integer-indexed circle scalars in \eqref{eq:admissible-K-circles}.

\begin{lemma}[Normalization of cyclotomic KLR induction and restriction]
\label{lem:K-pure-normalization}
The categorification isomorphism for the algebras $H_r$ can be
normalized so that $[H_0]$ corresponds to the highest weight vector,
$[Q_b]$ corresponds to $b$, and induction with residue $i$ and no
grading shift acts as $F_i$. In this normalization, restriction with
residue $i$ and no shift acts on the weight space of weight $\nu$ as
$v^{\nu_i+1}E_i$. Projective duality induces the ordinary bar involution.
\end{lemma}
\begin{proof}
For the root datum \eqref{eq:rootdatum} give the content-$\alpha$ summand
weight $\Lambda-\alpha$ in $X$, so $K_h$ acts by $v^{\langle
h,\Lambda-\alpha\rangle}$. The extra $D$-coordinate preserves
$h_i(\Lambda-\alpha)$ and the Cartan entries. Thus the Chevalley
operators and their divided powers give the same highest weight lattice
with this torus action. The bar and crystal operators on each $i$-string
are unchanged, hence so is the ordinary canonical basis. Independence of
the simple roots preserves the content grading even for multiples of the
null root. Put $d(\alpha)=(\Lambda,\alpha)-(\alpha,\alpha)/2$, where
$(\Lambda,\alpha_i)=m_i$ and $(\alpha_i,\alpha_j)=a_{ij}$. Let $\mathsf
I_i,\mathsf R_i$ denote unshifted induction and restriction at $i$, and
let $Q^\#$ be $\Hom_{H_r}^\bullet(Q,H_r)$ with left action via $*$ for a
graded projective $H_r$-module $Q$. On weight $\nu$ the convention of
\cite[(4.13)--(4.14) and Theorem~4.18(2)]{BKgraded} is $E_i^{\rm
BK}=\mathsf R_i$ and $F_i^{\rm BK}=v^{1-\nu_i}\mathsf I_i$. Denote the
corresponding map from the highest weight module to projective classes by
$\delta_{\rm BK}$ and set $\delta_{\rm unsh}=v^{d(\alpha)}\delta_{\rm
BK}$ at content $\alpha$. Since
\[
 d(\alpha+\alpha_i)-d(\alpha)=\nu_i-1,\qquad
 d(\alpha-\alpha_i)-d(\alpha)=-\nu_i-1,
\]
this makes $F_i$ act by $\mathsf I_i$ and $E_i$ by
$v^{-\nu_i-1}\mathsf R_i$.
Put $H=H_\alpha$, $B=H_{\alpha+\alpha_i}$ and $e=e_{\alpha,i}$.
For a finitely generated graded projective $Q$ over $H$,
adjunction and evaluation give degree-zero isomorphisms
\[
 \Hom_B^\bullet(Be\otimes_H Q,B)
 \cong\Hom_H^\bullet(Q,eB)
 \cong\Hom_H^\bullet(Q,H)\otimes_H eB .
\]
The anti-involution $*$ of $B$ fixes $e$ and commutes with appending a
strand $H\to eBe$. Twisting by $*$ gives $(\mathsf I_iQ)^\#\cong\mathsf
I_i(Q^\#)$ without a shift. The transported bar fixes the highest vector
and commutes with all $F_i$, so it is the ordinary bar. By \cite[Lemma
3.12 and Theorem 5.14]{BKgraded} the quasi-canonical vector $Y_b$
corresponds to the normalized projective cover of $L_b^{\rm pure}$ and
$b=v^{-d(\alpha)}Y_b$. Hence $\delta_{\rm unsh}(b)=\delta_{\rm
BK}(Y_b)=[Q_b]$. Bar invariance and graded Krull--Schmidt give
$Q_b^\#\cong Q_b$ without a shift. The convention changes of
Section~\ref{sec:branching} preserve these dualities and appending maps
at finite period.
\end{proof}

\begin{theorem}[Self-dual projective covers]\label{thm:K-PIM-bar}
For each canonical basis element $b$ of rank $r$ there is, up
to graded isomorphism, a unique indecomposable graded projective
$A$-module $P_b$ with $r(P_b)=r$ and
$E_r(P_b/F_{<r}P_b)\cong Q_b$ without a grading shift.
Write $L_b$ for the simple head of $P_b$.
Up to isomorphism the $P_b\langle d\rangle$ exhaust the finitely
generated graded indecomposable projective $A$-modules. They cover the
$L_b\langle d\rangle$, respectively, which exhaust the simple
locally finite-dimensional graded $A$-modules.
The categorical reflection gives
a duality on projective modules $\#$ satisfying
\[
 P_b^\#\cong P_b,\qquad
 (P\langle d\rangle)^\#\cong P^\#\langle-d\rangle,
 \qquad \#\mathsf B_i\cong\mathsf B_i\#.
\]
Here $\mathsf B_i$ is the functor on graded $A$-modules given
by left Kan extension along $Y\mapsto B_iY$. In particular
$\mathsf B_i(Ae_\ii)\cong Ae_{(\ii,i)}$.
Thus the classes $[P_b]$ form a bar-invariant $\mathcal A$-basis
of $K_0^{\rm split}(A\text{-gproj})$, where the bar sends
$v$ to $v^{-1}$. This conclusion holds in all three cases of
Proposition~\ref{prop:types}. We impose no positivity condition
on the degrees of homomorphisms between projective $A$-modules.
\end{theorem}
\begin{proof}
Lemma~\ref{lem:K-minimal-rank} gives existence and uniqueness of the
normalization. Define $P^\#$ by twisting the right $A$-module
$\Hom_A^\bullet(P,A)$ by $D$. Evaluation at $p$ gives
$\Hom_A^\bullet(Ap,A)\cong pA$, hence $(Ap)^\#\cong AD(p)$. Passing to
finite sums, shifts and summands gives an involutive duality reversing
shifts. Since $D$ preserves ranks, $E_r(P_b^\#/F_{<r}P_b^\#)\cong
Q_b^\#\cong Q_b$. Lifting in degree zero by
Lemma~\ref{lem:K-minimal-rank} gives $P_b^\#\cong P_b$. Self-duality of
$P_b\langle d\rangle$ would give $Q_b\cong Q_b\langle2d\rangle$ on
applying $E_r(-/F_{<r}(-))$. Since $Q_b$ is finite dimensional and
nonzero, $d=0$.

For every proper submodule $N$ of $Ap$ we have
$pN\subseteq\operatorname{rad}(pAp)$, since a unit in $pN$ would generate
$Ap$. Thus the sum of all proper submodules is proper and is the unique
maximal submodule. For homogeneous $p$, degree scalings permute the
proper submodules. Vandermonde projection on the finitely many components
of each vector shows that their sum is homogeneous. The resulting simple
head is locally finite dimensional. Conversely, let $L$ be graded simple
and choose a nonzero homogeneous vector in some $e_\ii L$. This vector
generates $L$. Hence an indecomposable summand of a shift of $Ae_\ii$
surjects onto $L$ in degree zero. The head projection is a projective
cover since its kernel contains every proper submodule.

Since $E_r(P_b/F_{<r}P_b)\cong Q_b\ne0$, $F_{<r}P_b$ is proper and $L_b$
is an $A^{(r)}$-module. Also $E_rL_b\ne0$ since $E_rP_b$ generates $P_b$.
For a nonzero graded $H_r$-submodule $U\subseteq E_rL_b$, simplicity
gives $A^{(r)}U=L_b$, whence $E_rL_b=E_rA^{(r)}E_rU=U$. The degree-zero
surjection $Q_b\to E_rL_b$ therefore identifies $E_rL_b$ with $L_b^{\rm
pure}$ without shift.

View unital graded left $A$-modules as covariant graded
functors on $\mathscr C$ by $M(M_{\ii})=e_{\ii}M$.
The colour functor is the left Kan extension along left whiskering,
given by
\[
 (\mathsf B_iM)(X)=\int^Y
   \Hom^\bullet(B_iY,X)\otimes_\C M(Y).
\]
On $Ae_\ii$ the Yoneda lemma identifies this functor with adjoining the
unshifted $i$-strand. Reflection commutes with this operation on objects
and morphisms by Proposition~\ref{prop:K-reflection}, giving the stated
natural isomorphism on projectives and their summands. Krull--Schmidt and
uniqueness of the self-dual shifts give the basis and bar action.
\end{proof}

\begin{corollary}[Indecomposable projectives of $K_n$]\label{cor:K-rank-projectives}
Let $L_b$ be the head of $P_b$. The indecomposable projectives of
$K_n\cong E_nAE_n$ are precisely the modules $E_nP_b$, up to
shift, for labels satisfying $E_nL_b\ne0$. Each has a unique
self-dual normalization. The condition on $E_nL_b$ is essential;
one cannot replace it by merely $r(b)\leq n$.
\end{corollary}
\begin{proof}
If $E_nL_b\ne0$, a shifted indecomposable summand of $AE_n$ surjects onto
$L_b$, hence is isomorphic to $P_b$ up to shift by the projective-cover
property. Applying $E_n$ gives an indecomposable projective with simple
head $E_nL_b$. Conversely, every primitive summand of $K_n$ comes from a
primitive summand of $AE_n$ whose head has nonzero $E_n$-component. Since
reflection fixes $E_n$ and preserves $E_nAE_n$, the induced duality fixes
these modules in the stated normalization. Finite-dimensionality gives
uniqueness.
\end{proof}

\subsection{Finite standard filtrations}
For a finite-dimensional graded $H_r$-module $V$ set
\[
 \Delta_r(V)=A^{(r)}E_r\otimes_{H_r}V,
 \qquad \Delta_b=\Delta_r(Q_b)\quad\big(r=r(b)\big).
\]
These are modules over $A$ via its quotient $A^{(r)}$. The functor
$\Delta_r$ is exact, since each $e_\ii A^{(r)}E_r$ is
projective as a right $H_r$-module by
Proposition~\ref{prop:K-rank-layer}.

\begin{proposition}\label{prop:K-standard-flags}
Every finitely generated graded projective has a finite filtration
by shifts of the $\Delta_b$. For the normalization above,
\begin{equation}\label{eq:K-standard-expansion}
 [P_b]=[\Delta_b]+\sum_{r(a)<r(b)}d_{ba}(v)[\Delta_a],
 \qquad d_{ba}(v)\in\N[v,v^{-1}].
\end{equation}
Each sum is finite. Hence the split projective group is identified
integrally with the Grothendieck group of modules admitting
finite standard filtrations,
and then, as an $\mathcal A$-module, with the highest weight
module $V_{\mathcal A}(\Lambda)$ by $[\Delta_b]\mapsto b$.
\end{proposition}
\begin{proof}
For $P=Ae_\ii$ with $|\ii|=N$ use the filtration $F_{\leq r}e_\ii$,
$0\leq r\leq N$. Applying \eqref{eq:K-layer-multiplication} at each left
idempotent $e_\jj$ identifies the rank-$r$ layer with
\[
 A^{(r)}E_r\otimes_{H_r}(E_rA^{(r)}e_\ii).
\]
The right factor is a finite-dimensional graded projective left
$H_r$-module, hence a finite sum of shifts of the $Q_a$. This remains
true after applying any homogeneous idempotent on the right, giving the
filtration for all projective summands. For $P_b$ the rank-$r(b)$ layer
is $\Delta_b$ and all other nonzero layers have smaller rank. This gives
\eqref{eq:K-standard-expansion} with coefficients in $\N[v,v^{-1}]$.

Let $\bar\nabla_a$ be the costandardization of $L_a^{\rm pure}$ under the
right adjoint to $E_{r(a)}(-)$ on $A^{(r(a))}$-modules, constructed in
Section~\ref{sec:K-truncation}. For independence and additivity we use
the orthogonality of \cite[Theorem~7.5 and (8.3)--(8.5)]{BrundanGTB},
\[
 \Hom_A^\bullet(\Delta_b,\bar\nabla_a)=\delta_{ab}\C,
 \qquad\operatorname{Ext}^1_A(\Delta_b,\bar\nabla_a\langle j\rangle)=0
 \quad(j\in\Z).
\]
Put $r=r(b)$, $s=r(a)$ and $m=\min(r,s)$. In an extension of $\Delta_b$
by a shift of $\bar\nabla_a$, $F_{<m}$ annihilates both ends and hence
the middle term since $F_{<m}^2=F_{<m}$. For $r\le s$ the module
$\Delta_b$ is projective over $A^{(r)}$. By adjunction the Hom space is
computed against $E_r\bar\nabla_a$, which vanishes for $r<s$ and equals
$L_a^{\rm pure}$ for $r=s$. The degree-zero maps $Q_a\twoheadrightarrow
L_a^{\rm pure}$ give the stated normalization.

For $s<r$ we have $E_s\Delta_b=0$. By the adjunction between $E_s$ and
costandardization on $A^{(s)}$-modules, $E_s\bar\nabla_a=L_a^{\rm pure}$
and the Hom space vanishes. Applying $E_s$ to the inclusion of the
shifted costandardization gives an isomorphism. Its inverse corresponds
by adjunction to a retraction, so the extension splits in every shift.

Thus $\Hom_A^\bullet(-,\bar\nabla_a)$ is exact on modules with finite
standard filtrations. Reversing the degrees in its graded dimension
counts the shifts of $\Delta_a$, giving additive multiplicities
independent of the filtration and proving independence of the standard
classes. The finite expansions \eqref{eq:K-standard-expansion} are
unitriangular in rank. Recursion in smaller ranks inverts the map from
the split Grothendieck group of projectives. Cyclotomic KLR
categorification~\cite{BKgraded,KK} identifies $\bigoplus_{r\ge0}K_0^{\rm
split}(H_r\text{-gproj})$ with $V_{\mathcal A}(\Lambda)$. We determine
the coideal action on this $\mathcal A$-module in the next section.
\end{proof}

\section{Projective duality and the \texorpdfstring{$\imath$}{i}-canonical basis}
\label{sec:K-affine-bar}
\subsection{Homogeneous standard branching}
For $\operatorname{ht}(\alpha)=r$ let $H_\alpha=R^\Lambda(\alpha)$ be the
summand of $H_r$ of ordinary content $\alpha$. Write $\Delta_\alpha$ for
the corresponding standardization and $\mathsf I_i,\mathsf R_i$ for
unshifted induction and restriction of residue $i$ between cyclotomic KLR
algebras. For $\nu=\Lambda-\alpha$ put
\[
 \omega=[\nu+\sigma],\qquad
 s'_i=\varsigma_i-(h_i-h_{\tau i})(\sigma),\qquad
 \varpi_i(\nu)=\omega_i-\varsigma_i-1.
\]
Here $\sigma$ is the explicit lift correction following
\eqref{eq:K-vacuum}. Consequently
\begin{equation}\label{eq:K-effective-parameters}
 s'_i=b_i\quad(i\ne\tau i),\qquad s'_f=-1\quad(f\in\fix),
 \qquad s'_i+s'_{\tau i}=-a_{i,\tau i}.
\end{equation}
On each exchanged edge $s'_i$ is one at the endpoint selected by $A_\ell$
and zero at the other. Changing $t_*$ interchanges these two values
on every exchanged edge and fixes all remaining exponents.

\begin{theorem}[Homogeneous standard branching]
\label{thm:K-standard-branching}
For a finitely generated graded projective $H_\alpha$-module $Q$
there is a natural short exact sequence with degree-zero maps
\begin{equation}\label{eq:K-standard-branching}
\begin{split}
0\longrightarrow{}&\Delta_{\alpha-\alpha_{\tau i}}
       (\mathsf R_{\tau i}Q)\langle \varpi_i(\nu)\rangle
\longrightarrow\mathsf B_i\Delta_\alpha(Q)\\
&\longrightarrow\Delta_{\alpha+\alpha_i}(\mathsf I_iQ)
\longrightarrow0.
\end{split}
\end{equation}
The first term is zero if $\alpha-\alpha_{\tau i}\notin\sum_{j\in I}\N\alpha_j$.
The functor $\mathsf B_i$ is exact. It preserves projectives and
modules with finite standard filtrations.
\end{theorem}
\begin{proof}
Morphisms preserve the final folded weight, so every module splits into
submodules supported at single folded weights. For $M$ supported at
$\omega$, $\mathsf B_iM$ is supported at $\omega-\bar\alpha_i$. At an
object $X=M_\ii$ of this target weight, adjunction gives
\begin{equation}\label{eq:K-precomposition}
 (\mathsf B_iM)(X)\cong
 M(B_{\tau i}X)\langle\omega_i-\varsigma_i-1\rangle.
\end{equation}
The coend map $f\otimes m\mapsto M((B_{\tau i}f)\eta_Y)(m)$ is balanced
by composition. The unit for $B_i1_\omega$ has degree
$h=1+\varsigma_i-\omega_i$, so the shift $-h$ makes the map homogeneous
of degree zero. Its inverse sends $m\in M(B_{\tau i}X)$ in this shift to
$\epsilon_X\otimes m$, where the counit $\epsilon_X:B_iB_{\tau i}X\to X$
has degree $-h$. Both composites are identities by the triangles.
Exactness follows objectwise on each weight.

Put $r=\operatorname{ht}(\alpha)$ and $N_i=\mathsf B_i\Delta_\alpha(Q)$.
The rank-$r$ generators of $\Delta_\alpha(Q)$ have folded weight
$\omega=[\Lambda-\alpha+\sigma]$, so \eqref{eq:K-precomposition} gives
$E_mN_i=0$ for $m<r-1$. For $r>0$, summing over sequences of length $r-1$
selects the summand of $E_r\Delta_\alpha(Q)=Q$ with last residue $\tau i$
and prefix content $\alpha-\alpha_{\tau i}$. Compatibility with appending
a colour in Proposition~\ref{prop:top-KLR} and the isomorphisms in
Proposition~\ref{prop:K-rank-layer} give $E_{r-1}N_i\cong\mathsf R_{\tau
i} Q\langle \varpi_i(\nu)\rangle$ as graded $H_{r-1}$-modules. For $r>0$
and $\alpha-\alpha_{\tau i}\in\sum_j\N\alpha_j$ the standardization
counit is
\[
 \Delta_{\alpha-\alpha_{\tau i}}(E_{r-1}N_i)
     \longrightarrow N_i,\qquad f\otimes w\longmapsto N_i(f)w .
\]
Write $T_i$ for its image and set both source and image to zero if $r=0$
or $\alpha-\alpha_{\tau i}\notin\sum_j\N\alpha_j$. For $r>0$ the counit
induces the identity at rank $r-1$, also on the zero component. Since
$E_rN_i=0$ by parity, $\overline N_i=N_i/T_i$ vanishes below rank $r+1$.
Hence $F_{<r+1}\overline N_i=0$.

The copy of $Q$ at rank $r$ generates $\Delta_\alpha(Q)$. Left Kan
extension preserves epimorphisms and sends a representable to the
representable with one more strand. Thus the corresponding elements at
rank $r+1$ generate $N_i$. At this rank define
\[
 H_{\alpha+\alpha_i}e_{\alpha,i}\otimes_{H_\alpha}Q
      \longrightarrow E_{r+1}\overline N_i,\qquad
 a\otimes w\longmapsto [a\otimes(1\otimes w)] ,
\]
where $e_{\alpha,i}$ selects sequences of prefix content $\alpha$ and
last residue $i$. For each prefix $\jj$ of content $\alpha$ take the
coend generator $1_{B_iM_\jj}\otimes(e_\jj\otimes e_\jj w)$. Apply a lift
of $a$ to their sum in $\overline N_i$. The result is independent of the
lift since maps through smaller ranks act by zero. The coend relation
moves a rank-$r$ morphism across the tensor sign by appending $i$. A
change of lift through rank $s<r$ then factors through $s+1<r+1$. Hence
the map is balanced over $H_\alpha$ by Propositions~\ref{prop:top-KLR}
and~\ref{prop:K-rank-layer}. Its image generates the quotient.
Standardization gives two natural degree-zero epimorphisms
\begin{equation}\label{eq:K-both-epis}
 \Delta_{\alpha-\alpha_{\tau i}}(\mathsf R_{\tau i}Q)
       \langle \varpi_i(\nu)\rangle\twoheadrightarrow T_i,
 \qquad
 \Delta_{\alpha+\alpha_i}(\mathsf I_i Q)
       \twoheadrightarrow\overline N_i .
\end{equation}

For each output rank $m$ compare ungraded dimensions, setting $d(m,s)=0$
for invalid indices in \eqref{eq:K-half-rank}. We have
\begin{align*}
 \sum_i\dim E_m N_i&=d(m+1,r)\dim Q,\\
 \sum_i\dim E_m\Delta_{\alpha-\alpha_{\tau i}}
             (\mathsf R_{\tau i}Q)&=d(m,r-1)\dim Q,\\
 \sum_i\dim E_m\Delta_{\alpha+\alpha_i}
             (\mathsf I_iQ)&=\ell(r+1)d(m,r+1)\dim Q .
\end{align*}
The first equality sums \eqref{eq:K-precomposition} over the final
residues at rank $m+1$. For the second, restriction decomposes $Q$ by
last residue if $r>0$, and both sides vanish if $r=0$. All three
equalities use freeness in Proposition~\ref{prop:K-rank-layer} to compute
the dimensions of standardizations.

For the last line, extend $Q$ by zero to the other blocks of
$H_r$. By Lemma~\ref{lem:KLR-free},
\[
 \sum_i\dim\mathsf I_i Q
 =\dim(H_{r+1}\otimes_{H_r}Q)
 =\ell(r+1)\dim(H_r\otimes_{H_r}Q)=\ell(r+1)\dim Q .
\]

Finally \eqref{eq:d-rank-rec} gives, also at the endpoints,
\[
 d(m+1,r)=d(m,r-1)+\ell(r+1)d(m,r+1).
\]
Thus at each rank $m$ the sum over $i$ of the two kernel dimensions in
\eqref{eq:K-both-epis} is zero. Both kernels vanish for each $i$. Since
the maps are homogeneous, the lower term has the shift in
\eqref{eq:K-precomposition} and the upper term is unshifted. This proves
\eqref{eq:K-standard-branching}. The functors $\mathsf I_i$ and $\mathsf
R_i$ preserve projectives by \cite[(4.13)--(4.15) and the discussion
following (4.15)]{BKgraded}, as induction differs only by a shift on each
source content. Exactness and the two standard terms show that $\mathsf
B_i$ preserves finite standard filtrations. It preserves projectives by
adjoining a strand to representables.
\end{proof}

\begin{lemma}[Content of lower standard sections]
\label{lem:K-content-support}
If $r(a)<r(b)$ and $d_{ba}(v)\ne0$ in
\eqref{eq:K-standard-expansion}, then
\[
 \alpha_b-\alpha_a\in
 \sum_{i\in I}\N(\alpha_i+\alpha_{\tau i})\setminus\{0\}.
\]
Thus $a$ has strictly higher ordinary weight than $b$.
Their folded weights agree in every coordinate, including the
parity coordinates.
\end{lemma}
\begin{proof}
First take $Ae_\ii$ with $\gamma=\sum_j\alpha_{i_j}$ the content of
$\ii$. We claim that the content $\alpha$ of each standard section
satisfies
\[
 \gamma-\alpha\in
        \sum_{i\in I}\N(\alpha_i+\alpha_{\tau i}).
\]
For $\ii=\varnothing$ we have the rank-zero standard $AE_0$. On appending
$i$, apply Theorem~\ref{thm:K-standard-branching} to each section.
Induction sends $(\gamma,\alpha)$ to $(\gamma+\alpha_i,\alpha+\alpha_i)$
and restriction to $(\gamma+\alpha_i,\alpha-\alpha_{\tau i})$. Thus
$\gamma-\alpha$ is unchanged or increases by $\alpha_i+\alpha_{\tau i}$,
respectively. Exactness of $\mathsf B_i$ and preservation of standard
filtrations give the claim by induction.

Choose $\ii\in I^{r(b)}$ such that $Ae_\ii$ contains a shift of $P_b$ as
a summand. Then $H_{r(b)}e_\ii$ contains a shift of $Q_b$, so $\ii$ has
content $\alpha_b$. Standard multiplicities are additive and lie in
$\N[v,v^{-1}]$ by Proposition~\ref{prop:K-standard-flags}. If
$d_{ba}\ne0$, a shift of $\Delta_a$ therefore occurs in $Ae_\ii$. The
claim gives the required condition on $\alpha_b-\alpha_a$, which is
nonzero for distinct ranks. Since $\bar\alpha_i+\bar\alpha_{\tau i}=0$ in
$X^\imath$ also at fixed vertices, the folded weights agree in every
coordinate, including each parity.
\end{proof}

\subsection{The bar from projective duality}\label{sec:K-intrinsic-bar}
Let $\mathcal B$ be the ordinary canonical basis of $V(\Lambda)$, with
the normalization of Lemma~\ref{lem:K-pure-normalization}. For $b\in\mathcal B$
write $\alpha_b$ for its content and $r(b)=\operatorname{ht}(\alpha_b)$.
Work in
\[
 G=K_0^{\rm split}(A\text{-gproj}),\qquad
 \beta[P]=[P^\#],\qquad \mathsf m_b=[\Delta_b]\in G.
\]
We regard $\mathsf m_b$ as an element of $G$ via the inverse isomorphism
in Proposition~\ref{prop:K-standard-flags}. Thus $\beta$ acts on the
standard classes. Write $\overline{f(v)}=f(v^{-1})$ on $\mathcal
A=\Z[v,v^{-1}]$. By Theorem~\ref{thm:K-PIM-bar},
\[
 \beta(fx)=\bar f\beta(x),\qquad \beta^2=1,\qquad
 \beta[P_b]=[P_b],\qquad \beta\mathsf B_i=\mathsf B_i\beta.
\]
Define a strict partial order on $\mathcal B$ by
\begin{equation}\label{eq:K-IC-order}
 a\prec b\quad\Longleftrightarrow\quad
 \alpha_b-\alpha_a\in
 \sum_{i\in I}\N(\alpha_i+\alpha_{\tau i})\setminus\{0\}.
\end{equation}
Then $r(a)\le r(b)-2$ and the folded weights agree. The order is lower
finite since $I$ is finite, there are finitely many contents of bounded
height and each weight space is finite dimensional.

Write $\Theta:G\to V_{\mathcal A}(\Lambda)$ for the integral linear
isomorphism $\mathsf m_b\mapsto b$ and $\psi$ for the ordinary bar
fixing $\mathcal B$. Put
\[
 \widetilde B_i=F_i+v^{-s'_i}E_{\tau i}K_i,\qquad
 B_i^{\rm st}=F_i+v^{s'_i}E_{\tau i}K_i^{-1}.
\]
Subtract $[\sigma]$ from the categorical weight $[\nu+\sigma]$ to label
folded weights. Thus $K_h$ acts on weight $\nu$ by $v^{\langle
h,\nu\rangle}$ for $h\in Y^\imath=\{h\in Y:\tau h=-h\}$.

\begin{theorem}[Categorical construction of the module bar]
\label{thm:K-algebraic-bar}
The bar $\beta$ is unitriangular on the standard classes,
\[
 \beta(\mathsf m_b)-\mathsf m_b\in
          \bigoplus_{a\prec b}\mathcal A\mathsf m_a.
\]
Define
\begin{equation}\label{eq:K-bar-identification}
 \Phi=\psi\Theta\beta,\qquad
 \psi^\imath=\Phi\beta\Phi^{-1}=\psi\Theta\beta\Theta^{-1}\psi .
\end{equation}
Then $\Phi$ is an $\mathcal A$-linear isomorphism intertwining
$\mathsf B_i$ with $B_i^{\rm st}$. On $V(\Lambda)$ the map
$\psi^\imath$ is the unique semilinear involution fixing the highest
vector $\eta_\Lambda$ and commuting with every $B_i^{\rm st}$. It preserves
the integral form and each folded weight space, and
$\psi^\imath(b)-b\in\bigoplus_{a\prec b}\mathcal A a$. Moreover
\begin{equation}\label{eq:K-PIM-expansion}
 p_b:=\Phi([P_b])=b+\sum_{a\prec b}d_{ba}(v^{-1})a,
 \qquad \psi^\imath(p_b)=p_b.
\end{equation}
\end{theorem}
\begin{proof}
Apply $\beta$ to the standard filtration formula
\eqref{eq:K-standard-expansion}. Lemma~\ref{lem:K-content-support}
and the self-duality of $P_b$ give the recursion
\begin{equation}\label{eq:K-bar-recursion}
 \beta(\mathsf m_b)-\mathsf m_b
 =\sum_{a\prec b}\left(d_{ba}(v)\mathsf m_a
                    -d_{ba}(v^{-1})\beta(\mathsf m_a)\right).
\end{equation}
Induction on $r(b)$ gives triangularity over $\mathcal A$ and shows that
$\beta$ preserves folded weights, including all fixed-vertex parities.

On ordinary weight $\nu$, the lower term in
Theorem~\ref{thm:K-standard-branching} has normalized coefficient
\[
 v^{\omega_i-\varsigma_i-1}v^{\nu_{\tau i}+1}=v^{\nu_i-s'_i}
\]
by Lemma~\ref{lem:K-pure-normalization}. At a fixed vertex $f$ this is
$v^{\nu_f+1}$. Thus $\Theta\mathsf B_i=\widetilde B_i\Theta$. Since
$\psi\widetilde B_i\psi=B_i^{\rm st}$ and $\beta$ commutes with $\mathsf
B_i$, $\Phi$ is a linear intertwiner with inverse $\beta\Theta^{-1}\psi$.
Conjugating $\beta$ gives the involution $\psi^\imath$ with the stated
triangularity and commutation relations. The class of $AE_0$ gives
$\psi^\imath(\eta_\Lambda)=\eta_\Lambda$. Preservation of folded weights
gives $\psi^\imath K_h=K_{-h}\psi^\imath$. Finally
$\Phi([P_b])=\psi\Theta([P_b])$ gives \eqref{eq:K-PIM-expansion}.

The height-$r$ component of $B_{i_r}^{\rm st}\cdots B_{i_1}^{\rm
st}\eta_\Lambda$ is $F_{i_r}\cdots F_{i_1}\eta_\Lambda$. Every term
involving $E_{\tau i}$ has height at most $r-2$. By induction on height
the $\mathbb Q(v)$-span of the $B_{i_r}^{\rm st}\cdots B_{i_1}^{\rm
st}\eta_\Lambda$ contains every $F_{i_r}\cdots F_{i_1}\eta_\Lambda$ and
hence equals $V(\Lambda)$. A semilinear map fixing $\eta_\Lambda$ and
commuting with the $B_i^{\rm st}$ is determined on this spanning set.
\end{proof}

The integral intertwiner $T_\Lambda=\Phi\Theta^{-1}=\psi^\imath\psi$
fixes $\eta_\Lambda$ and satisfies $T_\Lambda\widetilde B_i=B_i^{\rm
st}T_\Lambda$ and $T_\Lambda\psi T_\Lambda\psi=1$. The same cyclicity
argument for the $\widetilde B_i$ identifies any normalized
quasi-$K$-matrix action satisfying the intertwining relation with
$T_\Lambda$. Thus the construction on $V(\Lambda)$ is independent of the
existence or integrality of a universal quasi-$K$-matrix.

\subsection{Positivity on the self-dual projective basis}

Let $M=V(\Lambda)$, $M_{\mathcal A}=V_{\mathcal A}(\Lambda)$,
and put
\[
 p_b=\Phi([P_b]),\qquad \mathbb P_\Lambda=\{p_b\mid b\},
 \qquad
 \mathcal L_P=\bigoplus_b\Z[v^{-1}]p_b.
\]
The lattice $\mathcal L_P$ is determined by the normalized projectives.

\begin{theorem}[The positive projective based module]
\label{thm:K-projective-based}
For every parameter choice covered by Theorem~\ref{thm:K-comparison},
including all three affine reflection cases, the following hold.
\begin{enumerate}[label=\textup{(\roman*)}]
\item $(M,\mathbb P_\Lambda)$ is a based $\imath$-quantum-group
module in the sense of \cite[Definition 6.11]{BWcanonical}.
Its integral form is $M_{\mathcal A}$ and its bar is the already
specified $\psi^\imath$. In particular the projective basis is
homogeneous for the full folded-weight decomposition, including
the parity coordinates.
\item For each colour $i$ there are finite expansions
\begin{equation}\label{eq:K-positive-projective-action}
 B_i^{\rm st}p_b=\sum_a m^i_{ab}(v)p_a,
 \qquad m^i_{ab}(v)\in\N[v,v^{-1}],
 \qquad m^i_{ab}(v^{-1})=m^i_{ab}(v).
\end{equation}
The same coefficient positivity holds for compositions of these
generators. More generally, let $\mathsf G$ be a graded direct summand
of a finite direct sum of shifts of composites of the functors
$\mathsf B_i$. The operator induced by $\mathsf G$ has matrix entries
in $\N[v,v^{-1}]$ on the projective basis.
\item The projective lattice has the canonical lifting property
\begin{equation}\label{eq:K-projective-balanced}
 \begin{split}
 E_P&:=M_{\mathcal A}\cap\mathcal L_P
                   \cap\psi^\imath(\mathcal L_P)
       =\bigoplus_b\Z p_b,\\
 E_P&\xrightarrow{\ \sim\ }
               \mathcal L_P/v^{-1}\mathcal L_P.
 \end{split}
\end{equation}
Here the second map is reduction. Thus $p_b$ is the unique
$\psi^\imath$-fixed lift in $\mathcal L_P$ of its specified residue
class in $\mathcal L_P/v^{-1}\mathcal L_P$.
\end{enumerate}
None of these assertions requires a restriction on the exponents
that occur in $d_{ba}(v)$.
\end{theorem}
\begin{proof}
By Theorem~\ref{thm:K-algebraic-bar} the projective classes give an
$\mathcal A$-basis of $M_{\mathcal A}$ fixed by $\psi^\imath$. All
ordinary-weight components of $p_b$ have the same folded weight by
Lemma~\ref{lem:K-content-support}. Hence $\mathbb P_\Lambda$ restricts to
a basis of each folded-weight space.

By \cite[Definition~3.10]{BWcanonical}, $\dot U^\imath_{\mathcal
A}=\{u\in\dot U^\imath\mid u\dot U_{\mathcal A}\subseteq\dot U_{\mathcal
A}\}$. Use the parameters \eqref{eq:K-effective-parameters} and the
translated weights of Theorem~\ref{thm:K-algebraic-bar}. Since
$M_{\mathcal A}=\dot U_{\mathcal A}\eta_\Lambda$, we have
$u(x\eta_\Lambda)=(ux)\eta_\Lambda\in M_{\mathcal A}$ for $u\in\dot
U^\imath_{\mathcal A}$ and $x\in\dot U_{\mathcal A}$. By
Theorem~\ref{thm:K-algebraic-bar} the bar is compatible with $B_i^{\rm
st}$, $K_h$ and the folded weight projectors. Thus
$\psi^\imath(um)=\overline u\,\psi^\imath(m)$. Put $R_\infty=\mathbb
Q(v)\cap\mathbb Q[[v^{-1}]]$. The $p_b$ freely span an $R_\infty$-lattice
and reduce to a $\mathbb Q$-basis modulo $v^{-1}$ since
$R_\infty/v^{-1}R_\infty=\mathbb Q$. This verifies the four conditions of
\cite[Definition 6.11]{BWcanonical} and proves (i).

Since $\mathsf B_i(Ae_\jj)\cong Ae_{(\jj,i)}$, adjoining an $i$-strand
preserves finitely generated projectives. Their endomorphism algebras are
finite dimensional, so graded Krull--Schmidt gives a finite decomposition
\[
 \mathsf B_iP_b\cong
       \bigoplus_{a,d}(P_a\langle d\rangle)^{\oplus m^i_{ab,d}},
 \qquad m^i_{ab,d}\in\N.
\]
Applying $\Phi$ gives \eqref{eq:K-positive-projective-action} with
$m^i_{ab}(v)=\sum_d m^i_{ab,d}v^d$. By Theorem~\ref{thm:K-PIM-bar},
$\#\mathsf B_i\cong\mathsf B_i\#$ and $P_a^\#\cong P_a$. Thus duality
reverses the shifts in this decomposition, and uniqueness gives
$m^i_{ab,d}=m^i_{ab,-d}$. Compositions multiply matrices with nonnegative
Laurent coefficients. Graded summands again have nonnegative direct-sum
multiplicities, proving (ii).

For (iii), bar invariance of the $\mathcal A$-basis $\mathbb P_\Lambda$
gives $\psi^\imath(\mathcal L_P)=\bigoplus_b\Z[v]p_b$. All supports are
finite, so $\Z[v^{-1}]\cap\Z[v]=\Z$ gives the first equality in
\eqref{eq:K-projective-balanced} coefficientwise. Reduction maps this
$\Z$-basis to a basis of the quotient. Two fixed lifts in $\mathcal L_P$
of the same residue class differ by a vector with bar-invariant
coefficients in $v^{-1}\Z[v^{-1}]$, hence coincide.
\end{proof}

Formula \eqref{eq:K-projective-balanced} characterizes the $p_b$ relative
to their own lattice $\mathcal L_P$ and residue basis. For the
$\imath$-canonical basis we prescribe the lattice and residue classes of
the standard modules indexed by the ordinary canonical basis.

\subsection{The IC basis of the standard lattice}\label{sec:K-du}
In $G$ take the lattice
\[
 \mathcal L_\Delta=\bigoplus_{b\in\mathcal B}\Z[v]\mathsf m_b .
\]
The standard classes give a basis of $\mathcal L_\Delta/v\mathcal
L_\Delta$. We apply Du's IC basis construction~\cite[Theorem~1.2 and
Remark~1.2.1(1)]{DuIC}, following Lusztig, with $v$ on the category side
and $v^{-1}$ on the highest weight module.

\begin{theorem}[Existence and uniqueness of the $\imath$-canonical basis]
\label{thm:K-du}
For each $b\in\mathcal B$ there is a unique $\beta$-fixed element
$\mathsf C_b\in\mathcal L_\Delta$ congruent to $\mathsf m_b$ modulo
$v\mathcal L_\Delta$. It has the form
\begin{equation}\label{eq:K-IC-standard}
 \mathsf C_b=\mathsf m_b+\sum_{a\prec b}k_{ba}(v)\mathsf m_a,
 \qquad k_{ba}(v)\in v\Z[v].
\end{equation}
These elements form a $\Z[v]$-basis of $\mathcal L_\Delta$ and
an $\mathcal A$-basis of $G$. The vectors
\[
 b^\imath:=\Phi(\mathsf C_b)=b+\sum_{a\prec b} k_{ba}(v^{-1})a
\]
form the unique $\psi^\imath$-invariant basis with
$b^\imath\equiv b\pmod{v^{-1}\mathcal L_B}$, where
$\mathcal L_B=\bigoplus_b\Z[v^{-1}]b$. This is the $\imath$-canonical
basis of $V(\Lambda)$ of \cite[Theorems~6.12--6.13]{BWcanonical}.
\end{theorem}

\begin{proof}
The order \eqref{eq:K-IC-order} is lower finite and
\eqref{eq:K-bar-recursion} is unitriangular, so the IC construction
applies with all initial shifts zero. Suppose $\mathsf C_a$ is
constructed for $a\prec b$. These elements form an $\mathcal A$-basis of
the lower span by triangularity. Write
\[
 \beta(\mathsf m_b)-\mathsf m_b
      =\sum_{a\prec b} f_{ba}(v)\mathsf C_a .
\]
Applying $\beta$ shows $\overline{f_{ba}}=-f_{ba}$. For such a
Laurent polynomial $f$ put $f_+=\sum_{j>0}[v^j]f\,v^j$.
Then $f=f_+-\overline{f_+}$. Hence
\begin{equation}\label{eq:K-IC-step}
 \mathsf C_b=\mathsf m_b+\sum_{a\prec b}(f_{ba})_+\,\mathsf C_a
\end{equation}
is fixed and satisfies \eqref{eq:K-IC-standard}. Inverting the
unitriangular matrix on each finite principal lower ideal gives both
basis assertions. In this fixed basis a fixed element of $v\mathcal
L_\Delta$ has bar-invariant coefficients in $v\Z[v]$, hence vanishes.
This proves uniqueness without restricting the support of the lift.

For fixed $x$ we have $\Phi(x)=\psi\Theta(x)$. Applying this to
\eqref{eq:K-IC-standard} gives the expansion of $b^\imath$ in strictly
negative powers off the diagonal. Unitriangularity gives a basis of
$\mathcal L_B$, and a fixed difference in $v^{-1}\mathcal L_B$ vanishes.
By \eqref{eq:K-IC-order} each correction has strictly higher ordinary
weight and the same folded weight.

For \cite[Theorems~6.12--6.13]{BWcanonical} use the parameters of
\eqref{eq:K-effective-parameters} listed in
\eqref{flag:eq:K-three-parameters}. The weights of the ordinary based
module $V(\Lambda)$ are bounded above by $\Lambda$. Every positive-weight
term of the normalized quasi-$K$-matrix annihilates $\eta_\Lambda$, so
the bar in \cite[Proposition~6.5]{BWcanonical} fixes $\eta_\Lambda$. It
commutes with each $B_i^{\rm st}$ by compatibility with the coideal bar.
Cyclicity in Theorem~\ref{thm:K-algebraic-bar} identifies it with
$\psi^\imath$, which preserves the integral form by
\eqref{eq:K-bar-identification}. The vector indexed by $b$ in
\cite[(6.4)]{BWcanonical} is congruent to $b$ modulo $v^{-1}\mathcal
L_B$. By uniqueness it equals $\Phi(\mathsf C_b)$, independently of the
signs of its coefficients.
\end{proof}

Starting with $[P_b]$ in standard coordinates, consider lower ranks in
decreasing order. For a current coefficient $g=\sum_j g_jv^j$ of $\mathsf
m_a$, subtract
\[
 \left(g_0+\sum_{j<0}g_j(v^j+v^{-j})\right)\mathsf C_a.
\]
This fixed correction removes the nonpositive powers at $a$ and preserves
all preceding coefficients. By uniqueness the result is $\mathsf C_b$. In
particular, for $a\prec b$ with $r(a)=r(b)-2$,
\begin{equation}\label{eq:K-first-IC}
 k_{ba}(v)=\bigl(d_{ba}(v)-d_{ba}(v^{-1})\bigr)_+ .
\end{equation}
The IC recursion gives $k_{ba}(v)\in v\Z[v]$, while standard filtrations
give $d_{ba}(v)\in\N[v,v^{-1}]$.

\subsection{When is an IC element a projective class?}
\begin{proposition}[Recognition of a self-dual projective]
\label{prop:K-canonical-criterion}
For a fixed $b$ the following are equivalent.
\begin{enumerate}[label=\textup{(\roman*)}]
\item $p_b=b^\imath$, or equivalently $[P_b]=\mathsf C_b$.
\item $\mathsf C_b$ is the class of a finitely generated graded projective.
\item The lower standard multiplicities of $P_b$ satisfy
\begin{equation}\label{eq:K-missing-positivity}
 d_{ba}(v)\in v\N[v]\qquad\text{for every }r(a)<r(b).
\end{equation}
\end{enumerate}
In particular all three conditions hold for every $b$ if the
normalized projectives satisfy
\begin{equation}\label{eq:K-positive-basic}
 \Hom_A^d(P_a,P_b)=0\ (d<0),\qquad
 \Hom_A^0(P_a,P_b)=\delta_{ab}\C.
\end{equation}
\end{proposition}
\begin{proof}
Uniqueness of the lift of $\mathsf m_b$ in Theorem~\ref{thm:K-du} gives
(iii)$\Rightarrow$(i). Conversely, (i) gives $d_{ba}(v)\in v\Z[v]$, with
nonnegative coefficients by the standard filtration. Under (i) the
projective in (ii) is $P_b$.

Suppose (ii) holds. Triangularity of the two bases and
Krull--Schmidt give
\[
 \mathsf C_b=[P_b]+\sum_{a\prec b}u_a(v)[P_a],
 \qquad u_a(v)\in\N[v,v^{-1}].
\]
Both sides are fixed, so $u_a=\overline{u_a}$. If $u_a\ne0$, some
coefficient of degree $j\le0$ is positive. Then $u_a[P_a]$ contributes
positively to $v^j\mathsf m_a$. All standard multiplicities are
nonnegative, so this coefficient in $\mathsf C_b$ is positive,
contradicting \eqref{eq:K-IC-standard}. Thus $\mathsf C_b=[P_b]$, proving
the equivalences and Theorem~\ref{main:IC}.

Assume \eqref{eq:K-positive-basic}. Suppose a copy of
$\Delta_a\langle j\rangle$ occurs in the rank-$s$ layer of
$P_b$, with $s=r(a)<r(b)$. By the construction in
Proposition~\ref{prop:K-standard-flags} there is a split inclusion
\[
 Q_a\langle j\rangle\longrightarrow E_s(P_b/F_{<s}P_b).
\]
Adjunction gives a nonzero degree-zero map $\Delta_a\langle j\rangle\to
P_b/F_{<s}P_b$. Precompose with $P_a\langle j\rangle\twoheadrightarrow
\Delta_a\langle j\rangle$ and lift along $P_b\twoheadrightarrow
P_b/F_{<s}P_b$ by graded projectivity. This gives a nonzero element of
$\Hom_A^j(P_a,P_b)$. Since $a\ne b$, \eqref{eq:K-positive-basic} forces
$j>0$.
\end{proof}

\subsection{Reduction to an ungraded character comparison}

We apply the coefficient argument of Brundan and Kleshchev~\cite[proof of
Theorem~5.14, following (5.9)]{BKgraded} to the rank filtration. As in
Gao and Rui~\cite[Lemma~13.1]{BrauerIC} we treat one label at a time,
replacing their grading variable $q$ by $v^{-1}$.

\begin{lemma}[Specialization rigidity]\label{lem:K-rigidity}
Let $L$ be a free $\mathcal A$-module with basis $\{b\}$,
equipped with a nonnegative integer rank and a semilinear
involution. Suppose two families of invariant vectors have
finite expansions
\[
 p_b=b+\sum_{r(a)<r(b)}D_{ba}(v)a,
       \qquad D_{ba}(v)\in\N[v,v^{-1}],
\]
\[
 c_b=b+\sum_{r(a)<r(b)}C_{ba}(v)a,
       \qquad C_{ba}(v)\in v^{-1}\Z[v^{-1}].
\]
For any fixed label $b$, equality $p_b(1)=c_b(1)$ implies
$p_b=c_b$. The evaluations lie in $L/(v-1)L$. No coefficient positivity
for the $C_{ba}$ is needed.
\end{lemma}
\begin{proof}
Each substitution in the triangular expansions involves finitely many
terms of strictly smaller rank. Thus the transition is invertible over
$\mathcal A$, and the $c_a$ form a basis before and after specialization.
Write
\[
 p_b-c_b=\sum_{r(a)<r(b)}u_a(v)c_a
\]
with finite support. Invariance gives $u_a(v)=u_a(v^{-1})$ and
specialization gives $u_a(1)=0$ for all $a$. For nonempty support choose
$a$ of maximal rank. By triangularity the coefficient of $a$ is
$u_a(v)=D_{ba}(v)-C_{ba}(v)$. Its coefficients in nonnegative degrees are
nonnegative since $C_{ba}$ has only strictly negative degrees. By
symmetry all coefficients of $u_a$ are nonnegative. Their sum is
$u_a(1)=0$, contradicting the choice of $a$.
\end{proof}

\begin{corollary}[Testing $p_b=b^\imath$ by specialization at $v=1$]
\label{cor:K-ungraded-recognition}
For any label $b$, the following are equivalent:
\begin{enumerate}[label=\textup{(\roman*)}]
 \item $\Phi([P_b])=b^\imath$;
 \item $\Phi_1([P_b](1))=b^\imath(1)$;
 \item $d_{ba}(v)\in v\N[v]$ for all $a$ with $r(a)<r(b)$.
\end{enumerate}
Here the subscript $1$ specializes the grading variable $v$,
leaving the complex quantum parameter $q_0$ unchanged.
\end{corollary}
\begin{proof}
Apply Lemma~\ref{lem:K-rigidity} to $p_b=\Phi([P_b])$ of
Theorem~\ref{thm:K-algebraic-bar}, with $D_{ba}(v)=d_{ba}(v^{-1})$ and
$c_b=b^\imath$. Theorem~\ref{thm:K-du} gives a finite expansion of $c_b$
with strictly negative powers at smaller content heights. The lemma gives
(ii)$\Rightarrow$(i), and specialization at $v=1$ gives the converse.
Proposition~\ref{prop:K-canonical-criterion} gives
(i)$\Leftrightarrow$(iii).

In their invariant bases $\beta$ and $\psi$ specialize to the identity.
Thus $\Phi_1=\Theta_1$, and the coefficients of $\Phi_1([P_b](1))$ are
the ungraded standard multiplicities in \eqref{eq:K-standard-expansion}.
Proposition~\ref{prop:K-truncation} identifies the specialized split
projective group with the ungraded one.
\end{proof}

\section{Decomposition numbers and an endomorphism criterion}
\label{sec:K-truncation}
The formulas for decomposition numbers and Cartan entries in terms of
$\mathsf d_{ba}(v)$ are independent of the positivity assertion
\eqref{eq:K-missing-positivity}. The diagonal Cartan entries reduce
Theorem~\ref{main:recognition} to an endomorphism calculation. The
identification in Section~\ref{flag:full} then gives the formulas in
terms of $t_{ba}(v^{-1})$.

\subsection{Vector-space duality and reciprocity}
For a locally finite-dimensional graded module $M$ let $M^\vee$ denote
its componentwise graded vector-space dual with action twisted by $D$.
Thus
\[
 (M^\vee)_X^d=\Hom_\C(M_X^{-d},\C),\qquad
 (af)(m)=f(D(a)m).
\]
This exact contravariant involution reverses grading shifts. We
distinguish it from the projective duality $\#$. Define the proper
standards and proper costandards by
\[
 \bar\Delta_a=\Delta_{r(a)}(L_a^{\rm pure}),\qquad
 \bar\nabla_a=(\bar\Delta_a)^\vee.
\]
To identify the second module with the costandardization, put
$r=r(a)$ and $L=L_a^{\rm pure}$. For every residue sequence $\ii$, reflection
and the tensor--Hom adjunction give
\[
 e_\ii\bar\nabla_a
  \cong \big(e_\ii A^{(r)}E_r\otimes_{H_r}L\big)^\vee
  \cong \Hom_{H_r}^\bullet(E_rA^{(r)}e_\ii,L^\vee).
\]
The second isomorphism sends $f$ to $y\mapsto (w\mapsto f(D(y)\otimes
w))$, which is $H_r$-linear by balancing. For $x\in e_\jj A e_\ii$ the
action on Hom is precomposition with $y\mapsto yx$ since
$D(yx)=D(x)D(y)$. Each component is finite dimensional by
Proposition~\ref{prop:K-rank-layer}. Summing over residue sequences and
using $L^\vee\cong L$ gives the locally unital right adjoint of $M\mapsto
E_rM$ on $A^{(r)}$-modules evaluated at $L$.

For a finitely generated graded $A$-module $X$ and a locally
finite-dimensional graded $M$, let $\Hom_A^j(X,M)$ consist of
maps taking $X_d$ into $M_{d+j}$ for every $d$. Set
\[
 h_{X,M}(v)=\sum_j\dim_\C\Hom_A^j(X,M)v^j .
\]
A surjection from a finite sum of shifts of $Ae_\ii$ onto $X$ embeds the
graded Hom space by precomposition into a finite sum of shifted
components of $M$. Hence $h_{X,M}(v)$ is a Laurent polynomial. This
applies to $X=\Delta_c$, generated by its finite-dimensional component of
lowest rank. Our shift convention gives
\[
 h_{X\langle j\rangle,M}(v)=v^{-j}h_{X,M}(v),\qquad
 h_{X,M\langle j\rangle}(v)=v^j h_{X,M}(v).
\]
In a finite graded composition series each $L\langle j\rangle$
contributes $v^j$ to $[M:L]_v$. With the same convention for standard
filtrations put
\[
 \mathsf d_{ba}(v)=(P_b:\Delta_a)_v
 =\begin{cases}
 1&a=b,\\
 d_{ba}(v)&r(a)<r(b),\\
 0&\text{otherwise}.
 \end{cases}
\]

\begin{proposition}[Graded reciprocity]\label{prop:K-reciprocity}
The simple modules have degree-zero self-dualities
$L_b^\vee\cong L_b$. For all labels $a,b$,
\begin{equation}\label{eq:K-reciprocity}
 h_{P_b,\bar\Delta_a}(v)=\mathsf d_{ba}(v),\qquad
 h_{P_b,\bar\nabla_a}(v)=\mathsf d_{ba}(v^{-1}).
\end{equation}
These statements require no finite composition series for the
$A$-module $\bar\Delta_a$.
\end{proposition}
\begin{proof}
Reflection preserves $F_{<r}$, so $L_b^\vee$ and $L_b$ have the same
least nonzero rank $r=r(b)$. There $E_rL_b^\vee\cong (L_b^{\rm
pure})^\vee\cong L_b^{\rm pure}$ as graded $H_r$-modules.
Theorem~\ref{thm:K-PIM-bar} determines the simple $A$-module with its
grading, giving $L_b^\vee\cong L_b$ without shift.

For a finitely generated projective there is a natural graded
vector-space isomorphism
\[
 \Hom_A^\bullet(P,M^\vee)
 \cong\Hom_A^\bullet(P^\#,M)^\vee.
\]
For $P=Ap$ this is $pM^\vee\cong(D(p)M)^\vee$. It extends to shifts,
finite sums and summands. Self-duality gives
$h_{P_b,M^\vee}(v)=h_{P_b,M}(v^{-1})$. By
Proposition~\ref{prop:K-standard-flags}, $\Hom_A^\bullet(-,\bar\nabla_a)$
is exact on modules with finite standard filtrations. Each section
$\Delta_c\langle j\rangle$ contributes $\delta_{ac}v^{-j}$, whence
$h_{P_b,\bar\nabla_a}(v)=\mathsf d_{ba}(v^{-1})$. Taking $M=\bar\Delta_a$
in the duality identity gives $h_{P_b,\bar\Delta_a}(v)=\mathsf
d_{ba}(v)$.
\end{proof}

\subsection{Projective modules under truncation by the rank idempotent}
Fix $n\geq0$, let $K_n=E_nAE_n$, and set
\[
 \mathcal P_n=\operatorname{add}
       \{AE_n\langle d\rangle:d\in\Z\},\qquad
 \mathcal B_n^{\rm vis}=\{b:E_nL_b\ne0\}.
\]
The additive closure includes direct summands.
For $b\in\mathcal B_n^{\rm vis}$ write
$S_b^{(n)}=E_nL_b$ and $Q_b^{(n)}=E_nP_b$.

\begin{proposition}[Projective truncation and its bar]
\label{prop:K-truncation}
There are inverse graded equivalences
\begin{equation}\label{eq:K-truncation-equivalence}
 E_n(-):\mathcal P_n\xrightarrow{\sim}K_n\text{-gproj},
 \qquad I_n(Q)=AE_n\otimes_{K_n}Q.
\end{equation}
As $b$ ranges over $\mathcal B_n^{\rm vis}$, the modules
$S_b^{(n)}$ form a complete set of simple graded $K_n$-modules up
to shift and isomorphism, without repetition. Their projective
covers $Q_b^{(n)}\twoheadrightarrow S_b^{(n)}$ have degree zero.
The $S_b^{(n)}$ are self-dual for graded vector space duality and
the $Q_b^{(n)}$ for projective duality, both with the action
twisted by reflection.

The induced map
\begin{equation}\label{eq:K-truncation-injection}
 \upsilon_n:K_0^{\rm split}(K_n\text{-gproj})
       \longrightarrow K_0^{\rm split}(A\text{-gproj}),
 \qquad [Q_b^{(n)}]\longmapsto[P_b],
\end{equation}
is a split injection of $\mathcal A$-modules and commutes
with the projective bars. Forgetting the grading identifies
its specialization at $v=1$ with the analogous injection
on ungraded projective groups.
\end{proposition}
\begin{proof}
The functor $E_n(-)$ is exact. The adjunction unit $Q\to
E_nAE_n\otimes_{K_n}Q$, $w\mapsto E_n\otimes w$, is an isomorphism. The
counit is multiplication
\[
 AE_n\otimes_{K_n}E_nP\longrightarrow P.
\]
It is an isomorphism on $AE_n$ and hence on its shifts, finite sums and
summands. Induction takes each finite projective to such a summand. This
proves \eqref{eq:K-truncation-equivalence} and gives, for $P\in\mathcal
P_n$ and every locally finite-dimensional $M$,
\begin{equation}\label{eq:K-truncation-Hom}
 \Hom_{K_n}^\bullet(E_nP,E_nM)
        \cong\Hom_A^\bullet(P,M).
\end{equation}

Since $\Hom_A^\bullet(AE_n,L_b)=E_nL_b$ and $P_b$ covers $L_b$, a shift
of $P_b$ occurs in $AE_n$ exactly for $b\in\mathcal B_n^{\rm vis}$. The
equivalence gives the asserted list of indecomposable projectives. Every
nonzero $K_n$-submodule $U$ of $E_nL_b$ generates $L_b$ over $A$, so
$E_nL_b=E_nAU=E_nAE_nU=U$. Thus $E_nL_b$ is simple when nonzero and the
truncated degree-zero cover is its projective cover. Since every simple
$K_n$-module is the head of an indecomposable projective, these labels
exhaust the simples without repetition.

Since reflection fixes $E_n$, truncation commutes with componentwise
vector-space duality. For projective duality, restriction gives
\[
 \Hom_A^\bullet(P,A)E_n
       \xrightarrow{\sim}
 \Hom_{K_n}^\bullet(E_nP,K_n),\qquad P\in\mathcal P_n.
\]
This is an isomorphism on $AE_n$ and hence on $\mathcal P_n$. Twisting by
reflection gives $E_n(P^\#)\cong(E_nP)^{\#_n}$ with the stated shifts,
where $\#_n$ is the projective dual for $K_n$.

The basis in \eqref{eq:K-truncation-injection} maps to a subset of the
basis $[P_b]$. Projection along the remaining basis vectors gives an
$\mathcal A$-linear retraction compatible with bar since bar fixes both
bases. By Lemma~\ref{lem:K-primitives} a complete degree-zero primitive
family remains primitive after forgetting the grading, so each ungraded
indecomposable projective lifts. For two lifts decompose an ungraded
isomorphism and its inverse into homogeneous components $f_d$ and $g_d$.
In degree zero we have $\sum_d g_{-d}f_d=1$. Some $g_{-d}f_d$ is a unit
in the local endomorphism ring. Then $f_d$ is a split injection into an
indecomposable module, hence an isomorphism. The lifts therefore differ
by a shift. The argument also applies in the endomorphism algebra of a
finite sum of modules $Ae_\ii$ containing the given projectives as
summands up to shift. In both groups forgetting the grading identifies
shift orbits of graded indecomposable projectives with ungraded
isomorphism classes. The tensor and multiplication maps commute with this
operation, giving the specialization assertion.
\end{proof}

For $\epsilon_-=1$ in Example~\ref{ex:two-framings}, the projective
$AE_0$ truncates to the nonprojective $K_2$-module $E_2AE_0$. This
explains the restriction to $\mathcal P_n$. The image of $\upsilon_n$ is
a bar-stable direct summand over $\mathcal A$. The colour functors need
not preserve it.

We express the circle criterion for the empty multipartition in
\cite[Theorem~5.3(b)]{RX} in terms of the multiplicities $m_i$ and $t_*$.

\begin{corollary}[Nonzero truncations of simple modules]\label{cor:K-visible}
Let $b_\varnothing$ denote the rank-zero label. For $r(b)>0$,
\[
  b\in\mathcal B_n^{\rm vis}
  \quad\Longleftrightarrow\quad n\ge r(b)\quad\text{and}\quad n-r(b)\in2\Z .
\]
We have $E_0L_{b_\varnothing}\ne0$ and $E_nL_{b_\varnothing}=0$ for odd $n$.
For every even $n\ge2$ one has
\begin{equation}\label{eq:K-vacuum-visible}
 b_\varnothing\in\mathcal B_n^{\rm vis}
 \quad\Longleftrightarrow\quad
 \begin{cases}
   m_f\text{ is odd for some } f\in\fix,\\
   \text{or } D_i=m_{\tau i}+b_i-m_i<0
                  \text{ for some }i\notin\fix .
 \end{cases}
\end{equation}
Both members of each nonfixed orbit are tested. Equivalently,
for each even $n\ge2$, $E_nL_{b_\varnothing}\ne0$ if and only if
$\omega_r\ne0$ for some $0\le r\le\ell-1$, where the $\omega_r$ are the
circle scalars in \eqref{eq:admissible-K-circles}.

More precisely, put
\[
 r_i=\begin{cases}
  \max(0,-D_i)& i\ne\tau i,\\
  m_i\bmod 2 & i=\tau i ,
 \end{cases}
 \qquad [r]_v=\sum_{k=0}^{r-1}v^{1-r+2k}.
\]
Then the rank-two character is given by
\[
 \operatorname{gdim} e_{(i,j)} L_{b_\varnothing}
 =\begin{cases}
 [r_i]_v & j=\tau i,\\
 0 & j\ne\tau i .
 \end{cases}
\]
\end{corollary}
\begin{proof}
By Theorem~\ref{thm:K-PIM-bar} the least nonzero rank of $L_b$ is $r(b)$.
Simplicity and parity of morphisms give the congruence. For $\ii=(\jj,a)$
the triangle identity factors $1_{M_\ii}$ through $M_{(\jj,a,\tau a,a)}$
by a cup and a cap of opposite degrees. Thus nonvanishing of $L_b$ at any
positive rank implies nonvanishing two ranks higher.

Let $U_{i,k}$ be the cup with steps $(i,\tau i)$ and $k$ dots on its
right leg, and $V_{i,k}=D(U_{i,k})$ the corresponding cap. By
Lemma~\ref{lem:matchings}, the dot slide and cyclotomy, the $U_{i,k}$ for
$0\le k<m_i$ span $E_2AE_0$. There are $\sum_i m_i=\ell$ such cups and
$\dim E_2AE_0=d(2,0)=\ell$ by Proposition~\ref{prop:K-rank-layer} and
\eqref{eq:K-half-rank}. Hence they form a basis and the reflected caps
form a basis of $E_0AE_2$.

Fix a degree-zero generator $\xi_0$ of $E_0L_{b_\varnothing}$. By
simplicity, $u\mapsto u\xi_0$ maps $E_2AE_0$ onto $E_2L_{b_\varnothing}$.
Its kernel is the common kernel of left multiplication by the caps, since
$E_0AE_0=\C E_0$ acts faithfully on $\C\xi_0$ and any nonzero $u\xi_0$
generates the simple module, so can be mapped back to $\xi_0$.

Caps and cups with different first colours have zero composite.
At the vacuum, \eqref{eq:D}, \eqref{eq:fixedbubble} and
\eqref{eq:K-vacuum} give the dotted circle series
\[
 \big[z_i(\kappa)w^{D_i}\big]_{<0}\quad(i\ne\tau i),
 \qquad \frac{1-(-1)^{m_f}}{2w}\quad(f=\tau f).
\]
Here $\varsigma_i-\kappa_i=D_i$ also on the opposite
representatives by \eqref{eq:auxiliary-boundary-count}.
Reading off the coefficient of $w^{-k-l-1}$ gives
\[
 V_{i,l}U_{i,k}=
 \begin{cases}
 z_i(\kappa)\delta_{k+l,r_i-1}E_0&i\ne\tau i,\\
 (m_i\bmod 2)\delta_{k+l,0}E_0&i=\tau i .
 \end{cases}
\]
Since $0\le r_i\le m_i$, the first $r_i$ cups form a basis of the
corresponding quotient summand. For $r_i>0$ their degrees are $1-r_i+2k$.
This gives the character and \eqref{eq:K-vacuum-visible} at $n=2$. If the
truncation is nonzero, the zigzag gives nonvanishing at every positive
even rank. Otherwise every diagram from rank zero to positive rank kills
$\xi_0$, since it factors through rank two at its first cup. Simplicity
gives vanishing at every positive rank.

For the circle formulation of \eqref{eq:K-vacuum-visible} put
\[
 L(u)=t_*A_\ell(u)\frac{\check M(u)}{M(u)},\qquad
 J(u)=(t_*^{-1}-z)u^2-t_*^{-1}.
\]
By \eqref{eq:admissible-K-circles},
$L(u)-J(u)=z(u^2-1)\sum_{r\ge0}\omega_r u^{-r}$. For nonfixed $i$ the
order of $L$ at $\iota(i)$ is $D_i$. At a fixed point the multiplicities
in $\check M$ and $M$ cancel. Since all possible finite poles are roots
of $M$ in the chosen orbit, $L$ is a polynomial precisely when every
nonfixed $D_i$ is nonnegative. It then has degree two and
\[
 L(0)=-t_*^{-1},\qquad L(\rho)=-z(-1)^{m(\rho)}
 \quad(\rho=1,-1),
\]
by \eqref{eq:admissible-K-parameters} and the fixed-point evaluations in
Subsection~\ref{sec:uniformfinite}. Here $m(\rho)=\#\{b:u_b=\rho\}$
vanishes outside the orbit. As $J(1)=J(-1)=-z$, interpolation at $0,1,-1$
gives $L=J$ exactly when both alternatives in \eqref{eq:K-vacuum-visible}
fail. Since $M(0)\ne0$, every Laurent power modulo $M$ lies in the span
of $1,X,\ldots,X^{\ell-1}$. Closing the strand expresses each $\omega_r$
in terms of $\omega_0,\ldots,\omega_{\ell-1}$. Hence $L=J$ if and only if
$\omega_0=\cdots=\omega_{\ell-1}=0$.
\end{proof}

\Needspace{13\baselineskip}
\begin{worked}[Truncating a proper standard module and its head for both values of $t_*$]\label{ex:two-framings}
Take $\operatorname{ord}(q_0)=8$, $s=q_0$, $\mathbf u=(q_0^{-1})$ and
first $(\epsilon_+,\epsilon_-)=(-1,1)$. Then $e=4$, $m_3=1$ and the
auxiliary roots have labels $2,3$. Thus $(D_0,D_1,D_2,D_3)=(1,0,1,0)$ and
$\kappa_3=0$. Neither alternative in \eqref{eq:K-vacuum-visible} holds.
Of the two sequences $30,32$ in $S_2(\mathbf c)$ only $30$ permits a
removal. Write
\[
 u=\begin{tikzpicture}[gnine diagram]\GnineCupPath{GnineCategory}{0}{3}\end{tikzpicture},
 \qquad
 c=\begin{tikzpicture}[gnine diagram]\GnineCapPath{GnineCategory}{0}{3}\end{tikzpicture},
 \qquad
 U=uc=\eps_1(30,30).
\]
The cup $u$ and cap $c$ have degree $1+\varsigma_3-\kappa_3=1$. By
\eqref{eq:K-half-rank}, $E_2AE_0$ and $E_0AE_2$ are one-dimensional.
Opposite colours force the sequence $30$ in a matching between ranks zero
and two. Dots slide to the first strand, where they vanish since $m_3=1$.
Hence $u$ and $c$ span the respective spaces. By
\eqref{eq:K-layer-multiplication} we have $uc\ne0$, and the circle
relation at $\kappa$ gives $cu=0$, so $U^2=0$. The two standard tableaux
have distinct residue sequences. Thus $e_{30}H_2e_{30}$ and
$e_{32}H_2e_{32}$ each have dimension one. Hence
\[
 e_{30}K_2e_{30}\cong\C[U]/(U^2),\qquad \deg U=2,
 \qquad e_{32}K_2e_{32}\cong\C .
\]
The first algebra is local, so $K_2e_{30}$ is indecomposable.
The map
\[
 K_2e_{30}\langle1\rangle\longrightarrow E_2AE_0=\C u,\qquad x\longmapsto xu
\]
is onto since $e_{30}u=u$. Its kernel contains $U\ne0$ since
$Uu=u(cu)=0$. Indecomposability excludes a splitting even after
forgetting the grading, so $E_2AE_0$ is nonprojective.

The projective $H_2$-module $H_2e_{30}$ corresponds to
$b=F_0F_3\eta_\Lambda$ by Lemma~\ref{lem:K-pure-normalization},
since appending $3,0$ gives a one-dimensional projective $H_2$-module
in degree zero. The cap gives the lower standard multiplicity,
and the cup gives the truncation of the vacuum proper standard.
Thus
\[
 d_{b,b_\varnothing}(v)=v,\qquad
 E_2L_{b_\varnothing}=0,\qquad
 E_2\bar\Delta_{b_\varnothing}\cong S_b^{(2)}\langle1\rangle .
\]
The graded dimension of $e_{30}K_2e_{30}$ is $1+v^2$. Since $s'_0=0$,
$K_0^{-1}F_3\eta_\Lambda=v^{-1}F_3\eta_\Lambda$ and
$E_3F_3\eta_\Lambda=\eta_\Lambda$, we obtain $B_0^{\rm st}B_3^{\rm
st}\eta_\Lambda=b+v^{-1}\eta_\Lambda$. This bar-invariant vector is
$b^\imath$ by Theorem~\ref{thm:K-du}.

Keep $q_0$ and $\mathbf u$ fixed and take $(\epsilon_+,\epsilon_-)=(1,-1)$.
Now $t_*=-q_0^{-1}$ and the auxiliary roots $q_0,-q_0^{-1}$
have labels $0,1$. Hence $(D_0,D_1,D_2,D_3)=(2,1,0,-1)$.
We have $E_nL_{b_\varnothing}\ne0$ for every positive even $n$ by
\eqref{eq:K-vacuum-visible}, in agreement with the circle scalar $\omega_0=2$ of
\eqref{eq:admissible-K-circles}.
The highest weight is still $\Lambda_3$, but $s'_0=1$, so
\[
 B_0^{\rm st}B_3^{\rm st}\eta_\Lambda=b+\eta_\Lambda .
\]
Both this vector and $\eta_\Lambda$ are bar invariant, so $b^\imath=b$.
The coefficient of $\eta_\Lambda$ in $b^\imath$ thus changes from
$v^{-1}$ to zero.
\end{worked}

\begin{theorem}[Decomposition numbers in a fixed rank]
\label{thm:K-decomposition}
For the chosen value of $t_*$, take $a\in\mathcal B$ and
$b\in\mathcal B_n^{\rm vis}$ as in Corollary~\ref{cor:K-visible}. Put
$\bar\Delta_a^{(n)}=E_n\bar\Delta_a$. Then
\begin{equation}\label{eq:K-decomposition}
 [\bar\Delta_a^{(n)}:S_b^{(n)}]_v=\mathsf d_{ba}(v).
\end{equation}
In particular these multiplicities are one for $a=b$ and
zero unless $a=b$ or $r(a)<r(b)$. Their values at $v=1$
are the ungraded multiplicities for the corresponding
cyclotomic BMW algebra.

Write $b^\imath=\sum_a t_{ba}(v)a$ in the ordinary canonical basis,
using the coideal parameters of \eqref{eq:K-effective-parameters}.
For either choice of $t_*$ and every $b\in\mathcal B_n^{\rm vis}$ we have
\begin{equation}\label{eq:K-canonical-decomposition}
 [\bar\Delta_a^{(n)}:S_b^{(n)}]_v=t_{ba}(v^{-1}).
\end{equation}
\end{theorem}
\begin{proof}
The module $\bar\Delta_a^{(n)}$ is finite dimensional. For
$b,c\in\mathcal B_n^{\rm vis}$ the degree-zero cover maps give
\[
 \operatorname{gdim}\Hom_{K_n}^\bullet
       (Q_b^{(n)},S_c^{(n)}\langle d\rangle)=\delta_{bc}v^d.
\]
Apply $\Hom_{K_n}^\bullet(Q_b^{(n)},-)$ to a finite graded composition
series. By exactness its graded dimension gives the corresponding
composition multiplicity polynomial. Now \eqref{eq:K-truncation-Hom} and
Proposition~\ref{prop:K-reciprocity} give \eqref{eq:K-decomposition}.
Forgetting the grading sums the coefficients, giving the specialization
at $v=1$.

Section~\ref{flag:full} proves $\Phi([P_b])=b^\imath$ independently of
\eqref{eq:K-canonical-decomposition}. Comparing coefficients in
\eqref{eq:K-PIM-expansion} gives $t_{ba}(v)=\mathsf d_{ba}(v^{-1})$ and
hence the canonical formula. Conversely, since $E_{r(b)}L_b\ne0$,
\eqref{eq:K-canonical-decomposition} at $n=r(b)$ recovers every
coefficient of $\Phi([P_b])$.
\end{proof}

\subsection{Homogeneous cellular bases of the rank algebras}

For an $\ell$-multipartition $\lambda$ of $r$ let $S^\lambda$ be the
graded left cell module of $H_r$ in
Proposition~\ref{prop:branching-input}. Its vector indexed by $T$ has
degree $\deg T$, so
$S^\lambda=\Delta_\lambda^L\langle-\delta_\lambda\rangle$. Define
\begin{equation}\label{eq:K-cell-standardization}
 \mathcal S_n^\lambda
   =E_n\Delta_r(S^\lambda)
   =E_nA^{(r)}E_r\otimes_{H_r}S^\lambda.
\end{equation}
We use $H_r\cong\A_r/J_r$ from Proposition~\ref{prop:pure}. The labels
and shifts below refer to the left modules of
\eqref{eq:K-cell-standardization} with the tableau grading of
Section~\ref{sec:branching}.

\begin{theorem}[Graded cellular bases for cyclotomic BMW algebras]
\label{thm:K-cellular-rank-algebras}
The elements $\psi^\lambda_{\s,\ft}$ of
Definition~\ref{S:def:psi} with $\s,\ft\in\Td_n(\lambda)$
form a homogeneous cellular basis of $K_n$ with anti-involution
$D$. The shapes are the multipartitions
$\lambda\in\Lambda_{\ell,n}$. The left cell modules are
$\mathcal S_n^\lambda$ with the grading in
\eqref{eq:K-cell-standardization}. As cell order one may put $\lambda$ above $\mu$ if
$|\lambda|<|\mu|$, or if $|\lambda|=|\mu|$ and $\lambda$ is larger than
$\mu$ in a fixed total order refining dominance.
In particular
\[
 \dim_\C\mathcal S_n^\lambda
       =d(n,r)\,|\Std(\lambda)|,\qquad r=|\lambda|,
\]
where $d(n,r)$ is given in \eqref{eq:K-half-rank}.
This assertion holds for all three affine reflection cases
and all the parameters of Subsections~\ref{sec:framings} and~\ref{sec:dict}.
\end{theorem}
\begin{proof}
Refine the rank filtration by cell ideals as in
\cite[Theorem~8.19]{BrauerIC}. For $r\le n$ of the same parity as $n$ put
\[
 M=E_nA^{(r)}E_r,\qquad N=E_rA^{(r)}E_n,\qquad
 J_{\leq r}=E_nF_{\leq r}E_n,\quad J_{<r}=E_nF_{<r}E_n .
\]
By Proposition~\ref{prop:K-rank-layer}, $J_{\leq r}/J_{<r}\cong
M\otimes_{H_r}N$ and both factors are graded projective over $H_r$ on
their respective sides. Reflection interchanges them and induces
$\sigma_r$ on $H_r$.

Let $\mathfrak{a}'\subset \mathfrak{a}$ be successive cell ideals of
$H_r$ in the given order, with corresponding shape $\lambda$. Realize
$S^\lambda$ as
$(\Delta_\lambda^R)^{L,\sigma_r}\langle-\delta_\lambda\rangle$. The
isomorphism $v^{\sigma_r}\mapsto G(\ii^\lambda)vg_r$ to the module
defined using $*$ preserves degrees and fixes the row vector. Then
\eqref{eq:sigma-middle} reads
\begin{equation}\label{eq:K-pure-cell-layer}
 \mathfrak{a}/\mathfrak{a}'\cong S^\lambda\otimes_\C(S^\lambda)^{\sigma_r}.
\end{equation}
Here the second factor has the right action given by
$\sigma_r$. The class of $\widehat m_\lambda$ corresponds to
the tensor of the two row vectors.

Since $K_n$ acts on the outer factors and $\sigma_r$ preserves the cell
ideals, the images of $M\otimes_{H_r}\mathfrak{a}\otimes_{H_r}N$ are
homogeneous $D$-stable ideals in the rank layer. Their inverse images in
$J_{\leq r}$ refine the rank filtration. Projectivity of $M,N$ gives the
successive quotients
\[
 M\otimes_{H_r}(\mathfrak{a}/\mathfrak{a}')\otimes_{H_r}N
    \ \cong\ \mathcal S_n^\lambda\otimes_\C
                       (\mathcal S_n^\lambda)^D .
\]
The right isomorphism $s^{\sigma_r}\otimes D(m)\mapsto(m\otimes s)^D$ is
balanced by $D\pi_r=\pi_r\sigma_r$ and inverted by the reverse
assignment. All maps preserve degrees.

By \eqref{eq:row-vectors} and reflection the vectors
\[
 w_\s=[D(C_\s)]\otimes v_\lambda^{\sigma_r},
 \qquad \s\in\Td_n(\lambda),
\]
form a basis of $\mathcal S_n^\lambda$. The row vector of $S^\lambda$ has
degree $\delta_\lambda$, so $\deg w_\s=d_\s+\delta_\lambda$. By
\eqref{eq:psi-cat} the image of $\psi^\lambda_{\s,\ft}$ is $w_\s\otimes
w_\ft^D$. Thus the tableau elements lift the tensor bases and span the
corresponding ideals by induction on the filtration. Reflection exchanges
the two indices by Lemma~\ref{S:lem:closing}. Left multiplication on the
quotient acts only on $w_\s$, with coefficients independent of $\ft$.
This proves graded cellularity and identifies the left cell module with
\eqref{eq:K-cell-standardization}.

The dimension formula follows from ungraded freeness of $M$ of rank
$d(n,r)$ over $H_r$ by Proposition~\ref{prop:K-rank-layer} and $\dim
S^\lambda=|\Std(\lambda)|$. This holds for all residue sequences
independently of the shifts in standard filtrations of the $P_b$.
Together with Theorem~\ref{thm:K-GTB} this proves Theorem~\ref{main:GTB}.
\end{proof}

Write
\[
 D^{\rm H}_{\lambda a}(v)
       =[S^\lambda:L_a^{\rm pure}]_v,
       \qquad r(a)=|\lambda|.
\]
These are the graded decomposition polynomials for cyclotomic Hecke
algebras, with $S^\lambda$ in the tableau grading and $L_a^{\rm pure}$
self-dual. We obtain a graded version of \cite[Proposition
4.3(2)]{GRSTri}.

\begin{corollary}[Cell-module decomposition formula]
\label{cor:K-cell-decomposition}
For $\lambda\in\Lambda_{\ell,n}$ and
$b\in\mathcal B_n^{\rm vis}$,
\begin{equation}\label{eq:K-cell-decomposition}
 [\mathcal S_n^\lambda:S_b^{(n)}]_v
     =\sum_{r(a)=|\lambda|}
           D^{\rm H}_{\lambda a}(v)\,\mathsf d_{ba}(v).
\end{equation}
All sums are finite, and evaluation at $v=1$ gives the
composition multiplicities of these cell modules after
forgetting the grading.
For either choice of $t_*$ the graded multiplicity in \eqref{eq:K-cell-decomposition} is
\[
 \sum_{r(a)=|\lambda|}D^{\rm H}_{\lambda a}(v)t_{ba}(v^{-1}),
\]
where $t_{ba}$ is computed with the corresponding coideal parameters.

Keep the given order of the cyclotomic parameters and number the
strands from the right. With $r=|\lambda|$ and $f=(n-r)/2$, let
$C(f,\lambda)$ be the ordinary cell module in the notation of
Rui and Xu~\cite{RX}, with the basis of
\cite[Theorem~2.14]{RSiBMW} at arbitrary level.
We view right modules as left modules via the usual tangle
anti-involution fixing the crossings and the Jucys--Murphy elements.
In the Grothendieck group of finite-dimensional ungraded left
modules one has
\[
 [\operatorname{For}\mathcal S_n^\lambda]=[C(f,\lambda)]
 \quad\text{in }G_0(K_n),
\]
where $\operatorname{For}$ forgets the grading.
\end{corollary}
\begin{proof}
Since $E_nA^{(r)}E_r$ is projective as a right $H_r$-module,
$E_nA^{(r)}E_r\otimes_{H_r}-$ is exact. It takes a graded composition
series of $S^\lambda$ to a filtration by shifts of $E_n\Delta_r(L_a^{\rm
pure})=\bar\Delta_a^{(n)}$ with shift polynomial $D^{\rm H}_{\lambda
a}(v)$. By \eqref{eq:K-decomposition} each shift $j$ contributes
$v^j\mathsf d_{ba}(v)$. Summing gives the product formula, and forgetting
the grading gives its specialization. Substituting
\eqref{eq:K-canonical-decomposition} yields the expression in terms of
$t_{ba}$.

The Hecke quotient of $K_r$ surjects onto $T_r$ since cup--caps factor
through lower ranks. Both have dimension $\ell^r r!$, so the map is an
isomorphism. By Theorem~\ref{thm:K-comparison}, \eqref{S:eq:gauge} and
Proposition~\ref{prop:K-rank-layer}, the $e_\ii$ of $H_r$ are the joint
primary projections for the Jucys--Murphy elements. Thus
\[
 \dim e_\ii\operatorname{For}S^\lambda
 =\#\{T\in\Std(\lambda):\ii^T=\ii\}
 =\dim e_\ii C(0,\lambda).
\]
The first equality follows from Proposition~\ref{prop:branching-input}
and the second from \cite[Theorem~3.17]{RSiBMW} with no horizontal pairs.
Triangularity suffices for repeated parameters since the projections are
polynomials in the commuting Jucys--Murphy elements.

These dimensions determine the class in $G_0(H_r)$. By
Lemma~\ref{lem:K-pure-normalization}, $[H_re_\ii]$ corresponds to
$F_{i_r}\cdots F_{i_1}\eta_\Lambda$. These vectors span the rank-$r$
projective group over $\mathbb Q(v)$ and, at $v=1$, over $\mathbb Q$
since the divided powers then have only factorial denominators. The
normalized covers become ordinary projective covers by
Lemma~\ref{lem:K-primitives} and the argument of
Proposition~\ref{prop:K-truncation}. The pairing of $[H_re_\ii]$ with
$[V]$ is $\dim e_\ii V$. The projective covers pair with the simple
classes by the identity matrix, so the pairing is nondegenerate. Since
$G_0(H_r)$ is free abelian on the simple classes, the Hecke classes agree
integrally.

For the cell-module identification of \cite[Proposition~4.3(1) and
Remark~6.9]{GRSTri}, consider the basis of \cite[(2.7)--(2.8) and
Theorem~2.14]{RSiBMW}. The elements with $k>f$ pairs at each end factor
through lower ranks and hence form a basis of $I_{<r}=E_nF_{<r}E_n$ by
the dimension count in Proposition~\ref{prop:K-rank-layer}. Let $U_f,C_f$
be $f$ undotted cups and caps to the left of $r$ strands and put
$P_\alpha=X^{\kappa_d}T_{d^{-1}}U_f$ for $\alpha=(d,\kappa_d)$. For the
Murphy basis $m^{\rm Mur}_{ST}$ of $H_r$, the products $P_\alpha m^{\rm
Mur}_{ST}C_f$ are distinct cellular basis elements modulo $I_{<r}$ since
$U_fC_f=E^{f,n}$. Thus the $d(n,r)$ elements $P_\alpha$ are independent
over $H_r$ and form a right basis of $M=E_nA^{(r)}E_r$ by
Proposition~\ref{prop:K-rank-layer}.

Modulo cells strictly above $(f,\lambda)$ these products vanish for
shapes strictly dominating $\lambda$. Thus $g\otimes[x]\mapsto[gxC_f]$
defines a left $K_n$-map on $M\otimes_{H_r}C(0,\lambda)$. It maps the
basis $P_\alpha\otimes[m^{\rm Mur}_{S,t^\lambda}]$ bijectively onto the
column of right index $(t^\lambda,1,0)$ realizing $C(f,\lambda)$, also
for $r=0$. Applying the exact functor $M\otimes_{H_r}-$ to the equality
of Hecke classes proves the claim.
\end{proof}

\Needspace{12\baselineskip}
\begin{worked}[Changing $t_*$ at period three]\label{ex:rank-three}
Let $q_0$ have order three, $s=1$ and $\mathbf u=(1)$. Then
$\Lambda=\Lambda_0$, $\tau 0=0$ and $\tau 1=2$. Put
\[
 a=F_0\eta_\Lambda,\qquad b(i)=F_{\tau i}F_i a\quad(i=1,2),
 \qquad s'_1=b_1=\mathbf1_{\epsilon_+=-1}.
\]
Here $b_1$ is the auxiliary-root multiplicity of
Subsection~\ref{sec:dict}. Since $\iota(1)=q_0^{-1}$ and $\iota(2)=q_0$,
we have $s'_2=1-s'_1$, $\kappa_1=-s'_1$ and $\kappa_2=s'_1$.

The only residue sequences of standard tableaux of size three are $012$
and $021$. Thus only $e_{012}$ and $e_{021}$ survive in $H_3$ by
Proposition~\ref{prop:branching-input}. In both sequences the colours are
distinct and pairwise adjacent, so all dots and nonzero crossings have
positive degree. Hence $H_3^0=\C e_{012}\oplus\C e_{021}$. The
corresponding projectives are indecomposable with one-dimensional heads
in degree zero. By Lemma~\ref{lem:K-pure-normalization},
$H_3e_{0\,i\,\tau i}$ has ordinary canonical label $b(i)$.

The three up--down tableaux for $\mathcal S_3^{(1)}=\bar\Delta_a^{(3)}$
pass through $\varnothing$, $(2)$ and $(1,1)$ at rank two. All row and
insertion degrees vanish. In \eqref{eq:degree-C} the first path has a
degree-zero cap at the fixed vertex. On the other two paths the final cap
has degree $h(i;\kappa-\bar\alpha_0)=1+\varsigma_i-\kappa_i$ since
$a_{10}=a_{20}$. Thus
\[
\begin{array}{c|ccc}
 \text{residue sequence}&000&012&021\\ \hline
 \text{degree}&0&1+s'_1&1+s'_2
\end{array}
\]
The simple quotient $S_a^{(3)}$ is nonzero by
Corollary~\ref{cor:K-visible} and self-dual by
Proposition~\ref{prop:K-truncation}. Hence it is concentrated in degree
zero and supported on $000$. Each remaining component comes from the
corresponding rank-three simple inflated from $H_3$. By
\eqref{eq:K-decomposition},
\[
 \mathsf d_{b(i),a}(v)
 =[\mathcal S_3^{(1)}:S_{b(i)}^{(3)}]_v=v^{1+s'_i}
 \qquad (i=1,2).
\]
In particular the multiplicities are $v^2,v$ for $(-1,1)$
and $v,v^2$ for $(1,-1)$.

For $i=1,2$ we have $E_iF_i a=a$ and $K_{\tau i}^{-1}F_i a=v^{-2}F_i a$.
Hence
\[
 B_{\tau i}^{\rm st}B_i^{\rm st}B_0^{\rm st}\eta_\Lambda
       =b(i)+v^{s'_{\tau i}-2}a .
\]
The left side is $\psi^\imath$-invariant and $s'_{\tau i}-2=-1-s'_i<0$,
so this is $b(i)^\imath$ by Theorem~\ref{thm:K-du}.
\end{worked}

\Needspace{12\baselineskip}
\phantomsection\label{ex:K-rank-four}
\begin{worked}[A rank-four cell module for both values of $t_*$]\label{ex:rank-four}
We compute a full row of \eqref{eq:K-cell-decomposition} for each choice of $t_*$,
independently of Theorem~\ref{main:recognition}, starting with the two
factors for one constituent. Take $\operatorname{ord}(q_0)=8$, $s=q_0$,
$\mathbf u=(q_0,q_0,q_0,q_0)$ and $(\epsilon_+,\epsilon_-)=(1,1)$. Then
$e=4$, $\tau i=-1-i$ and $\Lambda=4\Lambda_0$. The roots of $A_4(u)$ in
\eqref{eq:admissible-K-parameters} are $\pm q_0$. Neither equals
$\iota(3)=q_0^{-1}$, so $s'_3=0$ by \eqref{eq:K-effective-parameters}.
Put
\[
 a=F_0^{(2)}\eta_\Lambda,\qquad
 c=F_0^{(3)}\eta_\Lambda,\qquad b=F_3c .
\]
The first two vectors are canonical on the highest $0$-string. For
$\nu=\operatorname{wt}(c)=\Lambda-3\alpha_0$ we have $\nu_0=-2$,
$\nu_3=3$ and $E_3c=0$. At the top of the $3$-string, $F_3c=\widetilde
f_3 c$ has nonzero crystal reduction since $\nu_3>0$. Integrality and
ordinary bar invariance give $b\in\mathcal B$ by the global basis
characterization. Since $r(b)=4$, Corollary~\ref{cor:K-visible} gives
$E_4L_b\ne0$.

\smallskip
\noindent\emph{The standard multiplicity $d_{ba}(v)$.}
The content $3\alpha_0$ contains no opposite pair.
Lemma~\ref{lem:K-content-support} gives $[P_c]=\mathsf m_c$,
so $p_c=c$. Since $E_0c=(v+v^{-1})a$, Theorem~\ref{thm:K-algebraic-bar}
gives
\[
 \Phi([\mathsf B_3P_c])=B_3^{\rm st}c
     =b+v^{-3}(v+v^{-1})a=b+(v^{-2}+v^{-4})a .
\]
The vector is $\psi^\imath$-invariant since $\psi^\imath$ fixes $p_c$ and
commutes with $B_3^{\rm st}$. The content difference $\alpha_0+\alpha_3$
gives $a\prec b$ and the coefficient of $a$ belongs to
$v^{-1}\Z[v^{-1}]$. By Theorem~\ref{thm:K-du} the vector equals
$b^\imath$. Thus $\mathsf C_b$ is the class of the projective $\mathsf
B_3P_c$, so $p_b=b^\imath$ by
Proposition~\ref{prop:K-canonical-criterion}. Since
$\Phi=\psi\Theta\beta$ and $\beta[P_b]=[P_b]$, the ordinary bar in
$\Phi([P_b])=\psi\Theta([P_b])$ fixes $a$ and inverts $v$. Hence
\eqref{eq:K-PIM-expansion} gives
\[
 d_{ba}(v^{-1})=v^{-2}+v^{-4},\qquad d_{ba}(v)=v^2+v^4 .
\]
In \eqref{eq:K-standard-branching} we have
$\varpi_3(\nu)=\nu_3-\nu_0-s'_3-1=4$. By
Lemma~\ref{lem:K-pure-normalization}, $\mathsf R_0$ contributes
$v^{\nu_0+1}(v+v^{-1})$, giving $v^4v^{-1}(v+v^{-1})=v^2+v^4$.

\smallskip
\noindent\emph{The Hecke decomposition polynomial $D^{\rm H}_{\lambda a}(v)$.}
Let $\lambda=((1),(1),\varnothing,\varnothing)$. Both standard tableaux
have residue sequence $(0,0)$. In component order $1,2$ the degree is
$3+2=5$ and in order $2,1$ it is $2+(2-1)=3$, since the node in component
$2$ is removable below the last node. The two-dimensional module
$S^\lambda$ is simple. On a one-dimensional factor $\widehat\chi_1^2=0$
would imply $\widehat\chi_1=0$, contradicting $\widehat\chi_1\widehat
y_2-\widehat y_1\widehat\chi_1=1$ on the $e_{00}$-component. The weight
space of content $2\alpha_0$ is one-dimensional with canonical basis
element $a$. Shifting by $-4$ takes degrees $3,5$ to $-1,1$, the
self-dual normalization. Hence
\[
 S^\lambda\cong L_a^{\rm pure}\langle4\rangle,\qquad
 \mathcal S_4^\lambda\cong\bar\Delta_a^{(4)}\langle4\rangle .
\]
The first isomorphism gives $D^{\rm H}_{\lambda a}(v)=v^4$ and the second
follows from \eqref{eq:K-cell-standardization}. Shifting the module by
$4$ multiplies the multiplicity polynomial by $v^4$. By
\eqref{eq:K-decomposition} and \eqref{eq:K-cell-decomposition},
\[
 [\bar\Delta_a^{(4)}:S_b^{(4)}]_v=v^2+v^4,\qquad
 [\mathcal S_4^\lambda:S_b^{(4)}]_v
       =v^4(v^2+v^4)=v^6+v^8 .
\]
Both multiplicities specialize to $2$ at $v=1$.

\Needspace{7\baselineskip}
\smallskip
\noindent\emph{A direct calculation on the $e_{0003}$-component.}
We can also compute both multiplicities independently of $\psi^\imath$
and graded reciprocity. Put $u=e_{0003}$ and
$f(v)=[3]_v!=(v+v^{-1})(v^2+1+v^{-2})$. For $H_3$ and $H_4$,
Lemma~\ref{lem:K-pure-normalization} gives
\[
 [H_3e_{000}]=f(v)[Q_c],\qquad [H_4u]=f(v)[Q_b],
\]
by applying $F_0^3$ and $F_3F_0^3$ to $\eta_\Lambda$. Taking graded Hom
into $L_c^{\rm pure}$ and $L_b^{\rm pure}$ gives
$\operatorname{gdim}L_c^{\rm pure}
=\operatorname{gdim}uS_b^{(4)}=f(v^{-1})=f(v)$ since $e_{000}$ acts
identically on $L_c^{\rm pure}$. The same argument gives $uS_d^{(4)}=0$
for all other labels $d$ of rank $r(d)=4$.

Write $0^j$ for $j$ zeros and put $H[0^j]=e_{0^j}H_je_{0^j}$. Since
$D_0=0+1-4=-3$, $\varsigma_0=1$ and $\varsigma_3=0$, \eqref{eq:K-vacuum}
gives $\kappa_3=-\kappa_0=-4$. Each $0$ adds $-a_{30}+a_{00}=3$ by
\eqref{eq:weightshift}. Before the last $3$ the weight is
$\nu^{(4)}(0003)=\kappa-3\bar\alpha_0$, with
$(\kappa-3\bar\alpha_0)_3=-4+3\cdot3=5$. By
Lemma~\ref{lem:K-adjunction-bases}, transferring $B_3$ from target to
source has degree $1+\varsigma_3-5=-4$. For $|\ii|=2$ it identifies maps
$M_\ii\to M_{0003}$ with maps $M_{(\ii,0)}\to M_{000}$. Since $\tau 0=3$,
two zeros cannot pair. Lemma~\ref{lem:matchings} therefore forces
$\ii=00$ for a nonzero map and all matchings on $000$ are through
matchings. A matching from $0^j$ to fewer than $j$ strands would require
a bottom cap joining two zeros. Thus $M_{000}$ and $M_{00}$ have no maps
to smaller ranks and their endomorphism algebras survive unchanged in the
rank quotients. Also $uAE_0=0$ since $0003$ admits no complete pairing,
so $uA^{(2)}E_2=uAE_2$ under the quotient map. Naturality gives
compatibility with postcomposition on the first three strands and
precomposition on the two input strands. Hence
\[
 uA^{(2)}E_2\cong H[0^3]\langle4\rangle
\]
as an $(H[0^3],H_2)$-bimodule. The left action on $uA^{(2)}E_2$ appends
$3$ to an endomorphism of $M_{000}$. Since $e_{00}$ is the full block
idempotent of content $2\alpha_0$ in $H_2$, the right action factors
through $H[0^2]$ and appends $0$. The inverse of the degree-$(-4)$
adjunction map gives the shift $+4$. Tensoring on the right and using
$L_a^{\rm pure}\cong S^\lambda\langle-4\rangle$ gives
\[
 u\mathcal S_4^\lambda\cong(\mathsf I_0 S^\lambda)\langle4\rangle,
 \qquad u\bar\Delta_a^{(4)}\cong\mathsf I_0 S^\lambda .
\]
The addable $0$-nodes of $\lambda$ lie in components $3,4$ with
$d_A(\lambda)=1,0$, respectively. The enlarged shapes have row degrees
$6,5$. For each shape the six tableaux lose two degrees per inversion, so
the $H_3$-cell modules have graded dimensions $v^3f(v),v^2f(v)$.
Cancelling the row shifts in
Proposition~\ref{prop:branching-input}(ii)--(iii) leaves the shifts
$d_A(\lambda)$, giving
\[
 \operatorname{gdim} u\bar\Delta_a^{(4)}
       =v\cdot v^3f(v)+v^2f(v)=(v^2+v^4)f(v).
\]

Suppose $r(d)<4$ and $E_4L_d\ne0$. By adjunction from
$E_{r(d)}L_d=L_d^{\rm pure}$, $L_d$ is a degree-zero quotient of
$\bar\Delta_d$. Since $uAE_0=0$, parity and the right $H[0^2]$ support
above give $uS_d^{(4)}=0$ unless $d=a$. The unique canonical vector of
content $3\alpha_0$ is $c$, so the two $H[0^3]$-composition factors of
$u\bar\Delta_a^{(4)}$ are $L_c^{\rm pure}\langle2\rangle$ and $L_c^{\rm
pure}\langle4\rangle$. After cancelling $f(v)$ the character of any
nonzero graded quotient is a nonempty subsum of $v^2+v^4$, hence is not
invariant under $v\mapsto v^{-1}$. The quotient $uS_a^{(4)}$ is an
$H[0^3]$-module by the same appending map. Its graded dimension is
symmetric since $D(u)=u$ and the simple is self-dual by
Proposition~\ref{prop:K-truncation}. Thus $uS_a^{(4)}=0$. Up to shift,
$S_b^{(4)}$ is therefore the only simple $K_4$-module on which $u$ acts
nontrivially. Applying the exact functor $u(-)$ to a graded composition
series of any finite-dimensional graded $K_4$-module $M$ gives
\[
 \operatorname{gdim}uM=f(v)[M:S_b^{(4)}]_v .
\]
Taking $M=\bar\Delta_a^{(4)}$ and $M=\mathcal S_4^\lambda$
recovers $v^2+v^4$ and $v^6+v^8$, respectively.

In $\Hom_A^\bullet(Ae_{\ii},L_d)\cong e_{\ii}L_d$ each summand
$P_d\langle j\rangle$ contributes $v^{-j}$. Since $f(v^{-1})=f(v)$ and
$000$ has no contribution from smaller ranks, we obtain
\[
 [Ae_{000}]=f(v)[P_c],\qquad [Au]=f(v)[P_b].
\]
By Yoneda, $\mathsf B_3(Ae_{000})\cong Au$. Cancelling
$f(v)$ in the free split
Grothendieck group and using Krull--Schmidt yields
$\mathsf B_3P_c\cong P_b$ without a shift.

\smallskip
\noindent\emph{The other choice of $t_*$.}
Keep $q_0$ and $\mathbf u$ fixed and take $(-1,-1)$. Now
$s'_3=1$. The same calculation with $p_c=c$ gives
\[
 B_3^{\rm st}c=b+v^{-2}(v+v^{-1})a=b+(v^{-1}+v^{-3})a .
\]
Both lower powers are strictly negative. The same uniqueness and
projectivity argument gives $d_{ba}(v)=v+v^3$. With $D^{\rm H}_{\lambda
a}(v)=v^4$ unchanged, \eqref{eq:K-cell-decomposition} gives $[\mathcal
S_4^\lambda:S_b^{(4)}]_v=v^5+v^7$.

\Needspace{10\baselineskip}
\smallskip
\noindent\emph{The remaining constituents.}
Put $b'=F_2F_1a$. We have $s'_1=s'_3=0$ for $(1,1)$
and $s'_1=s'_3=1$ for $(-1,-1)$. The operators $F_1$ on $a$ and $F_2$ on $F_1a$ act at
the tops of strings of lengths two and one, respectively. Hence $F_1a$
and $b'$ are canonical by the argument for $b$. By
Lemma~\ref{lem:K-content-support} the only rank-four contents possible
above $a$ are $3\alpha_0+\alpha_3$ and $2\alpha_0+\alpha_1+\alpha_2$.
Each supports one canonical vector. With $[j]=[j]_v$, the table lists all
residue sequences of these contents giving nonzero vectors. The indices
are listed in the order of application of the lowering operators.
\[
\begin{array}{c|ccc|ccc}
 \ii&0003&0030&0300&0012&0102&0120\\ \hline
 F_{i_4}F_{i_3}F_{i_2}F_{i_1}\eta_\Lambda
 &[2][3]b&[2]^2b&[2]b&[2]b'&b'&b'.
\end{array}
\]
We have $F_j\eta_\Lambda=0$ for $j\ne0$. The quantum Serre relation gives
$[2]F_0F_jF_0\eta_\Lambda=F_jF_0^2\eta_\Lambda$ for $j=1,3$. Applying it
for $j=3$ to $F_0\eta_\Lambda$ gives the entry at $0030$. Together with
commutation of $F_0$ and $F_2$ this gives the table and shows that
all other residue sequences of these contents give zero. The displayed
vectors span the two weight spaces over $\mathbb Q(v)$, proving the
assertion.

There is no opposite pair in $2\alpha_0$, so $[P_a]=\mathsf m_a$.
Set $P=\mathsf B_2\mathsf B_1P_a$. By
Theorem~\ref{thm:K-standard-branching} and the normalization
in Lemma~\ref{lem:K-pure-normalization},
\[
 [P]=\mathsf m_{b'}+v^{1-s'_2}[2]\mathsf m_a
     =\mathsf m_{b'}+v^{s'_1}[2]\mathsf m_a .
\]
Here $E_2a=0$, $E_1F_1a=[2]a$ and the $2$-coordinate of
$\operatorname{wt}(F_1a)$ is one. By \eqref{eq:K-standard-expansion} and
nonnegativity of standard multiplicities, $P$ contains $P_{b'}$ once
without shift, and all other summands are shifts of $P_a$.

Applying $\mathsf B_0$ twice to $AE_0$ gives $[Ae_{00}]=[2][P_a]$. Under
Yoneda, $P_a$ is represented by a retract $Y$ of a shift of $M_{00}$. By
interchange the cup and cap for $(1,2)$ act on $Y$. In region
$\mu=\kappa-2\bar\alpha_0$ their degree is $1+\varsigma_1-\mu_1=s'_1-1$ by
\eqref{eq:weightshift}.

For $s'_1=0$ take the undotted and once-dotted cups and caps, with
dots on the first step. Their respective degrees are $-1,1$.
By the leading term of the normalized bubble series their matrix
of composites on $Y$ is
\[
 \begin{pmatrix}
  0&z_1(\mu)1_Y\\ z_1(\mu)1_Y&\gamma_2
 \end{pmatrix},
\]
where $\gamma_2$ is the two-dot bubble on $Y$. The matrix is invertible
since $z_1(\mu)\ne0$. The cups give a degree-zero map
$Y\langle-1\rangle\oplus Y\langle1\rangle\to B_2B_1Y$, and the caps map
back with the two shifts reversed. Composing the caps with the inverse
matrix gives a retraction. Thus $P_a\langle-1\rangle\oplus
P_a\langle1\rangle$ splits off $P$, exhausting the lower standard terms.

For $s'_1=1$ the undotted cup and cap have degree zero and composite
$z_1(\mu)1_Y$. They split off $P_a$, leaving only $v^2\mathsf m_a$ below
the top. By self-duality of $P$, a summand $P_a\langle2\rangle$ would
force $P_a\langle-2\rangle$, excluded by the standard expansion. Hence
$d_{b'a}(v)$ equals $0$ for $s'_1=0$ and $v^2$ for $s'_1=1$.

\Needspace{10\baselineskip}
Since $S^\lambda\cong L_a^{\rm pure}\langle4\rangle$, the factor $v^4$ in
\eqref{eq:K-cell-decomposition} gives the full row, with entry $[\mathcal
S_4^\lambda:S_x^{(4)}]_v$ in column $x$.
\[
\begin{array}{c|ccc}
 (\epsilon_+,\epsilon_-)&a&b&b'\\ \hline
 (1,1)&v^4&v^6+v^8&0\\
 (-1,-1)&v^4&v^5+v^7&v^6 .
\end{array}
\]
The column for $a$ uses $\mathsf d_{aa}=1$, and all other
multiplicities vanish. At $v=1$, summing the coefficients of $b$ and $b'$
separately in the table of residue sequences gives
$\dim S_b^{(4)}=12$ and $\dim S_{b'}^{(4)}=4$ by
Lemma~\ref{lem:K-pure-normalization}. Since
$\dim\mathcal S_4^\lambda=d(4,2)\cdot2=48$, we obtain
$\dim S_a^{(4)}=24$ and $20$, respectively.
\end{worked}

\subsection{A Cartan factorization}
For labels $a,d$ define
\[
 C^{\rm pure}_{ad}(v)=
 \begin{cases}
 \operatorname{gdim}\Hom_{H_r}^\bullet(Q_a,Q_d)
       &r(a)=r(d)=r,\\
 0&r(a)\ne r(d).
 \end{cases}
\]
Let $C_{bc}(v)=h_{P_b,P_c}(v)$ and let
$\mathsf D(v)=(\mathsf d_{ba}(v))_{b,a}$.

\begin{proposition}[Graded Cartan factorization]
\label{prop:K-Cartan}
Entrywise, with finite sums in every entry,
\begin{equation}\label{eq:K-Cartan}
 C(v)=\mathsf D(v)C^{\rm pure}(v)\mathsf D(v)^{\mathsf T}.
\end{equation}
For $b,c\in\mathcal B_n^{\rm vis}$ the same entry is the graded Hom dimension
between $Q_b^{(n)}$ and $Q_c^{(n)}$. No inversion of $v$ is
made in the transpose in \eqref{eq:K-Cartan}.
\end{proposition}
\begin{proof}
Apply the exact functor $\Hom_A^\bullet(P_b,-)$ to a finite
standard filtration of $P_c$. This gives
\[
 C_{bc}(v)=\sum_d\mathsf d_{cd}(v)\,h_{P_b,\Delta_d}(v).
\]
For $r=r(d)$ take a graded composition series of the finite-dimensional
$H_r$-projective $Q_d$. At rank $r$ the degree-zero covers give
$\Hom_{H_r}^\bullet(Q_a,L_{a'}^{\rm pure})=\delta_{aa'}\C$, hence
$[Q_d:L_a^{\rm pure}]_v=C^{\rm pure}_{ad}(v)$. Exactness of $\Delta_r$
gives a filtration of $\Delta_d$ by shifts of $\bar\Delta_a$. Applying
the same Hom functor and \eqref{eq:K-reciprocity} gives
\[
 h_{P_b,\Delta_d}(v)=
 \sum_{r(a)=r}C^{\rm pure}_{ad}(v)h_{P_b,\bar\Delta_a}(v)
 =\sum_{r(a)=r}\mathsf d_{ba}(v)C^{\rm pure}_{ad}(v).
\]
Substitution gives \eqref{eq:K-Cartan}. Both filtrations occur in the
second argument of Hom, so their shifts add with the same sign. We use a
composition series only at the Hecke stratum. The sums are finite since
both projectives have finite standard filtrations and each $H_r$ has
finitely many simple types. Taking $M=P_c$ in \eqref{eq:K-truncation-Hom}
gives the formula for $K_n$.
\end{proof}

\subsection{An endomorphism criterion for identifying projective classes}

We first bound the degrees in the Cartan matrix of the cyclotomic KLR
algebra $H_r$.

\begin{lemma}[Positivity of the Cartan matrix of $H_r$]\label{lem:K-pure-Cartan}
In the normalizations of Lemma~\ref{lem:K-pure-normalization},
\[
 C^{\rm pure}_{ad}(v)\in\delta_{ad}+v\N[v]
 \quad\text{if }r(a)=r(d).
\]
\end{lemma}
\begin{proof}
Use the graded cellular basis in Proposition~\ref{prop:branching-input},
with its cellular anti-involution $*$. For its cell module
$S^\lambda$ put
\[
 D^{\rm H}_{\lambda a}(v)
       =[S^\lambda:L_a^{\rm pure}]_v.
\]
The simple modules here are normalized to be self-dual
under graded vector-space duality. The graded decomposition theorem
\cite[Theorems~3.9, 3.26 and Corollary~5.15]{BKgraded} gives
\[
 D^{\rm H}_{aa}(v)=1,\qquad
 D^{\rm H}_{\lambda a}(v)\in v\N[v]\quad(\lambda\ne a).
\]
Here the restricted multipartitions index the simple $H_r$-modules. The
Specht module in that theorem has tableau degrees $\deg T$, as does
$S^\lambda$ after removing the shift $\delta_\lambda$ in
Proposition~\ref{prop:branching-input}(ii). The change of convention
\eqref{eq:pure-convention-map} preserves the grading and the
anti-involution.

The cellular filtration gives
\[
 C^{\rm pure}_{ad}(v)
       =\sum_\lambda
           D^{\rm H}_{\lambda a}(v)D^{\rm H}_{\lambda d}(v).
\]
Write $Q_a=H_r p\langle u\rangle$ and $Q_d=H_r q\langle w\rangle$. The
contribution of $S^\lambda\otimes(S^\lambda)^*$ to
$\operatorname{gdim}pH_r q\langle w-u\rangle$ is
\[
  \big(v^{-u}\operatorname{gdim}pS^\lambda\big)
  \big(v^w\operatorname{gdim}q^*S^\lambda\big).
\]
Reflection preserves degrees on the second factor. The two factors are
the graded Hom dimensions into $S^\lambda$ from $Q_a$ and $Q_d^\#\cong
H_r q^*\langle-w\rangle$, respectively. Since $Q_d^\#\cong Q_d$,
exactness and the degree-zero covers identify them with $D^{\rm
H}_{\lambda a}(v)$ and $D^{\rm H}_{\lambda d}(v)$. The inner change of
reflection following \eqref{S:eq:star-gauge} has degree zero. Summing
over the cellular layers gives the formula, with constant term
$\delta_{ad}$ and all other terms of positive degree.
\end{proof}

\begin{proposition}[A diagonal endomorphism test]
\label{prop:K-endomorphism-test}
For a fixed label $b$, each of the three equivalent conditions
in Corollary~\ref{cor:K-ungraded-recognition} is equivalent to
\begin{equation}\label{eq:K-diagonal-positive}
 \operatorname{gdim}\End_A^\bullet(P_b)\in1+v\N[v].
\end{equation}
Thus it suffices, for this one label, to prove
$\End_A^d(P_b)=0$ for $d<0$ and
$\End_A^0(P_b)=\C$. The criterion for $P_b$ involves no maps
to or from other indecomposable projectives. For $r(a)<r(b)$,
if the coefficient of $v^m$ in
$d_{ba}(v)$ is $k>0$, then
\begin{equation}\label{eq:K-square-obstruction}
 [v^{2m}]\bigl(C_{bb}(v)-C^{\rm pure}_{bb}(v)\bigr)
       \geq k^2.
\end{equation}
In particular, \eqref{eq:K-diagonal-positive} fails if some
$\Delta_a\langle m\rangle$ with $r(a)<r(b)$ and $m\le0$ is a section
of $P_b$.
\end{proposition}
\begin{proof}
In row $b$ of $\mathsf D$ the only nonzero entry of rank $r(b)$ is the
diagonal $1$. Hence \eqref{eq:K-Cartan} gives
\[
 C_{bb}(v)=C^{\rm pure}_{bb}(v)
 +\sum_{r<r(b)}\
   \sum_{r(a)=r(d)=r}
       d_{ba}(v)C^{\rm pure}_{ad}(v)d_{bd}(v).
\]
All summands have nonnegative coefficients. If every lower $d_{ba}$ lies
in $v\N[v]$, Lemma~\ref{lem:K-pure-Cartan} puts the second term in
$v^2\N[v]$ and gives $C^{\rm pure}_{bb}\in1+v\N[v]$. This proves
\eqref{eq:K-diagonal-positive}.

Conversely, let $[v^m]d_{ba}(v)=k>0$. The summand $d_{ba}(v)^2C^{\rm
pure}_{aa}(v)$ for $d=a$ contributes at least $k^2$ in degree $2m$ since
$C^{\rm pure}_{aa}$ has constant term $1$. Nonnegativity excludes
cancellation, proving \eqref{eq:K-square-obstruction}. For $m<0$ this
contradicts \eqref{eq:K-diagonal-positive}. For $m=0$ the constant term
is at least $1+k^2$. Thus every lower standard shift is strictly
positive. Corollary~\ref{cor:K-ungraded-recognition} gives the remaining
equivalences.
\end{proof}

\subsubsection*{Detecting all copies in a rank layer}
Counting all lower standard sections with a given shift gives the
stronger bound
\begin{equation}\label{eq:K-layer-squares}
 [v^{2m}]C_{bb}(v)\ \ge\
 \delta_{m,0}+\sum_{r(a)<r(b)}\big([v^m]d_{ba}(v)\big)^2
 \qquad(m\in\Z).
\end{equation}
We prove \eqref{eq:K-layer-squares} directly from rank-layer
multiplication and projective self-duality, independently of the Hecke
decomposition polynomials and the IC basis.

Write $P_b=Ap\langle u\rangle$ with $p$ a primitive idempotent in
$(e_\ii A e_\ii)^0$ for some $\ii\in I^{r(b)}$.
By Theorem~\ref{thm:K-PIM-bar},
\[
 \End_A^\bullet(P_b)\cong
 \Hom_A^\bullet(P_b^\#,P_b)\cong D(p)Ap\langle 2u\rangle
\]
as graded vector spaces. The shifts add since the source is
$AD(p)\langle-u\rangle$. Filter the last space by $F_{\le r}$ and put
$W_r=E_rA^{(r)}p\langle u\rangle$. With right action
$x^{\sigma_r}h=(\sigma_r(h)x)^{\sigma_r}$ on the same graded space, the
rank-$r$ quotient is
\[
 D(p)(F_{\le r}/F_{<r})p\langle 2u\rangle
 \ \cong\ W_r^{\sigma_r}\otimes_{H_r}W_r
 \ \cong\ \Hom_{H_r}^\bullet(W_r^\#,W_r).
\]
The first isomorphism is induced by $x^{\sigma_r}\otimes y\mapsto D(x)y$
in \eqref{eq:K-layer-multiplication}. Give $W_r^\#$ the action
$(hf)(x)=f(x)\sigma_r(h)$. The map $f\mapsto fg_r$, $(fg_r)(x)=f(x)g_r$,
identifies this dual with the one defined using $*$ since
$\sigma_r(h)g_r=g_rh^*$ and $g_r$ is invertible of degree zero. For the
second isomorphism send $x^{\sigma_r}\otimes y$ to
$f\mapsto\sigma_r(f(x))y$, viewing $f\in W_r^\#$ as a left-linear map
$W_r\to H_r$. The identity $\sigma_r(f(\sigma_r(h)x))=\sigma_r(f(x))h$
gives balancing and the twisted action gives left linearity. Replacing
the two copies of $W_r$ by $U,V$ gives a natural map to
$\Hom_{H_r}^\bullet(U^\#,V)$. It is a degree-zero isomorphism for the
regular module and hence for all finite graded projectives by taking
shifts, sums and summands in each variable.

For $r=r(a)<r(b)$ let $k=[v^m]d_{ba}(v)$. In the decomposition of $W_r$
used in \eqref{eq:K-standard-expansion}, the $k$ copies of $Q_a\langle
m\rangle$ give $k$ copies of $Q_a\langle-m\rangle$ in $W_r^\#$ by
$Q_a^\#\cong Q_a$ in degree zero. Each ordered pair gives a degree-$2m$
map induced by $1_{Q_a}$. These $k^2$ maps occupy distinct matrix
entries, also independent across different $a$. At $r=r(b)$ the single
$Q_b$ contributes one further dimension in degree zero. Adding dimensions
along the finite filtration proves \eqref{eq:K-layer-squares}. The count
uses the actual multiplicities in $W_r$ even when cup factorizations
share a summand.

\subsubsection*{All projective Hom spaces}
Condition \eqref{eq:K-diagonal-positive} for all $b$ is equivalent to
\eqref{eq:K-positive-basic} for all pairs. Under the former, $\mathsf D$
has diagonal $1$ and its only possible nonzero off-diagonal entries are
$d_{ba}(v)\in v\N[v]$ with $r(a)<r(b)$. Lemma~\ref{lem:K-pure-Cartan} and
\eqref{eq:K-Cartan} give $C_{bc}(v)\in\delta_{bc}+v\N[v]$. Conversely,
take $c=b$.

\subsection{The three affine types and their parameters}\label{flag:aim}
In identifying the projective Grothendieck group with the integral form
of $V(\Lambda)$ we retain the boundary correction $\sigma$ of
\eqref{eq:K-vacuum}. Let $U$ be the quantum group of type $A_{e-1}^{(1)}$
with datum \eqref{eq:rootdatum}. The Satake diagram has no black
vertices. The table uses the original spectral indices and the notation
of \cite[Figures 1--4]{FLLLW} for the involutions.
\begin{equation}\label{flag:eq:K-three-table}
\begin{array}{cccccc}
\toprule
 e&s&\tau(a)&\text{fixed vertices}&\text{exchanged edges}&
 \text{diagram}\\ \midrule
 2r+1&1&-a&0&\{r,r+1\}&\imath\jmath\\
 2r+1&q_0&-1-a&r&\{2r,0\}&\jmath\imath\\
 2r&1&-a&0,r&\varnothing&\imath\imath\\
 2r&q_0&-1-a&\varnothing&\{2r-1,0\},\{r-1,r\}&\jmath\jmath\\
\bottomrule
\end{array}
\end{equation}
Translation $i=a-r$ conjugates the involution in the second row to that
in the first. Transporting all labels and parameters gives the spectral
map
\[
       q_0\xi^{i+r}=q_0^e\xi^i .
\]
For $q_0^e=-1$ the spectral orbits are distinct. Translation identifies
the reflected diagrams, with multiplicities and auxiliary-root indicators
computed using the transported spectral map. This gives the three cases
in Proposition~\ref{prop:types}. In type $\imath\imath$ the two parities
are $m_0\bmod 2$ and $m_r\bmod 2$. In type $\jmath\jmath$ the selected
ends have values $q_0^{\epsilon_+}$ and $-q_0^{\epsilon_-}$, one on each
exchanged edge. At odd period we use the auxiliary root on the chosen
orbit.

With quantum parameter $v$, the diagram exponents $\varsigma_i$ and
boundary weight give the following embedding parameters in the weight
convention of Theorem~\ref{thm:K-algebraic-bar}.
\begin{equation}\label{flag:eq:K-three-parameters}
\begin{gathered}
 \zeta=[\Lambda]=\kappa-[\sigma]\in X^\imath,\qquad
 B_i=B_i^{\rm st}=F_i+\xi_i E_{\tau i}K_i^{-1},\\
 \xi_i=v^{s'_i}=
 \begin{cases}
   v^{-1}&\tau i=i,\\
   1&a_{i,\tau i}=0,\\
   v^{b_i}&a_{i,\tau i}=-1,
 \end{cases}
 \qquad b_i=\mathbf1_{\iota(i)=q_0^{\epsilon_+}}
            +\mathbf1_{\iota(i)=-q_0^{\epsilon_-}}.
\end{gathered}
\end{equation}
Here $\zeta$ is a weight, the $\xi_i$ are units in $\Z[v,v^{-1}]$ and
$\xi=q_0^2$ is the Hecke parameter. The additional coefficient of
$K_i^{-1}$ in the Bao--Wang embedding is zero at every vertex. At a fixed
vertex $\xi_i^2=v^{-2}$. For a nonfixed pair,
\eqref{eq:auxiliary-boundary-count} gives product $v$ on an exchanged
edge and both parameters equal to one on a nonadjacent pair. Hence
\[
 \xi_{\tau i}=v^{-a_{i,\tau i}}\overline{\xi_i}.
\]
For the empty black subdiagram the longest parabolic element is $1$ and
$\rho_\bullet=0$, so this is \cite[(3.7)]{BWcanonical}. On nonadjacent
exchanged pairs $\xi_i=\xi_{\tau i}=1$, as required by
\cite[(3.6)]{BWcanonical}. The units and zero additive parameters satisfy
\cite[(3.3)--(3.5)]{BWcanonical}, and \cite[(3.11)]{BWcanonical} follows
from emptiness of the black subdiagram. We keep the full folded weight
with $\bar D$-coordinate zero.

\subsection{Endomorphisms of $1$-morphisms with source $\kappa$}
Let $\uu$ be the diagram $2$-category of \cite[Definition~3.5]{BWW} with
the data of Section~\ref{sec:data}. For $1$-morphisms with source
$\kappa$, before imposing the cyclotomic ideal put
\[
 R=\EE_{\uu}^\bullet(\one_\kappa)=R^\imath .
\]
By \cite[Theorem~5.10]{BWW} the graded morphism space between parallel
composites of generators is free over $R$. It is bounded below and finite
dimensional in each degree since there are finitely many undotted
matchings, dots have degree two and only finitely many bubble generators
occur in each positive degree. The source action commutes with vertical
composition. For each graded indecomposable summand $X$ of $B_{i_n}\cdots
B_{i_1}1_\kappa$ we shall prove
\begin{equation}\label{flag:criterion}
              \EE_{\uu}^{<0}(X)=0,\qquad \EE_{\uu}^0(X)=\C.
\end{equation}

\begin{lemma}[Passage to the cyclotomic quotient]\label{flag:project}
Equation~\eqref{flag:criterion} for all such $X$ implies
Theorem~\ref{main:recognition}.
\end{lemma}
\begin{proof}
Since $E_n=\sum_{\ii\in I^n}e_\ii$, graded Krull--Schmidt realizes $P_b$
up to shift as a summand of some $Ae_\ii$. Decompose $B_{i_n}\cdots
B_{i_1}1_\kappa$ by degree-zero primitive idempotents in the principal
$2$-representation. The quotient functor to $\Q$ is onto in every
morphism degree, also between summands defined by $p,q$, since a lift $f$
can be replaced by $qfp$. By \eqref{flag:criterion} each nonzero image
has degree-zero endomorphism algebra a nonzero quotient of $\C$ and no
negative-degree endomorphisms. Thus it is indecomposable. By
Krull--Schmidt one of these images represents $P_b$ up to shift. Passing
to the opposite algebra preserves both endomorphism conditions.

We obtain \eqref{eq:K-diagonal-positive} for all $b$. By
Proposition~\ref{prop:K-endomorphism-test} all lower standard shifts are
strictly positive. A shift $m\le0$ would contribute in degree $2m$ by
\eqref{eq:K-square-obstruction}. The transpose in the Cartan formula
preserves degrees, so this implication uses only nonnegativity of $C^{\rm
pure}(v)$ and the degree-zero identity of each $Q_a$, including $Q_b$.
Strict positivity gives the uniqueness condition in
Theorem~\ref{thm:K-du}. Self-duality and
Proposition~\ref{prop:K-canonical-criterion} give $[P_b]=\mathsf C_b$.
Hence \eqref{eq:K-PIM-expansion} gives $p_b=b^\imath$ and
$t_{ba}(v)=\mathsf d_{ba}(v^{-1})$ for all $a,b$. Substitution in
\eqref{eq:K-decomposition} and \eqref{eq:K-cell-decomposition} proves
both decomposition formulas. For $b\in\mathcal B_n^{\rm vis}$ the
equivalence of Proposition~\ref{prop:K-truncation} gives
$\upsilon_n([E_nP_b])=[P_b]$, proving the assertion at rank $n$.
\end{proof}

In Section~\ref{flag:full} we descend a complete family of idempotents to
the cyclotomic quotient and then prove \eqref{flag:criterion} for
prescribed summands before quotienting. Both arguments use
Corollary~\ref{flag:fibre}.

\section{Singular Soergel bimodules and the diagram relations}
\label{sec:singular-model}
Fix $q_0$, $\Lambda$ and $\kappa$. For a finite list of composites of
generating $1$-morphisms and a degree bound, we choose sufficiently large
blocks and associate a singular Soergel bimodule to each composite. In
the given degree range Lemma~\ref{flag:sep} reduces the diagram relations
to matrix entries on specified paths.

For a fixed source $\lambda$ write $U=(i_1,\ldots,i_l)$ for the
$1$-morphism $B_{i_l}\cdots B_{i_1}1_\lambda$ in $\uu$ and $\cT_U$ for
its bimodule. Two $1$-morphisms are parallel if they have the same source
and target. In this section and the next, $I,J$ in subscripts of
invariant rings refer to parabolics, $A$ is the ambient polynomial ring
and colours range over $\Z/e\Z$.

\subsection{Boundary data and block sizes}\label{flag:data}
In Sections~\ref{sec:singular-model} and~\ref{flag:full} put
$s_i=\varsigma_i$. Read residue sequences in order of action, starting on
the right. We call the block positions \emph{slots} and index them by
$\Z/e\Z$. Residue $i$ labels the directed edge from slot $i$ to slot
$i+1$. The involutions on edges and slots are $\tau$ and $\theta$,
respectively. Write
\[
 \tau i=d-i,\qquad \theta k=d+1-k,\qquad
 s_i=\begin{cases}
 -1&i=\tau i,\\
 1&\tau i=i-1,\\
 0&\text{otherwise}.
 \end{cases}
\]
Here $d$ specifies the reflection. Once this is fixed we also use $d$ for
a degree bound. The \emph{walls} are the midpoints of edges fixed by
$\tau$ and the slots fixed by $\theta$ on the reflection axis. Call the
slots fixed by $\theta$ \emph{signed} and the others \emph{ordinary}.
Take $d=-1$ for two signed slots and $d=0$ otherwise. At odd period
translate the second labelling of \eqref{flag:eq:K-three-table} to $d=0$,
transporting the orientation and parameters.

\begin{center}
\begin{tikzpicture}[x=1.03cm,y=.8cm,ink,thick]
\foreach \y/\labA in {2/{\imath\jmath},1/{\imath\imath},0/{\jmath\jmath}}{
\node at (-1.05,\y) {$\labA$};
\draw[ink!60,dashed] (0,\y-.32)--(0,\y+.32);
\draw[ink!60,dashed] (6,\y-.32)--(6,\y+.32);
\draw[->] (0,\y)--(2.25,\y);
\draw[->] (3.75,\y)--(6,\y);
\node at (3,\y) {$\cdots$};}
\foreach \y in {1,2}{
\foreach \x in {.65,1.75}{\filldraw[fill=white] (\x,\y) circle (2.4pt);}
\draw[->] (.53,\y) .. controls (-.38,\y+.69) and (-.38,\y-.69) .. (.53,\y-.06);}
\foreach \y in {0,2}{
\filldraw[fill=white] (4.55,\y)circle(2.4pt);
\fill (6,\y) rectangle ++(.08,.08);
\fill (5.9,\y-.12) rectangle ++(.20,.24);}
\foreach \x in {4.25,5.35}{\filldraw[fill=white] (\x,1) circle(2.4pt);}
\draw[->] (5.47,1) .. controls (6.38,1.69) and (6.38,.31) .. (5.47,.94);
\fill (-.1,-.12) rectangle ++(.20,.24);
\filldraw[fill=white] (1.45,0) circle(2.4pt);
\node[anchor=west,black,font=\small] at (6.6,2){one sign change};
\node[anchor=west,black,font=\small] at (6.6,1){two sign changes};
\node[anchor=west,black,font=\small] at (6.6,0){two signed blocks};
\end{tikzpicture}

{\small Ordinary slots are circles. Signed slots are squares.
The drawings show the ends of the interval.}
\end{center}

Choose integer sizes $n_k$ with $n_{\theta k}=n_k$. At a signed slot put
$n_k=2b_k$, where $b_k$ is the number of independent variables in the
block. Choose a parity $\eps_f\in\{0,1\}$ at each fixed edge $f$ and set
$\eps_i=0$ at nonfixed edges. We reserve
$\epsilon_+,\epsilon_-\in\{1,-1\}$ for the signs defining $t_*$. For the current
\emph{diagram} weight $\lambda$ impose
\begin{equation}\label{flag:size}
 \lambda_i=n_i-n_{i+1}+s_i-s_{\tau i}\quad(i\ne\tau i),
 \qquad t_f(\lambda)=n_f+\eps_f\bmod 2.
\end{equation}
A step $j$ changes $n_k$ by
\begin{equation}\label{flag:update}
 -\da_{k,j}+\da_{k,j+1}+\da_{k,\tau j}-\da_{k,\tau j+1}.
\end{equation}
This gives the weight change $-\bar\alpha_j$ in \eqref{eq:weightshift},
including each fixed parity. Writing $\Delta_j n_k$ for
\eqref{flag:update}, we have
\[
 \Delta_j n_i-\Delta_j n_{i+1}=-a_{ij}+a_{\tau i,j},
 \qquad \Delta_j n_f\equiv -a_{fj}\pmod 2\quad(f=\tau f).
\]
The two changes in a fixed slot occur with the same sign, so its
size stays even. A fixed step preserves all sizes.

\begin{lemma}\label{flag:sizelemma}
Let $\kappa$ be the weight \eqref{eq:K-vacuum} for either choice of $t_*$
in any of the three cases of \eqref{flag:eq:K-three-table}. There are
integers $n_k^0$ and parameters $\eps_f\in\{0,1\}$ such that, for every
sufficiently large even $N$, the numbers $n_k=N+n_k^0$ are positive,
satisfy $n_{\theta k}=n_k$ and \eqref{flag:size} with $\lambda=\kappa$,
and are even at every signed slot.
\end{lemma}
\begin{proof}
On the interval of slot orbits the nonfixed edges prescribe successive
differences. If there is one fixed slot set its size to $N$. If there is
none start at any slot with size $N$. The parity condition in
\eqref{flag:size} then determines $\eps_f$ separately at each fixed edge
$f$. For the second odd-period labelling in
\eqref{flag:eq:K-three-table}, $a\mapsto a-r$ sends the fixed vertex $r$
to $0$ and $\{2r,0\}$ to $\{r,r+1\}$. This preserves $\tau i=i-1$ and
hence the size equations. Compute the indicators $b_i$ in
\eqref{flag:eq:K-three-parameters} with the transported spectral map.

For two fixed slots take $e=2r$ with slots $0,\ldots,r$. Since
$\sum_{i=0}^{r-1}(s_i-s_{\tau i})=0$, the two endpoint sizes have the
same parity precisely when $\sum_{i=0}^{r-1}\kappa_i$ is even. Denote the
indicator $b_i$ of \eqref{flag:eq:K-three-parameters} by $b_i^{\rm K}$ to
distinguish it from a signed block size. By \eqref{eq:K-vacuum},
\[
 \kappa_i=m_i-m_{\tau i}+s_i-b_i^{\rm K}\qquad(0\le i<r).
\]
Here $\iota(i)=q_0^{2i+1}$ and $q_0^e=-1$. Of the four endpoints $\pm
q_0^{\pm1}$ only $q_0$ and $-q_0^{-1}$ occur in this range, at $0$ and
$r-1$. Thus
\[
 \sum_{i=0}^{r-1} b_i^{\rm K}
   =\one_{\epsilon_+=1}+\one_{\epsilon_-=-1}
   \equiv 1+\ell\pmod2,
\]
since $\epsilon_+\epsilon_-=(-1)^\ell$. The interval contains one member
of each reflected pair, so $\sum_{i=0}^{r-1}(m_i-m_{\tau
i})\equiv\ell\pmod2$. Only $s_0=1$ is nonzero in this range. Hence
$\sum_{i=0}^{r-1}\kappa_i$ is even for either choice of $t_*$, and $n_0=N$ gives
even $n_r$. In every case the differences are fixed. Increasing $N$ by
two adds two to each $n_k$ and preserves all $\eps_f$.
\end{proof}

\subsection{The affine reflection group and its parabolics}\label{flag:moves}
The sign change at a fixed edge is motivated by the nil-Brauer
construction of \cite{BBE}. An affine reflection group treats both walls
simultaneously. At a fixed edge $f$ the generators depend on $\eps_f$ in
\eqref{flag:size}.

The \emph{auxiliary rank} $D$ counts independent coordinates, $n_k$ for
one representative of each ordinary slot orbit and $b_k$ at each signed
slot. Thus $2D=\sum_k n_k$ is invariant under \eqref{flag:update}. Take
the polynomial ring
\[
      A=\C[\hbar,x_1,\ldots,x_D,h]
\]
with all generators of degree two. The adjacent permutations and the end
reflections $x_1\mapsto-x_1$ and $x_D\mapsto 2\hbar-x_D$ fix $\hbar$ and
preserve $\sum x_p^2+\hbar h$. The right reflection sends $h\mapsto
h+4x_D-4\hbar$ and the other generators fix $h$. The walls are $0,\hbar$.
At an end corresponding to a fixed edge $f$ with $\eps_f=0$, let $s$ be
the end reflection and $t$ the adjacent transposition. Replace $s$ by
$sts$ in the Coxeter generating set and retain $t$. Then $s$ acts as a
length-zero diagram automorphism interchanging $t$ and $sts$. At all
other ends the generators are unchanged.

With zero, one or two fork ends we obtain types $\widetilde
C_D,\widetilde B_D, \widetilde D_D$, respectively. On the slice $\hbar=1$
the ordered chamber has end inequalities $x_1\ge0$, $x_D\le1$, replaced
at forks by $x_1+x_2\ge0$, $x_{D-1}+x_D\le2$, respectively. Reflection in
an omitted wall exchanges the two end facets. To verify reflection
faithfulness, write the action on $x$ as $wx+\hbar b$ with $w$ a signed
permutation. For $w=1$, $b=0$ gives the identity. If $b\ne0$ and $w=1$,
the difference from the identity has rank two because of the extra
coordinate $h$. Thus rank one forces $w\ne1$. The rows for the
$x$-coordinates give $(w-1\mid b)$, so $\operatorname{rank}(1-w)=1$ and
$b\in\operatorname{im}(1-w)$. Orthogonality forces $w$ to act by $-1$ on
this image.

The element is therefore an affine hyperplane reflection. Its hyperplane
cannot meet an alcove interior, so it is a chamber wall up to conjugacy.
This gives a reflection faithful action. The simple reflecting forms are
the $D-1$ successive differences and one inward form at each end, with
the indicated fork replacements. Modulo the differences put
$x_1=\cdots=x_D=x$. The remaining forms are positive multiples of $x$ and
$\hbar-x$, so all simple forms are independent. The nondegenerate
invariant quadratic form gives independence of the coroots. Normalize the
inward forms to squared length two for the dual form. The differences and
end facets give off-diagonal Gram entries $-2\cos(\pi/m_{st})$. The Gram
matrix has rank $D$ on $D+1$ forms, so dimension $D+2$ is minimal for
independent roots and coroots. This is the realization of \cite[Section
3.1]{EW}. We may take all ranks sufficiently large.

A \emph{state} is the tuple $n=(n_k)_k$ of slot sizes in a region, with
$n_k=2b_k$ for a signed block of $b_k$ variables. Let $W_I$ be the
standard finite parabolic generated by the simple reflections in $I$,
permuting variables in each ordinary block and acting by signed
permutations about the corresponding wall in each signed block. Put
$S_I=A^{W_I}$. We use singular Soergel bimodules with the omitted end
reflections as twists. Their product in a composite is its \emph{total
twist}. The two end twists, when present, commute and have order two. A
twist $\omega$ induces $S_I\cong S_{\omega I}$ and transports parabolic
inclusions to their conjugates. Moving the twists past translations in
this way places them at the outgoing boundary and preserves the starting
scalar action. Removing a common exterior twist preserves the
endomorphism algebra. Write $\HH_{\rm sing}^\bullet$ for all graded
bimodule maps between objects of the same total twist. Parallel
$1$-morphisms have the same final sizes, determined by the differences in
\eqref{flag:size} and the fixed total $D$. Each matched pair of fixed
edges uses its twist twice, so the diagrams below preserve total twist.

\subsection{Edges and shifts}
A transfer between distinct blocks separates one variable from the source
and joins it to the target. The unshifted bimodule is the invariant ring
of the common refinement with the two natural actions. The singleton is
ordinary. At a signed block either sign relative to the wall is allowed,
and departure or arrival replaces $b$ by $b-1$ or $b+1$, respectively.
Order the blocks along the interval with the singleton at the separating
boundary. The refined parabolic omits the two simple reflections bounding
the singleton and retains the wall for the remaining signed block at a
signed end. Its simple reflections belong to both endpoint parabolics.
Thus the transfer is translation out of one parabolic and into the next.

The refined ring is generated over the starting invariants by the
selected coordinate. Take $h_I$ to be the average of $h$ over the
starting parabolic, a common coordinate for the two rings. Removing the
chosen root from the elementary symmetric series recovers the remaining
invariants. At a signed source use the squares of the centred variables
and remove the selected square. The monic orbit polynomial is the product
of $u-y$ over all choices $y$, with degree equal to the index of the
refined stabilizer. A relation of smaller degree would vanish on this
entire orbit of distinct roots. Thus the orbit polynomial is minimal and
the powers below its degree form a module basis.

At a fixed edge use coordinates relative to its wall, oriented with
entering coordinate $x$. Let $Z$ be their multiset and put
$P(u)=\prod_{z\in Z}(u-z)$, $n=|Z|$. For $\eps=0$ split off one
coordinate, change its sign by the twist and merge it back. This is
translation to the refined parabolic, the diagram automorphism and
translation back. The omitted reflection normalizes the refined parabolic
since the end coordinate is a singleton. The underlying right module is
$S_I[x]/(P(x))$ and the outgoing multiset replaces $x$ by $-x$.

\begin{lemma}[The fixed edge with $\eps=1$]\label{flag:ghost}
For $\eps=1$ the module
\[
                S_I[x]/\big(xP(x)\big)
\]
with the same replacement rule, including a stationary choice
$x=0$, is, up to a grading shift, a direct summand of the
singular Soergel bimodule obtained by the translations described below.
\end{lemma}
\begin{proof}
Split off one coordinate $a$, translate to invariants for its
sign change and back, and merge the outgoing coordinate $b$.
Before shifts the ring is
\[
         S_I[a,b]/(P(a),b^2-a^2).
\]
Set $x=(a-b)/2$. Then $x(x-a)=0$ and $xP(x)=0$. The monic relations give
the basis $a^j,ba^j$ for $0\le j<n$. We claim that $1,x,\ldots,x^n$
together with $(a+b)a^j$ for $0\le j\le n-2$ give another basis. Since
$2x^{j+1}=(a-b)a^j$, addition and subtraction recover $a^{j+1}$ and
$ba^j$ for $0\le j\le n-2$. Now $P(a)=0$ determines $a^n$ and
$2x^n=a^n-ba^{n-1}$ gives the last vector. Thus these $2n$ generators
form a basis. On the complementary summand generated by the $(a+b)a^j$,
endpoint polynomials act with $b=a$. On the first summand the change in
the $k$th power sum is $b^k-a^k=(-x)^k-x^k$. The action on $h$ follows
from invariance of the quadratic form. Equivalently, for a wall at
$\hbar$ average $h$ over the larger signed group of the whole end block,
including the singleton, and the parabolics of all other blocks. This
common linear lift differs from $h$ by a linear combination of the other
variables and is fixed by the intermediate sign change. The sign step
then identifies $a^2$ and $b^2$. Both summands are therefore bimodules
and the first retains exactly one stationary choice.
\end{proof}

\subsection{Unfolded coordinates}
Lift the slots to the integer line with walls at the ends of a
fundamental interval. Extend the coordinates by reflection about $0$ and
$\hbar$, so a full period translates by $2\hbar$. Give each directed edge
an origin, reflecting origins with the edges. Use the wall origin for a
fixed edge or an edge incident with a signed slot. Subtracting the edge
origin from the entering coordinate gives the dot $x$, with dot $-x$ on
the reverse move. A coordinate transferred along neighbouring edges is
unchanged before subtraction, so the two dots differ by the difference of
origins. These local origins work also for $e=3$.

For $0\le i<e$ take edge origins $\mu_i$ given by
$(0,\hbar,\ldots,\hbar)$ for $d=0$ and $(0,\hbar,\ldots,\hbar,2\hbar)$
for $d=-1$. Extend by $\mu_{i+e}=\mu_i+2\hbar$ and put
$l_i=\mu_i-\mu_{i+1}$. Use the origin of the outgoing edge at each slot.
A step $i$ with dot $x$ makes the two replacements
\[
      (i,x)\ \to\ (i+1,x+l_i),\qquad
      (\tau i+1,-x+l_{\tau i})\ \to\ (\tau i,-x).
\]
Each entry records a slot and the coordinate removed or inserted there.
At a fixed slot both signs belong to one variable. The transferred root
contributes $u-x-l_i$ in the chart of $i+1$. Reversing the transfer gives
dot $-x$ on the same index and undoes both changes. Two steps on distinct
indices give the same coordinates $x_p$ in either order, hence the same
$h$ by invariance of the quadratic form.

Unless stated otherwise, we now specialize at $\hbar=0$.
Let $Z_k$ be the multiset of coordinates at slot $k$. Then
$Z_{\theta k}=-Z_k$, and both signs of each coordinate occur at
a signed slot. Set
\[
 \widetilde P_k(u)=\prod_{z\in Z_k}(u-z),\quad
 P_i(u)=u^{\eps_i}\widetilde P_i(u),\quad
 a_i=\deg P_i,\quad L_i=a_i-1.
\]
For nonzero $\hbar$ use the chosen edge chart. Shift each step $i$ by
$-L_i$, the degree of its constant section. After step $j$ with dot $y$
write $n^j$ for the new sizes and $P_i^j$ for the new polynomial at $i$.
The sizes depend only on $n,j$ and the polynomial may also depend on $y$.
Then
\begin{align}
 B_i&=L_{\tau i}(n^i),\qquad B_i-L_i=1+s_i-\lambda_i, \label{flag:legs}\\
 A_{ij}(x,y)&=(x-y)^{e_{ij}},\qquad
       e_{ij}=\da_{i,j+1}-\da_{ij},\notag\\
 \frac{P_i^j(u)}{P_i(u)}
    &=\frac{A_{ij}(u,y)}{A_{i,\tau j}(u,-y)}. \label{flag:rootchange}
\end{align}
The symbol $B_i$ in \eqref{flag:legs} denotes the integer $L_{\tau
i}(n^i)$ and in a $1$-morphism denotes a generator of $\uu$. For
$i\ne\tau i$ the reverse source has size $n_{i+1}+1+[\,\tau
i=i+1\,]=n_{i+1}+1+s_{\tau i}$. Subtracting $n_i$ and using
\eqref{flag:size} gives \eqref{flag:legs}. For $i=\tau i$ both sides of
the difference formula vanish. Thus $B_i-L_i$ is independent of $N$
although $L_i$ grows with $N$. At the last edge use $l_j=\mu_j-\mu_{j+1}$
with $\mu_e=\mu_0+2\hbar$. For a step $j$ with dot $y$ the formula before
specialization is
\begin{equation}\label{flag:affroot}
 \frac{P_i^j(u)}{P_i(u)}
 =\frac{(u-y-l_j)^{[i=j+1]}(u+y)^{[i=\tau j]}}
 {(u-y)^{[i=j]}(u+y-l_{\tau j})^{[i=\theta j]}} .
\end{equation}
Write $[P]$ for the indicator of $P$. Since $\mu_{d-j}=-\mu_j$ on the
integer line, $l_j=l_{\tau j-1}$. If $j+1=\tau j$ in $I$, then
$\theta(j+1)=j+1$. Both edges at this signed slot have the same wall
origin, so $\mu_j=\mu_{j+1}$ and $l_j=0$. This includes $d=-1$, $j=e-1$,
when $\mu_{e-1}=\mu_e=2\hbar$. The denominator removes the selected label
and its reflection, and the numerator inserts them at the two targets.
For a stationary choice $j=\tau j$ and $y=0$, both pairs of factors
cancel. The replacements also act on $h$. If the physical coordinates
change by $x\mapsto wx+\hbar b$ for a signed permutation $w$, then
\[
 h\ \longmapsto\ h-2b\cdot wx-\hbar\, b\cdot b .
\]
Thus changes giving the same final coordinates up to the endpoint
parabolic act identically on its invariants. Before specialization this
follows by preserving the quadratic form and cancelling $\hbar$ in the
polynomial ring.

For $U=(i_1,\ldots,i_l)$ let $I_0=I,I_1,\ldots,I_l=J$ be its successive
parabolics and $n^{(a)}$ the state after $a$ steps, with $n^{(0)}=n$.
Write $\cT_{i_a}(n^{(a-1)})$ for the step bimodule with its twist and
shift $-L_{i_a}(n^{(a-1)})$. Set
\[
 \cT_U=\cT_{i_l}(n^{(l-1)})\otimes_{S_{I_{l-1}}}\cdots
       \otimes_{S_{I_1}}\cT_{i_1}(n^{(0)}),\qquad
 \cT_\varnothing=S_I .
\]
Here $S_I$ acts on the right and $S_J$ on the left. Forgetting shifts
gives a tower of monic extensions with one variable per selected dot,
free over $S_I$. Over the fraction field of $A$ the tower splits into
one-dimensional summands indexed by paths. A path selects at each step a
labelled coordinate with its sign or, when allowed, the stationary root
$x=0$. The left action evaluates at the resulting affine configuration,
including translations. For equal source and target a bimodule map from
$S_I$ vanishes on paths ending outside the initial $W_I$-orbit since
finite-group invariants separate orbits. This vanishing persists on
reduction even when configurations coincide after specialization.

\begin{lemma}[Order of base change]\label{flag:special}
Put $\bar S_I=S_I/(\hbar)$. Let $U,V$ be parallel composites from the state with
parabolic $W_I$ to the state with parabolic $W_J$, with the
same total twist. Reduction modulo $\hbar$ embeds
$\HH_{\rm sing}^\bullet(\cT_U,\cT_V)/(\hbar)$ into the graded space of
$(\bar S_J,\bar S_I)$-bimodule maps
from $\cT_U/\hbar\cT_U$ to $\cT_V/\hbar\cT_V$.
Such maps are determined by their matrix entries on paths
over the fraction field of $A/(\hbar)$.
\end{lemma}
\begin{proof}
A map vanishing on specialization is divisible by $\hbar$ as a
right-linear map by freeness. The quotient is left linear by torsion
freeness. At each state every absolute index occurs once in the
fundamental interval. The roots of each step are distinct signed
indeterminates, possibly with the additional root zero. Opposite signs
remain distinct in characteristic zero. The Chinese remainder theorem at
each monic extension therefore gives the path decomposition after
specialization. The specialized tower is free over the starting invariant
ring, which embeds in the stated field. Thus a map with all matrix
entries zero after scalar extension vanishes. The path argument applies
to all specialized bimodule maps, including those for which no lift is
given.
\end{proof}

\subsection{Separation by distinct return paths}\label{flag:separate}
At $\hbar=0$ choose an orientation for each initial coordinate
$p=1,\ldots,D$ and denote its value by $X_p$. The signed labels $p,-p$
refer to $X_p,-X_p$ and have the same \emph{absolute index} $p$. If $k_p$
is the slot of $X_p$, then $k_{-p}=\theta k_p$. Even in a signed slot
$X_p$ and $-X_p$ are distinct roots. A nonstationary step $i$ selects a
signed label $r$ with $k_r=i$. Its dot is $\operatorname{sgn}(r)X_{|r|}$
and its update is
\begin{equation}\label{flag:position}
          k_r\gets i+1,\qquad k_{-r}\gets\theta(i+1).
\end{equation}
All other labels stay in place. A stationary choice $x=0$ is available
precisely at a fixed edge $f$ with $\eps_f=1$ and leaves all positions
unchanged. Reducing the two affine replacements modulo $\hbar$ gives
exactly these choices in the monic tower, with either sign available at
each departure from a signed slot.

Suppose $U$ ends at its initial state. A path is \emph{closed in the
slots} if each $k_p$ returns to its initial value. Put $\bar
S_I=S_I/(\hbar)$ and $\bar{\cT}_U=\cT_U/\hbar\cT_U$. For any bimodule map
$\bar S_I\to\bar{\cT}_U$, whether or not it lifts, the image $f$ of $1$
satisfies $(a_{\rm out}-a_{\rm in})f=0$ for every initial invariant $a$.
The elementary symmetric functions distinguish the oriented labels in an
ordinary block by algebraic independence of the $X_p$. Those in the
squares distinguish the absolute labels in a signed block. These
functions are reductions of invariants and detect any change of slot.
Thus $f$ vanishes on every path not closed in the slots, independently of
the action on invariants involving $h$.

A \emph{distinct return} is a path closed in the slots with no stationary
step and each used absolute index occurring twice. Each nonstationary
step using $p$ or $-p$ changes $k_p$ by $\pm1$, even at a wall. Since
$e\ge3$, the index needs at least two moves to return. If it returns in
two moves, the directions and dots are opposite and the successive
colours on that index are $i,\tau i$. The second move undoes the first
affine change before specialization, so every distinct return lifts to
general $\hbar$.

\subsubsection*{Independent exchanges}
Let $p,q$ be distinct absolute indices and $\sigma=\pm1$. A \emph{cut}
records the state after an initial segment, possibly empty. Internal cuts
separate consecutive steps. At a cut with $k_p=k_{\sigma q}$ the
involution
\[
        s=(p,\sigma q)(-p,-\sigma q)
\]
preserves the list of current positions. Apply $s$ to the selected labels
on a subsequent interval, keeping colours fixed. By \eqref{flag:position}
the final list is the original one permuted by $s$. Thus at the next cut
with the same slot equality we may choose independently whether to
exchange the labels on the next interval. The last interval may extend to
the end. On a single interval a dot monomial has congruent values modulo
$X_p-\sigma X_q$ with and without the exchange. For $r$ disjoint
intervals the alternating sum over the $2^r$ choices is divisible by
$(X_p-\sigma X_q)^r$. Each monomial is a common coefficient times the
product of its interval monomials, so the sum factors into $r$
differences times that coefficient. This applies also at a signed slot.
The two signs give the relatively prime factors $X_p-X_q$ and $X_p+X_q$.

\begin{lemma}[Separation]\label{flag:sep}
Fix a length $l$, a degree bound $d$ and a constant $B\ge0$
independent of $N$. Suppose that $|n_k-N|\le B$ for every
slot $k$ at the initial state. Let $N$ in Lemma~\ref{flag:sizelemma} be
even and sufficiently large in terms of $l,d,B$. Let $U$ be a sequence of $l$
steps whose final state equals its initial state. A bimodule map
$\bar S_I\to\bar{\cT}_U$ of degree at most $d$ is determined by
the values of the image of $1$ on distinct returns. This applies
in particular to the reduction of a morphism modulo $\hbar$.
If $l$ is odd, every such map is zero.
\end{lemma}
\begin{proof}
Work homogeneously. The image of $1$ is a polynomial in the
selected dots with initial invariant coefficients, of ordinary
polynomial degree at most
\[
      (d+\textstyle\sum_s L_{i_s}(n^{(s-1)}))/2
                         = lN/2+O(1).
\]
Suppose the section vanishes on all distinct returns but is nonzero.
Freeness and the path decomposition in Lemma~\ref{flag:special} give a
path with nonzero value. Choose one using the maximal number $b$ of
distinct absolute indices and let $z$ count its stationary steps. Then
$2b\le l-z$. We count factors in its value as a polynomial in the initial
variables, including $h$.

At each repeated use of an absolute index $p$, consider every available
oriented label whose absolute index $q$ is unused on the path. For
selected $+p$ and available $\sigma q$, mark the cut just before that
step. For selected $-p$ and available $-\sigma q$, use the same
transposition, since $\theta$ gives the equivalent slot equality. Group
cuts by $(p,q,\sigma)$ to count a factor and its negative together.
Exchange independently on successive intervals starting at these cuts.
The first changed interval introduces $q$, while $p$ has already occurred
and all other used indices persist. By maximality every changed path has
zero value. The alternating sum therefore gives divisibility by
$X_p-\sigma X_q$ to the full number of marked cuts. Both signs at a
signed slot contribute distinct factors.

At a wall with stationary steps take any unused variable $y$ of its
ordinary block. At each such step either stay or flip $y$, prescribing
its sign independently after the step and starting with sign $+$ in the
initial orientation. No other step uses this index. All signs are allowed
since a fixed edge interchanges only its two mirror slots. The dot is
$(\sigma_{\rm before}-\sigma_{\rm after})y/2$. Every changed path again
has zero value. In the alternating sum a contributing monomial must
involve every sign variable. Since each dot is linear in the signs with a
factor $y$, this gives $y^s$ for $s$ stationary steps at this wall. The
two fixed edges, when present, have disjoint ordinary blocks since
$e\ge3$. Thus different variables or walls give distinct factors, also
distinct from the two-index factors.

More precisely, take the character $\prod_{j=1}^s\sigma_j$ on the sign
cube with $\sigma_0=1$. A monomial of total sign degree $<s$ has zero
character sum and the unchanged path has coefficient one. Each sign
counted contributes a factor $y$. Since used and unused indices are
disjoint, the factors $X_p-\sigma X_q$ with $p$ used and $q$ unused agree
up to sign only for the same triple $(p,q,\sigma)$.

Only boundedly many indices have moved, so each counted step gives
$N+O(1)$ factors with multiplicity. Unique factorization gives degree at
least
\[
              (l-z-b+z)N+O(1)=(l-b)N+O(1).
\]
For $b<l/2$ this contradicts the upper bound. Otherwise $z=0$ and every
used index occurs twice, contradicting vanishing on distinct returns.
Explicitly, put $C=B+2l+2$. Each counted step has at least $N-C$ unused
oriented choices and $L_{i_s}\le N+C$ throughout. Hence
\[
         (l-b)(N-C) \le \tfrac12\big(d+l(N+C)\big).
\]
For $2b<l$ this is impossible once $N>3lC+\max(d,0)$. This bound suffices
for separation. The comparison below imposes further finite conditions on
$N$.
\end{proof}

\subsection{Normalizations of the elementary maps}\label{flag:action}
Take any orientation reversed by $\tau$ as in \eqref{eq:Q}, with
$r_{ij}=1$ in \cite{BWW}. Put $t_{ii}=1$ and
$Q_{ij}(x,y)=t_{ij}(x-y)^{-a_{ij}}$ for $i\ne j$, where $t_{ij}=1$ off
the edges and $t_{ij}=\pm1$ on them. Thus $t_{\tau i,\tau
j}=(-1)^{a_{ij}}t_{ij}$. We use $z_i(\lambda)=\zeta_i\gamma_i(\lambda)$
from \eqref{eq:gamma} and the diagram parameters $s_i$ of
Subsection~\ref{flag:data}. We suppress the initial state in the notation
for the rings.

Recall $H_{ij}(x,y)=(-1)^{\da_{i,\tau j}}Q_{ij}(x,y)$,
including $H_{ii}=0$. Set $K_{ii}=1$ and for $i\ne j$ put
\[
 K_{ij}=(-1)^{\da_{j,i+1}+\da_{i,\tau j}}t_{ij}.
\]
The signs $K_{ij}$ are symmetric and invariant under simultaneous
reflection. For $i\to i+1$ they equal $(-1)^{\one_{i\sim j}+\da_{i,\tau
j}}$ off the diagonal. For different colours
$K_{ij}A_{ij}(x,y)A_{ji}(y,x)=H_{ij}(x,y)$. We choose nonzero constants
$D_i(n),g_{ij}$ and signs $L_{ij}'$ satisfying
\begin{align}
 D_i(n^j)/D_i(n)&=L_{ij}',\qquad
 \frac{D_i(n)}{D_{\tau i}(n^i)}
    =\chi_i(n):=z_i(\lambda)(-1)^{B_i}2^{-s_{\tau i}}
                        \quad(i\ne\tau i),\label{flag:Dsign}\\
 g_{ii}&=-1,\quad g_{ij}g_{ji}=K_{ij},\quad
             g_{j,\tau i}=g_{ij}L_{ij}'.\label{flag:gsign}
\end{align}
Take $D_i=1$ for $i=\tau i$. The signs on exchanged edges enter the
crossing square.

Put $R_{ij}=K_{ij}K_{\tau i,j}$. This is symmetric and invariant under
$\tau$ in either argument. For nonfixed $i$, \eqref{eq:zshift} gives
\[
 \chi_i(n^j)/\chi_i(n)=R_{ij},
 \qquad \chi_i(n)\chi_{\tau i}(n^i)=1 .
\]
For the first identity, $z_i$ changes by the factor $(-1)^{a_{\tau
i,j}}t_{\tau i,j}/t_{ij}$ and $B_i$ changes by the increment of $n_{i+1}$
in \eqref{flag:update}. The combined sign is $t_{ij}t_{\tau i,j}$ times
$(-1)^{\da_{j,i+1}+\da_{j,\tau i+1}+\da_{i,j}+\da_{\tau i,j}}$. For the
second use $z_i(\lambda)z_{\tau i}(\lambda-\bar\alpha_i)
=(-1)^{s_i+1+\lambda_i}2^{-a_{i,\tau i}}$ and $B_{\tau i}(n^i)=L_i(n)$.

Choose one representative of each nonfixed orbit. Set $L'_{ij}=1$ for
representatives and fixed vertices, and $L'_{\tau i,j}=R_{ij}$ for each
nonfixed representative $i$. For such $i$ put
\[
 D_i(n)=1,\qquad D_{\tau i}(n)=\chi_i(n^{\tau i})^{-1}.
\]
The changes of sizes commute and the steps $i,\tau i$ undo each
other. Thus
\[
 \frac{D_{\tau i}(n^j)}{D_{\tau i}(n)}=R_{ij}^{-1}=R_{ij},
 \qquad D_{\tau i}(n^i)=\chi_i(n)^{-1}.
\]
The second identity for $\chi$ gives $D_{\tau i}(n)=\chi_{\tau i}(n)$,
proving \eqref{flag:Dsign} on both vertices.

For distinct colour orbits extend $g$ from $(i,j)$ by rotation
$\rho(i,j)=(j,\tau i)$ and transposition $\sigma(i,j)=(j,i)$ using
\eqref{flag:gsign}. The multiplier for four rotations is
\[
 L'_{ij}L'_{j,\tau i}L'_{\tau i,\tau j}L'_{\tau j,i}
     =R_{ij}R_{ji}=1 .
\]
A rotation changes the product with the transpose by $L'_{ij}/L'_{\tau
i,j}=R_{ij}=K_{j,\tau i}/K_{ij}$. If either colour is fixed, we may take
$i=\tau i$. Then $\rho(i,j)=(j,i)$, so choose $g_{ij}^2=K_{ij}$, also
when $j=\tau j$. These checks suffice since $\sigma^2=1$,
$\sigma\rho\sigma=\rho^{-1}$ and two distinct nonfixed orbits give eight
distinct ordered pairs. Within one orbit start with $g_{ii}=-1$. The
diagonal values agree since $L'_{ii}=L'_{i,\tau i}$, and $L'_{ii}L'_{\tau
i,\tau i}=K_{i,\tau i}$. This proves consistency. In particular,
\begin{equation}\label{flag:opsign}
       g_{i,\tau i}=-D_i(n)/D_i(n^{\tau i}).
\end{equation}

\subsection{Cups, caps and bubbles}\label{flag:bubbles}
The dot acts by the selected variable. For the steps $i,\tau i$ the cup
and cap are supported on $(x,-x)$ with respective values
\begin{equation}\label{flag:cd}
        c_i(x)=\frac{(P_{\tau i}^{i})'(-x)}{D_{\tau i}(n^i)},
       \qquad d_i(x)=\frac{D_i(n)}{P_i'(x)} .
\end{equation}
In a two-step return the second choice reverses the first on the same
index or both choices are stationary. The cap sums over these paths. It
is regular since $\sum_{P_i(x)=0} f(x,-x)/P_i'(x)$ is the coefficient of
$u^{a_i-1}$ in the remainder of $f(u,-u)$ modulo $P_i(u)$. For the cup
work before specialization in the first-step ring $T_i=S_I[x]/(P_i(x))$
of the chosen edge chart. Every generic choice $x$ admits the reverse
$-x$, including the stationary choice when available. Hence $P_{\tau
i}^{i}(-x)=0$ over a splitting field of the generic fibre and already in
$T_i$ by freeness over $S_I$. Dividing by the monic $y+x$ in $T_i[y]$
before imposing the second-step relation gives the cup representative
\[
 \frac{1}{D_{\tau i}(n^i)}\frac{P_{\tau i}^{i}(y)}{y+x}.
\]
At $y=-x$ this gives the derivative in \eqref{flag:cd}. Both maps lift at
nonzero $\hbar$ since the reverse uses the reflected origin. On each
return the endpoint actions coincide, including on $h$. Thus both maps
are bimodule maps on the generic fibre and hence on the free modules.
Before shifting, the cup has degree $2B_i$ and the cap lowers degree by
$2L_i$ by coefficient extraction. The shift $-L_i-B_i$ gives both maps
degree $B_i-L_i$. Cancelling $(P_{\tau i}^i)'(-x)$ and $D_{\tau i}(n^i)$
gives $c_i(x;n)d_{\tau i}(-x;n^i)=1$. Reversing the move gives the other
zigzag.

Put
\[
 N_i(u)=u^{s_{\tau i}}\frac{\widetilde P_{i+1}(u)}{\widetilde P_i(u)},\qquad
 F_i(u)=z_i(\lambda)N_i(u).
\]
The auxiliary series $P_i(u;\lambda)$ of Subsection~\ref{C:sec:quotient}
is $[F_i]_{\ge0}$ for $i\ne\tau i$ and $-1/(2u)$ for $i=\tau i$. Here
$P_i(u)$ denotes the polynomial defined before \eqref{flag:legs}. The
actual bubbles have generating series
\begin{equation}\label{flag:res}
              \sum_{P_i(x)=0}\frac{c_i(x)d_i(x)}{u-x}.
\end{equation}
For nonfixed $i$ the reverse derivative in \eqref{flag:cd} is
$(-1)^{B_i}2^{s_{\tau i}}x^{s_{\tau i}}\widetilde P_{i+1}(x)$, including
the other sign of the inserted root at a signed target. Apply
\eqref{flag:Dsign} and partial fractions. At a fixed edge the sum in
\eqref{flag:res} equals
\[
       \frac1{2u}\left(1-(-1)^{n_i+\eps_i}
                 \prod_{z\in Z_i}\frac{u+z}{u-z}\right).
\]
For $x\ne0$ the new polynomial $P_i(u)(u+x)/(u-x)$ has derivative
$P_i(-x)/(-2x)$ at $-x$. Dividing by $P_i'(x)$ gives the residue of the
displayed expression at $x$. The residue at zero is
$(1-(-1)^{\eps_i})/2=\eps_i$. For the stationary path, when present, the
derivatives cancel in $c_i(0)d_i(0)=1$. Both functions vanish at infinity
and have no other poles, proving the formula.

The leading exponent of $N_i$ is $s_{\tau i}+n_{i+1}-n_i
=s_i-\lambda_i$. Since
$\widetilde P_{\theta k}(-u)=(-1)^{n_k}\widetilde P_k(u)$, we have
\[
 N_{\tau i}(u)N_i(-u)
 =(-1)^{s_{\tau i}+n_i-n_{i+1}}u^{s_i+s_{\tau i}}
 =(-1)^{s_i-\lambda_i}u^{-a_{i,\tau i}}.
\]
After step $j$, dividing \eqref{flag:rootchange} for $i+1$ by the formula
for $i$ gives the multiplier $(u-y)^{a_{ij}}(u+y)^{-a_{\tau i,j}}$ for
$N_i$, with Cartan entries $a_{ij}$. Together with \eqref{eq:zshift} this
gives the bubble identities and slides of \cite[(3.30)--(3.32)]{BWW}. At
each starting state send the independent coefficients of
Subsection~\ref{C:sec:quotient} to those of $N_i$. The product identity
determines the others, including the even coefficients at a fixed vertex.
At the vacuum $\lambda=\kappa$ the resulting graded bubble map is
\[
 \phi:R\longrightarrow\bar S_I,\qquad
 \phi(n_{i,r})=[u^{s_i-\kappa_i-r}]N_i(u)\quad(r\ge1).
\]
The leading normalized coefficient is one and the coefficient $r$ steps
below it has degree $2r$. Thus the two augmentations to $\C$ agree. In
each intermediate region lift a fake bubble coefficient to any
homogeneous preimage in the corresponding invariant ring. Two lifts
differ by a multiple of $\hbar$. This remains true after horizontal
composition since the two actions of $\hbar$ agree on every step.

\subsection{Crossings without a pole at zero}\label{flag:cross}
Write an input section as $f(x,y)$ with initial invariant
coefficients. The output section of $\Psi_{ij}$ on $j,i$ has
variables $z,w$. For $j=\tau i$ put
\[
       G_f(u)=f(u,-u),\qquad
       T_f(u)=[G_f(u)/P_i(u)]_{\ge0},
\]
by polynomial division and set $T_f=0$ otherwise. On polynomial lifts
define
\begin{align}
 i\ne j:\quad
 (\Psi_{ij}f)(z,w)
   &=g_{ij}A_{ij}(w,z)
               \big(f(w,z)-P_i(w)T_f(w)\big), \label{flag:neq}\\
 i=j:\quad
 (\Psi_{ii}f)(z,w)
   &=\frac{f(z,w)-f(w,z)}{w-z}
       +\frac{P_i(w)-P_i(z)}{w-z}T_f(w).
                                                   \label{flag:eq}
\end{align}
Both quotients in \eqref{flag:eq} are polynomials. Compute $T_f$ on an
arbitrary polynomial lift over the starting ring before passing to either
tower. At nonzero $\hbar$ translate the adjacent factor in
\eqref{flag:neq} to the common chart as in \eqref{flag:affroot}.

For descent over $S_I$ before reduction modulo $\hbar$, use $A_{ij}^{\rm
aff}(w,z)=(w-z-l_j)^{[i=j+1]}$ for $i\ne j$ in \eqref{flag:neq}. Fix an
output path with colours $j,i$ and dots $z,w$. There are three cases.

\begin{enumerate}
\item Independent choices can be reversed with the same dots and final
configuration. Call the crossing entry a \emph{swap} for reversed order
and \emph{straight} for unchanged order. The choices may be one
stationary and one nonstationary step or two stationary steps at
different walls. For nonstationary steps on distinct absolute indices the
two coordinate changes commute. The $T_f$ term vanishes since $P_i(w)=0$
and, for equal colours, $P_i(z)=0$. For different colours the swapped
input contributes $g_{ij} A_{ij}^{\rm aff}(w,z)f(w,z)$. For equal colours
the terms are $f(z,w)/(w-z)$ and $-f(w,z)/(w-z)$.
\item A second forward step on the same absolute index gives $i=j+1$ and
$w=z+l_j$. The prefactor in \eqref{flag:neq} vanishes for every lift of
$f$.
\item A reverse step gives $i=\tau j$ and $w=-z$, including the double
stationary choice at one wall. We compute the return matrix below.
\end{enumerate}

At a signed arrival the two directions can have the same colour, with
dots $z$ and $-z$ since $l_j=0$. For a nonstationary step $z$ is nonzero
in the fraction field. If both steps start in the same block of
independent coordinates and $w$ was initially present, selecting $w$
first could remove $z$. By \eqref{flag:affroot} the two deletion tests
are
\[
  j=i,\quad z=w,\qquad\text{or}\qquad
  j=\theta i,\quad z=-w+l_{\tau i}.
\]
The second is equivalent to $i=\theta j,\ w=-z+l_{\tau j}$ since then
$l_{\tau i}=l_{\tau j}$. Both tests also remove the same absolute index
from the output choices, so neither obstructs an independent swap. The
numerator factors of \eqref{flag:affroot} account for reinsertion and the
stationary factors cancel as above. This includes $i=j=\theta i$, where
the removed roots are the two signs of one index.

At a return $w=-z$ the generic formula, with columns indexed
by $(x,-x)$ and rows by $(z,-z)$, is
\begin{equation}\label{flag:ret}
        S_{ji}(z,x)=
           \frac{c_j(z)d_i(x)-\da_{ij}\da_{zx}}{x+z}
                      \qquad (j=\tau i).
\end{equation}
The numerator uses the Kronecker delta on root choices. For distinct
opposite colours the initial slots $i,\tau i$ lie in different slot
orbits since $\theta i=\tau i+1$. At a fixed edge the initial block is
ordinary, carrying only one sign of each variable in the chosen chart.
Thus $x+z$ can vanish in the generic path field only at the double zero.
For \eqref{flag:ret} use
\begin{equation}\label{flag:inter}
 \sum_{P_i(x)=0}\frac{G_f(x)}{P_i'(x)(u-x)}
            =\frac{G_f(u)}{P_i(u)}-T_f(u).
\end{equation}
At $u=-z$ we have $(P_i^j)'(-z)=P_i(-z)A_{ij}(-z,z)$ if $z\ne0$ or the
colours differ. The only possible neighbouring numerator has $i=j+1=\tau
j$, hence $l_j=0$, so the identity holds in the affine chart as well.
Substitution and \eqref{flag:opsign} give \eqref{flag:neq} or
\eqref{flag:eq}. At a fixed edge with $\eps_i=1$ write $P_i(u)=uP(u)$.
The remaining entry of \eqref{flag:ret} is
\begin{equation}\label{flag:stay}
                         S_{ii}(0,0)=-P'(0)/P(0).
\end{equation}
Put $G=G_f$ and $T=T_f$. Comparing constant terms at $u=0$ in
\eqref{flag:inter} gives
\[
 -\sum_{x\ne0}\frac{G(x)}{xP_i'(x)}
  =\frac{G'(0)}{P(0)}
      -\frac{G(0)P'(0)}{P(0)^2}-T(0).
\]
The value of \eqref{flag:eq} at $z=w=0$ is therefore
\[
 -G'(0)+P(0)T(0)
  =\sum_{x\ne0}\frac{P(0)G(x)}{xP_i'(x)}
     -\frac{P'(0)}{P(0)}G(0).
\]
The derivative of the input cancels. Thus every entry of
\eqref{flag:ret}, including the double stationary entry, depends only on
input values. The calculations hold in the affine charts before
specialization. Returns and independent swaps preserve the outgoing
configuration, giving left linearity. Freeness of the output tower now
gives descent from polynomial lifts. Including both tower shifts, the
crossing has degree
\[
 2e_{ij}+L_i(n)+L_j(n^i)-L_j(n)-L_i(n^j)
     =e_{ij}+e_{ji}=-a_{ij},
\]
using \eqref{flag:rootchange} and $e_{i,\tau j}=e_{j,\tau i}$.

\subsection{Local relations after specialization}\label{flag:local}
We verify \cite[Definition~3.5]{BWW} with $Q^\imath=H$, using the
numbering (3.33)--(3.39) of \cite{BWW}. For finitely many starting states
with uniformly bounded $|n_k-N|$ the degrees and lengths in these checks
are bounded. Each step changes a block size by at most two. Hence one
sufficiently large even $N$ suffices for all uses of
Lemma~\ref{flag:sep}. Let $U,V$ be parallel with the same total twist,
and let $f:\bar{\cT}_U\to\bar{\cT}_V$. Reverse $U$ and apply $\tau$ to
its residues to obtain $U^\vee$. Inserting nested cups and applying $f$
to the $\bar{\cT}_U$ factor gives $\operatorname{adj}_{U,V}(f):\bar
S_I\to\bar{\cT}_{U^\vee V}$. Read $V$ first and then $U^\vee$. On a
distinct return write $q$ for the $V$-segment and $-x_r,\ldots,-x_1$ for
the remaining dots. Reading the $U^\vee$-segment backwards from the
initial labelled slots recovers a unique path $p$ of $U$ with dots
$x_1,\ldots,x_r$, since each signed dot determines its label and reversal
restores the preceding slots by \eqref{flag:position}. For $n^{(a-1)}$
the state before step $i_a$ of $p$, we have
\[
    \bigl(\operatorname{adj}_{U,V}(f)(1)\bigr)_{(q,p^\vee)}
       = f_{q,p}\prod_{a=1}^r c_{i_a}(x_a;n^{(a-1)}).
\]
Each nested cup pairs a dot with its negative, so the terminal segment
determines a single input term. The derivatives in the product are
nonzero since the selected roots are simple. Lemma~\ref{flag:sep}
therefore reduces the local relations to these entries. An index used
twice on one boundary is absent on the other. Each remaining index occurs
once on each boundary.

We have verified the bubbles and (3.33)--(3.34). For two-step returns use
\eqref{flag:ret} and, at the double stationary choice, \eqref{flag:stay}.
In (3.36) let $X_1,X_2$ denote the chronological dots. Both $X_2\Psi-\Psi
X_1$ and $\Psi X_2-X_1\Psi$ vanish on a swap. On an independent straight
entry for equal colours, $w-z$ cancels the denominator in
\eqref{flag:eq}, giving $1$. On a return both differences multiply
\eqref{flag:ret} by $-x-z$, giving $\delta_{ij}\delta_{zx}-c_j(z)d_i(x)$.
At $x=z=0$ the right side is $1-c_i(0)d_i(0)=0$ directly. These are the
identity and cap--cup terms in the two slides.

\begin{lemma}\label{flag:pitch}
Fix a finite set of starting weights reached from $\kappa$ by
fixed finite sequences of steps. For all sufficiently large even
$N$, the specialized maps satisfy the pitchforks
\cite[(3.35)]{BWW} and the curl \cite[(3.37)]{BWW} at these weights.
\end{lemma}
\begin{proof}
For the cap pitchfork on $i,j,\tau i$ compare crossing the first two
strands and capping the last two with crossing the last two and capping
the first two. After adjunction both diagrams have four upper endpoints.
By Lemma~\ref{flag:sep} we need two distinct absolute indices, each used
twice, and no stationary step. One index connects the output to an input
and the other pairs the inputs in positions $(1,3)$, $(1,2)$ or $(2,3)$.
Thus the denominators involve independent nonzero variables. For $(1,3)$
the input is $(x,y,-x)$ and the equation is
\[
 g_{ij} A_{ij}(x,y)d_i(x;n^j)
     =g_{j,\tau i} A_{j,\tau i}(y,-x)d_i(x;n).
\]
Here $d_i(x;n^j)=D_i(n^j)/(P_i^j)'(x)$ with $P_i^j$ computed after step
$j$ with dot $y$. Since $x$ remains a simple root, differentiating
\eqref{flag:rootchange} for $P_i$ at $x$ and using \eqref{flag:cd} gives
\[
 \frac{d_i(x;n^j)}{d_i(x;n)}
 =L'_{ij}\frac{A_{i,\tau j}(x,-y)}{A_{ij}(x,y)}.
\]
Now apply $A_{i,\tau j}(x,-y)=A_{j,\tau i}(y,-x)$ and \eqref{flag:gsign}.
For input $(x,-x,t)$ we have $j=\tau i$. The cap forces $z=t$ in
\eqref{flag:ret} and $c_j(t;n)d_i(-t;n^j)=1$. The straight term on
$(-x,t)$ in the other composite gives the same coefficient
$d_i(x;n)/(x+t)$. For input $(t,y,-y)$ we have $j=i$. The cap forces
$z=-t$ for the last two outputs and $d_i(t;n)c_{\tau i}(-t;n^i)=1$. Both
this composite and the straight term on $(t,y)$ give $d_i(y;n^i)/(y-t)$,
where $d_i(y;n^i)=D_i(n^i)/(P_i^i)'(y)$ uses the polynomial after the
first step with dot $t$. Separation proves the cap identity from these
three matchings. Taking mates by the zigzags gives the cup identity.

For the one-strand right curl \cite[(3.37)]{BWW} take its mate, the cup
followed by the crossing. Put $j=\tau i$, adjoin a straight $j$-strand on
the left and cap the two left outputs. The cap pitchfork gives the right
curl on $j$. The zigzags invert this operation as for the mates after
\eqref{C:eq:curl-residue}. Sliding a dot through the cap changes its
sign, giving the argument $-z$ of $\Pi_i$ in \eqref{flag:cup-curl}. Write
\[
 R_i(u)=\sum_{P_i(x)=0}\frac{c_i(x)d_i(x)}{u-x},\qquad
 \Pi_i(u)=[F_i(u)]_{\ge0}.
\]
The composite is supported on returns. For $(z,-z)$ with $z\ne0$,
\eqref{flag:ret} gives
\begin{equation}\label{flag:cup-curl}
 \sum_x S_{ji}(z,x)c_i(x)
 =c_j(z)\left(-R_i(-z)-\frac{\delta_{ij}}{2z}\right)
 =c_j(z)\Pi_i(-z).
\end{equation}
The reflected multiset in the numerator gives $F_i(-z)=0$. For $i\ne j$
use $R_i=F_i-\Pi_i$. For $i=j$ we have $\Pi_i=0$ and $R_i=F_i+1/(2u)$, so
the extra term cancels the diagonal correction.

At a stationary root $i=j$ and $P_i(u)=uP(u)$. By
\eqref{flag:cd} and the fixed-colour formula following
\eqref{flag:res},
\[
 c_i(0)d_i(0)=1,\qquad
 R_i(u)=\frac1u-\frac{P'(0)}{P(0)}+O(u),\qquad
 \sum_{x\ne0}\frac{c_i(x)d_i(x)}{x}=\frac{P'(0)}{P(0)} .
\]
The nonzero roots contribute $c_i(0)P'(0)/P(0)$, cancelled by the $x=0$
term by \eqref{flag:stay}. For the cap, summing over output roots gives
$\sum_z d_j(z)S_{ji}(z,x)=d_i(x)\Pi_j(-x)$ with the same cancellation at
zero.
\end{proof}

\begin{lemma}[The square and the braid by dot slides]\label{flag:braid}
For any finite set of starting weights as in Lemma~\ref{flag:pitch}
and all sufficiently large even $N$, the specialized maps satisfy
the square and braid relations \cite[(3.38)--(3.39)]{BWW}.
\end{lemma}
\begin{proof}
\emph{The square.} By Lemma~\ref{flag:sep} and adjunction it suffices to
check entries on distinct returns. Suppose each input index occurs once
at the output. For different colours the two crossing coefficients have
product $H_{ij}$. For equal colours the divided difference has symmetric
output and hence square zero. The cap vanishes in both cases.

Now take $j=\tau i$ with input $(x,-x)$ and output $(t,-t)$ on distinct
absolute labels. Use $R_j,\Pi_j$ as in Lemma~\ref{flag:pitch}. The scalar
identity term vanishes and the left-leg dots in \cite[(3.38)]{BWW} take
values $-t,-x$. After division by $c_i(t)d_i(x)$ the required coefficient
is $(\Pi_j(-x)-\Pi_j(-t))/(t-x)$ by the coefficient extraction in
\textup{(R11)}. In the model \eqref{flag:ret} gives
\begin{align*}
 \frac{\sum_z S_{ij}(t,z)S_{ji}(z,x)}{c_i(t)d_i(x)}
 &=\sum_z \frac{c_j(z)d_j(z)}{(t+z)(x+z)}
   -\frac{\delta_{ij}}{t+x}
             \left(\frac1{2t}+\frac1{2x}\right)\\
 &=\frac{R_j(-t)-R_j(-x)}{t-x}-\frac{\delta_{ij}}{2tx}.
\end{align*}
Since $x,t$ are independent and nonzero, the two delta terms never occur
for the same $z$. The sum includes the stationary intermediate value
$z=0$ when available. As for the curl, $F_j(-t)=F_j(-x)=0$. For $i\ne j$
substitute $R_j=F_j-\Pi_j$. For $i=j$ the extra term in $R_j=F_j+1/(2u)$
cancels the last subtraction. This gives the required coefficient and
proves the square by Lemma~\ref{flag:sep}.

\emph{Dot slides through triple crossings.} For the specialized maps
write $x,y,z$ for the dots in chronological order and $s=\Psi_1$,
$t=\Psi_2$ for the crossings in positions $1,2$ and $2,3$, respectively.
Let $E,F$ denote the cap followed by the cup in the respective positions,
summing over all opposite pairs for the inserted cup. Take sums over
intermediate colours componentwise. Put
\[
 [W]=e_{kji}W e_{ijk},\qquad
 U=[FE],\quad V=[EF],\quad C=[tst-sts].
\]
Here $e_{ijk}$ projects onto $\bar{\cT}_{(i,j,k)}$ in the direct sum over
length-three sequences. In this proof $U,V$ denote the displayed maps.
Then $U=0$ unless $i=\tau j$ and $V=0$ unless $j=\tau k$. Sliding dots
along the through strand and across the cup and cap gives
\[
 Uz=xU,\quad U(x+y)=(y+z)U=0,\qquad
 Vx=zV,\quad V(y+z)=(x+y)V=0 .
\]

Define $\partial_1 W=Wx-zW$ and $\partial_3 W=Wz-xW$.
We claim that
\begin{align*}
 \partial_1 C&=\delta_{ik}[s^2-t^2]+Ut^2-s^2U,\\
 \partial_3 C&=-\delta_{ik}[s^2-t^2]+Vs^2-t^2V .
\end{align*}
Squares on the right act at the source and those on the left at the
target. By (3.36) put $a=sx-ys=xs-sy$ and $b=ty-zt=yt-tz$. Expanding
gives
\begin{align*}
 \partial_1 C&=[tat-sbs+bst-sta],\\
 \partial_3 C&=[sbs-tat+ats-tsb].
\end{align*}
On colours $p,q$ each error is the cap--cup component $pq\to qp$ minus
$\delta_{pq}$ times the identity. Each term contains one error and two
crossings permuting the colours. Thus the outer projections force this
cap--cup component, so within these brackets we may use the full $E$ or
$F$. The identity terms cancel in $bst-sta$ and $ats-tsb$. In $tat-sbs$
they give $\delta_{ik}[s^2-t^2]$.

The two pitchforks of Lemma~\ref{flag:pitch} and the zigzags
give, with all intermediate colours summed,
\[
 Fs=FEt,\qquad tE=sFE,\qquad Et=EFs,\qquad sF=tEF,
 \qquad EFE=E,\quad FEF=F .
\]
The first identity moves the crossing past the cap and inserts a
cancelling cup--cap pair on the through strand. In $EFE$ on $(p,\tau
p,r)$ the next cap forces the first cup to insert $(r,\tau r)$, and the
last cap forces the middle cup to insert $(\tau r,r)$. The zigzags leave
$E$. Reversing positions gives $FEF=F$. Thus $tEt=tEFEt=sFEFEFs=sFs$, and
\[
 Fst-stE=FEt^2-s^2FE,\qquad
 Ets-tsF=EFs^2-t^2EF.
\]
This proves the claim.

\emph{The correction terms.} Put $h_{ab}=\widetilde d(a,b)$, the constant
divided difference of $H_{ab}$ in its first variable. In chronological
order the terms on the right of \cite[(3.39)]{BWW} apart from the two
bubbles are
\[
 G=\delta_{ik}h_{ij}[1]-h_{jk}U-h_{ji}V .
\]
The scalar parts of the squares give $\partial_1 G,\partial_3 G$. For
$i=k$ their difference on $(i,j,i)$ is
$H_{ij}(x,y)-H_{ij}(z,y)=h_{ij}(x-z)$. For the other terms the dot
identities for $U,V$ give
\begin{align*}
 U H_{jk}(y,z)-H_{jk}(y,x)U&=-h_{jk}\partial_1 U,\\
 V H_{ji}(y,x)-H_{ji}(y,z)V&=-h_{ji}\partial_3 V .
\end{align*}
Also $\partial_3 U=\partial_1 V=0$.

A nonscalar square term requires opposite colours. In the difference with
factor $\delta_{ik}$ this forces $i=k=\tau j$. In the terms with $U$ it
requires $j=\tau k$ as well as $i=\tau j$, and for $V$ the conditions are
interchanged. Only $(i,j,i)$ with $j=\tau i$ remains.

Restrict $E,F$ to the diagonal component of $(i,j,i)$. The adjacent cap
forces the intermediate pair in each product, so $U=FE$, $V=EF$, $EFE=E$
and $FEF=F$ still hold. Put $r_a=(u-a)^{-1}$ and let
$\langle\,\cdot\,\rangle_{-1}$ extract the coefficient of $u^{-1}$ at
infinity. Write $P=\Pi_j(u;n)$ in the initial region and $Q=\Pi_i(u;n^i)$
after the first step with dot $x$. The coefficients of $P$ are starting
scalars. Those of $Q$ may depend on $x$. By interchange they commute with
the dots and $F$, and we keep $Q$ on its given side of $E$. The square
relation gives the respective extra terms in $s^2,t^2$ as
\[
 K_E=\langle r_y E P r_y\rangle_{-1},\qquad
 K_F=\langle r_z F Q r_z\rangle_{-1}.
\]
In the same notation the two bubble terms of (3.39) give
$T_1-T_2$, where
\[
 T_1=\langle r_z F Q r_z r_x\rangle_{-1},\qquad
 T_2=\langle r_{-z}r_y E P r_y\rangle_{-1}.
\]
Read \cite[(3.39)]{BWW} from the right. In $T_1$ the through strand
contributes $r_x$ and separates the bubble from the initial region. In
$T_2$ the gap between cup and cap connects the bubble to that region. By
(3.34) sliding the two barred series across the cup and cap gives $r_y$
each time. The through strand retains $r_{-z}$, contributing $(-1)^A$ in
dot power $A$ independently of the subtraction of $T_2$. This gives
\eqref{C:eq:T1}--\eqref{C:eq:T2}. Negative bubble powers contribute zero.

For $a=x,y,z$ let $a_L,a_R$ act on a map by left and right
multiplication. The six operators commute. Put $P_m=[u^m]P$,
$Q_m=[u^m]Q$, $e_m=EP_m$ and $f_m=FQ_m$. Let $\mathsf h_b$ be the
complete homogeneous symmetric polynomial of degree $b$, with $\mathsf
h_b=0$ for $b<0$. Expanding at infinity gives
\begin{align*}
 T_1&=\sum_{m\ge0}\mathsf h_{m-2}(z_L,z_R,x_R)f_m,&
 K_F&=\sum_{m\ge0}\mathsf h_{m-1}(z_L,z_R)f_m,\\
 T_2&=\sum_{m\ge0}\mathsf h_{m-2}(-z_L,y_L,y_R)e_m,&
 K_E&=\sum_{m\ge0}\mathsf h_{m-1}(y_L,y_R)e_m .
\end{align*}
The sums are finite. On $f_m$ we have $x_L=x_R$ and on $e_m$ we have
$z_L=z_R$, $x_L=-y_L$ and $x_R=-y_R$. All six operators preserve these
equalities. Thus $(\partial_1,\partial_3)=(x_R-z_L,z_R-x_L)$ acts on the
first row by $(x_R-z_L,z_R-x_R)$ and on the second by
$((-z_L)-y_R,y_L-(-z_L))$. The polynomial identity
\[
 (a-b)\mathsf h_{m-2}(a,b,c)
    =\mathsf h_{m-1}(a,c)-\mathsf h_{m-1}(b,c)
\]
follows by subtracting the two generating series, also for $m=0,1$.
Applying it to both rows without dividing by a dot difference gives
\[
\begin{array}{c|cc}
 &\partial_1&\partial_3\\ \hline
 T_1& U K_F-K_F & K_F-K_F V\\
 T_2& K_E U-K_E & K_E-V K_E
\end{array}
\]
The four products involving $K_E$ or $K_F$ and $U$ or $V$ are
\begin{align*}
 U K_F&=\langle F Q r_z r_x\rangle_{-1},&
 K_F V&=\langle r_z F Q r_x\rangle_{-1},\\
 K_E U&=\langle r_{-z}r_y E P\rangle_{-1},&
 V K_E&=\langle r_{-z} E P r_y\rangle_{-1}.
\end{align*}
For the first row use $U r_z=r_x U$, $r_zV=V r_x$
and $UF=FV=F$. In particular
\[
 r_zFQ r_zV=r_zQFV r_x=r_zFQ r_x .
\]
For the second use $r_yU=r_{-z}U$, $V r_y=V r_{-z}$
and $EU=VE=E$. For example, the $m$-th term of
$\partial_1T_2$ is
\[
 \big(\mathsf h_{m-1}(-z_L,y_L)
        -\mathsf h_{m-1}(y_R,y_L)\big)e_m ,
\]
giving $K_EU-K_E$ on summation. Subtracting the two rows supplies the
remaining terms
\[
 K_E-K_F+U K_F-K_E U,\qquad
 K_F-K_E+V K_E-K_F V .
\]
At a fixed vertex both polynomial parts are zero, so the
same computation applies there.

\emph{The remaining matrix entries.} Put $D=C-G-(T_1-T_2)$, where
$T_1=T_2=0$ unless $i=k=\tau j$. We have $\partial_1D=\partial_3D=0$.
Since all crossings and cap--cups commute with $x+y+z$ by (3.34) and
(3.36), we also have $Dy=yD$. Thus $D x_a=x_{4-a}D$ for all three
positions.

On a distinct return after adjunction, a pair of input positions forces a
pair of output positions. The corresponding input label is absent from
the output, so $D x_a=x_{4-a}D$ forces the entry to vanish. Only entries
with the three input labels occurring once each in reverse order at the
output remain.

With three distinct absolute labels no pair can return. Each crossing
swaps labels or, for equal colours, can leave them in place. Thus the
labels remain distinct. Terms with a cap vanish and the scalar term
cannot reverse the labels. Since the reversing permutation has length
three, only the term swapping at each crossing contributes. Its
coefficient is
\[
       g_{ij}g_{ik}g_{jk}
            A_{ij}(x,y)A_{ik}(x,z)A_{jk}(y,z)
\]
for both orders of the crossings. All remaining entries of $D$ therefore
vanish. Lemma~\ref{flag:sep} and inverse adjunction give $D=0$.
\end{proof}

\subsection{Evaluating finite lists of equalities}\label{flag:finite}
The \emph{evaluation} of a formal diagram replaces its dots, cups, caps
and crossings by the bimodule maps of Subsections~\ref{flag:bubbles}
and~\ref{flag:cross} and takes their composite. For each finite list we
choose a common auxiliary rank.

\begin{lemma}[Finite diagram calculations]\label{flag:cert}
Fix a finite list of formal diagrams with source $\kappa$,
and a finite list of linear equalities between their
composites valid in $\uu$. Include specific diagrams for
all coefficients from $R$. For every sufficiently large even
$N$ the evaluations satisfy all these equalities modulo $\hbar$.
\end{lemma}
\begin{proof}
For each equality express the difference in the free linear diagram
category as a finite sum of defining relations in contexts. Such
expressions exist by definition of the quotient, with formal series
relations taken coefficientwise. Only finitely many intermediate
$1$-morphisms occur, possibly outside the original list. Choose these
expressions in $\uu$ before fixing $N$.

For this finite list the proofs of Lemmas~\ref{flag:pitch}
and~\ref{flag:braid} require only finitely many applications of
Lemma~\ref{flag:sep}. The lengths and degree bounds depend on the
starting weights and the chosen diagrams and remain fixed as the block
sizes increase together. Every region is reached by a bounded number of
moves and has sizes $N+O(1)$ with constants independent of $N$. The
weight and the fixed total number of variables determine the sizes by
\eqref{flag:size}. End twists agree on both sides of a local relation
since a cup or cap at a fixed colour adds or removes two occurrences of
it. Taking the maximum of the finitely many lower bounds on $N$ ensures
that all parabolics are defined and separation applies at every listed
state. For composable $1$-morphisms $U,V$ with intermediate parabolic
$J$, both actions of $\hbar$ agree on every step. Thus
\[
 (\cT_V\otimes_{S_J}\cT_U)/(\hbar)
 \ \cong\ \bar{\cT}_V\otimes_{\bar S_J}\bar{\cT}_U
\]
by balancing. A multiple of $\hbar$ in either map gives a multiple of
$\hbar$ under horizontal or vertical composition. Hence reduction
respects both operations. By Subsection~\ref{flag:local} each relation in
context evaluates to zero between the specialized bimodules of
Lemma~\ref{flag:special}. Injectivity in Lemma~\ref{flag:special} then
gives zero in the original Hom space modulo $\hbar$.
\end{proof}

\section{Comparison of morphism spaces and identification of projective classes}\label{flag:full}
Fix finitely many parallel composites with source $\kappa$ and a common
total twist. In bounded degrees we compare diagram morphisms with
bimodule maps by filtering the latter by their values on distinct
returns. The comparison preserves composition in the indicated degrees.
Taking the bound to be zero gives the endomorphisms of indecomposable
summands in nonpositive degrees.

\subsection{Leading values and divisibility on matchings}
Let $W$ be a sequence of $2k$ steps starting and ending at the same
state, with parabolic subgroup $W_I$. A matching $M$ of $W$ pairs each
position of colour $i$ with one of colour $\tau i$. The first and second
positions of an arc are its \emph{opening} and \emph{closing},
respectively. For each arc $A$ opening in colour $i$, choose a label from
the initial slot $i$, using distinct absolute indices for distinct arcs.
This is possible for $N$ sufficiently large. Each chosen index stays in
its initial slot until its opening, so these choices give a distinct
return $p_M$. For fixed $M$ the returns form one $W_I$-orbit, with either
sign allowed at a signed source. Write $x_A$ for the oriented opening dot
of $A$.

At each cut, count the arcs that have opened but have yet to close. Order
the matchings lexicographically by these counts, larger counts first. For
equal counts put the matching with more interlacing pairs first, breaking
any remaining ties arbitrarily. Two arcs interlace if their endpoints
alternate along the boundary. To draw the reduced cup diagram $U_M$, read
$W$ in chronological order. Call a leg \emph{pending} until its closing
is read. At an opening insert a cup between the completed positions and
the pending legs. At a closing, move the corresponding leg across the
pending legs in front of it and mark it completed. Each interlacing pair
crosses once, and $U_M$ has no other crossings, self-intersections or
closed components.

\begin{lemma}[Evaluation of $U_M$ on distinct returns]\label{flag:lead}
The section $U_M$ vanishes at every distinct return whose matching
precedes $M$. Its value $F_M$ on $p_M$ is a nonzero scalar times the
following product.
\begin{enumerate}
\item Suppose the arc $A$ opens with colour $i$ and dot $x_A$.
In $(P_{\tau i}^{i})'(-x_A)$ from \eqref{flag:cd}, take the
factor $-x_A-y$ for each root $y$ of $P_{\tau i}^{i}$ whose
absolute index is unused by $M$. Include one further factor
$x_A$ if this step ends at a signed slot or crosses a fixed
edge $f$ with $\eps_f=1$.
\Needspace{15\baselineskip}
\item For arcs $A,C$ in opening order write $a\to a'$ and
$j\to j'$ for their respective opening steps. For the factor
$x_A-x_C$ put $(c,c')=(j,j')$. For $x_A+x_C$ put
$(c,c')=(\theta j,\theta j')$. In both cases use the following table,
with slot comparisons modulo $e$. Write $[P]=1$ when $P$ holds
and $[P]=0$ otherwise. Put
\[
      u=[a'=c],\qquad v=[a'=c'],\qquad w=[a=c'].
\]
The exponent of the corresponding factor is
\begin{center}
\begin{tabular}{lcl}
\toprule
order of endpoints & drawing & exponent\\
\midrule
$A A C C$ & disjoint & $u+w$\\
$A C C A$ & nested & $u+v$\\
$A C A C$ & interlacing &
 $u+v+w-[a=c,\ a'=c']-[a=c',\ a'=c]$\\
\bottomrule
\end{tabular}
\end{center}
\end{enumerate}
\end{lemma}
\begin{proof}
Expand a matrix entry of $U_M$ on root paths. By
\eqref{flag:neq}--\eqref{flag:stay} each crossing gives a swap, a
straight connection or a cap and cup. Separate the two numerator terms in
\eqref{flag:ret} and use a straight connection at the single all-zero
entry. These connections describe the labels even if the coefficient of a
cap and cup does not factor. Each component is stationary or carries one
absolute label, with the dot changing sign at every cup or cap. On a
distinct return each boundary index occurs twice in absolute value. Thus
every term has the prescribed boundary pairing, even in the presence of
internal closed components.

Once $j$ positions are complete, only the pending legs and new cups enter
the construction. Each arc joining a completed position to a later one
passes through at least one pending leg, and different arcs use disjoint
legs. Hence the open count of any term is bounded by that of $M$ at every
cut. Suppose all counts agree. By planar separation each interlacing pair
requires at least one swap, since both a straight connection and a cap
and cup are planar in the local disc. Removing closed components leaves
the boundary pairing unchanged. The number of crossings in $U_M$ is the
number of interlacing pairs of $M$. Thus omitting any swap gives strictly
fewer interlacing pairs. If every crossing is a swap, the boundary labels
determine all internal labels. The variables on distinct arcs are
algebraically independent, so all swaps are allowed and nonzero. This
proves the vanishing and uniqueness assertions.

At each insertion the derivative is the product of the differences from
the other choices at the reverse step. A signed target contributes a
factor $\pm2x_A$ from the opposite sign of the same index. At a fixed
edge $f$ with $\eps_f=1$, the zero choice contributes a single factor
$\pm x_A$. The remaining choices come from unused indices and other arcs.
For disjoint arcs, $C$ is at $c$ when $A$ opens and $A$ is back at $a$
when $C$ opens, giving $u+w$. For nested arcs, $A$ is still at $a'$ when
$C$ opens, giving $u+v$. For interlacing arcs the cups again give $u+v$.
If $i,j$ are the opening colours, the closing legs cross with factor
$A_{\tau j,\tau i}(-x_C,-x_A)$. For equal orientations this adds
$[a=c']-[a=c,\ a'=c']$ to the exponent. For opposite orientations it adds
zero, and $a'=a+1$, $c'=c-1$ imply $w=u=[a=c',\ a'=c]$. Thus the
interlacing exponent is $u+w$ for equal orientations and $u+v$ for
opposite orientations, as in the table. Both are nonnegative.
\end{proof}

\Needspace{5\baselineskip}
\begin{lemma}[Divisibility on a distinct return]\label{flag:divide}
Let $f$ be the image of $1$ under a bimodule map
$\bar S_I\to\bar{\cT}_W$. Suppose $f$ vanishes on every distinct
return whose matching precedes $M$. Then $F_M$ divides $f(p_M)$
in $A/(\hbar)$.
\end{lemma}
\begin{proof}
At a closing replace the returning label by one in the same slot with
absolute index unused by $M$. The new index moves only once, so the path
is not closed in the slots. Since all other selected labels are
unchanged, the two evaluations agree modulo the difference of the
oriented dots. This gives every unused-index factor as in
Lemma~\ref{flag:sep}. For a signed forward target, choosing the opposite
sign on the reverse transfer returns the index to an ordinary block with
changed sign. At a fixed edge $f$ with $\eps_f=1$, replace the reverse
transfer by the stationary choice. Neither path returns. The evaluations
agree with the original one modulo $2x_A$ and $x_A$, respectively, giving
the factor $x_A$ since $2$ is a unit. For $\eps_f=0$ neither comparison
is needed at the fixed edge.

For factors involving two indices, use the notation of
Lemma~\ref{flag:lead}. Mark the labels of $A,C$ and the four steps at
their endpoints. A \emph{meeting} is a cut at which the marked labels
occupy the same slot. For the factor $x_A+x_C$ we first reflect the
second label. From a meeting onwards we may exchange the labels by the
signed transposition of Subsection~\ref{flag:separate}. By
\eqref{flag:position} the new path is admissible, and its dots agree with
the original ones modulo $x_A-x_C$ or $x_A+x_C$, respectively. If the
initial slots differ, an exchange from a meeting to the end leaves each
label in the initial slot of the other in the chosen orientation. Even
for mutually reflected ordinary slots the oriented labels then have the
wrong signs. Each signed slot is fixed by reflection. Hence the path is
not closed in the slots.

\begin{center}
\begin{tikzpicture}[x=.85cm,y=.64cm,thick,ink]
\foreach \base/\name in {0/{AACC},5.6/{ACCA},11.2/{ACAC}}{
 \foreach \j in {0,1,2,3}{\fill (\base+\j,0) circle (2pt);}
 \node[below,black,font=\small] at (\base+1.5,-.16) {$\name$};
}
\draw (0,0) .. controls (0,1.2) and (1,1.2) .. (1,0);
\draw (2,0) .. controls (2,1.2) and (3,1.2) .. (3,0);
\draw (5.6,0) .. controls (5.6,2) and (8.6,2) .. (8.6,0);
\draw (6.6,0) .. controls (6.6,1) and (7.6,1) .. (7.6,0);
\draw (11.2,0) .. controls (11.2,1.7) and (13.2,1.7) .. (13.2,0);
\draw[preaction={draw=white,line width=4pt}] (12.2,0) .. controls (12.2,1.7) and (14.2,1.7) .. (14.2,0);
\draw[->] (3.25,.67) .. controls (5.3,2.9) and (8.45,2.9) .. (10.9,.83);
\draw[->] (8.95,.35)--(10.90,.35);
\end{tikzpicture}

{\small Exchanging the labels at steps two and three of $AACC$,
or after the second step of $ACCA$, gives $ACAC$.}
\end{center}

\noindent
There are three cases.
\begin{enumerate}
\item For $AACC$, a meeting at the second cut requires $a=c$, whence
$u=w=0$. The first and third cuts contribute $u$ and $w$, respectively.
Either meeting forces $a\ne c$, so an exchange from that cut to the end
gives a path with zero value. For $u=w=1$ we may exchange the labels
independently on two intervals. Let $\alpha$ record an exchange on the
interval containing the second and third marked steps and $\beta$ one on
the last interval, containing the fourth. The four lists of absolute
indices are
\[
\begin{array}{c|cccc}
(\alpha,\beta)&00&10&01&11\\ \hline
\text{labels}&AACC&ACAC&AACA&ACAA\\
\text{closed in the slots}&\text{yes}&\text{yes}&\text{no}&\text{no}.
\end{array}
\]
Here $a'=c$ and $c'=a$. Since $e\ge3$, only the reflected comparison is
possible, and $C$ opens in colour $\theta(a+1)=\tau a$. For signed labels
$p,q$ with values $x_A,-x_C$, the middle exchange takes $(p,-p,-q,q)$ to
$(p,-q,-p,q)$. The two reverse pairs give a distinct return with matching
$ACAC$, which precedes $AACC$ by its larger open count at the second cut.
Thus $f_{10}=0$, where $f_{\alpha\beta}$ denotes the corresponding
evaluation. An exchange on the last interval interchanges the final slots
independently of $\alpha$, so $f_{01}=f_{11}=0$. Hence
\[
 f_{00}= f_{00}-f_{10}-f_{01}+f_{11}
                       \ \in\ (x_A+x_C)^2
\]
by the interval factorization in Subsection~\ref{flag:separate}.

\item For $ACCA$, the first and second cuts contribute $u$ and $v$,
respectively, with $u+v\le1$ since $c\ne c'$. If $u=1$, or if $v=1$ and
$a\ne c$, an exchange from the corresponding cut to the end changes the
final slots and gives zero. If $v=1$ and $a=c$, the middle exchange gives
$ACAC$. This matching precedes $ACCA$ since it has the same openings and
more interlacing pairs. Indeed, fixed openings determine the number of
disjoint pairs, and the number of nested pairs is the inversion number of
the opening labels in closing order. Swapping an inverted pair strictly
decreases this number.
\item For $ACAC$, the three cuts contribute $u,v,w$, respectively. If
$v=1$, then $u=w=0$. For $a=c$ the term $-[a=c,\ a'=c']$ makes the
exponent zero, and for $a\ne c$ the middle exchange gives one factor. If
$v=0$ and $u+w>0$, then $a\ne c$ and an exchange at the corresponding cut
gives one factor. This suffices even for $u=w=1$, since the term
$-[a=c',\ a'=c]$ reduces the exponent to one. For $u=v=w=0$ there is no
condition.
\end{enumerate}
All other arcs are unchanged. Since $x_A-x_C$ and $x_A+x_C$ are
relatively prime, these divisibilities give the assertion.
\end{proof}

\subsection{Comparison of morphism spaces in bounded degrees}
Let $U,V$ be parallel composites of generating $1$-morphisms with source
$\kappa$ and a common total twist. Write $I,J$ for the parabolics at the
source and target, respectively. With $\bar{\cT}_U=\cT_U/\hbar\cT_U$, put
\[
\begin{aligned}
 D(U,V)&=\HH_{\uu}^\bullet(U,V),\\
 L(U,V)&=\HH_{\rm sing}^\bullet(\cT_U,\cT_V)/(\hbar),\\
 M(U,V)&=\HH^\bullet_{\bar S_J\text{-}\bar S_I}
                       (\bar{\cT}_U,\bar{\cT}_V).
\end{aligned}
\]
We suppress the common exterior twist in the singular category of
bimodules. Coefficients at the source act on the right via $\bar S_I$.

Suppose $U$ has steps $i_1,\ldots,i_r$ and successive states
$n^{(0)},\ldots,n^{(r)}$. Then $U^\vee$ starts at $n^{(r)}$ and has steps
$\tau i_r,\ldots,\tau i_1$. Write $\one_I,\one_J$ for the identity
bimodules $S_I,S_J$ or their specializations. In the diagram category we
use the identities of the corresponding weights, with $\one_\kappa$ at
the source. The unit $\one_I\to U^\vee U$ has degree
\begin{equation}\label{flag:adjunction-degree}
 \eta_U=\sum_{a=1}^r
 \big(L_{\tau i_a}(n^{(a)})-L_{i_a}(n^{(a-1)})\big).
\end{equation}
The counit $U U^\vee\to\one_J$ has degree $-\eta_U$. For a single step
the triangle identities in the coordinates of \eqref{flag:cd} are
\[
 c_i(x;n)d_{\tau i}(-x;n^i)=1,\qquad
 d_{\tau i}(y;n^i)c_i(-y;n)=1 .
\]
The forward choice $x$ in the first identity and the reverse choice $y$
in the second determine the other leg. The derivative cancels even for a
stationary choice. Iteration proves both zigzags for $U$. For bimodules
they hold before specialization. The mutually inverse adjunction maps are
\[
 \operatorname{adj}_{U,V}(f)=(1_{U^\vee} f)\circ{\rm unit}_U,\qquad
 \operatorname{adj}_{U,V}^{-1}(g)=({\rm counit}_U 1_V)\circ(1_U g).
\]
Here $f:U\to V$ and $g:\one_I\to U^\vee V$. The degrees of
$\operatorname{adj}_{U,V}$ and its inverse are $\eta_U$ and $-\eta_U$,
respectively. In the first map, interchange moves a scalar on the right
of $f$ from the right boundary of $U^\vee U$ through ${\rm unit}_U$ to
$\one_I$. For bimodules this reads ${\rm unit}_U(r)={\rm unit}_U(1)r$ for
$r\in S_I$. In the inverse map the scalar stays on the right of $V$. Thus
both maps commute with the right action of $R$ for diagrams, and of $S_I$
or $\bar S_I$ for bimodules before or after specialization.

\begin{theorem}[Bounded comparison and products]\label{flag:compare}
Take the vacuum $\kappa$ of \eqref{eq:K-vacuum} and the
family of sizes and parity parameters $\eps_f$ in Lemma~\ref{flag:sizelemma}.
Fix an integer $d$ and a finite list of parallel composites of
generating $1$-morphisms with source $\kappa$ and a common total
twist. Let $R$ act on $\bar S_I$ through the graded bubble map
$\phi:R\to\bar S_I$ of Subsection~\ref{flag:bubbles}. For all sufficiently
large even $N$ and all $U,V$ in the list, the following maps are
isomorphisms of graded vector spaces in the stated range.
\begin{equation}\label{flag:hom}
 \big(D(U,V)\otimes_R\bar S_I\big)^{\le d}
 \ \xrightarrow{\ \sim\ }\ L(U,V)^{\le d}
 \ \xrightarrow{\ \sim\ }\ M(U,V)^{\le d}.
\end{equation}
The first map evaluates the dotted matching representatives chosen
in Step~1 of the proof.
The second sends the class of a bimodule map modulo $\hbar$ to the
map it induces between the specialized bimodules. Both maps commute
with multiplication by homogeneous scalars in $\bar S_I$ whenever
the degrees before and after multiplication are at most $d$.
For all $U,V,V'$ in the list, the isomorphisms preserve composition of
morphisms $U\to V$ and $V\to V'$ of degrees $a,b$ whenever $a,b,a+b\le d$. They preserve the
identities if $d\ge0$. Thus $d=0$ gives isomorphisms between the
nonpositive parts of the graded endomorphism algebras.
\end{theorem}
\begin{proof}
\emph{Step 1. The choice of representatives.} Put $W=U^\vee V$, whose
steps begin with $V$ and whose twists cancel. By
\eqref{flag:adjunction-degree}, $\operatorname{adj}_{U,V}$ reduces the
comparison to maps $\one_I\to W$ of degree at most $d'=d+\eta_U$,
independent of $N$. Let $Z$ denote either $L(\one_I,W)$ or $M(\one_I,W)$,
using the inclusion of Lemma~\ref{flag:special}. The adjunction maps
commute with $\hbar$ and hence descend to $L$. On $M$ the specialized
cups and caps give the same adjunction by the triangle identities,
without choosing lifts of maps. Let $l$ be the length of $W$. If $W$ has
no admissible matching, in particular if $l$ is odd, the diagram space
vanishes by spanning and $Z^{\le d'}=0$ by Lemma~\ref{flag:sep}.

Otherwise order the matchings $M_1,\ldots,M_t$ as above. Let $\mathcal
F_R$ be the free graded $R$-module on $\operatorname{adj}_{U,V}^{-1}(C)$,
where $C$ runs over the diagrams $U_{M_j}$ with arbitrary numbers of dots
at their openings. The generator indexed by $C$ has degree $\deg
C-\eta_U$. There is a surjection
\[
 \pi:\mathcal F_R\twoheadrightarrow D(U,V)
\]
by \cite[Definition~5.8 and Lemma~5.9]{BWW} applied to
$\HH_{\uu}^\bullet(\one_\kappa,W)$ with the reduced cup diagrams
$U_{M_j}$. Indeed, sliding the dots to the openings has leading
coefficient $\pm1$. Every error term has fewer crossings, and
straightening does not increase their number. Induction gives spanning,
which the $R$-linear map $\operatorname{adj}_{U,V}^{-1}$ preserves even
if the resulting drawing is no longer reduced. For $l=0$ the empty
matching denotes the identity.

Use the graded bubble map $\phi:R\to\bar S_I$ of
Subsection~\ref{flag:bubbles}, defined after \eqref{flag:res}, to form
$\mathcal F_{\bar S}=\mathcal F_R\otimes_R\bar S_I$. On each formal
generator compose the lifted maps and reduce modulo $\hbar$. Extending
$\bar S_I$-linearly gives
\[
 \mathcal F_{\bar S}\xrightarrow{\widetilde E} L(U,V)
                   \hookrightarrow M(U,V).
\]
By the zigzags, $\operatorname{adj}_{U,V}$ takes these images to the
prescribed dotted cups.

\emph{Step 2. A split filtration of the target.} Take the sizes large
enough for each matching to admit distinct labels. Put $\bar
A=A/(\hbar)$. Choose a distinct return $p_j=p_{M_j}$ for each $j$ and let
$H_j\subset W_I$ be the stabilizer of its ordered oriented labels. Write
$F_j=U_{M_j}(p_j)$ and $g_j=\deg U_{M_j}$. Set $Z_0=Z$ and
\[
 Z_j=\{f\in Z:f(p_i)=0\ (1\le i\le j)\}.
\]
A section is a polynomial in the dots with initial invariant
coefficients, so evaluation is $W_I$-equivariant. The group $W_I$ acts
transitively on the ordered distinct choices in the prescribed source
slots. A reflected ordinary slot fixes the orientation, and a signed
block allows either sign. Thus evaluation at $p_j$ determines the values
on the entire orbit.

For each $j$ there is a split exact sequence of graded
$\bar S_I$-modules
\begin{equation}\label{flag:evseq}
 0\longrightarrow Z_j\longrightarrow Z_{j-1}
 \xrightarrow{\ \rho_j\ }\bar A^{H_j}\langle g_j\rangle
 \longrightarrow0,\qquad
 \rho_j(f)=f(p_j)/F_j.
\end{equation}
Here $\langle g_j\rangle$ places the constant in degree $g_j$. By
Lemmas~\ref{flag:lead} and~\ref{flag:divide}, $F_j\ne0$ and $F_j\mid
f(p_j)$ in $\bar A$, including the double factor in the disjoint case.
Both numerator and denominator are $H_j$-invariant. Evaluation adds the
same tower shift to both degrees, so $\rho_j$ is homogeneous of degree
zero with kernel $Z_j$.

Replace $h$ by $h_I=|W_I|^{-1}\sum_{w\in W_I}w(h)$ and reduce modulo
$\hbar$. This linear change of coordinates has coefficient one at $h$.
The group $W_I$ fixes $h_I$ and acts by permutations on ordinary blocks
and signed permutations on signed blocks. Averaging gives $\bar
A^{W_I}=S_I/(\hbar)=\bar S_I$, since invariance and cancellation of
$\hbar$ give kernel $\hbar S_I$ on invariants.

Choose the oriented variables $x_A$ in opening order. Just before
choosing $x_A$, let $r_A$ be the number of unused absolute indices in its
block. Set $m_A=r_A$ for an ordinary block and $m_A=2r_A$ for a signed
block. Then
\begin{equation}\label{flag:power}
       \bar A^{H_j}=
         \bigoplus_{0\le b_A<m_A}\bar S_I\prod_A x_A^{b_A}.
\end{equation}
Indeed, after choosing $x_A$, divide the generating series of elementary
symmetric functions by $1\pm x_A t$ in an ordinary block, with sign
determined by $x_A$ relative to the block representative, or by
$1+x_A^2t$ in a signed block. The coefficients give the remaining
elementary symmetric functions. Thus adjoining $x_A$ gives the new
invariant ring. The orbit polynomial of $x_A$ under the preceding
stabilizer is monic of degree $m_A$. A relation of smaller degree would
have $m_A$ distinct roots over the fraction field of $\bar A$ and hence
be zero. Successive monic division over the coefficient ring proves
\eqref{flag:power}.

Let $Y_A$ be the dot at the opening of $A$ on the final boundary of
$U_{M_j}$. On the basis in \eqref{flag:power} define a section of
$\rho_j$ by
\[
 s_j\Big(\prod_A x_A^{b_A}\Big)
       =\Big(\prod_A Y_A^{b_A}\Big)U_{M_j}
\]
and extend $\bar S_I$-linearly. At a path $p$ the value is
$U_{M_j}(p)\prod_A y_A(p)^{b_A}$, where $y_A(p)$ is the dot at that
position. Earlier values vanish, and $y_A(p_j)=x_A$ gives $\rho_js_j=1$.
For $Z=L$ the section also lands in $Z_{j-1}$, since the cups and
boundary dots lift individually. Arbitrary powers use only composition of
bimodule maps before specialization, so no uniform assertion about
relations of unbounded dot degree is needed.

\emph{Step 3. The two bounds.} For either choice of $Z$ the sections
defined on \eqref{flag:power} give
$Z=\big(\bigoplus_{j=1}^t\operatorname{im}s_j\big)\oplus Z_t$ as $\bar
S_I$-modules. We need two bounds in degree $\le d'$.
\begin{enumerate}[label=\textup{(\roman*)}]
\item By Lemma~\ref{flag:sep}, with $C$ as there, $Z_t^{\le d'}=0$ for
$N>3lC+\max(d',0)$. Indeed, for $N>3lC$ every nonzero homogeneous element
vanishing on all distinct returns has degree at least $N-3lC$.
\item Take $m_A>\max_j\max(0,\lfloor(d'-g_j)/2\rfloor)$ for every $A$. A
monomial omitted from \eqref{flag:power} has $b_A\ge m_A$ for some $A$.
The corresponding dotted cup has degree $>d'$ and its inverse image under
$\operatorname{adj}_{U,V}$ has degree $>d$ in $\mathcal F_{\bar S}$.
Multiplication by elements of $\bar S_I$ cannot lower the degree.
\end{enumerate}
The numbers $g_j$ are independent of $N$, since each insertion
contributes $1+s_i-\lambda_i$ in its current region by \eqref{flag:legs},
each crossing contributes $-a_{ij}$, and the region weights differ from
the initial weight by fixed root shifts. For $l=2k>0$ put
$B=\max_i|n_i^{\rm initial}-N|$. Each of the at most $k-1$ previous
selections removes at most two oriented choices, so $m_A\ge N-B-2(k-1)$.
For $l=0$ there is no exponent restriction. Thus both bounds hold
simultaneously for the finite list and both choices of $Z$. The same
dotted sections span $L$ and $M$ in the required degrees. Applying
$\rho_j$ to the first nonzero matching block of a relation gives
independence by \eqref{flag:power}. Inverse adjunction now shows that
$\widetilde E$ and the inclusion in Step~1 are isomorphisms through
degree $d$.

\emph{Step 4. Descent and products.} Put $\mathcal K=\ker\pi$. Since
there are finitely many shapes, each dot has degree two and $R$ is
nonnegatively graded with finite-dimensional graded pieces, $\mathcal
F_R^{\le d}$ is finite dimensional. Choose a homogeneous $\C$-basis of
$\mathcal K^{\le d}$ and express the coefficients by starting bubbles.
The resulting finite list of identities in $\uu$ is independent of $N$.
By Lemma~\ref{flag:cert} they evaluate to zero for all sufficiently large
$N$. By right exactness of scalar extension the sequence
\[
 \mathcal K\otimes_R\bar S_I\longrightarrow
 \mathcal F_{\bar S}\xrightarrow{\pi\otimes 1}
 D(U,V)\otimes_R\bar S_I\longrightarrow 0
\]
is exact. Take the degree-$a$ component after tensoring the full modules,
where $a\le d$. Let $\iota(k)$ be the image of $k\otimes1$ in $\mathcal
F_{\bar S}$. Since $\bar S_I$ is nonnegatively graded,
\[
 \ker\big((\pi\otimes1)^a\big)
    =\sum_{j\le a}\bar S_I^{a-j}\,\iota(\mathcal K^j).
\]
A starting bubble acts by $\phi$, so $\widetilde E(\iota(k))$ is the
evaluation of the corresponding relation. Hence $\widetilde E$ vanishes
on this kernel, which is therefore zero by Step~3. It follows that
$\pi\otimes1$ is an isomorphism through degree $d$. In this range the
first map $E$ in \eqref{flag:hom} is determined by
\[
                 E\circ(\pi\otimes1)=\widetilde E .
\]
Lifting the input to $\mathcal F_{\bar S}$ and multiplying there gives
scalar compatibility whenever both degrees are in range.

For each pair $(U,V)$ retain from Step~1 the diagrams
$\operatorname{adj}_{U,V}^{-1}(C)$ of degree at most $d$. For each
composable pair $b_1,b_2$ among them with $\deg b_1+\deg b_2\le d$,
choose a homogeneous expansion in $\uu$
\[
        b_2 b_1=\sum_c r^c_{21} c,\qquad
        \deg r^c_{21}=\deg b_1+\deg b_2-\deg c,\qquad r^c_{21}\in R.
\]
Since $R$ is nonnegatively graded, each $c$ with nonzero coefficient is
retained. Include zero products and, for $d\ge0$, expansions of the
identities. Express the coefficients as boundary bubbles and apply
Lemma~\ref{flag:cert} to these finitely many equalities. Choose $N$ large
enough for all these equalities, the relations used in descent and the
two bounds in Step~3. This choice precedes the choice of coefficients in
$\bar S_I$. Writing $b$ also for $\pi(b)\otimes1$, we obtain in $L$
\[
              E(b_2)E(b_1)=\sum_c\phi(r^c_{21})E(c).
\]
Indeed, Lemma~\ref{flag:cert} evaluates the equality between the
composite and its expansion. Independence of the expansion follows from
the kernel calculation.

Take homogeneous $\alpha_i\in\bar S_I$ with $\deg(\alpha_i b_i)\le d$ and
$\deg(\alpha_1 b_1)+\deg(\alpha_2 b_2)\le d$. Since $\bar S_I$ is
nonnegatively graded, the same bounds hold for $b_i$ and $b_2b_1$.
Scalars act on the full Hom spaces, so a coefficient of degree $>d$ may
multiply a map of negative degree. Since the action at the common source
commutes with each map,
\[
 E(\alpha_2 b_2)E(\alpha_1 b_1)
   =\alpha_2\alpha_1\sum_c\phi(r^c_{21})E(c)
   =E\big((\alpha_2 b_2)(\alpha_1 b_1)\big).
\]
Linearity gives the product assertion, including multiplication on either
side by degree-zero idempotents for $d=0$. The second map in
\eqref{flag:hom} preserves composition by reduction modulo $\hbar$. For
$d=0$ the nonpositive degrees are closed under addition, so the
comparison preserves all products in the indicated endomorphism algebras.
\end{proof}

\subsection{The two augmentations}
Put $T(U,V)=\HH^\bullet_{\rm sing}(\cT_U,\cT_V)$ and $S=S_I$. For a
graded coefficient ring $B$ write $B_+=\bigoplus_{j>0}B^j$. In both
augmentations we quotient the full morphism spaces by the action of
positive-degree scalars at the source.

\begin{corollary}[The two augmentations]\label{flag:fibre}
With the same bounds as in Theorem~\ref{flag:compare} there
are compatible isomorphisms
\begin{equation}\label{flag:fibreiso}
 \big(D(U,V)/R_+D(U,V)\big)^{\le d}
   \ \simeq\
 \big(T(U,V)/S_+T(U,V)\big)^{\le d}.
\end{equation}
The comparison preserves composition of maps of degrees $a,b$
whenever $a,b,a+b\le d$. For $U=V$ and $d=0$ it is an
isomorphism of algebras.
\end{corollary}
\begin{proof}
For any graded $\bar S_I$-module $H$ one has in degree $a$
\begin{equation}\label{flag:truncideal}
 (\bar S_{I,+}H)^a=\sum_{k>0}\bar S_I^k H^{a-k}.
\end{equation}
For $a\le d$ we have $a-k\le d$ for every $k>0$. Thus
Theorem~\ref{flag:compare} and scalar compatibility in both directions
identify these subspaces in the first two terms of the comparison. We use
\eqref{flag:truncideal} in the full module, since a positive-degree
scalar need not belong to the nonpositive endomorphism algebra.

The two augmentations agree, so the diagram quotient is $(D\otimes_R\bar
S_I)\otimes_{\bar S_I}\C=D\otimes_R\C$. Since $\hbar\in S_+$, the
quotient of $T/\hbar T$ by $\bar S_{I,+}$ is $T/S_+T$. This proves
\eqref{flag:fibreiso}. For any positive-degree scalar $s$ at the common
source, $g\circ(sf)=(sg)\circ f=s(g\circ f)$. Hence composition descends
to both quotients for $a,b,a+b\le d$.
\end{proof}

\begin{remark}[Lifting the basis before specialization]\label{flag:liftbasis}
Let $\mathcal F$ be the free graded $S$-module on the diagrams
$\operatorname{adj}_{U,V}^{-1}(C)$ of Step~1. Sending each generator to
its lift defines an $S$-linear isomorphism $\mathcal F\to T(U,V)$ through
degree $d$. Indeed, under $\mathcal F/\hbar\mathcal F\simeq\mathcal
F_{\bar S}$ the reduction is $\widetilde E$, which in this range is
$\pi\otimes1$ followed by the first isomorphism in \eqref{flag:hom}. For
surjectivity lift the expansion of a homogeneous map modulo $\hbar$,
subtract it and divide the remainder by $\hbar$. Each iteration lowers
the degree by two. For injectivity reduce a relation modulo $\hbar$ and
divide by $\hbar$, using the absence of $\hbar$-torsion in $T(U,V)$. Both
arguments terminate since both modules are bounded below. For $T(U,V)$
this follows from finite graded right freeness of $\cT_U,\cT_V$ over $S$,
and for $\mathcal F$ from finiteness of the undotted matchings and
positivity of the dot degree. The product comparison takes place modulo
$\hbar$ and requires no multiplicative lift of $R\to\bar S_I$.
\end{remark}

\begin{remark}[A relation among the specialized bubbles]\label{flag:nonflat}
The map $\phi:R\to\bar S_I$ has a nonzero kernel in degree two. Let
$n_{i,1}$ be the first normalized coefficient below the leading monomial.
The opposite-series identity gives $n_{\tau i,1}=n_{i,1}$ in $R$. In the
bimodule model the polynomials cancel in the product
\[
                   \prod_i N_i(u)=u^{\sum_i s_i}.
\]
Consequently the element
\[
          2\sum_{i\in I^+}n_{i,1}+\sum_{f\in\fix}n_{f,1}
\]
maps to zero, although it is nonzero in $R$ by the polynomial description
in Subsection~\ref{C:sec:quotient}. Multiplication by this element is
injective on $R$ and zero on $\bar S_I$, so $\phi$ is not flat. For
$U=V=\one_\kappa$ the map to the extended Hom space kills this element.
Theorem~\ref{flag:compare} compares the extended space with $L$ via the
free module on matching representatives. The common augmentation then
gives \eqref{flag:fibreiso}.
\end{remark}

\subsection{Multiplication on overlapping cup summands}
Fix a nonfixed colour $i$ and a starting weight $\lambda$ with
$1+s_i-\lambda_i=-m$ for some $m\ge0$. For $U=(i,\tau i)$ let $C_a$ and
$D_b$ be the cup and cap with $a$ and $b$ dots on the first step,
respectively. Write $D_b C_a=\gamma_{a+b}$. The normalized bubble
identity in $\uu$ gives
\[
 \gamma_r=0\quad(r<m),\qquad \gamma_m=z_i(\lambda)\ne0.
\]
For a state of weight $\lambda$ reached from $\kappa$ by a fixed finite
sequence of steps, let $\phi$ denote the corresponding bubble map. The monic tower, \eqref{flag:cd}
and the reverse derivative give
\[
 \phi(\gamma_r)=z_i(\lambda)
  [u^{a_i-1}]\,\operatorname{rem}_{P_i}
           \big(u^{r+s_{\tau i}}\widetilde P_{i+1}(u)\big).
\]
The monic polynomial in parentheses has degree $a_i-1+r-m$. Hence the
indicated coefficient is zero for $r<m$ and one for $r=m$. For $r>m$ the
agreement follows from the full series \eqref{flag:res}.

Reversing the columns of $G=(\gamma_{r+s})_{0\le r,s\le m}$ gives a
triangular matrix, so $\det G=(-1)^{m(m+1)/2}z_i(\lambda)^{m+1}$.
Inverting the triangular matrix shows that $(G^{-1})_{bs}$ is homogeneous
of degree $2(m-b-s)$ and vanishes when this degree is negative.
Composition gives
\[
 (C_aD_b)(C_cD_d)=\gamma_{b+c}C_aD_d,\qquad
 e_{ab}=C_a\sum_{s=0}^m(G^{-1})_{bs}D_s,\qquad
 e_{ab}e_{cd}=\delta_{bc}e_{ad}.
\]
Thus $\deg e_{ab}=2(a-b)$. For $b+c>m$, the coefficient $\gamma_{b+c}$
has degree $2(b+c-m)>0$ and can multiply a negative-degree map in a
degree-zero product. After augmentation only $b+c=m$ contributes, with
coefficient $z_i(\lambda)$. Since $i\ne\tau i$, the only matchings are
the straight and cap--cup matchings. In nonpositive degrees the former
gives just the identity after augmentation. The latter gives
$C_aD_b=z_i(\lambda)e_{a,m-b}$ for $a+b\le m$, since the augmented $G$ is
$z_i(\lambda)$ times the antidiagonal permutation matrix. Thus the
augmented algebra in nonpositive degrees is the product of the upper
triangular $(m+1)$-by-$(m+1)$ matrix algebra and the scalar algebra on
$1-\sum_a e_{aa}$. For $m=0$ this is $\C\times\C$ in degree zero. For
$m\ge1$ there are negative-degree maps between distinct summands, such as
$e_{01}$ of degree $-2$. Multiplying on both sides by the same primitive
idempotent leaves only scalar endomorphisms of the corresponding
indecomposable summand in nonpositive degrees.

\subsection{Endomorphisms of indecomposable summands in nonpositive degrees}\label{flag:conclude}

Fix a composite $U$ with source $\kappa$ and take $d=0$ in
Corollary~\ref{flag:fibre}. Put $D=D(U,U)$, $T=T(U,U)$ and let $D_{\rm
cyc}$ be the graded endomorphism algebra of the image of $U$ in $\Q$. All
arrows in the following diagram are surjective graded algebra maps.
\begin{equation}\label{flag:square}
\begin{tikzpicture}[baseline=(B.base),x=1cm,y=1cm]
\node (T) at (0,1.05) {$T^{\le0}$};
\node (D) at (5.0,1.05) {$D^{\le0}$};
\node (A) at (0,0) {$\big(T/S_+T\big)^{\le0}$};
\node (B) at (5.0,0) {$\big(D/R_+D\big)^{\le0}$};
\node (C) at (9.3,0) {$D_{\rm cyc}^{\le0}$};
\draw[ink,thick,->>] (T) -- (A);
\draw[ink,thick,->>] (D) -- (B);
\draw[ink,thick,->] (A) -- node[above,black] {$\sim$} (B);
\draw[ink,thick,->>] (B) -- (C);
\end{tikzpicture}
\end{equation}
The middle isomorphism is the inverse of \eqref{flag:fibreiso}. By
Subsection~\ref{C:sec:quotient} the last arrow imposes the cyclotomic dot
relations on $D/R_+D$. Suppose $U$ has nonzero image in $\Q$. Write
$\pi_{\rm cyc}:D\to D_{\rm cyc}$ for the quotient, $\epsilon_{\bar
S}:\bar S_I\to\C$ and $\epsilon_R:R\to\C$ for the augmentations, and $E$
for the first isomorphism in \eqref{flag:hom} with $d=0$. The composite
from the top left to the bottom right is
\[
 \begin{aligned}
 T^{\le0}&\twoheadrightarrow L(U,U)^{\le0}
 \xrightarrow{\,E^{-1}\,}(D\otimes_R\bar S_I)^{\le0}
 \xrightarrow{\ \Pi\ } D_{\rm cyc}^{\le0},\\
 \Pi(x\otimes a)&=\epsilon_{\bar S}(a)\pi_{\rm cyc}(x).
 \end{aligned}
\]
The identities $\pi_{\rm cyc}(r x)=\epsilon_R(r)\pi_{\rm cyc}(x)$ and
$\epsilon_{\bar S}\phi=\epsilon_R$ make $\Pi$ balanced over $R$. It is
multiplicative since the starting scalars commute with composition, and
surjective since each homogeneous element of $D_{\rm cyc}$ lifts to an
$x$ of the same degree in $D$, hence to $x\otimes1$. The first arrow is
the quotient by $\hbar T$ in the indicated degrees, and $E^{-1}$
preserves products by Theorem~\ref{flag:compare}. By
Corollary~\ref{flag:fibre} reduction by the two positive scalar ideals
gives the factorization in \eqref{flag:square}.

\begin{lemma}\label{flag:singpos}
For every primitive $e\in T^0$,
\begin{equation}\label{flag:EW}
                    e T^{\le0}e=\C e .
\end{equation}
\end{lemma}
\begin{proof}
Move the total twist $\omega$ to the outgoing boundary as in
Subsection~\ref{flag:moves}. Removing it replaces $J$ by
$J'=\omega^{-1}J$ and leaves $I'=I$. Transport along $S_{J'}\to S_J$
identifies the graded endomorphism algebras.

Decompose the untwisted bimodule over the real realization of
Subsection~\ref{flag:moves}. The full singular category is idempotent
complete and the degree-zero endomorphism algebra is finite dimensional.
Let $Y$ be a real indecomposable summand. Since shifts cancel in its
self-Hom, we may ignore an overall shift. Consider the extension
\[
                 A\otimes_{S_{J'}}Y\otimes_{S_{I'}}A
\]
over $\mathbb R$. The parabolics are finitary, the realization is
reflection faithful, and \cite[(4.1.1)]{Will} holds in characteristic
zero by \cite[Remark~4.1.2]{Will}. By \cite[Theorem~7.4.2]{Will}, $Y$ is
a shift of the indecomposable singular Soergel bimodule attached to a
double coset. Taking both smaller parabolics empty in
\cite[Proposition~7.4.3(1)]{Will} identifies the extension, up to shift,
with the ordinary indecomposable indexed by the longest element of this
double coset. Extension is injective on morphisms. Indeed, averaging
splits each invariant-ring inclusion as a module map. Applying these
splittings to the image of $1\otimes y\otimes1$ recovers the original map
at $y$. By \cite[Theorems~1.1 and~3.6, and the consequence following
Theorem~3.6]{EW}, the ordinary indecomposable has no negative
endomorphisms and only scalars in degree zero. In our grading the
diagonal pairing has constant term one and no negative powers. This
proves \eqref{flag:EW} over $\mathbb R$.

The bimodules $\cT_U$, including the summand in Lemma~\ref{flag:ghost},
are defined over $\mathbb R$ independently of the possibly complex
normalizations of the diagram maps. In each degree the bimodule condition
on right-linear maps is a system of real linear equations for the
finitely many left-ring generators. Hence Hom commutes with
complexification. Each real indecomposable remains indecomposable since
its degree-zero endomorphisms are scalar. By graded Krull--Schmidt every
complex indecomposable summand is isomorphic to one in this
decomposition, even if $e$ is not defined over $\mathbb R$. Its graded
endomorphism algebra is $eTe$, proving \eqref{flag:EW}.
\end{proof}

\subsection{Descent to the cyclotomic category}
\begin{lemma}\label{flag:descend}
Let $B\to C$ be a surjective degree-preserving unital
homomorphism of nonpositively graded algebras with
finite-dimensional degree-zero parts. Suppose
$eBe=\C e$ for every degree-zero primitive $e$ of $B$.
Then $pCp=\C p$ for every degree-zero primitive $p$ of $C$.
No nilpotence of the kernel is required.
\end{lemma}
\begin{proof}
Taking the corresponding homogeneous component of a lift gives
surjectivity in each degree. Decompose $1$ into a finite sum of
orthogonal primitive idempotents of $B^0$. For each summand $e$ with
image $\bar e$, the equality
\[
 \bar e C^j\bar e=\operatorname{im}\big(eB^je\longrightarrow C^j\big)
 \qquad(j\le0)
\]
follows by multiplying a homogeneous lift on both sides by $e$. Each
nonzero $\bar e$ therefore satisfies $\bar e C\bar e=\C\bar e$ and is
primitive in $C^0$. These idempotents sum to $1$. By Krull--Schmidt for
the regular right $C^0$-module, $pC^0\simeq\bar e C^0$ for some $\bar
e\ne0$. Choose $a\in pC^0\bar e$ and $b\in\bar e C^0p$ with $ab=p$ and
$ba=\bar e$. The mutually inverse maps $x\mapsto bxa$ and $y\mapsto ayb$
identify $pCp$ with $\bar e C\bar e$ degree by degree. Hence $pCp=\C p$.
\end{proof}

\begin{proof}[Direct proof of Theorem~\ref{main:recognition}]
Fix $b$. By Lemma~\ref{lem:K-minimal-rank} choose $\ii\in I^{r(b)}$ such
that a shift of $P_b$ is a summand of $Ae_\ii$. Apply
Corollary~\ref{flag:fibre} with $U=V=B_{i_{r(b)}}\cdots B_{i_1}1_\kappa$
and $d=0$. Compatibility with products, including multiplication on
either side by degree-zero projectors, makes the inverse comparison in
\eqref{flag:square} an algebra map. Thus we have a unital surjection
$T^{\le0}\twoheadrightarrow D_{\rm cyc}^{\le0}$. Both degree-zero parts
are finite dimensional, by finite graded right freeness and local
finiteness of $S_I$ for $T$, and by Corollary~\ref{cor:basis} for $D_{\rm
cyc}$. Lemmas~\ref{flag:descend} and~\ref{flag:singpos} now give $pD_{\rm
cyc}^{\le0}p=\C p$ for every primitive idempotent $p$ of $D_{\rm cyc}^0$.
The endomorphism algebra of the corresponding summand of $Ae_\ii$ is
opposite to $pD_{\rm cyc}p$ and is unchanged by a grading shift. Hence
$[v^j]C_{bb}(v)=\delta_{j,0}$ for $j\le0$.

For $m\le0$ the left side of \eqref{eq:K-layer-squares} is
$\delta_{m,0}$, so every square on the right vanishes. By
\eqref{eq:K-standard-expansion} we have $d_{ba}(v)\in v\N[v]$ for
$r(a)<r(b)$ and hence $[P_b]\in\mathsf m_b+v\mathcal L_\Delta$.
Theorem~\ref{thm:K-PIM-bar} gives $\beta[P_b]=[P_b]$, so uniqueness in
Theorem~\ref{thm:K-du} gives $[P_b]=\mathsf C_b$. On this class $\Phi$
acts by $\psi\Theta$, whence
\[
   p_b=b^\imath,\qquad t_{ba}(v)=\mathsf d_{ba}(v^{-1})
   \quad\text{for every }a .
\]
Specializing at $v=1$ gives the ungraded assertion. The action
coefficients are the nonnegative, bar-invariant Laurent polynomials in
\eqref{eq:K-positive-projective-action}. For $b\in\mathcal B_n^{\rm
vis}$, Proposition~\ref{prop:K-truncation} gives
$\upsilon_n([E_nP_b])=[P_b]$. Substitution in \eqref{eq:K-decomposition}
and \eqref{eq:K-cell-decomposition} proves both decomposition formulas.
Finally, \eqref{eq:K-Cartan} and Lemma~\ref{lem:K-pure-Cartan} give
\eqref{eq:K-positive-basic} for all pairs of labels.

For both values of $t_*$ and all three cases of \eqref{flag:eq:K-three-table},
Lemma~\ref{flag:sizelemma} supplies the sizes with parameters
\eqref{flag:eq:K-three-parameters}. Only the auxiliary rank varies with
the residue sequence. The root of unity and highest weight are fixed.
\end{proof}

\subsection{Lifting a primitive idempotent before the cyclotomic quotient}
For a prescribed indecomposable summand the two vertical maps in
\eqref{flag:square} yield \eqref{flag:criterion}. Together with
Lemma~\ref{flag:project} this gives a second proof of
Theorem~\ref{main:recognition}.

\begin{lemma}[Positive central coefficients]\label{flag:nil}
Let $B$ be a graded algebra bounded below by $-m$ for some
$m\ge0$, with a central action of a connected nonnegatively
graded ring $S'$. Write $J=S'_+B$. Then
$(J^0)^{m+1}=0$. If $S'_+$ starts in degree two, the exponent
can be reduced to $\lfloor m/2\rfloor+1$. The same bound
holds for $J=\hbar B$ with $\deg\hbar=2$.
\end{lemma}
\begin{proof}
In a product of $r$ homogeneous terms of $J^0$, move the central scalar
factors to the front. The remaining product has degree $\le-r$, or
$\le-2r$ in the two degree-two cases, and vanishes as soon as this bound
is below $-m$.
\end{proof}

\begin{proposition}[Lifting a prescribed primitive idempotent]\label{flag:lift}
Let $p$ be a primitive idempotent of $D^0$. Its image in
$(D/R_+D)^0$ is nonzero and primitive. Under
\eqref{flag:fibreiso} this image lifts to a primitive idempotent
$q$ of $T^0$. One has $pD^{\le0}p=\C p$.
\end{proposition}
\begin{proof}
Consider the vertical arrows in \eqref{flag:square}. The matching basis
bounds $D$ below, and finite graded right freeness of $\cT_U$ bounds $T$
below. By Lemma~\ref{flag:nil} both kernels are nilpotent in degree zero.
In particular the image $\bar p$ of $p$ in $(D/R_+D)^0$ is nonzero.
Multiplying lifts on both sides by $p$ gives a surjection
$pD^0p\twoheadrightarrow\bar p(D/R_+D)^0\bar p$. The source is local, so
the target is local and $\bar p$ is primitive.

Choose $x\in T^0$ lifting the image of $\bar p$ under
\eqref{flag:fibreiso}. Then $x^2-x\in J^0=(S_+T)^0$. Put
$f(t)=3t^2-2t^3$. Then
\[
 f(t)-t\in(t^2-t)\Z[t],\qquad
 f(t)^2-f(t)=(t^2-t)^2(4t^2-4t-3).
\]
These identities hold in $T^0$ since they involve only one element. After
$k$ iterations the error lies in $(J^0)^{2^k}$, so nilpotence gives an
idempotent lift $q$. Since a nilpotent ideal contains no nonzero
idempotent, any nontrivial orthogonal decomposition of $q$ would survive
modulo $J^0$, contradicting primitivity of the image of $\bar p$.

For $J=S'_+B$ and a degree-zero idempotent $e$, centrality gives $eBe\cap
J=eJe=S'_+eBe$. Every $\bar e\bar x\bar e$ lifts to $exe$, whence
$eBe/S'_+eBe\cong\bar e(B/J)\bar e$ in all degrees. The same argument
applies to $J=\hbar B$. Applying this to $p,q$ and using multiplicativity
in \eqref{flag:fibreiso} gives, for $a\le0$,
\[
 \big(pDp/R_+pDp\big)^a
    \ \simeq\ \big(qTq/S_+qTq\big)^a.
\]
By Lemma~\ref{flag:singpos} the right side is zero for $a<0$ and
one-dimensional for $a=0$. If $a<0$ were the least degree with
$pD^ap\ne0$, then \eqref{flag:truncideal} with $R$ in place of $\bar S_I$
would give $(R_+pDp)^a=0$. Thus $pD^ap$ would inject into zero, a
contradiction. Hence $(R_+pDp)^0=0$ as well, and $pD^0p=\C p$.

The idempotents $p,\bar p,q$ remain primitive on forgetting the grading.
Indeed, $pDp$, $\bar p(D/R_+D)\bar p$ and $qTq$ are nonnegatively graded
with scalar degree-zero parts. An idempotent with zero constant component
vanishes, since otherwise squaring would raise its least nonzero degree.
If the constant component is the identity, apply this argument to the
complementary idempotent.
\end{proof}

Alternatively, lift first modulo $\hbar$. Put $D_p=pDp$ and
$D'_p=D_p\otimes_R\bar S_I$. The $R$-linear projection $x\mapsto pxp$
splits, giving $D'_p=p(D\otimes_R\bar S_I)p$ without flatness. The
surjection $(D'_p)^0\to (D_p/R_+D_p)^0$ has nonzero local target. Its
kernel $(\bar S_{I,+}D'_p)^0$ is nilpotent by Lemma~\ref{flag:nil} since
$D'_p$ is bounded below. Thus $(D'_p)^0$ is local. By
Theorem~\ref{flag:compare} the image of $p\otimes1$ in $(T/\hbar T)^0$ is
primitive. The same polynomial lifts it through $(\hbar T)^0$. Both
arguments use nilpotence only in degree zero.

\end{document}